\documentclass[11pt,a4paper]{article}
\usepackage[T1]{fontenc}
\usepackage[margin=29mm,top=27mm,bottom=28mm,headheight=15pt,headsep=13pt]{geometry}
\usepackage{amsmath,amsthm,newtxtext,newtxmath}
\usepackage{enumitem,fancyhdr,xcolor}
\definecolor{ink}{RGB}{22,67,88}
\usepackage{booktabs,tikz,microtype}
\definecolor{teal}{HTML}{006961}
\definecolor{rust}{HTML}{A34520}
\usepackage[colorlinks=true,linkcolor=ink,citecolor=ink,urlcolor=ink]{hyperref}
\newcommand{\PaperTitle}{M\"obius Traces and Region Orders}
\DeclareMathOperator{\Sep}{Sep}
\ifdefined\pdfglyphtounicode
  \pdfglyphtounicode{ij}{0069 006A}
  \begingroup
  \def\mapoperator#1#2{%
    \pdfglyphtounicode{#1text}{#2}\pdfglyphtounicode{#1display}{#2}}
  \mapoperator{product}{220F}       \mapoperator{summation}{2211}
  \mapoperator{intersection}{22C2}  \mapoperator{union}{22C3}
  \mapoperator{logicaland}{22C0}    \mapoperator{logicalor}{22C1}
  \mapoperator{unionsq}{2A06}       \mapoperator{circlemultiply}{2A02}
  \def\mapdelimiter#1#2{%
    \pdfglyphtounicode{#1big}{#2}\pdfglyphtounicode{#1Big}{#2}%
    \pdfglyphtounicode{#1bigg}{#2}\pdfglyphtounicode{#1Bigg}{#2}}
  \mapdelimiter{parenleft}{0028}    \mapdelimiter{parenright}{0029}
  \mapdelimiter{bracketleft}{005B}  \mapdelimiter{bracketright}{005D}
  \mapdelimiter{braceleft}{007B}    \mapdelimiter{braceright}{007D}
  \mapdelimiter{floorleft}{230A}    \mapdelimiter{floorright}{230B}
  \mapdelimiter{ceilingleft}{2308}  \mapdelimiter{ceilingright}{2309}
  \pdfglyphtounicode{parenlefttpA}{239B}\pdfglyphtounicode{parenrighttpA}{239E}
  \pdfglyphtounicode{parenleftexA}{239C}\pdfglyphtounicode{parenrightexA}{239F}
  \pdfglyphtounicode{parenleftbtA}{239D}\pdfglyphtounicode{parenrightbtA}{23A0}
  \endgroup
\fi
\hypersetup{bookmarksdepth=2,pdftitle={\PaperTitle},pdfauthor={Ang Li and Suijie Wang},
 pdfkeywords={Hyperplane arrangements, posets of regions, M\"obius traces,
 Varchenko matrices, oriented matroids, facial weak order, lattice congruences}}
\setlist[enumerate]{label=(\roman*),leftmargin=2em,itemsep=2pt,topsep=4pt}
\numberwithin{equation}{section}
\newtheorem{thm}{Theorem}[section]
\newtheorem{lem}[thm]{Lemma}
\newtheorem{prop}[thm]{Proposition}
\newtheorem{cor}[thm]{Corollary}
\theoremstyle{definition}\newtheorem{ex}[thm]{Example}

\newcommand{\TT}{\mathcal T}
\newcommand{\UU}{\mathcal U}
\newcommand{\HH}{\mathcal H}
\newcommand{\rk}{\operatorname{rk}}
\newcommand{\cl}{\operatorname{cl}}
\newcommand{\pat}[2]{[\,#1\mid #2\,]_R}
\newcommand{\ab}{\{a,b\}}
\newcommand{\yes}{\mathsf A}
\newcommand{\oc}{\mathsf C}
\newcommand{\od}{\mathsf D}
\newcommand{\tocgroup}[1]{\addtocontents{toc}{\protect\par\protect\medskip
  \protect\noindent\protect\textbf{#1}\protect\par\protect\nobreak\protect\smallskip}}
\begin{document}
\thispagestyle{plain}
{\centering
{\LARGE\bfseries \PaperTitle\par}
\medskip
{\large Ang Li and Suijie Wang\par}
{\small School of Mathematics, Hunan University, Changsha 410082, Hunan, P. R. China\par}
{\small
\href{mailto:leonli@hnu.edu.cn}{\texttt{leonli@hnu.edu.cn}}\qquad
\href{mailto:wangsuijie@hnu.edu.cn}{\texttt{wangsuijie@hnu.edu.cn}}\par}
}

{\linespread{1}\selectfont\setlength{\leftmargini}{0pt}
\begin{abstract}
For a finite central arrangement of real hyperplanes, the poset
of regions is determined up to isomorphism by a single polynomial.
Let $N_B$ be its M\"obius matrix at the base chamber $B$ and
$V(x)$ the Varchenko matrix with a variable for each hyperplane.
For any fixed $k\ge3$, two such orders are isomorphic if and only
if the corresponding traces $\operatorname{tr}((N_BV(x))^k)$ agree
up to a permutation of the variables.

For real affine arrangements the first two traces are independent
of $B$. The first classifies labeled intersection posets and the
second classifies chamber sign sets up to reorientation. Even the
full sequence need not detect whether the order is a lattice.
For every $k\ge3$ the constant and linear terms of the cone trace
in the variable at infinity recover the sign set and the base
together up to reorientation.

Each trace is absolutely irreducible if the normal matroid is
connected of rank at least two. We characterize region lattices
by pairs of upward walls. For a central arrangement with a region
lattice, the first trace and the base walls determine which incident
faces induce lattice quotients. Ordering the intervals of nonzero M\"obius
value by endpoints gives the facial weak order. For a nonempty finite poset,
the endpoint order on these intervals is a semidistributive lattice
if and only if the original poset is one. The same equivalence
holds for congruence uniformity.
\end{abstract}}

\setcounter{tocdepth}{1}
\makeatletter
{\small\linespread{.88}\selectfont
 \setlength{\medskipamount}{4pt plus 1pt minus 1pt}%
 \setlength{\smallskipamount}{1.6pt plus .5pt minus .5pt}%
 \renewcommand*\l@section{\@dottedtocline{1}{0em}{2.1em}}
 \medskip
 {\noindent\large\bfseries\contentsname\par}
 \smallskip
 \@starttoc{toc}}
\makeatother

\par\vfill
\noindent\begin{minipage}{\textwidth}
\footnotesize
\hrule width .28\linewidth height .4pt
\smallskip
\end{minipage}\par
\newpage

\section{Introduction}

How much of a poset of regions can be recovered from one polynomial?
For a real hyperplane arrangement the chamber graph determines
the separating sets up to relabeling~\cite{BEZ,KM}. A choice of base chamber then
determines the order. We will recover this information from the
trace of a power of a matrix indexed by the chambers. The power
matters, as does the distinction between central and affine
arrangements.

\subsection{What a single trace determines}

Let $\mathcal A=\{H_e:e\in E\}$ be a finite arrangement of distinct
affine hyperplanes in a finite-dimensional real vector space $V$.
Choose defining forms $\alpha_e(v)=a_e(v)-b_e$, where $a_e$ is
linear. The connected components of the complement are the
\emph{chambers}. We identify each chamber with its vector of signs
and write $\TT=\TT(\mathcal A)$ for the resulting subset of
$\{+,-\}^E$. A \emph{reorientation} reverses a fixed set of
coordinates in every vector. For a pair $(\TT,B)$ it acts on the
distinguished chamber $B$ as well.

Write $\Sep(R,Q)$ for the labels separating $R$ and $Q$.
The chamber graph joins chambers differing in one sign.
Edelman's poset of regions~\cite{Edelman} with base $B$ is
the order $P_B$ on $\TT$ given by
\[
 R\le_B Q\quad\Longleftrightarrow\quad
 \Sep(B,R)\subseteq\Sep(B,Q).
\]
Let $Z_B=(\mathbf1_{\{R\le_B Q\}})_{R,Q\in\TT}$ be its zeta matrix
and $N_B=Z_B^{-1}=(\mu_B(R,Q))_{R,Q\in\TT}$ its M\"obius matrix.
For indeterminates $x=(x_e)_{e\in E}$ put $x^D=\prod_{e\in D}x_e$
and $x_D=(x_e)_{e\in D}$. The Varchenko matrix~\cite{Varchenko}
has entries $V(x)_{R,Q}=x^{\Sep(R,Q)}$. We define the
\emph{$k$th M\"obius trace} by
\[
 \mathfrak M_k^B(\mathcal A,x)=\operatorname{tr}\bigl((N_B V(x))^k\bigr),
 \qquad k\ge1.
\]
In particular,
\[
 \mathfrak M_1^B(\mathcal A,x)
    =\sum_{R\le_B Q}\mu_B(R,Q)x^{\Sep(R,Q)}.
\]
Setting all variables equal to $t$ gives the M\"obius polynomial
of $P_B$~\cite[Section~1]{JDposet}, since the rank difference on
$[R,Q]_B$ is $|\Sep(R,Q)|$. In a higher power each summand
involves a cyclic sequence of intervals. The weight of each step
records the hyperplanes separating the upper endpoint of one
interval from the lower endpoint of the next.

Write $X_D=\bigcap_{e\in D}H_e$, with $X_\varnothing=V$. The
intersection poset $L(\mathcal A)$ consists of the nonempty $X_D$,
ordered by reverse inclusion, with atoms labeled by $E$. The
arrangement is \emph{central} if $X_E\ne\varnothing$.
The \emph{normal matroid} $M$ records the linear independence of
the $a_e$. Its rank $r$ is the rank of the arrangement.
A circuit is a minimally dependent set of normals. The components
of $M$ are those of the graph joining labels in a common circuit.

\begin{thm}[Reconstruction]\label{mainrec}
Let $\mathcal A,\mathcal A'$ have the same label set and respective
base chambers $B,B'$. The first two traces are independent of the base.
\begin{enumerate}
\item The first traces agree if and only if the intersection posets
are isomorphic by a map preserving the atom labels.
\item The second traces agree if and only if the chamber sign sets
agree up to reorientation. Every single trace of order $k\ge2$
determines this reorientation class.
\item Suppose both arrangements are central. For each fixed $k\ge3$,
the $k$th traces agree if and only if a reorientation carries
$(\TT(\mathcal A),B)$ to $(\TT(\mathcal A'),B')$.
\end{enumerate}
In \textup{(iii)}, equality up to permutation of the variables is
equivalent to $P_B\simeq P_{B'}$ as abstract posets.
\end{thm}

We omit $B$ from $\mathfrak M_1$ and $\mathfrak M_2$.
Both distinctions in the theorem are strict. Two central arrangements
of six planes with the same labeled intersection lattice have
coefficients $768$ and $780$ at $t^2$ in their equal-weight second
traces (Theorem~\ref{twofamilies}). For three concurrent lines the
third trace identifies the unique line that does not bound $B$
(Example~\ref{penciltest}).

The proof uses three different features of the trace.
Setting $x_e=1$ deletes $H_e$. Setting the remaining variables
to zero then counts the chambers of the deletion
(Theorem~\ref{compression}). These values determine the
multiaffine first trace. The supports of its monomials are exactly
the sets $E_X=\{e:X\subseteq H_e\}$ for $X\in L(\mathcal A)$.
Ordering them by inclusion proves \textup{(i)}. In the variables
$x_e-1$ the same polynomial is a multivariate Tutte specialization
at $q=-1$ (Theorem~\ref{threeforms} and~\cite[Definition~7.1]{ArdilaMulti}).

For \textup{(ii)} suppose first that the arrangement is central
of rank $r$. It suffices to recover the signs of the maximal
minors of a matrix of normals. On $r+2$ spanning labels the space of dependences
has dimension two. Its nonzero coordinate forms define points of
a projective line. Mixed second derivatives determine the cyclic
order of these points up to reversal. The resulting local orders
determine signs of products of four minors. The main difficulty
is to show that these products determine the individual signs up
to reorientation and one overall sign. Lemma~\ref{gluing} proves
this even when all the spanning sets must contain a prescribed
label, a restriction needed for the affine case.

For \textup{(iii)} orient the forms positively on $B$. On a circuit
exactly two opposite vertices of the sign cube are missing. For
$k\ge3$ the trace of the circuit is invariant under exchanging two variables
exactly when the two coefficients in the dependence have the same
sign (Theorem~\ref{circuitsign}). This recovers the signed circuits
relative to $B$. Section~\ref{orderproof} concludes the proof.

\subsection{The base chamber in an affine arrangement}

Two points on a line give three chambers. With an end chamber as
base the order is a chain. With the middle chamber as base it has
two maximal elements. In either case the first trace is
$3-x_1-x_2$. In fact the two bases give identical traces at every
order. For each $r\ge1$ consider the coordinate hyperplanes in
$\mathbb R^r$ together with $\sum_i v_i=1$, where the $v_i$ are
the coordinates. The normal matroid is connected and
all bases give the same characteristic polynomial of $N_BV(x)$,
yet one gives a lattice and another gives an order with $r+1$
maximal elements (Theorem~\ref{affspectral}).

To see what information suffices, form the cone
$\widehat{\mathcal A}$ in $V\oplus\mathbb R$ with equations
$a_e(v)-b_e t=0$ and $t=0$. Give the hyperplane at infinity $t=0$
the label $g$ and variable $y$. Lift $B$ to the chamber
$\widehat B=(B,+)$ meeting the slice $t=1$. For fixed $k\ge3$ put
\[
 H_B(x,y)=\mathfrak M_k^{\widehat B}(\widehat{\mathcal A},(x,y)).
\]

\begin{thm}\label{firstmark}
For two real affine arrangements on the same labels and each fixed
$k\ge3$, the following are equivalent.
\begin{enumerate}
\item A reorientation carries one chamber sign set to the other
and matches the base chambers.
\item The cone traces agree modulo $y^2$.
\item The cone traces agree as polynomials in $x$ and $y$.
\end{enumerate}
\end{thm}

By Proposition~\ref{slice}, the two halves of the cone give
\[
 H_B(x,y)\equiv
  2\mathfrak M_k^B(\mathcal A,x)+y\,\partial_yH_B(x,0)\pmod{y^2}.
\]
The constant term recovers the chamber signs up to reorientation
by Theorem~\ref{affrecover}. The linear term gives the missing
relative signs on circuits through $g$ (Section~\ref{firstmarksec}).
For the two points above, label them from left to right. At $k=3$
the coefficients of $x_1^2x_2y$ and $x_1x_2^2y$ are $(6,24)$,
$(6,6)$ and $(24,6)$ for the left, middle and right bases,
respectively (Example~\ref{penciltest}).

How many variables must vary together? Restrict each polynomial
below to all coordinate faces of $[0,1]^E$ of dimension at most
$d$, fixing the other coordinates at zero or one. For affine
arrangements of rank $r\ge1$ the least uniform bounds are
as follows (Corollary~\ref{affthreshold}).
\begin{center}
\begin{tabular}{@{}llc@{}}
\toprule
Data recovered & Polynomial & Least $d$\\
\midrule
Labeled intersection poset & $\mathfrak M_k^B,\ k\ge1$ & $0$\\
Chamber signs up to reorientation & $\mathfrak M_k^B,\ k\ge2$ & $2$\\
Based signs up to reorientation & $H_B\bmod y^2,\ k\ge3$ & $r+1$\\
\bottomrule
\end{tabular}
\end{center}
In the last row we restrict both coefficients in $y$. For central
arrangements of rank $r\ge2$ the same bounds hold with the ordinary
trace throughout (Theorem~\ref{freethreshold}).

\subsection{Factorization and chamber weights}

For a fixed labeled central arrangement and any fixed $k\ge3$, two
bases give the same trace precisely when their separating labels
form a union of components of $M$
(Corollary~\ref{componentbase}). The first trace already determines
these components. Write $\mathcal A|S$ for the subarrangement
on $S$ and $B|_S$ for its chamber containing $B$.

\begin{thm}\label{traceproduct}
For every real affine arrangement, base $B$, integer $k\ge1$
and partition $E=X\sqcup Y$ into nonempty parts, the following
are equivalent.
\begin{enumerate}
\item $\rk_M X+\rk_M Y=\rk_M E$.
\item Restriction of signs induces an isomorphism
$P_B\longrightarrow P_{B|_X}\times P_{B|_Y}$.
\item $\mathfrak M_k^B=G(x_X)H(x_Y)$ over $\mathbb C$.
\end{enumerate}
With $G(\mathbf1)=H(\mathbf1)=1$, the factors are the traces
of the two subarrangements. Every nontrivial direct product
decomposition of $P_B$ arises this way, up to isomorphism and
permutation of the factors. The finest partition is the component
partition of $M$.
\end{thm}

The proof in Section~\ref{prodsec} uses distances in the chamber graph.
For $k>1$ two factors could still share a variable.
On a component of rank at least two, a calculation on circuits
excludes this possibility (Section~\ref{absolute}).

\begin{thm}\label{affirred}
If the normal matroid of a real affine arrangement is connected
of rank at least two, then $\mathfrak M_k^B$ is irreducible over
$\mathbb C$ for every $B$ and every $k\ge1$.
\end{thm}

For two or more parallel hyperplanes we prove absolute
irreducibility for $k=1,2,3$ (Proposition~\ref{parallelirred}).

A real polynomial is stable if it never vanishes when all
variables have positive imaginary part. The first trace is stable
if and only if choosing one hyperplane per parallel class gives
independent normals. Equivalently, some base gives a distributive
region lattice (Theorem~\ref{mainstable}).

Chamber weights give another description of the three invariants.
Since $V(\mathbf0)=I$, its inverse exists over the rational
function field. Put $w(x)=V(x)^{-1}\mathbf1$ and let $z$ be an
independent set of variables.
For arrangements on the same labels, the two entries in each row
determine one another (Corollary~\ref{weightlevels}).
\[
\begin{array}{c@{\qquad\longleftrightarrow\qquad}l}
 \mathfrak M_1 & \displaystyle\sum_{R\in\TT} w_R(x)\\[3pt]
 \mathfrak M_2 & \displaystyle K_{\mathcal A}(x,z)=\sum_{R\in\TT}w_R(x)w_R(z)\\[3pt]
 H_B\bmod y^2\ (k\ge3) & (K_{\mathcal A}(x,z),w_B(x)).
\end{array}
\]
On the right it suffices to know which squarefree coefficients
at the origin are nonzero. The first sum is the multivariate
magnitude of the chamber graph. At equal weights, magnitude, the first trace and the
Tutte polynomial determine one another in central rank three.
In affine rank three and central rank four equal Tutte polynomials
can give different magnitudes (Section~\ref{diagonals}).

\subsection{When is the region order a lattice?}

Call $B$ a \emph{lattice base} if $P_B$ is a lattice. The second
trace determines the set of lattice bases up to reorientation.
To test a given base, we return to the question of a local
criterion raised by Bj\"orner, Edelman and Ziegler~\cite[p.~273]{BEZ}
and Reading~\cite[Problem~9.1]{Reading}.

A \emph{wall} of a chamber $R$ is a label $a$ whose hyperplane
supports a facet of $\overline R$. It is upward if the neighbor
$R^a$ across it covers $R$ in $P_B$. Two upward walls $a,b$
\emph{force} a third upward wall $c$ if $R^a,R^b$ have a common
upper bound and $R^c$ lies below every such bound. Two walls
meet in a ridge if their closed facets intersect in codimension two.

\begin{thm}\label{mainlocal}
For a chamber $B$ the following are equivalent.
\begin{enumerate}
\item $P_B$ is a lattice.
\item At every chamber, each pair of distinct upward walls meets
in a ridge or forces a third upward wall.
\item There is a chamber $U$ with $\Sep(B,U)=E$. At every chamber,
each pair of distinct upward walls meets in a ridge of the lifted
chamber in the cone or forces a third upward wall in $P_B$.
\end{enumerate}
\end{thm}

Condition \textup{(ii)} uses affine ridges. For the middle chamber
of the two-point example the lifted facets meet at the cone vertex,
but the covers have no common upper bound. This explains the extra
requirement in \textup{(iii)}. The proof in Section~\ref{affine}
shows why \textup{(ii)} alone implies the existence of $U$.

The criterion tests pairs of walls at a chamber. It need not be
possible to recognize a forced wall in a small neighborhood.
For even $n\ge8$, the least radius for deciding the lattice property
by imposing the same condition on every rooted ball in the
sign-labeled chamber graph of a central rank-four arrangement on
$n$ labels lies between $\lceil(n-2)/4\rceil$ and $n/2$
(Theorem~\ref{radius}).

\subsection{Faces, quotients and intervals}

The nonempty sign classes of the defining forms, now allowing
zero signs, are the relatively open faces. A face $F$ is incident
to a chamber $R$ if $F\subseteq\overline R$. Let $\TT_F$ be the
set of such chambers. In the two-point example the whole
chain is the only interval lost upon changing the base to the
middle chamber. It is also the only interval of M\"obius value
zero. In general, writing $\operatorname{Int}(P_C)$ for the
nonempty closed intervals viewed as chamber sets, we have
\[
 \bigcap_{C\in\TT}\operatorname{Int}(P_C)
   =\{\TT_F:F\text{ a face}\}
   =\{[R,Q]_B:\mu_B(R,Q)\ne0\}.
\]
The endpoints may change with $B$. The second equality is
Edelman's formula~\cite[Theorem~1.11]{Edelman}. For the first
see Theorem~\ref{universalinterval} and~\cite[Theorem~4.9]{KM}.

For a finite poset $P$, order its M\"obius support by endpoints,
\[
 \mathcal I_\mu(P)=\{[a,b]:a\le b,\ \mu_P(a,b)\ne0\},\qquad
 [a,b]\le[c,d]\ \Longleftrightarrow\ a\le c,\ b\le d .
\]
For $P_B$ this is the facial weak order $W_B$, given on signs
by the coordinate chains $B_e<0<-B_e$. Reverse inclusion of the
same chamber sets gives ordinary face incidence. For any real affine arrangement $W_B$ is a lattice if and
only if $P_B$ is, and the same holds for meet-semilattices. In the lattice case the chambers form
a sublattice of $W_B$ (Theorem~\ref{fwlat}). For the central case
see Dermenjian, Hohlweg, McConville and Pilaud~\cite{DHMP}.

For a face $F$ incident to $B$, restrict the arrangement to the
affine span $X$ of $F$ by taking the distinct nonempty proper
sections $H_e\cap X$. Let $Q_F$ and $W_F^X$ be the region order
and the facial weak order of this restriction based at $F$.
A restriction chamber is a face of $\mathcal A$. Filling its
zero signs with those of $B$ gives an embedding
$j_{B,F}:Q_F\to P_B$. When does this embedding admit a lattice
retraction?

Let $[x^D]f$ denote the coefficient of $x^D$ in $f$. For
$S\subseteq E$ let $\xi_S$ have zeros on $S$ and ones elsewhere.
Write $\cl_M S$ for the labels whose normals belong to the span of
the normals indexed by $S$.

\begin{thm}\label{facialtracequot}
Suppose $\mathcal A$ is central, $P_B$ is a lattice and $F$ is
incident to $B$. Let $I$ be the walls of $B$ containing $F$ and
$J$ the remaining walls. Put $L_I=\cl_M I$ and $L_J=\cl_M J$.
Then
\[
 \big|[x^{L_I}]\mathfrak M_1(\mathcal A,x)\big|
       \ \ge\ \mathfrak M_1(\mathcal A,\xi_{L_J}).
\]
The following conditions are equivalent.
\begin{enumerate}
\item Equality holds.
\item There is a lattice homomorphism $p:P_B\to Q_F$ with
$p j_{B,F}=\operatorname{id}_{Q_F}$.
\item There is a map $p$ with $p j_{B,F}=\operatorname{id}_{Q_F}$
for which the rule $[R,Q]\mapsto[p(R),p(Q)]$ defines a lattice
homomorphism $\rho:W_B\to W_F^X$.
\end{enumerate}
When they hold, $p$ and $\rho$ are unique and surjective.
\end{thm}

The two sides count chambers of the restriction and of the
subarrangement on $L_J$, respectively. The proof compares them
by deletion (Sections~\ref{q:trace} and~\ref{facequotient}).
There is also a global characterization (Theorem~\ref{mainquot}).
For a real affine arrangement, require that for every incident pair
$(B,F)$ both $P_B$ and $Q_F$ be lattices and $j_{B,F}$ admit
a lattice retraction. This holds if and only if the arrangement
modulo the common kernel of its normals is a product of central
arrangements of rank at most two.

\subsection{The endpoint order for finite posets}
The endpoint order on $\mathcal I_\mu(P)$ need not be a lattice
even when $P$ is a lattice (Example~\ref{sevenbin}).
Recall that a lattice is \emph{semidistributive} if it satisfies
\[
 x\vee y=x\vee z\quad\Longrightarrow\quad x\vee(y\wedge z)=x\vee y
\]
and its dual. A finite lattice is \emph{congruence uniform} if the
map sending a join-irreducible $j$ to the congruence generated by
$j$ and its unique lower cover is a bijection onto the
join-irreducible congruences, and the dual map is also a bijection.

\begin{thm}\label{maintransfer}
Let $P$ be a nonempty finite poset. For either property
\emph{semidistributivity} or \emph{congruence uniformity},
$P$ is a lattice with that property if and only if
$\mathcal I_\mu(P)$ is a lattice with the same property.
In particular, the equivalence holds for $P_B$ and $W_B$.
\end{thm}

For a complete lattice $L$ let $\mathcal N(L)$ be the intervals
in which the atoms join to the top and the coatoms meet to the
bottom, ordered by endpoints. Complete semidistributivity means that
$x\vee y_i=z$ for all members of a nonempty family implies
$x\vee\bigwedge_i y_i=z$, and that the dual law holds. Theorem~\ref{hansoncriterion}
gives a necessary and sufficient condition for these intervals to
form a lattice when either endpoint condition implies the other,
answering Hanson's Question~2.15~\cite{Hanson}.
Moreover, $L$ is completely semidistributive if and only if
$\mathcal N(L)$ is a completely semidistributive complete lattice
(Theorem~\ref{csdtransfer}). This answers the corresponding part of
his Question~7.15. The proof of Theorem~\ref{maintransfer}
in Section~\ref{arrapp} gives Dermenjian's conjectures for simplicial arrangements and finite Coxeter groups
\cite[Conjectures~5.4.9--5.4.10]{DermThesis}.

Finally let a linear functional nonconstant on every edge orient
the graph of a simple convex polytope as the Hasse diagram of a
lattice $L$. Every directed path with both endpoints in a face
stays in that face. The vertex sets of the nonempty faces are
exactly the intervals in $\mathcal I_\mu(L)$
(Theorem~\ref{hershface} and Corollary~\ref{polyweak}).
The path assertion proves the face nonrevisiting conjecture of
Hersh~\cite[Conjecture~1 in the preprint]{Hersh}.

\tocgroup{Reconstruction}

\section{Real arrangements and their cones}\label{prelim}

Write $\rk S$ for $\rk_M S$ and $\cl_M S$ for closure in the
normal matroid. Thus
\[
 \rk S=\dim\operatorname{span}\{a_e:e\in S\},\qquad
 \cl_M S=\{f\in E:a_f\in\operatorname{span}\{a_e:e\in S\}\}.
\]
A label in no circuit is a coloop. For a central arrangement
we take a common point as origin. Passing to the quotient by $\bigcap_e\ker a_e$
makes the arrangement \emph{essential}, so that its rank equals
the ambient dimension. This preserves all face signs and codimensions.

\subsection{Faces and the chamber graph}
Write $\mathcal F$ for the relatively open faces, identified with
their sign vectors. The chambers are the faces with no zero signs.
For sign vectors $X,Y$ put $X^0=\{e:X_e=0\}$ and write $X\preceq Y$
if $Y$ agrees with $X$ on all nonzero entries of $X$. On faces this
means $X\subseteq\overline Y$, and $\operatorname{codim}X=\rk X^0$.
Composition $X\circ Y$ fills the zeros of $X$ from $Y$. For faces this
is realized by a short segment from a point of $X$ towards one of $Y$.
For any sign vector $F$, write $-F$ for the vector obtained by
reversing all nonzero signs. If $F$ is a face, then $-F$ is a face
in the central case but need not be one in the affine case.

Write $\Sep(X,Y)=\{e:X_eY_e=-1\}$, identifying the signs with
$0,\pm1$. For chambers these are exactly the differing signs.
Recall that $P_B$ orders $\TT$ by inclusion of $\Sep(B,\cdot)$.
If $P\le_B U$, then $[P,U]_B=[P,U]_P$ as ordered sets. Indeed,
\[
 [P,U]_B=\{R\in\TT:\Sep(P,R)\subseteq\Sep(P,U)\},
\]
and for $R,Q$ in this interval,
$R\le_B Q$ if and only if $\Sep(P,R)\subseteq\Sep(P,Q)$.
This holds because $P$ agrees with $B$ on $\Sep(P,U)$ and all
other signs are constant on the interval. For arbitrary $P,U$
we write $[P,U]$ for the interval with base $P$.

The chamber graph joins chambers that differ in one sign. A generic
segment from $P$ to $Q$ crosses the separating hyperplanes once each
and no others. It follows that the graph distance is
$d(P,Q)=|\Sep(P,Q)|$. In particular,
\[
 R\le_B Q\quad\Longleftrightarrow\quad
 d(B,Q)=d(B,R)+d(R,Q),
\]
since $\Sep(R,Q)=\Sep(B,R)\mathbin{\triangle}\Sep(B,Q)$.
Every shortest path from $B$ to $Q$ is a saturated chain.
Thus the chamber graph is the undirected cover graph of $P_B$
and $\rk_{P_B}R=d(B,R)$. Write $R\lessdot_B Q$ for a cover,
$R^e$ for the sign vector obtained by reversing $R_e$, and
$W(R)=\{e:R^e\in\TT\}$ for the wall labels of $R$.

The graph also determines its edge labels up to permutation.
For edges $ab$ and $uv$ the Djokovi\'c--Winkler relation
\cite{Djokovic,Winkler} is
\begin{equation}\label{edgeclass}
 d(a,u)+d(b,v)\ne d(a,v)+d(b,u).
\end{equation}
Counting one coordinate at a time shows that this holds exactly
when the two edges cross the same hyperplane. Every label occurs,
as one sees by crossing the hyperplane away from all the others.
Starting at a chosen vertex with all signs positive, reverse
the corresponding coordinate along each edge of a path. This
recovers the sign set up to reorientation and relabeling.

For central arrangements the chamber signs are the topes of
the oriented matroid~\cite{OM}. For reconstruction from the tope
graph see~\cite{BEZ} and, for simple complexes of oriented matroids,
Knauer and Marc~\cite[Corollary~4.10]{KM}.

\subsection{Coning and the affine slice}
To see why $F\circ(-B)$ is a chamber for every face $F$ even when
$-B$ is not, we pass to the cone $\widehat{\mathcal A}$. Its
hyperplanes in $V\oplus\mathbb R$ are $a_e(v)-b_e t=0$ for $e\in E$
and the hyperplane at infinity $H_g=\{t=0\}$. We keep the label $g$
distinguished. The chamber sign set of the cone is
\begin{equation}\label{conechambers}
 \TT(\widehat{\mathcal A})=
 \{(R,+),(-R,-): R\in\TT(\mathcal A)\}.
\end{equation}
Indeed every positive ray with $t>0$ meets $t=1$, and the other
half follows by negation. Each affine face $F$ lifts uniquely to
a cone face $\widehat F=(F,+)$ of the same codimension. In particular,
$\widehat B=(B,+)$. Composing $\widehat F$ with $\widehat B$ and
$-\widehat B$ preserves its positive $g$-coordinate and gives, on
the slice $t=1$, the least and greatest chambers incident to $F$
in $P_B$, respectively.

For $D\subseteq E$, the matroid $\widehat M$ of the cone satisfies
\begin{equation}\label{conerank}
 \rk_{\widehat M}D=\rk_M D+\mathbf1_{\{X_D=\varnothing\}},\qquad
 \rk_{\widehat M}(D\cup\{g\})=\rk_M D+1.
\end{equation}
This is the rank test for consistency of the linear system
$a_e(v)=b_e$ for $e\in D$. It realizes the correspondence
between semimatroids and pointed matroids in
Ardila~\cite[Theorem~5.4]{ArdilaSemi}, with $g$ as the distinguished element.

\begin{lem}[Mandel's criterion and the affine slice]\label{signfaces}
For a central arrangement a sign vector $F$ is a face if and only
if $F\circ R$ is a chamber for all chambers $R$. For an affine
arrangement the chamber signs likewise determine all faces and
their incidences.
\end{lem}
\begin{proof}
The central assertion is Mandel's theorem on recovering covectors
from topes~\cite[Theorem~4.2.13]{OM}. In the affine case,
\eqref{conechambers} gives the topes of the cone. Apply the central
criterion there and keep the covectors with positive $g$-coordinate.
Their sign order gives the incidences on the slice $t=1$.
\end{proof}

\section{M\"obius traces, deletion and changes of base}\label{deletionsec}

The matrix $N_B$ records oriented intervals. Their endpoints change
with $B$, but the chamber sets of the intervals with nonzero
M\"obius value do not. We first identify these sets. We then show
how grouping chambers by their signs on a subset of the labels
acts on $N_B$ and on every trace.

\subsection{The face expansion}\label{cyclicfaces}
For a face $F$ put $a_B(F)=F\circ B$ and $b_B(F)=F\circ(-B)$.
These chambers agree on the nonzero signs of $F$ and differ
on $F^0$. Hence the chambers incident to $F$ form the interval
\[
 \TT_F=\{R\in\TT:F\preceq R\}=[a_B(F),b_B(F)]_B .
\]
The endpoints may vary with the base, but the chamber set is fixed.

Write $\epsilon_F=(-1)^{\operatorname{codim}F}$ and
$E_{P,Q}$ for a matrix unit. The first identity below puts Edelman's
formula for the M\"obius function of an affine region order
\cite[Lemma~1.2 and Theorem~1.11]{Edelman} in matrix form.
For the topology of the intervals see Edelman and Walker~\cite{EW}
and the central formulation in~\cite[Theorem~5.4]{DHMP}.

\begin{lem}[Edelman's formula and deletion of faces]\label{covexp}
For any real affine arrangement,
\begin{equation}\label{omface}
 N_B=\sum_{F\in\mathcal F}\epsilon_F E_{a_B(F),b_B(F)} .
\end{equation}
For each face $G$ of the subarrangement $\mathcal A|S$,
\begin{equation}\label{covsum}
 \sum_{F|_S=G}\epsilon_F=(-1)^{\operatorname{codim}G}.
\end{equation}
\end{lem}
\begin{proof}
Quotienting by $\bigcap_{e\in E}\ker a_e$ makes the normals
span the dual space, as in Edelman's setting. This preserves the
region order and the codimensions of faces. For $R\le_B Q$ the
interval $[R,Q]_B$ is unchanged on taking $R$ as base, by
Section~\ref{prelim}. Edelman's formula at this base gives
$\mu_B(R,Q)=0$ unless some face $F\subseteq\overline R$ satisfies
$F^0=\Sep(R,Q)$, in which case $\mu_B(R,Q)=\epsilon_F$.
Such a face is unique since its nonzero signs agree with $R$.
As $R$ agrees with $B$ on $\Sep(R,Q)$, the two chambers are then
$a_B(F)$ and $b_B(F)$. Conversely these endpoints are comparable
in that order and differ precisely on $F^0$. This proves~\eqref{omface},
including the diagonal terms from the chambers.

Finally, inserting one hyperplane either leaves a relatively open
face unchanged or cuts it into two cells of its dimension and one
of dimension one less. In either case the total signed weight is
unchanged. Iteration proves~\eqref{covsum}.
\end{proof}

Substituting~\eqref{omface} into the trace gives a single expansion
over ordered tuples of faces. For $k\ge1$ and $F_{k+1}=F_1$,
\[
 \mathfrak M_k^B(\mathcal A,x)
   =\sum_{F_1,\ldots,F_k\in\mathcal F}
      \prod_{i=1}^k
      \left(\epsilon_{F_i}\,x^{\Sep(b_B(F_i),a_B(F_{i+1}))}\right).
\]
Indeed, the matrix unit for $F_i$ selects row $b_B(F_i)$ of $V(x)$.
Closing the product under the trace selects column $a_B(F_1)$
in the last factor. Only the endpoints depend on $B$.

\subsection{Intervals common to all bases}\label{commonearly}
We compare intervals as subsets of $\TT$. Write $\operatorname{Int}(P_C)$
for the family of nonempty closed intervals of $P_C$, including
singletons. Which intervals retain this property at every base?

Edelman's formula~\cite[Theorem~1.11]{Edelman} gives the second
equality below (Lemma~\ref{covexp}). In the central case Reading
\cite[Sections~3--4, Theorem~4.2]{ReadingFans} recovers the face
order by reverse inclusion using Edelman and Walker's interval
theorem~\cite[Theorem~2.2]{EW}. The first equality can also be deduced
from Knauer and Marc's characterization of faces by antipodal
subgraphs~\cite[Theorem~4.9]{KM}. We give a proof using the
two halves of the cone.

\begin{thm}[Common intervals]\label{universalinterval}
For every fixed base $B$,
\begin{equation}\label{commonidentity}
 \bigcap_{C\in\TT}\operatorname{Int}(P_C)
 =\{\TT_F:F\text{ a face}\}
 =\{[R,Q]_B:\mu_B(R,Q)\ne0\}.
\end{equation}
Each face occurs once, with
\[
 \TT_F=[a_B(F),b_B(F)]_B,\qquad
 \mu_B(a_B(F),b_B(F))=(-1)^{\operatorname{codim} F}.
\]
Inclusion among these subsets reverses the face order.
\end{thm}
\begin{proof}
Let $X$ record the signs common to a nonempty family $\mathcal S$
of chambers, with zeros at the varying coordinates. For a fixed
base $C$, we have
\[
 \mathcal S\in\operatorname{Int}(P_C)
 \quad\Longleftrightarrow\quad
 \mathcal S=\{R\in\TT:X\preceq R\}
 \ \text{ and }\ X\circ C,\,X\circ(-C)\in\TT .
\]
Indeed, on each varying coordinate some chamber of $\mathcal S$
agrees with $C$ and another disagrees. If $\mathcal S$ is an
interval, its minimum must therefore agree with $C$ on all such
coordinates and its maximum must disagree on all of them. Thus
the endpoints are $X\circ C$ and $X\circ(-C)$. Whenever these
are chambers, the interval between them consists of all chambers
extending $X$, by inclusion of separation sets.

For a face $F$ these endpoints exist at every base and give
$\TT_F$. Its common signs recover $F$, and inclusion of the
chamber sets reverses the face order.

Conversely, if $\mathcal S$ is an interval at every base, its
endpoints account for both halves of the cone in~\eqref{conechambers}.
Indeed,
\[
 (X,+)\circ(C,+)=(X\circ C,+),\qquad
 (X,+)\circ(-C,-)=(X\circ(-C),+).
\]
Both products are chambers for every $C\in\TT$. By
Lemma~\ref{signfaces}, $X$ is therefore an affine face.
The fixed-base criterion now gives $\mathcal S=\TT_X$.

The last equality and the stated signs follow from
Lemma~\ref{covexp}, since the common signs recover the face uniquely.
\end{proof}

\subsection{Deleting hyperplanes}
For a map $q:P\to Q$ of finite sets, its fiber matrix $D_q$ has
entries $(D_q)_{x,u}=\mathbf1_{\{q(x)=u\}}$. For $S\subseteq E$ put
$\pi_S(R)=R|_S$, $B_S=B|_S$ and $D_S=D_{\pi_S}$. The map $\pi_S$
preserves order by intersection of separation sets with $S$. It is
onto since every deletion chamber contains a point avoiding all
original hyperplanes.
Put $\xi_S=(\mathbf0_S,\mathbf1_{E\setminus S})$ and let
$\operatorname{ml}$ replace $x_e^a$ by $x_e$ for every $a\ge1$.

For a finite poset $P$ write $Z_P$ for its zeta matrix and
$N_P=Z_P^{-1}$ for its M\"obius matrix.

\begin{lem}\label{splitting}
Let $P,Q$ be finite posets of sizes $v,w$ and let
$D\in\mathbb Z^{v\times w}$ satisfy $D^{\mathsf T}N_P D=N_Q$.
A single unimodular change of basis gives
\[
        N_P D K D^{\mathsf T}\ \sim_{\mathbb Z}\
                 N_Q K\oplus 0_{v-w}
\]
for every $w$ by $w$ matrix $K$ over a commutative coefficient ring.
\end{lem}
\begin{proof}
Put $U=N_PD Z_Q$. Then $D^{\mathsf T}U=I_w$, so
$\mathbb Z^v=U\mathbb Z^w\oplus\ker D^{\mathsf T}$. In the basis
given by the columns of $U$ followed by a lattice basis of this
kernel the operator has the indicated form, since $N_PD=UN_Q$.
\end{proof}

To compare traces and characteristic polynomials under deletion, put
\[
 A_B(x)=N_BV(x),\qquad \Xi_B(z,x)=\det(zI-A_B(x)).
\]

\begin{thm}\label{compression}
For every $S\subseteq E$,
\begin{equation}\label{compressionformula}
 D_S^{\mathsf T}N_BD_S=N_{B_S},\qquad
 A_B(x_S,\mathbf1_{E\setminus S})
       \ \sim_{\mathbb Z}\ A_{B_S}(x_S)\oplus0 .
\end{equation}
The matrices on the right refer to $\mathcal A|S$. For every $k\ge1$,
the Boolean values of the trace count chambers of subarrangements.
\begin{equation}\label{booleandata}
 \mathfrak M_{k}^{B}(\mathcal A,\xi_S)=|\TT(\mathcal A|S)|.
\end{equation}
Thus all traces have the same multilinearization,
\begin{equation}\label{ml}
 \operatorname{ml}\mathfrak M_{k}^{B}(\mathcal A,x)=\mathfrak M_{1}(\mathcal A,x)\qquad(k\ge1).
\end{equation}
\end{thm}
\begin{proof}
Restricting signs to $S$ sends the endpoints of each face $F$
in~\eqref{omface} to those of the unique deletion face containing $F$.
Grouping the compressed matrix units by deletion face
gives the first identity by~\eqref{covsum}. Write
$V_S=V_{\mathcal A|S}(x_S)$ for the Varchenko matrix of the deletion.
Since only separating labels in $S$ contribute at these weights,
\[
 V_{\mathcal A}(x_S,\mathbf1_{E\setminus S})=D_S V_S D_S^{\mathsf T}.
\]
Lemma~\ref{splitting} gives the second identity. At $\xi_S$ we have
$V_S=I$ and $N_{B_S}$ is unitriangular in a linear extension.
This gives the Boolean values. The last identity follows by
multiaffine interpolation.
\end{proof}

Multilinearization records which hyperplanes separate successive
endpoints and forgets how often they do so. Each trace determines $M$.
Indeed, the count in~\eqref{booleandata} equals $2^{|S|}$ exactly
when $S$ is independent. Independent normals give a surjective affine
evaluation map. Otherwise its image lies in a proper affine hyperplane
and misses an open orthant.

Appendix~\ref{app:orders} characterizes when comparison of
representatives gives a lattice order on the fibers of $\pi_S$.

\subsection{The change of the trace across a wall}

The deletion formula controls how the spectrum changes when the
base crosses a wall.

\begin{thm}\label{wallfactor}
For any real affine arrangement and adjacent chambers $B,C=B^h$,
the polynomial $x_h(x_h^2-1)$ divides both
\[
 \Xi_C(z,x)-\Xi_B(z,x)
 \quad\text{and}\quad
 \mathfrak M_{k}^{C}(\mathcal A,x)-\mathfrak M_{k}^{B}(\mathcal A,x)\qquad(k\ge1).
\]
In particular the first two traces are independent of the base.
For $k=3$, dividing the trace difference by this factor gives a
polynomial independent of $x_h$.
For a fixed arrangement $\Xi_B$ is independent of $B$ at every
weight vector in $\{-1,0,1\}^E$.
\end{thm}
\begin{proof}
Group the chambers by their sign at $h$. Either side is order-convex
and has the same induced order at the two bases. Thus the diagonal
blocks of $N_B,N_C$ agree, and the two matrices are block triangular
in opposite directions. At $x_h=0$ the matrix $V$ is block diagonal,
so both products have the same diagonal blocks and the claims follow
at zero.

For $S=E\setminus\{h\}$ let $D=D_S$. At $x_h=1$ we have
$V=DV_SD^{\mathsf T}$ and $D^{\mathsf T}(N_C-N_B)D=0$ by
Theorem~\ref{compression}, since $B_S=C_S$. At $x_h=-1$ the same
factorization holds with $D$ replaced by $LD$, where $L$ is the
diagonal matrix of the signs at $h$. Since $N_C-N_B$ has only
off-diagonal blocks, $L(N_C-N_B)L=-(N_C-N_B)$, so the compressed
difference still vanishes. In both cases cyclic permutation of the
factors preserves traces and the rectangular determinant identity
gives equality of characteristic polynomials.

The three distinct roots give the claimed factor. The degree in
$x_h$ of each trace is at most $k$ by multiaffinity of the entries
of $A_B$. The remaining assertions follow by connectivity of the
chamber graph.
\end{proof}

For $\eta\in\{-1,1\}^E$ put $s_R=\prod_{e\in\Sep(B,R)}\eta_e$.
Then $V(\eta)=ss^{\mathsf T}$, so
$\mathfrak M_k^B(\mathcal A,\eta)=\mathfrak M_1(\mathcal A,\eta)^k$.

The face expansion explains why the base first matters at $k=3$
for an individual tuple. At a single coordinate $h$, changing $B_h$ interchanges
the two endpoint signs of each face. This has the same effect on
the number of separations as reversing the cycle. For one or two
faces reversal is a cyclic shift. For three faces with signs
$(0,+,-)$ at $h$, the three links contribute $x_h^3$ when $B_h=+$
and $x_h$ when $B_h=-$. Their difference is $x_h(x_h^2-1)$.
Reversing the triple exchanges these contributions. The differences cancel
if the other coordinates give the same weight in both directions.
Theorem~\ref{circuitsign} recovers relative signs on a central circuit.
Theorem~\ref{tracepowers} shows that only the first two powers are
base-independent for all arrangements, even on the diagonal.

\subsection{The specialization at infinity}
The specialization $x_g=0$ separates the two halves of the cone.
It will allow us to use a central reconstruction theorem without
knowing the variable at infinity.
\begin{prop}\label{slice}
For the cone of any real affine arrangement and every $k\ge1$,
\begin{align}
 \mathfrak M_{k}^{\widehat B}(\widehat{\mathcal A},(x,0))
    &=2\mathfrak M_{k}^{B}(\mathcal A,x),\label{sliceformula}\\
 \Xi_{\widehat B}(z,x,0)&=\Xi_B(z,x)^2.
\end{align}
The last weight belongs to $g$.
\end{prop}
\begin{proof}
Order the chambers by the two halves in~\eqref{conechambers}.
The positive half is an order ideal and the negative half is the dual
order under the antipodal identification. Thus the diagonal blocks
of the inverse zeta matrix are $N_B,N_B^{\mathsf T}$. At $x_g=0$
the Varchenko matrix is block diagonal with two copies of $V$.
The diagonal blocks of the product are $N_BV,N_B^{\mathsf T}V$.
They have the same characteristic polynomial and traces of powers
by transposition, symmetry of $V$ and the identity
$\det(I-AB)=\det(I-BA)$.
\end{proof}

\section{The first trace and the intersection poset}\label{polynomial}
We use two expansions of the same polynomial. In the variables $x_e$
its terms are indexed by flats. In the variables $x_e-1$ they
are indexed by all subarrangements with a common point. The first
expansion recovers the poset directly. The second identifies the
polynomial as a multivariate Tutte specialization.

\subsection{Intersection data for affine arrangements}\label{intersectiondata}
For a flat $X\in L(\mathcal A)$ the \emph{localization}
$\mathcal A_X=\mathcal A|E_X$ consists of the hyperplanes containing
$X$, considered in $V$.
For any nonempty affine subspace $X$ of $V$, the \emph{restriction}
$\mathcal A^X$ consists of the distinct nonempty proper traces
$H_e\cap X$ on $X$.
Call $D\subseteq E$ \emph{consistent} if $X_D\ne\varnothing$.
These are the central sets of the arrangement semimatroid
\cite[Section~2]{ArdilaSemi}. We write $[x^D]f$ for the
coefficient of the squarefree monomial $x^D$ in $f$.

\begin{thm}\label{threeforms}
For every finite real affine arrangement we have
\begin{align}
 \mathfrak M_{1}(\mathcal A,x)
  &=\sum_{F\in\mathcal F}(-1)^{\operatorname{codim} F}x^{F^0}
    =\sum_{X\in L(\mathcal A)}(-1)^{\operatorname{codim}X}
                     |\TT(\mathcal A^X)|x^{E_X}, \label{flatpoly}\\
  &=\sum_{\substack{S\subseteq E\\X_S\ne\varnothing}}
         (-1)^{\rk_M S}\prod_{e\in S}(x_e-1). \label{affsubset}
\end{align}
Thus the first trace is a complete invariant of the labeled intersection
poset. It also determines the rank function of the normal matroid
and that of the cone with its distinguished label.
\end{thm}
\begin{proof}
The endpoints in~\eqref{omface} differ on exactly $F^0$.
Faces with affine span $X$ are the chambers of $\mathcal A^X$.
This proves the two face sums. For $D\subseteq E$, Zaslavsky's
region formula~\cite{Zas} gives
\[
 |\TT(\mathcal A|D)|=
 \sum_{\substack{S\subseteq D\\X_S\ne\varnothing}}(-1)^{|S|+\rk_M S}.
\]
The sum on the right is the value of~\eqref{affsubset} at
$\xi_D$. Apply~\eqref{booleandata} and
multiaffine interpolation.

For each flat $X$, the coefficient of $x^{E_X}$ in~\eqref{flatpoly}
is nonzero, since $\mathcal A^X$ has at least one chamber.
Moreover, $X_{E_X}=X$. Hence $X\mapsto E_X$ identifies the
intersection poset with the monomial supports ordered by inclusion,
and sends $H_e$ to $\{e\}$.

Conversely, a set of labels is consistent exactly when its atoms
have a common upper bound. Their join is $X_D$ and its poset rank
is $\operatorname{codim}X_D=\rk_M D$. Indeed, a basis of the normals
on $D$ cuts out $X_D$ in successive steps of codimension one.
This recovers~\eqref{affsubset} from the labeled poset
(cf.~\cite[Section~6]{ArdilaSemi}). Every independent set is
consistent, since its evaluation map is surjective. Thus the rank
of an arbitrary set is the largest size of a consistent subset
whose rank equals its cardinality. Equation~\eqref{conerank}
then gives the cone ranks.
\end{proof}

In the notation of~\cite[Definition~7.1]{ArdilaMulti}, the right
side of~\eqref{affsubset} is
$\widetilde Z_{\mathcal A}(-1,x-\mathbf1)$, since the subarrangements
in that definition are precisely the ones with nonempty intersection.
Equivalently, this is the multivariate Tutte polynomial of the
arrangement semimatroid at the same arguments~\cite{FuSemi}.

For central $\mathcal A$ every subset is consistent, so
\begin{align}
 \mathfrak M_{1}(\mathcal A,x)
 &=\sum_{S\subseteq E}(-1)^{\rk_M S}\prod_{e\in S}(x_e-1)
     \label{subsetpoly}\\
 &=\widetilde Z_M(-1,x-\mathbf 1),\label{sokalpoly}
\end{align}
where $\widetilde Z_M(q,\mathbf v)=\sum_{S\subseteq E}q^{-\rk_M S}v^S$
is Sokal's multivariate Tutte polynomial~\cite[eq.~(1.3)]{Sokal}.
We use this expression also for minors with loops or parallel elements.
For a central arrangement the supports in~\eqref{flatpoly} are
the flats of $M$. The coefficient of $x^D$ is $(-1)^{\rk D}T_{M/D}(2,0)$,
where $T_{M/D}$ is the Tutte polynomial of the contraction.
For a flat $D$, the contraction represents the restriction up to
parallel copies. For a nonflat it has a loop.

Form $S_p\subseteq E$ by retaining each label $e$ independently
with probability $p_e$. Then
\begin{equation}\label{randomsub}
 \mathbb E\,|\TT(\mathcal A|S_p)|=\mathfrak M_{1}(\mathcal A,\mathbf1-p).
\end{equation}
This follows by taking expectations in~\eqref{booleandata}.
For real central arrangements this expectation is a specialization
of Tran's formula~\cite[Corollary~4.2 and Remark~4.4]{Tran}.
For equal probabilities compare also~\cite[Theorem~3.9]{Ardila}
with the deletion probability $1-p$.

For example, two distinct points on a line give $3-x_1-x_2$.
Although the two normals are parallel in $M$, the pair is
inconsistent. Its coefficient in the translated expansion is zero.

\subsection{Mixed derivatives and affine closure}\label{derivsec}
Put $\partial_S=\prod_{e\in S}\partial/\partial x_e$.
Differentiation selects the faces lying in $X_S$. We must account
for hyperplanes that induce the same hyperplane there.
For $X\in L(\mathcal A)$ and $K\in\mathcal A^X$ put
$E_K^X=\{e\notin E_X:H_e\cap X=K\}$
and $y_K=x^{E_K^X}$. Hyperplanes disjoint from $X$ contribute
no variable. By~\eqref{flatpoly},
\begin{equation}\label{flatderivative}
 \partial_{E_X}\mathfrak M_1(\mathcal A,x)
      =(-1)^{\operatorname{codim} X}\mathfrak M_1(\mathcal A^X,y).
\end{equation}
Indeed the derivative keeps exactly those faces contained in $X$
and removes the factors indexed by $E_X$. Codimensions add, and
the remaining zeros occur in whole blocks.
For instance, restricting the arrangement with forms $u,v,u+v$
to $u=0$ identifies the last two hyperplanes. Accordingly,
$\partial_1\mathfrak M_1=-2+x_2x_3$.

For $X_S\ne\varnothing$ define the affine closure
$\cl_{\mathcal A}S=E_{X_S}$. For instance, if $H_f$ is parallel to
and distinct from $H_e$, then $f\in\cl_M\{e\}$ and
$f\notin\cl_{\mathcal A}\{e\}$. For $S\subseteq E$ put
\[
 \nu(S)=\operatorname{ord}_{t=0}
 \big((\partial_S\mathfrak M_1)(\mathcal A,t\mathbf1)\big),
 \qquad \operatorname{ord}_0 0=\infty .
\]

\begin{thm}\label{vanishorder}
For every $S\subseteq E$ in a finite real affine arrangement,
\begin{equation}\label{vanishformula}
 \nu(S)=
 \begin{cases}
 |\cl_{\mathcal A}S|-|S|,& X_S\ne\varnothing,\\
 \infty,& X_S=\varnothing .
 \end{cases}
\end{equation}
For every consistent $S$,
\[
 \cl_{\mathcal A}S
 =S\cup\{e\notin S:\nu(S\cup\{e\})=\nu(S)-1\}.
\]
Thus $\nu$, the intersection poset with labeled atoms and the first
trace determine one another. The signs of all mixed derivatives at
a single unknown $x\in(0,1]^E$ also determine these data.
\end{thm}
\begin{proof}
By~\eqref{flatpoly}, differentiating in $S$ retains precisely the
faces in $X_S$. If $X_S=\varnothing$, the derivative vanishes identically.
Otherwise put $D=\cl_{\mathcal A}S$. Each surviving face has zero
labels throughout $D$, so with the restricted weights $y$ on $X_S$
from~\eqref{flatderivative},
\begin{equation}\label{affderivative}
 \partial_S\mathfrak M_1(\mathcal A,x)
  =x^{D\setminus S}\partial_D\mathfrak M_1(\mathcal A,x)
  =(-1)^{\rk S}x^{D\setminus S}\mathfrak M_1(\mathcal A^{X_S},y).
\end{equation}
Each $y_K$ has positive degree. The unique term of lowest degree is
$(-1)^{\rk S}|\TT(\mathcal A^{X_S})|x^{D\setminus S}$, proving~\eqref{vanishformula}.
Thus for $e\notin S$, $x_e$ divides the derivative exactly when $e\in D$.

The finite values of $\nu$ identify the consistent sets. For such
a set $S$, adjoining $e\in D\setminus S$ leaves $X_S$ unchanged
and decreases $\nu$ by one. If $e\notin D$ and $S\cup\{e\}$ is
consistent, the closure grows by at least one label, so $\nu$
cannot decrease.
In particular, the sets $D$ with $\nu(D)=0$ are exactly the
sets $E_X$. These recover the intersection poset as above.

For the sign assertion, we have
\[
 \operatorname{sgn}\bigl(\partial_S\mathfrak M_1(\mathcal A,x)\bigr)
 =\partial_S\mathfrak M_1(\mathcal A,\mathbf1)
 =\begin{cases}
   (-1)^{\rk S},&X_S\ne\varnothing,\\
   0,&X_S=\varnothing .
  \end{cases}
\]
For consistent $S$, the monomial in~\eqref{affderivative} is positive.
The restricted trace is at least one by~\eqref{randomsub}, since it
is the expected number of regions when each $K$ is retained
independently with probability $1-y_K$. Thus the signs give all
translated coefficients in~\eqref{affsubset}, and
Theorem~\ref{threeforms} applies. For consistent $S$, adjoining $e$
preserves the sign exactly when $e\in\cl_{\mathcal A}S$.
\end{proof}

By continuity, $(-1)^{\rk S}\partial_S\mathfrak M_1\ge0$ on $[0,1]^E$.
In particular, $\partial_e\mathfrak M_1\le0$ and
$\partial_e\partial_f\mathfrak M_1\ge0$ for $e\ne f$.
Indeed, two distinct hyperplanes either are disjoint or meet in
codimension two. By multiaffinity the diagonal is decreasing and
convex on $[0,1]$ when $E\ne\varnothing$.

For a central arrangement $D=\cl_M S$.
In this case Sokal's iterated contraction identity
\cite[eqs.~(4.18a) and~(4.18b)]{Sokal} gives
\[
 \partial_S\mathfrak M_1(\mathcal A,x)=
      (-1)^{\rk_M S}\widetilde Z_{M/S}(-1,x_{E\setminus S}-\mathbf1).
\]
The loops of $M/S$ contribute $x^{D\setminus S}$ in~\eqref{affderivative},
and the products $y_K$ give the parallel reduction
of~\cite[eq.~(4.22)]{Sokal} after translation.

\subsection{Deletion and restriction}\label{delresec}
Fix $h\in E$ in a real affine arrangement and put $H=H_h$,
$S=E\setminus\{h\}$ and $t=x_h$.
Write $\mathcal A'=\mathcal A|S$ and $\mathcal A''=\mathcal A^H$.
Let $\operatorname{ml}_S$ denote multilinearization in $x_S$ alone,
leaving all powers of $t$ intact. Taking traces of powers
in~\eqref{compressionformula} gives
\begin{equation}\label{delall}
 \left.\mathfrak M_k^B(\mathcal A,x)\right|_{t=1}
   =\mathfrak M_k^{B_S}(\mathcal A',x_S)\qquad(k\ge1).
\end{equation}
Give each hyperplane $K$ of $\mathcal A''$ weight $y_K=x^{E_K^H}$
and let $P_k(t)$ be the $k$th trace of a single hyperplane.

\begin{thm}\label{delres}
For every base $B$ and every $k\ge1$,
\begin{equation}\label{mlrestriction}
 \operatorname{ml}_S\mathfrak M_k^B(\mathcal A,x)
    =\mathfrak M_1(\mathcal A',x_S)
         +\bigl(P_k(t)-1\bigr)\mathfrak M_1(\mathcal A'',y).
\end{equation}
For $k\ge2$ one cannot in general omit $\operatorname{ml}_S$
(Proposition~\ref{delresobstruction}).
\end{thm}
\begin{proof}
Both sides of~\eqref{mlrestriction} are multiaffine in $x_S$,
since the blocks $E_K^H$ are disjoint. Fix $D\subseteq S$, set
$x_D=\mathbf0$ and $x_{S\setminus D}=\mathbf1$. Delete the labels
of weight one. Each chamber of $\mathcal A|D$ either avoids $H$
or is cut into two chambers by $H$. The cut chambers correspond
bijectively to the chambers of $(\mathcal A|D)^H$. Let $m$ be
their number and $n$ the total number of chambers of $\mathcal A|D$.

Order the fibers over these $n$ chambers by a linear extension
of the deletion order. The M\"obius matrix is block upper triangular,
and the Varchenko matrix is block diagonal since all labels in $D$
have weight zero. An uncut chamber contributes $1$ to the trace
of the $k$th power. A cut chamber contributes
\[
 P_k(t)=\operatorname{tr}\left(
  \begin{pmatrix}1-t&t-1\\ t&1\end{pmatrix}^{\!k}\right),
\]
using the two-element chain in that fiber. The sum is
$n+(P_k(t)-1)m$. On the right the first traces evaluate to $n$
and $m$ by~\eqref{booleandata}, since $y_K=0$ exactly when
$D\cap E_K^H\ne\varnothing$. Interpolation proves the result.
\end{proof}

Since $P_1(t)=2-t$, we recover semimatroid deletion--contraction
\cite[Theorem~2.1]{FuSemi} with coincident traces merged,
\begin{equation}\label{affdelres}
 \mathfrak M_1(\mathcal A,x)
   =\mathfrak M_1(\mathcal A',x_S)+(1-t)\mathfrak M_1(\mathcal A'',y).
\end{equation}
Equivalently,~\eqref{flatderivative} gives the slope in $t$ and
\eqref{delall} the value at $t=1$.
Setting all weights to zero gives $|\TT(\mathcal A)|=|\TT(\mathcal A')|+|\TT(\mathcal A'')|$.
For the second trace, $P_2(t)=2-4t+3t^2$.

\subsection{Inserting a hyperplane}\label{fulldelres}
Formula~\eqref{mlrestriction} discards powers of the other variables.
For $k\ge2$ even the full traces of the deletion and restriction
can fail to determine the original trace, as we show after
Theorem~\ref{affrecover}. There is an exact formula if we record the position of each
relatively open deletion face $U$ with respect to $H$. Orient $H$
so that $B_h=+$ and denote the open sides by $H^+,H^-$.
In the order $+,-$ let $E_{s,r}$ be a two-by-two matrix unit and put
\[
 V_1(t)=\begin{pmatrix}1&t\\t&1\end{pmatrix},\qquad
 L_U=\begin{cases}
 E_{s,s} & U\subseteq H^s,\quad s\in\{+,-\},\\
 E_{+,-} & U\subseteq H,\\
 I_2-E_{+,-} & U\text{ meets both open sides}.
 \end{cases}
\]
The faces meeting $H$ index the restriction faces $U\cap H$.
Write $\omega(U_1,\ldots,U_k)$ for the signed summand of the ordered
tuple $(U_1,\ldots,U_k)$ in the cyclic face expansion of
$\mathfrak M_k^{B_S}(\mathcal A',x_S)$ in Section~\ref{cyclicfaces}.

\begin{prop}\label{markeddelete}
For every real affine arrangement, every base $B$ and every $k\ge1$,
\[
 \mathfrak M_k^B(\mathcal A,x)=
 \sum_{U_1,\ldots,U_k\in\mathcal F(\mathcal A')}
 \omega(U_1,\ldots,U_k)\,
 \operatorname{tr}\bigl(L_{U_1}V_1(t)\cdots L_{U_k}V_1(t)\bigr).
\]
\end{prop}
\begin{proof}
Group the faces in~\eqref{omface} by their deletion face $U$.
Outside $h$ the endpoints give the same separation factors as
in $\omega$. At $h$ a face on side $s$ has endpoint signs $(s,s)$,
and one contained in $H$ has signs $(+,-)$. A cut face splits
into two pieces of its own dimension with signs $(+,+),(-,-)$
and a section of codimension one higher with signs $(+,-)$.
Factoring out $(-1)^{\operatorname{codim}U}$ from the sum of these
signed matrix units leaves $L_U$. Each $V_1(t)$ compares the upper endpoint
with the next lower endpoint at $h$, and the trace closes the cycle.
\end{proof}

At $t=1$ the matrix $V_1(1)$ is all ones and the entries of each
$L_U$ sum to one, recovering~\eqref{delall}. For $k=1$ the local
traces in the three cases are $1,t,2-t$. Thus a face contained in
$H$ and one cut by $H$ have opposite corrections, as required by
the change of codimension in~\eqref{affdelres}.

\subsection{Product decompositions}\label{prodsec}

For equal weights and $k=1$, multiplicativity on direct products
is the usual product formula for the M\"obius polynomial of a
ranked poset~\cite[Theorem~4.2]{Durst}. With separate variables
we can also prove a converse, valid at every order. Section~\ref{absolute}
treats factorizations in which two factors may share a variable.

\begin{proof}[Proof of Theorem~\ref{traceproduct}]
Write $U_X,U_Y$ for the two spans of normals. Under (i),
evaluation identifies $V/L$ with $U_X^*\oplus U_Y^*$, where $L$
is the common kernel of the normals. Each affine equation involves
only the corresponding summand, including its constant term.
Thus every pair of chamber signs occurs. The two separation sets
are the intersections of the original one with $X$ and $Y$,
respectively. This proves (ii). Under (ii) both $Z_B$ and $V(x)$
are tensor products. Inversion, multiplication and taking the trace
of the $k$th power give (iii).

Suppose (iii) holds. Since the trace is one at $\mathbf1$, normalize
both factors to have value one there. Setting the variables of one
part to one identifies the other factor by Theorem~\ref{compression}.
Setting all variables to zero now gives
\[
 |\TT(\mathcal A)|=|\TT(\mathcal A|X)|\,|\TT(\mathcal A|Y)|.
\]
Restriction of signs to the two parts is injective, hence bijective
by this equality. Take bases of $M|X$
and $M|Y$. Each family of normals realizes every sign pattern,
so their union does also. It is independent by the test
following~\eqref{ml}, which proves (i).

For the abstract assertion, suppose $P_B\simeq P^{(1)}\times P^{(2)}$
with both factors nontrivial. Its undirected cover graph is the
Cartesian product of two connected graphs, with distances adding.
Edges in different directions give equality of the two distance
sums in~\eqref{edgeclass}, so they have distinct labels. Thus the two
directions partition the labels into $X,Y$. Each sign on $X$ is
constant along the second factor and each sign on $Y$ along the
first. All combinations of the two projections occur, and the
projections are onto the two deletion chamber sets.
The sign map is therefore bijective, which gives (ii) by inclusion
of separation sets. Fixing the other coordinate identifies each
abstract factor with its deletion order. Finally (i) says exactly
that no circuit crosses the partition. Indeed, the union of
bases on the two sides is independent precisely when their spans
intersect trivially. A circuit meeting both sides would give
a nonzero vector in that intersection by minimality. Iterating proves the last assertion,
with the one-element order corresponding to the empty product.
\end{proof}

\begin{cor}\label{afffirstfactor}
Over a field of characteristic different from two, the irreducible
factors of $\mathfrak M_1$, normalized to equal one at $\mathbf1$,
are the first traces of the components of $M$. For an arbitrary
matroid the corresponding assertion holds for
$\widetilde Z_M(-1,x-\mathbf1)$.
\end{cor}
\begin{proof}
Theorem~\ref{traceproduct} gives the component product over
$\mathbb Z$. For $\widetilde Z_M$ this follows directly from
rank additivity. Every variable occurs, since its coefficient
in the translated expansion is $\pm1$. Multiaffinity forces any
further factorization to partition the variables of one component
and hence split a circuit $C$. Its two parts are independent.
After normalization, the coefficient of $\prod_{e\in C}(x_e-1)$
in the product would therefore be $(-1)^{|C|}$. In~\eqref{affsubset}
it is either zero or $(-1)^{|C|-1}$, and for an arbitrary matroid
it is $(-1)^{|C|-1}$ by~\eqref{sokalpoly}. Both are contradictions.
\end{proof}

\section{The second trace and chamber signs}\label{sec:reconstruct}
The first trace determines the intersection poset. To recover the
chamber signs we need the relative positions of the hyperplanes.
On a line, the second trace records which points are consecutive.
In arbitrary rank the same idea applies to the cyclic order of
points on a projective line, after passing to a rank-two Gale dual.
We shall recover these orders from mixed derivatives of any one
trace of order $k\ge2$.

\subsection{Pairs of faces}
\begin{thm}\label{secondtrace}
For any finite real affine arrangement,
\begin{equation}\label{tracefaces}
 \mathfrak M_{2}(\mathcal A,x)=
 \sum_{F,G\in\mathcal F}\epsilon_F\epsilon_G
                     \prod_{e\in E} x_e^{\delta(F_e,G_e)},
 \qquad
 \begin{array}{c|ccc}
  \delta & - & 0 & +\\ \hline
  - & 0&1&2\\
  0 & 1&2&1\\
  + & 2&1&0
 \end{array}.
\end{equation}
If $\mathcal A$ is central, with signs $0,\pm1$, then
\begin{equation}\label{distfaces}
 \mathfrak M_{2}(\mathcal A,x)=
 \sum_{F,G\in\mathcal F}\epsilon_F\epsilon_G
                  \prod_{e\in E} x_e^{\,2-|F_e-G_e|}.
\end{equation}
\end{thm}
\begin{proof}
In the expansion of Section~\ref{cyclicfaces}, $(F,G)$ gives
$\epsilon_F\epsilon_G V_{b_B(F),a_B(G)}V_{b_B(G),a_B(F)}$.
At each label, two zeros give two separations and one zero gives
one. Two nonzero signs give two separations if opposite and none
if equal. This gives~\eqref{tracefaces} and another proof of
base independence. In the central case
replace $G$ by $-G$ and use $\delta(u,-v)=2-|u-v|$ to
obtain~\eqref{distfaces}.
\end{proof}

In~\eqref{tracefaces}, the constant term counts chambers, since all
exponents vanish precisely for pairs of identical chambers.
All exponents equal two precisely when $G=-F$, in which case the
codimensions agree. Writing $L(M)$ for the flats of the normal matroid, we obtain
\[
 \Big[\prod_{e\in E}x_e^2\Big]\mathfrak M_2(\mathcal A,x)
 =|\{F\in\mathcal F:-F\in\mathcal F\}|
 =\sum_{\substack{D\in L(M)\\X_D\ne\varnothing}}T_{M/D}(2,0).
\]
Indeed, if $p,q$ realize $F,-F$, then $p-q$ has signs $F$ on
the linear forms $a_e$, so $D=F^0$ is a flat with $X_D\ne\varnothing$.
Conversely, if $v$ has these linear signs and $p\in X_D$, then
$p\pm tv$ realize $\pm F$ for large $t$. The contraction count in
Section~\ref{intersectiondata} gives $T_{M/D}(2,0)$ such sign
vectors with zero set $D$, unaffected by parallel copies.
Thus the first trace determines this coefficient by
Theorem~\ref{threeforms}. It is at most the number of faces of
$\{\ker a_e:e\in E\}$, with equality exactly for central $\mathcal A$.
In that case every linear face contributes. Otherwise the zero
vector is missing.

\begin{ex}\label{linepoints}
For $n$ distinct labeled points on a real line the first trace is
$n+1-\sum_i x_i$, independent of their order. For distinct labels
$i,j$, the coefficient of $x_i x_j$ in the second trace is two if
the points are consecutive and zero otherwise. Indeed a pair
contributing to $x_ix_j$ in~\eqref{tracefaces}
must have one zero at each of the two labels. Distinct points
have no common zero, so the two faces must be the points themselves,
in either order. Each intervening point contributes a square of
its variable.
Thus the second trace recovers the labeled path up to reversal.
\end{ex}

\subsection{Reconstruction from two free coordinates}

Let $M$ be the normal matroid, $r=\rk M$, and $B$ a base chamber.
At the Boolean point $\xi_S$ the coordinates in $S\subseteq E$ vanish
and the others equal one. For distinct $e,f\in S$ put
\[
 h_{S,k}(e,f)=
 \left.\frac{\partial^2\mathfrak M_{k}^{B}(\mathcal A,x)}{\partial x_e\,\partial x_f}
 \right|_{x=\xi_S}.
\]

\begin{thm}\label{recoveryfull}
Let $\mathcal A$ be a finite real central arrangement of distinct
hyperplanes. For each fixed $k\ge2$ the labeled polynomial
$\mathfrak M_{k}^{B}(\mathcal A,x)$ determines $\TT(\mathcal A)$ up to independent
reversals of the hyperplane signs. If $E$ is nonempty,
fix any $g\in E$. The following data are independent of the base
and suffice for reconstruction.
\begin{enumerate}
\item The values $\mathfrak M_{k}^{B}(\mathcal A,\xi_S)$ for all $S\subseteq E$.
\item For every spanning $S$ of size $r+2$ containing $g$, the
numbers $h_{S,k}(e,f)$ for pairs $e,f\in S\setminus\{g\}$
with $S\setminus\{e,f\}$ a basis of $M$.
\end{enumerate}
If $M$ is given, the second set of data alone suffices.
\end{thm}

Write $R(S)=|\TT(\mathcal A|S)|$. By~\eqref{booleandata} these are
the Boolean values. In the central case they determine $M$, since
$R(S)=2^{|S|}$ exactly for independent $S$. Conversely $M$ determines
them by~\eqref{subsetpoly} applied to each subarrangement.

It is important that all pairs avoid $g$. We shall take $g$
to be the hyperplane at infinity when we pass to affine arrangements.
The proof first interprets each mixed derivative as a count of
fibers of a projection. On a spanning set of size $r+2$ these
counts give a projective cyclic order, hence the local signs of the
maximal minors. We then show that the local signs determine the
global signs up to reorientation and a common change of sign.

\subsection{Projections onto two coordinates}
Allow $\mathcal A$ to be affine. For distinct $e,f\in E$ fix the
signs outside $\{e,f\}$ and project each resulting fiber onto
the two remaining coordinates. Two chambers in one fiber
can be joined by a generic segment crossing only their separating
hyperplanes. The chambers visited stay in that fiber, which is
therefore an isometric subgraph of the square of signs at $e,f$.
It is a point, an edge, a three-vertex path or the whole square.

Let $a_{ef}$ count the squares and $b_{ef}$ the fibers in which
both coordinates vary, namely the three-vertex paths and the squares.
Write $R_{-D}=R(E\setminus D)$. Then
\begin{equation}\label{squares}
 a_{ef}=|\TT|-R_{-\{e\}}-R_{-\{f\}}+R_{-\{e,f\}} .
\end{equation}
Indeed each fiber contributes its size minus the sizes of the
two one-coordinate projections plus one. Only a square contributes,
with value one.

\begin{prop}\label{edgesquares}
Let $\mathcal A$ be a finite real affine arrangement and $k\ge1$.
Fix all but one or two variables of $\mathfrak M_k^B(\mathcal A,x)$
at zero or one. Let $S$ consist of the free labels and those fixed
at zero. The resulting polynomial is independent of $B$.

With one free variable $x_e=x$ it is
\[
 R(S)-2d+d\,P_k(x),\qquad d=R(S)-R(S\setminus\{e\}),
\]
where $P_k$ is the single-hyperplane trace of Theorem~\ref{delres}.
With two free variables $x_e,x_f$, the coefficient of $x_ex_f$ is
\begin{equation}\label{twobitformula}
 h_{S,k}(e,f)=\gamma_k(b_{ef}-a_{ef})+k^4a_{ef},
 \qquad \gamma_k=k\binom{k+1}{3},
\end{equation}
where $a_{ef}$ and $b_{ef}$ count fibers in $\mathcal A|S$.
\end{prop}
\begin{proof}
By Theorem~\ref{compression} we may delete the labels of weight
one. For one free variable apply~\eqref{mlrestriction} to
$\mathcal A|S$ with all other weights zero. The restriction to
$H_e$ has $d$ chambers by the region count following
Theorem~\ref{delres}. This gives $R(S\setminus\{e\})+d(P_k(x)-1)$,
as claimed.

For two free variables put $x_e=x$, $x_f=y$. All other weights
in $\mathcal A|S$ are zero, so the coefficient of $xy$ is
$h_{S,k}(e,f)$. Order the fibers by a linear extension of the region order
after deleting $e,f$. Restriction of signs is order-preserving,
so $Z_B$ is block upper triangular. Its diagonal blocks are the
zeta matrices of the induced orders on the fibers, and inversion
replaces them by their M\"obius matrices. The matrix $V$ is block
diagonal since different fibers are separated by a label of weight
zero. Thus the traces of powers add over the fibers.

Within a fiber use $Z,V$ for the two matrices, put $A=Z^{-1}V$
and work with the formal identity in $\mathbb Q[x,y][[z]]$
\[
 -\log\det(I-zA)=
       \sum_{k\ge1}\frac{z^k}{k}\operatorname{tr}(A^k).
\]
A point or an edge gives no mixed term. On a single $x$-edge
$\det(I-zA)=(1-z)^2+zx-z^2x^2$, so the coefficient of $x$ in
$\operatorname{tr}(A^k)$ is $-k^2$. On a square the matrix $A$
is the tensor product of two edge matrices, giving $k^4$.

On a three-vertex path in path order we have
\[
 V=\begin{pmatrix}1&x&xy\\x&1&y\\xy&y&1\end{pmatrix}.
\]
Whether the path is a chain or a fork in either direction,
$\operatorname{tr}A=3-x-y$. The inverse $V^{-1}$ has zero entries
between the endpoints and is symmetric. Thus
$\operatorname{tr}(A^{-1})=\operatorname{tr}(V^{-1}Z)$ is the
sum of the diagonal entries of $V^{-1}$ and one entry for each
edge, independently of its direction. Since $\det A=\det V$,
the entire characteristic polynomial is the same for every such
order. Modulo $(x^2,y^2)$ the diagonal entries of $V^{-1}$ equal
one, its edge entries are $-x,-y$, and $\det V=1$. Hence
\[
 \det(I-zA)=(1-z)^3+z(1-z)(x+y)\pmod{(x^2,y^2)}.
\]
The coefficient of $xy$ in the negative logarithm is
$z^2/(1-z)^4$, so each three-vertex path contributes $\gamma_k$.
There are $b_{ef}-a_{ef}$ such paths and $a_{ef}$ squares,
giving~\eqref{twobitformula}. In every case the characteristic
polynomial of the block is independent of the base. The same
therefore holds for the entire two-variable trace.
\end{proof}

Equation~\eqref{squares} gives $a_{ef}$ from the
deletion counts in $\mathcal A|S$. For $k\ge2$ we have
$\gamma_k>0$, so we can solve~\eqref{twobitformula} for $b_{ef}$.

In particular the restrictions of all powers to the edges of the
Boolean cube contain exactly the information in the deletion counts.
To see what is added by the two-dimensional faces, we return to
central arrangements.

\subsection{Chamber signs and basis determinants}\label{signedcircuits}
Translate a common point to the origin. In coordinates on the
span of the defining forms let $A$ be the $r$-row matrix whose
columns $\alpha_e$ represent these forms. Fix an ordering of $E$. For each basis $D$
of $M$ put $\sigma(D)=\operatorname{sgn}\det A_D$, taking the
columns in increasing order. A change of coordinates may reverse
all $\sigma(D)$ at once. Reversing the sign of $\alpha_e$ changes
precisely the basis signs with $e\in D$.

We recall how the topes, signed circuits and chirotope of the
oriented matroid encode the same data~\cite[Sections~3.4--3.5,
in particular Theorem~3.5.5]{OM}. On a circuit $C$ write
$\sum_{i\in C}\lambda_i\alpha_i=0$ for a nonzero dependence.
Its coefficient signs and their simultaneous negatives give the
two signed circuits on $C$. These are exactly the two patterns
missing from the chamber signs restricted to $C$. Indeed, the
image of evaluation on $C$ is the hyperplane
$\sum_{i\in C}\lambda_i y_i=0$, which meets every other open
orthant. A small perturbation extends each such pattern to a chamber.

Conversely, reorient a full sign vector avoiding all forbidden
patterns to be positive. If the origin belongs to the convex hull
of the columns, a minimal subset with this property gives a positive
circuit. Indeed, a second independent dependence would allow us to
vary the positive coefficients until one vanishes, contradicting
minimality. Strict separation of the convex hull from the origin
therefore gives a point on which all forms are positive.

To pass between circuit and basis signs, extend $C\setminus\{e\}$ to
a basis $D$. For $i\in C\setminus\{e\}$ the coefficient of $\alpha_i$
in the expansion of $\alpha_e$ is $-\lambda_i/\lambda_e$. Its sign
is the ratio of the basis signs for $D-i+e$ and $D$, corrected for
the column permutation. Every basis exchange gives such a ratio,
so connectivity by exchanges recovers the basis signs up to one
common sign. These correspondences respect reorientation.

\subsection{Rank-two Gale duals}
Fix a spanning set $S\subseteq E$ of size $r+2$ and take $A_S$
to be the submatrix of $A$ on the columns in $S$. Compute
$a_{ef}$ and $b_{ef}$ in $\mathcal A|S$.
A Gale dual of $A_S$ is a two-row matrix $G$ whose rows form a basis
of $\ker A_S$~\cite[Chapter~6]{ZPolytopes}. The two-column minors
of $G$ agree with the complementary maximal minors of $A_S$ up to a
common nonzero multiplier and the signs of the permutations that put
the complementary columns first. Indeed, for $A_S=[I_r\mid U]$ and
$G=[-U^{\mathsf T}\mid I_2]$ the two determinants reduce, up to
the indicated sign, to the same minor of $U$. Any full-rank $A_S$
reduces to this form by a column
permutation and a change of row basis. The permutation contributes
its sign to the complementary minor identity, and changes of row
bases affect only the common multiplier.

In particular two columns of $G$ are independent exactly when
their complement in $S$ is a basis of $M|S$. Thus $M|S$ determines the
$\ell$ zero columns and the classes of proportional nonzero columns.
Each class gives a point on a real projective line. The cyclic order
of these labeled points up to reversal determines the signs of
all two-column minors up to column reversals and an overall sign.
In fact one may choose one direction per point in a half-open
semicircle, in the given order, taking equal representatives within
each class. Moving the cut across a direction reverses that
representative, and reversing the order changes the overall sign.
By the complementary minor formula a reversal at a label on the
Gale side amounts on the original side to a reversal at that label
and a common sign change. It therefore suffices to find the cyclic
order.

\begin{lem}\label{gale}
Suppose the nonzero columns of $G$ fall into at least three
proportionality classes. For $e\in C$ and $f\in D$ in distinct
classes,
\begin{equation}\label{galecount}
 b_{ef}=2^r-2^\ell(2^{|C|}+2^{|D|})
              +2^{\ell+1}\mathbf1_{\{C,D\text{ cyclically adjacent}\}}.
\end{equation}
\end{lem}
\begin{proof}
The set $K=S\setminus\{e,f\}$ is a basis. In the column order
$K,e,f$ choose coordinates giving $A_S=[I_r\mid u\ v]$. We may
take $G$ with columns $(-u_i,-v_i)^{\mathsf T}$ for $i\in K$
and the two coordinate vectors at $e,f$. The fibers are the
$2^r$ open orthants of the basis arrangement. Both coordinates vary
in such a fiber exactly when each of
the two extra hyperplanes cuts that orthant. The two cuts need not
meet inside the orthant.

In the orthant with signs $s_i$, the first cut fails precisely when
the nonzero $s_i u_i$ all have the same sign. The vector $u$ has
$\ell+|D|-1$ zero entries, giving $2^{\ell+|D|}$ such orthants.
The second cut fails on $2^{\ell+|C|}$ orthants. Both failures
can occur together precisely when the nonzero products $u_iv_i$
all have the same sign. At least one product is nonzero by the
third-class hypothesis. In the slope coordinate $v_i/u_i$, the
classes $C,D$ are $0,\infty$. The two open arcs between them consist
of the positive and negative slopes. Thus the nonzero $u_iv_i$
have the same sign exactly when one arc contains no other class,
that is, when $C$ and $D$ are cyclically adjacent.
In that case the common sign for the nonzero $s_i u_i$ fixes the
common sign for the nonzero $s_i v_i$, hence all $s_i$ except at
the $\ell$ zero columns. There are $2^{\ell+1}$ simultaneous
failures. Inclusion--exclusion gives~\eqref{galecount}.
\end{proof}

For instance, $h_{S,2}(e,f)=14a_{ef}+2b_{ef}$ by~\eqref{twobitformula}.
Since $a_{ef}$ is known, the two possible values of the derivative
in the adjacency test differ by $2^{\ell+2}$. For general $k\ge2$
the difference is $2^{\ell+1}\gamma_k$.

For two or three classes there is only one cyclic order up to
reversal. For four or more, the adjacency graph is the desired
cycle. Excluding $g$ from the chosen pairs leaves a representative
of each class unless $g$ forms a class by itself. In that case the
remaining graph is a path. Joining its ends to the missing vertex
restores the cycle.

\subsection{Compatibility of the local determinant signs}\label{signglue}
The choices of representatives on different projective lines need
not agree. If each label occurs an even number of times in four
distinct bases, the product of their signs is invariant under reorientation
and a common change of sign.

For algebraic descriptions of reorientation classes of oriented
matroids, see Gelfand, Rybnikov and Stone~\cite{GRS}.
For a chirotope the products above on $r+2$ labels are the signs
of cross ratios up to signs from ordering the columns. Baker and
Lorscheid~\cite[Theorem~7.25]{BL} show that all cross ratios together
determine the rescaling class. Here we have access only to sets of
$r+2$ labels containing a fixed nonloop $g$. The following lemma
handles this restriction even for arbitrary sign assignments to
bases. Write the ratio of two assignments at $D$ as $(-1)^{h(D)}$.

\begin{lem}[Determination of basis signs]\label{gluing}
Let $M$ be a finite matroid of rank $r$ on $E$ with a nonloop $g$.
Write $\chi_D\in\mathbb F_2^E$ for the incidence vector of a basis
$D$, and let $h$ map the bases to $\mathbb F_2$. Suppose that for
any four distinct bases $D_1,\ldots,D_4$ in a spanning set of size
$r+2$ containing $g$,
\[
 \sum_{\nu=1}^4\chi_{D_\nu}=0
 \quad\Longrightarrow\quad
 \sum_{\nu=1}^4 h(D_\nu)=0 .
\]
Then there are $a,u_i\in\mathbb F_2$ such that
\[
                  h(D)=a+\sum_{i\in D}u_i
                     \qquad\text{for every basis }D .
\]
\end{lem}
\begin{proof}
Choose a basis $D_0$ containing $g$. Its fundamental bipartite graph
has an edge $ie$ between $i\in D_0$ and $e\notin D_0$ when
$D_0-i+e$ is a basis. Put $d_{ie}=h(D_0-i+e)+h(D_0)$.
We first solve $u_i+u_e=d_{ie}$, so that the desired formula holds
at $D_0$ and its neighbors for a suitable $a$. We then extend the
formula to all bases by exchange.

\smallskip\noindent\emph{Cycle sums.}
The edge equations are solvable if the labels sum to zero on each
cycle. Splitting along chords reduces the assertion to a chordless
cycle
\[
                i_1,e_1,i_2,e_2,\ldots,i_m,e_m,i_1 .
\]
If $g$ is on this cycle, start at $i_1=g$. For $u,v\in\{1,m\}$
remove $i_u,e_v$ from the cycle. Their distances along the two
arcs are odd, so each remaining path has an even number of vertices.
Let $P_{uv}$ be the unique perfect matching on these paths.
The simultaneous exchange of the matched pairs gives the set
\[
 D_{uv}=(D_0\setminus\{i_1,\ldots,i_m\})\cup\{i_u\}
                     \cup(\{e_1,\ldots,e_m\}\setminus\{e_v\}).
\]
For each submatching of $P_{uv}$, its endpoints induce a forest in
the fundamental graph, since the original cycle is chordless and
two of its vertices have been removed. The submatching is the
unique perfect matching on these endpoints. By Krogdahl's exchange
theorem~\cite{Krogdahl} (see also~\cite[Theorem~39.13]{Schrijver}), the simultaneous exchanges
therefore give a basis. This includes $P_{uv}$ itself.

The submatchings form a Boolean cube of bases. Each square varies
two disjoint exchanges. Its union has size $r+2$, and every label
occurs an even number of times among its four vertices. Thus whenever
the union contains $g$, the differences of $h$ on opposite edges
agree. Perform the exchanges not involving
$g$ first. Every square used to compare one such edge with its
parallel edge at $D_0$ contains $g$ throughout. If an exchange
removes $g$, do it last. Its difference can also be compared with
the one at $D_0$ by undoing the previous exchanges one at a time.
Each comparison square has $g$ in its two bases before the removal,
so its union still contains $g$. It follows that
\[
             h(D_{uv})=h(D_0)+\sum_{ie\in P_{uv}}d_{ie}.
\]
The four bases $D_{uv}$ are distinct. Each label occurs zero,
two or four times, and their union consists of $D_0$ off the cycle,
$i_1,i_m$ and all $m$ labels $e_j$. The size of the union is $(r-m)+2+m=r+2$.
It contains $g$, either off the cycle or as $i_1$. The hypothesis therefore gives $\sum_{u,v}h(D_{uv})=0$.
Adding the four matching formulas over $\mathbb F_2$ shows that the
labels in the symmetric difference of the matchings sum to zero.
This difference is the whole cycle. Indeed,
$P_{11},P_{mm}$ use the pairs $i_je_j$ except for the respective
omitted pair. The matching $P_{1m}$ uses $e_ji_{j+1}$ for $j<m$,
and $P_{m1}$ uses $e_mi_1$ together with $i_je_j$ for $1<j<m$.

\smallskip\noindent\emph{Extension to all bases.}
Choose $u_i$ at one vertex of each component of the fundamental graph
and solve successively along a spanning forest. The cycle sums show
that the remaining edge equations hold. Subtract
$a+\sum_{i\in D}u_i$ from $h(D)$, choosing $a$ so that the remainder
vanishes at $D_0$ and hence at every neighbor of $D_0$ in the basis
graph. The remainder satisfies the same four-term equations by the
parity hypothesis.

Suppose the remainder vanishes at a basis $D$ containing $g$ and
at all its neighbors. Take a basis $D-i-j+e+f$ at distance two.
By Brualdi's matching theorem~\cite{Brualdi}
(see also~\cite[Corollary~39.12a]{Schrijver}),
the fundamental graph at $D$ has a matching between $\{i,j\}$ and
$\{e,f\}$, say $ie$ and $jf$.
The bases $D,D-i+e,D-j+f,D-i-j+e+f$ give a permitted equation
on $D\cup\{e,f\}$, forcing the last value to vanish.

If $D'$ is a neighbor of $D$ containing $g$, each neighbor of
$D'$ has distance at most two from $D$. Thus the argument can be
repeated at $D'$. Basis exchange in $M/g$ connects all bases
containing $g$, proving vanishing on these bases and their neighbors.
Every basis omitting $g$ is adjacent
to one containing $g$ by the fundamental circuit of this nonloop.
This also covers $|E|<r+2$, when there are no equations to impose.
\end{proof}

Write $\mathcal B$ for the bases and form a binary matrix $L_g$
with columns indexed by $\mathcal B$. Its rows encode the equations
for four bases in Lemma~\ref{gluing}. For each spanning set $S$ of
size $r+2$ containing $g$, identify each basis $D\subseteq S$
with the edge $S\setminus D$ of the rank-two dual $(M|S)^*$.
Four distinct edges give a row precisely when all vertex degrees
are even. A simple graph with four edges and even degrees is a
four-cycle together with isolated vertices, since each nonempty
cycle has length at least three. In particular the four bases have
union $S$, so each row has a unique supporting set.

\begin{prop}\label{gluecompat}
On each such $S$ prescribe signs $\sigma_S(D)$ of its bases,
allowing independent changes of the label signs and an overall
sign on each $S$. For a row $\rho$ supported on $S$ set
\[
        (-1)^{b_\rho}=\prod_{D:\rho_D=1}\sigma_S(D).
\]
There is a signing of all bases of $M$ inducing the prescribed classes if
and only if $\lambda^{\mathsf T}b=0$ for every
$\lambda\in\ker L_g^{\mathsf T}$. It is then unique up to
reorientation and overall sign. If $g$ is a nonloop of $(M|S)^*$,
it suffices on $S$ to use four-cycles through $g$.
\end{prop}
\begin{proof}
Writing a global signing as $(-1)^{z_D}$ turns the product
conditions into $L_g z=b$. Over $\mathbb F_2$ the image of $L_g$
is the orthogonal complement of $\ker L_g^{\mathsf T}$. For any
solution $z$ the ratios $(-1)^{z_D}/\sigma_S(D)$ have product one
on every four-cycle in $S$. Lemma~\ref{gluing} applied to $M|S$
shows that the solution induces the prescribed local class.
Applying the lemma on $M$ to the ratio of any two solutions gives
uniqueness of the global class.

For the last assertion, consider a four-cycle avoiding $g$. Its vertices
in the parallel class of $g$ in the dual form an independent set
of the cycle. Hence some opposite pair lies outside that class.
Close each of the two paths between them via $g$. Adding the two
new rows cancels the new edges, and the two right sides add in the
same way since they use the same $\sigma_S$.
\end{proof}

Compatibility is weaker than realizability. The linear system
alone need not produce a chirotope. For the data of an actual arrangement the
determinants supply a solution, and all solutions belong to its
reorientation class up to overall sign.

\begin{proof}[Proof of Theorem~\ref{recoveryfull}]
The empty arrangement is immediate. Fix $g\in E$ otherwise.
The Boolean data determine $M$. In every spanning $S$ of size
$r+2$ containing $g$, we therefore know the zero columns and
the proportionality classes of the Gale dual. For distinct classes
with representatives $e,f$ different from $g$, equations
\eqref{squares} and~\eqref{twobitformula} give $b_{ef}$ in the
subarrangement $\mathcal A|S$. By Lemma~\ref{gale} and the observation
following it we obtain the cyclic order. Thus we can choose signs
for the basis determinants on $S$ that differ from the real ones
only by column reversals and a common sign.

More explicitly, take a basis $D\subseteq S$ in increasing order, write
$S\setminus D=\{e,f\}$ with $e<f$, and multiply the sign of the
minor of $G$ on $e,f$ by the sign of the permutation from the
increasing order on $S$ to $(D,e,f)$. The resulting local signs give the right sides of
Proposition~\ref{gluecompat}. Solve $L_g z=b$. By uniqueness, the
solution gives the actual determinant signs up to the allowed
changes. Recover the signed minimal dependences by single exchanges
and discard precisely the full patterns containing a forbidden
circuit pattern. This gives the required chamber sign set.
\end{proof}

\subsection{Affine reconstruction via the cone}

Let $g$ label the hyperplane at infinity. The affine trace gives
the cone trace at $x_g=0$ by~\eqref{sliceformula}. Taking $g$ as
the fixed label in Theorem~\ref{recoveryfull} avoids all derivatives
in this missing variable.

\begin{thm}\label{affrecover}
Let $\mathcal A$ be a finite real affine arrangement of distinct
hyperplanes with normal rank $r$. For any fixed $k\ge2$, the labeled
trace $\mathfrak M_k^B(\mathcal A,x)$ determines $\TT(\mathcal A)$ up
to independent coordinate sign reversals and hence determines both
the first and second traces. The second trace is a complete invariant
of the unbased chamber sign set up to these reversals.

Reconstruction requires only the Boolean values of $\mathfrak M_k^B$
and the derivatives $h_{S,k}(e,f)$ for $|S|=r+2$ with
$S\setminus\{e,f\}$ a basis of the normal matroid.
\end{thm}
\begin{proof}
By~\eqref{ml}, Theorem~\ref{threeforms} and~\eqref{conerank} the
Boolean values determine the full normal matroid $\widehat M$ of
the cone. Its rank is $r+1$. A spanning set of size $r+3$ containing
$g$ is $S\cup\{g\}$ with $S$ spanning in $M$. The pairs needed in
Theorem~\ref{recoveryfull} avoid $g$. Their complementary sets
are bases of $\widehat M$ exactly when $S\setminus\{e,f\}$ is
a basis of $M$. Since $x_g$ is fixed at zero at every evaluation point,
differentiating~\eqref{sliceformula} gives
\[
  h^{\widehat{\mathcal A}}_{S\cup\{g\},k}(e,f)
                    =2h^{\mathcal A}_{S,k}(e,f).
\]
The central theorem now recovers the cone signs. Restrict to
the positive half at $g$ and drop that coordinate. A reorientation
at $g$ would give the other half, which differs only by simultaneous
negation by~\eqref{conechambers}. Conversely a reorientation
identifies the matrices at corresponding bases. Since the second
trace is base-independent, it is determined by this unbased sign
set, and~\eqref{ml} gives the first.
\end{proof}

The preceding theorem explains why the formula in
Section~\ref{fulldelres} records the position of the deleted
hyperplane relative to each face.
As in Section~\ref{delresec}, delete $H=H_h$ and put
$S=E\setminus\{h\}$.

\begin{prop}\label{delresobstruction}
For each fixed $k\ge2$, the $k$th trace of the deletion based at
$B_S$ does not in general determine $\mathfrak M_k^B(\mathcal A,x)$,
even given the blocks $E_K^H$ and the multiset of $k$th traces over
all bases of the restriction. This holds even for central arrangements.
\end{prop}
\begin{proof}
On the line take the points labeled $1,2$ at $0,2$ and put the
point labeled $h$ at $1$ or at $3$. Use the leftmost chamber
as base in each case. The based deletions coincide and both
restrictions are empty arrangements on a point. Yet the coefficient
of $x_1x_2$ in the second trace is $0$ in the first case and $2$
in the second by
Example~\ref{linepoints}. By Theorem~\ref{affrecover} the $k$th
traces therefore differ for every $k\ge2$.

Now cone both examples, using the lifted bases. The based deletions
still coincide. In both restrictions the three remaining labels,
including the label at infinity, give a single hyperplane with
the same product weight. Its traces agree for either base. Setting
the variable at infinity to zero gives twice the respective affine
traces by~\eqref{sliceformula}, so the two cone traces still differ.
\end{proof}

\subsection{Which mixed derivatives are needed?}
Return to a central arrangement. Some right sides in
Proposition~\ref{gluecompat} are already determined by the matroid. Let $d_0$ be the rank over $\mathbb F_2$ of those
rows of $L_g$ whose four-cycles use at most three parallel classes
of the corresponding rank-two duals.

\begin{prop}\label{sparse}
Let $M$ be the normal matroid in Theorem~\ref{recoveryfull},
with $n$ elements, set of bases $\mathcal B$ and $c$ connected
components, counting isolated elements. Fix a nonloop $g\in E$.
For reconstruction it suffices to take derivatives on at most
\[
                    |\mathcal B|-n+c-1-d_0
\]
spanning sets of size $r+2$. Each set $S$ can be chosen to contain
$g$ and to have $q_S\ge4$ classes of proportional nonzero Gale columns.
At most $q_S(q_S-3)/2$ pairs suffice on $S$, all avoiding $g$.
Both the sets and the pairs can be chosen from $M$ alone.
\end{prop}
\begin{proof}
By Lemma~\ref{gluing} and its immediate converse, the kernel of
$L_g$ in Proposition~\ref{gluecompat} consists precisely of the
functions $D\mapsto a+\sum_{i\in D}u_i$.
The map from the $n+1$ parameters to these functions has kernel
of dimension $c$. Indeed, vanishing at adjacent bases forces the
$u_i$ to agree along each edge of the fundamental graph.
Its components are those of $M$ by the Cunningham--Krogdahl
criterion~\cite[Proposition~4.3.2]{Oxley} applied on each
matroid component.
Conversely each component contributes a fixed number of elements
to every basis. Hence componentwise constant $u_i$ give the zero
function for a unique choice of $a$.

The row rank is therefore $|\mathcal B|-n+c-1$. The $d_0$ independent rows
specified above have known right sides. On the four vertices
of each such cycle the projective order is unique up to reversal,
even if the whole line has more classes. Thus the complementary
minor signs give the product without taking derivatives. Extend a
basis of these rows to a row basis of $L_g$ and take one supporting
set per added row. Each has $q\ge4$. The reduced system has the
same kernel and is consistent with the actual signs.

For $q\ge4$ choose a center among the $q$ projective points, taking
the class of $g$ if its Gale column is nonzero. Omit all $q-1$
pairs incident to the center and one further pair between two
other points. For each remaining pair use one representative per
class in~\eqref{galecount}. None of the chosen pairs uses $g$.
The pairs with unknown adjacency indicators form a triangle
with the remaining vertices attached as leaves to the chosen
center. The degree-two equations
of the cycle first determine the missing edges at the leaves.
The three remaining equations on the triangle have a unique solution
over $\mathbb Q$. This leaves $\binom q2-q$ mixed derivatives to compute.
\end{proof}

For example, in $U_{2,5}$ take $g=1$. On each four-set $S$
containing $1$,~\eqref{squares} gives $a_{ef}=8-6-6+4=0$.
By~\eqref{twobitformula} and~\eqref{galecount}, $h_{S,2}(e,f)$
is four on consecutive Gale pairs and zero otherwise.
Omitting $1$ leaves a path on three labels. Two of the three
derivatives suffice, since exactly two pairs are consecutive.

\subsection{Quadratic coefficients and the chamber graph}
The quadratic terms in~\eqref{tracefaces} record incidences between
chambers and walls. Even after all variables are set equal, these
terms can distinguish realizations of the same matroid.

\begin{prop}\label{wallcoefficient}
If $d_R$ is the number of walls of $R$, $e_G$ the number of
chamber graph edges, and $o$ the number of codimension-two
faces contained in exactly two hyperplanes, then
\begin{equation}\label{secondcoefficient}
 [t^2]\mathfrak M_{2}(\mathcal A,t\mathbf1)=\sum_{R\in\TT}d_R^2+e_G+8o.
\end{equation}
\end{prop}
\begin{proof}
Use the form of Theorem~\ref{secondtrace} with exponent $\delta$.

For degree two, if neither face has zeros, the two chambers must
be adjacent, contributing $2e_G$. If both have the same single
zero, they must be the same facet, contributing $e_G$. If each
has one zero and the zeros are distinct, they agree elsewhere.
They are two distinct facets of a unique chamber, obtained by
composing the signs. Conversely each ordered pair of different
facets of a chamber gives such a pair. This contributes
$\sum_R d_R(d_R-1)$. Finally one face can have two zeros and the
other none. The first is an ordinary codimension-two face, incident
to four chambers. Either order is allowed, giving $8o$.
All these signs are positive. Use $\sum_R d_R=2e_G$ to conclude.
\end{proof}

The same argument before specialization gives
\[
 [x_e^2]\mathfrak M_{2}(\mathcal A,x)=3f_e,\qquad
 [x_ex_f]\mathfrak M_{2}(\mathcal A,x)=2N_{ef}+8o_{ef}\quad(e\ne f),
\]
where $f_e$ counts the facets on $H_e$, $N_{ef}$ counts the chambers
having both $e,f$ as walls, and $o_{ef}$ counts the codimension-two
faces with zero set exactly $\{e,f\}$. For a central pencil of at least
three lines, the mixed coefficient is four on consecutive lines in
the projective cyclic order and zero otherwise. This recovers the order of a pencil
directly from its quadratic coefficients.

For a real central arrangement generic in codimension two,
Yagi and Yoshinaga~\cite{YY} recover the chamber signs up to
relabeling and reorientation from the filtered or graded
Varchenko--Gelfand algebra over an integral domain of characteristic
different from two. Without genericity Liu~\cite[Theorem~2.1 and
Example~2.3]{Liu} gives two arrangements with isomorphic filtered
algebras and nonisomorphic chamber graphs. Already the quadratic
coefficient in~\eqref{secondcoefficient} distinguishes this pair.

\begin{ex}[Liu's arrangements]\label{liucoefficient}
The decones in~\cite[Example~2.3]{Liu} consist of the seven lines
\[
 x\in\{0,-1,-y,-ay\},\qquad y\in\{0,\tfrac12,2\},
 \qquad a\in\{2,\tfrac12\}.
\]
For each $a$ the projective arrangement, including the line at
infinity, has two quadruple points and two triple points. These
occur at the origin, the horizontal direction at infinity, the
vertical direction at infinity and $(-1,1/a)$, respectively.
Thus $\binom82-2\binom42-2\binom32=10$ intersections are double,
giving $o=20$.

The numbers of chambers of degrees $3,4,5$ are $(34,6,2)$ for $a=2$
and $(32,10,0)$ for $a=1/2$. Indeed, the heights $0,1/2,1,2$
divide the plane into five strips within which the four displayed
$x$-values have fixed order. For each $y\in\{-1,1/4,3/4,3/2,3\}$
one $x$ in each of the five complementary intervals therefore
suffices. These $25$ samples yield $21$ distinct sign vectors.
Appending a positive sign at infinity and adjoining the negatives
gives all $42$ chambers. Counting single-coordinate changes within
this set gives the stated degrees. In both cases
$e_G=68$, so~\eqref{secondcoefficient} gives $680$ and $676$,
respectively.
\end{ex}

The same coefficient can vary even when every triple of normals
is independent.

\begin{thm}[Two realizations of a uniform matroid]\label{twofamilies}
For each even $n\ge6$ there are two real central realizations of
$U_{3,n}$ whose second traces differ even at equal weights.
Their respective coefficients
$[t^2]\mathfrak M_{2}(\mathcal A,t\mathbf1)$ are
\[
              28n^2-40n \qquad\text{and}\qquad 28n^2-40n+12.
\]
\end{thm}
\begin{proof}
For a point $(a,b)$ of the plane take $(a,b,1)$ as a normal in
$\mathbb R^3$. For the first arrangement take the vertices of a
regular $n$-gon. For the second take the vertices of a regular
$(n-1)$-gon together with its center.
There are no three collinear points in either set, since the second
polygon has odd order. In each arrangement every pair of planes
gives two ordinary rays, so $o=n(n-1)$. Each plane is
cut by $n-1$ distinct lines into $2(n-1)$ sectors. Hence
$e_G=2n(n-1)$.

The negative sets of chambers are precisely the subsets strictly
separable from their complements by an affine function. A wall
corresponds to changing exactly one membership. For the first
polygon the negative sets are the empty set, the full set and
the nonempty proper cyclic blocks. The empty and full sets have
degree $n$. Blocks of length one or $n-1$ have degree three,
and all other blocks have degree four, by adding or deleting at
an end. Thus
\[
             \sum_R d_R^2=2n^2+18n+16n(n-3)=18n^2-30n.
\]

For the second configuration put $m=n-1=2l+1$ and initially keep
the center positive. The negative sets on the polygon are the
empty set and the cyclic blocks of lengths $1,\ldots,l+1$.
Indeed a negative block must lie in an open semicircle. Conversely
a line normal to the radial bisector of such a block can separate
it from the other vertices and the center. A change of sign at the
center alone is possible precisely when the complementary polygon
block also has length at most $l+1$, that is, at lengths $l,l+1$.
The empty set has degree $m$. At lengths $1,l,l+1$ the respective
degrees are $3,5,3$. Each length from $2$ through $l-1$ gives degree
four. There are $m$ blocks of each length. Including antipodes yields
\[
 \sum_R d_R^2=2m^2+2m\bigl(9+25+9+16(l-2)\bigr)
             =18n^2-30n+12.
\]
Apply~\eqref{secondcoefficient}.
\end{proof}

\subsection{Expansion at \texorpdfstring{$\mathbf1$}{1}}
For a central arrangement the second formula in
Theorem~\ref{secondtrace} leads to a sum of squares. It gives a
second way of recognizing independent sets, this time from the
squarefree coefficients in the translated variables.

\begin{thm}\label{positivity}
Let $\mathcal A$ be a finite real central arrangement and write
$u^\alpha=\prod_e u_e^{\alpha_e}$.
For every $\alpha\in\{0,1,2\}^E$, the coefficient of $u^\alpha$
in $\mathfrak M_2(\mathcal A,\mathbf1+u)$ is strictly positive.
With $S=\{e:\alpha_e=2\}$ and $T=\{e:\alpha_e=1\}$, we have
\begin{equation}\label{cutlower}
 [u^\alpha]\mathfrak M_{2}(\mathcal A,\mathbf1+u)
            \ \ge\ 2^{|T|}\,|\mathcal F(\mathcal A|S)|.
\end{equation}
Equality holds for $T=\varnothing$. For squarefree monomials,
\begin{equation}\label{cutind}
 [u^T]\mathfrak M_{2}(\mathcal A,\mathbf1+u)=2^{|T|}
 \quad\Longleftrightarrow\quad T\text{ is independent in }M.
\end{equation}
\end{thm}
\begin{proof}
On each sign chain $-1<0<1$ place one cut in each gap.
For a set $J$ of cuts, let $\alpha(J)_e$ count those at $e$ and
let $\mathcal P_J$ group faces on the same side of each chosen cut.
Exactly $2-|F_e-G_e|$ cuts at $e$ leave $F_e,G_e$ on the same side.
Expanding~\eqref{distfaces} thus sums over choices $J$ and ordered
pairs in a common class, giving
\begin{equation}\label{cutsum}
 \mathfrak M_{2}(\mathcal A,\mathbf1+u)
   =\sum_Ju^{\alpha(J)}
        \sum_{D\in\mathcal P_J}\left(\sum_{F\in D}\epsilon_F\right)^2 .
\end{equation}

The double cuts prescribe the restriction to $S$. Before the single
cuts are imposed, the signed sum in each such fiber is $1$ or $-1$
by~\eqref{covsum}. Refining the fiber splits that integer into integer
summands, whose squares sum to at least one. There are $2^{|T|}$
choices of the single cuts, proving~\eqref{cutlower} with the stated
equality for $T=\varnothing$.

For~\eqref{cutind}, restrict the label set to $T$ by setting all other weights
to one. If $T$ is independent the trace factors into the one-label
polynomials $1+2u_e+3u_e^2$, giving the required coefficient.
Conversely suppose equality holds. For each choice of one cut per
label in $T$ the sum of squares is one. Since the total signed sum
is one by~\eqref{covsum} with empty target, exactly one class has
signed sum one and all others have sum zero. A cut isolates one
of the two nonzero signs. The total signed sum on that isolated
side is one by~\eqref{covsum} for a single label. Thus the unique
class of sum one lies on the isolated side of every chosen cut.
Every full sign pattern on $T$ can be prescribed by these choices,
so every pattern occurs. This proves independence.
\end{proof}

The lower bound also holds in each of the other orthants.
For signs $\eta_e\in\{1,-1\}$ replace $x_e$ by $\eta_e(1+u_e)$.
In~\eqref{cutsum} this changes the weight of $F$ to
$\epsilon_F\prod_e\eta_e^{|F_e|}$, since
$|F_e-G_e|\equiv |F_e|+|G_e|\pmod2$. Every double-cut fiber
still has odd total weight, so~\eqref{cutlower} continues to hold.
In particular
\[
 \mathfrak M_{2}(\mathcal A,x)\ \ge\ \prod_e x_e^2
                 \qquad (x_e\in\mathbb R,\ |x_e|\ge1\text{ for all }e).
\]
Indeed the right side has coefficients $2^{|T|}$ in the variables
$u_e=|x_e|-1$. The inequality is strict if some $|x_e|>1$, by the
coefficient of $u_e^2$.

\section{Higher traces and the base chamber}\label{pointed}
The second trace determines the chamber signs up to reorientation
but is independent of the base. Can a higher trace recover the based
chamber signs as well? For central arrangements, any single trace of
order $k\ge3$ does so by determining the circuit signs relative to $B$.

The distinction between central and affine arrangements already appears
on a single circuit. Its chamber signs omit two opposite vertices of
the sign cube if the hyperplanes meet, and just one otherwise.

\subsection{Signs of a circuit}
Assume until Section~\ref{affbase} that the arrangement is central
and translate a common point to the origin. Choose the forms $a_e$
positive on $B$. For a circuit $C$ of the normal matroid, write
$C=S\sqcup T$ for the positive and negative coefficients of the
unique dependence up to scale. Evaluating at a point of $B$ shows
that both parts are nonempty.
Put $m=|C|\ge3$. By Theorem~\ref{compression}, setting the variables
off $C$ to one gives $\mathfrak M_{k}^{B_C}(\mathcal A|C,x_C)$.
For distinct $e,g\in C$ define
\[
 u_e=[x^C x_e]\mathfrak M_{k}^{B_C}(\mathcal A|C,x_C),\qquad
 u_{eg}=[x^C x_e x_g]\mathfrak M_{k}^{B_C}(\mathcal A|C,x_C).
\]

\begin{thm}[Circuit signs from a trace]\label{circuitsign}
Let $C$ be a circuit of the normal matroid of a finite real central
arrangement. Fix $k\ge3$. For distinct $e,f\in C$ the following are equivalent.
\begin{enumerate}
\item The elements $e,f$ have the same sign in the circuit after
reorienting the base to be positive.
\item Transposing $x_e,x_f$ leaves $\mathfrak M_{k}^{B_C}(\mathcal A|C,x_C)$ invariant.
\item One has $u_e=u_f$ and $u_{eg}=u_{fg}$ for every
$g\in C\setminus\{e,f\}$.
\end{enumerate}
If $|S|\ne|T|$, the first equality in (iii) suffices.
\end{thm}

Thus we only need coefficients of total degrees $m+1$ and $m+2$.
For example, on a three-element circuit the singleton part is
distinguished already by $u_e$. On a four-element circuit with two
elements of each sign all $u_e$ agree, but the second comparison
recovers the two pairs.

\subsection{A complementary minor of a matrix on the Boolean lattice}

Identify a chamber with its negative set. On $C$ the evaluation
map has image the hyperplane given by the unique dependence. Its
open orthants are all sign patterns except the two coefficient
patterns $S,T$, since opposing terms can be balanced.
Thus the zeta and Varchenko matrices of the chamber order are
obtained from the corresponding Boolean matrices $Z,V$ by deleting
the two rows and columns indexed by $S,T$. The inverse zeta
matrix need not restrict in this way. We therefore take the
complementary minor of $H=Z-zV$ on all subsets of $C$.
With $V_1$ as in Section~\ref{fulldelres}, set
\[
 N_1=\begin{pmatrix}1&-1\\0&1\end{pmatrix},\qquad
 K_j(t)=(N_1V_1(t))^jN_1
 =\begin{pmatrix}d_j(t)&p_j(t)\\q_j(t)&d_j(t)\end{pmatrix}.
\]
The equal diagonals follow for $j=0,1$ directly and then by
Cayley--Hamilton. On the Boolean lattice both $Z$ and $V$ are tensor products.
Expanding $(I-zZ^{-1}V)^{-1}Z^{-1}$ therefore gives
\begin{equation}\label{cubeinverse}
 H^{-1}=\sum_{j\ge0}z^j\bigotimes_{e\in C}K_j(x_e).
\end{equation}
Write $d=d(z,x)$ for its common diagonal entry and put
$L_S=(H^{-1})_{T,S}(H^{-1})_{S,T}$. For the induced base $B_C$
of $\mathcal A|C$ we obtain
\begin{equation}\label{jacobipointed}
 \det(I-zA_{B_C}(x_C))=\det(H)(d^2-L_S).
\end{equation}
Indeed, let $U=2^C\setminus\{S,T\}$. The retained zeta matrix
$Z[U,U]$ is unitriangular, so factoring it from $H[U,U]$ gives
the determinant on the left. Jacobi's complementary minor identity
gives $\det H[U,U]=\det H\cdot\det H^{-1}[\{S,T\},\{S,T\}]$.
Equivalently, the inverse of the Schur complement of $H[U,U]$
is the indicated two-by-two block of $H^{-1}$. Both inverses
exist over formal series in $z$ since the constant matrices
are unitriangular.

To compute $L_S$, index the two factors by $j$ and $l$ in the order
$(T,S),(S,T)$. A coordinate in $S$ gives $p_j q_l$ and a coordinate
in $T$ gives $q_j p_l$. For $j,l\ge1$ put
\[
 A(x)=-p_j(x)q_l(x)/x,\qquad D(x)=-p_l(x)q_j(x)/x .
\]
These polynomials depend on $j,l$. We suppress the indices inside
products. Since $q_0=0$ and the deleted sets are incomparable, the
terms with $j=0$ or $l=0$ vanish. Since $q_j(0)=0$, we have
\begin{equation}\label{crosspointed}
 L_S=(-1)^m x^C\sum_{j,l\ge1}z^{j+l}
              \prod_{i\in S} A(x_i)\prod_{i\in T}D(x_i).
\end{equation}
All dependence on the circuit signs is in the two products.
At degree two in $z$ only $j=l=1$ contributes to $L_S$, so $A=D$.
Thus the coefficient of $z^2$ in the negative logarithm
of~\eqref{jacobipointed} is independent of the partition.
At degree three the terms $(j,l)=(1,2),(2,1)$ first allow the
roles of the two parts to differ. For higher powers we must
exclude cancellation after extracting the coefficient of $z^k$.

\subsection{Distinguishing circuit signs}
\begin{proof}[Proof of Theorem~\ref{circuitsign}]
A permutation within either part preserves the two deleted vertices
and therefore the polynomial. The implication (ii) to (iii) follows
by taking coefficients. Suppose $e\in S$, $f\in T$. By interchanging
the parts and the labels if necessary, assume $s=|S|\ge t=|T|$.
Let $\Delta$ denote the original expression minus its image under
the transposition of $x_e,x_f$.

The full determinant and $d$ are symmetric in the variables.
Factor $d^2-L_S=d^2(1-L_S/d^2)$ and take the negative logarithm
in~\eqref{jacobipointed}. The symmetric terms cancel, leaving
\begin{equation}\label{logpointed}
 \Delta \mathfrak M_{k}^{B_C}(\mathcal A|C,x_C)=k[z^k]\sum_{h\ge1}\frac{\Delta(L_S^h)}{h\,d^{2h}} .
\end{equation}
All expansions take place in $\mathbb Q[[z,(x_i)_{i\in C}]]$.
As $d(z,\mathbf0)=(1-z)^{-1}$, division by $d^{2h}$ introduces no
negative powers of the $x_i$. For $h\ge2$ the numerator is
divisible by $(x^C)^2$, of degree $2m>m+2$. Thus only $h=1$
can contribute to the coefficients of interest.

For each pair $j,l$ in~\eqref{crosspointed} we need only the
constant and linear terms of $A,D$.
By~\eqref{cubeinverse} in one variable,
$\sum_{j\ge0}z^j K_j(x)=(N_1^{-1}-zV_1(x))^{-1}$.
Its two off-diagonal entries have common denominator
$(1-z)^2+zx-z^2x^2$ and numerators $zx-1,zx$, respectively.
Taking $[z^j]$ and expanding at $x=0$ gives
\[
 p_j(x)=-(j+1)+\left(j+\binom{j+2}{3}\right)x+O(x^2),
 \qquad
 q_j(x)=jx-\binom{j+1}{3}x^2+O(x^3).
\]
Writing $a=A(0)$, $b=D(0)$ and $w=A'(0)b-D'(0)a$, we get
\[
 a=(j+1)l,\qquad b=(l+1)j,\qquad
 w=(l-j)jl\left(1+\frac{(j+1)(l+1)}{3}\right).
\]
The difference of the factors on $e,f$ is
\[
 A(x_e)D(x_f)-D(x_e)A(x_f)=w(x_e-x_f)+
                    \text{terms of degree at least two}.
\]
In particular the constant term after dividing $\Delta L_S$ by $x^C$
vanishes. Thus in its linear term we may replace $d^{-2}$ by
$(1-z)^2$.

Suppose first that $s>t$. Pair the summands $(j,l)$ and $(l,j)$,
which interchange $A,D$ and negate $w$. The terms $j=l$ vanish. After the coordinates $e,f$
are removed, $s-1$ factors have constant term $a$ and $t-1$
have constant term $b$. Taking $[x^C x_e]$ therefore gives
\begin{equation}\label{unbalanced}
 u_e-u_f=(-1)^m k[z^k](1-z)^2
 \sum_{j>l\ge1}z^{j+l} w
       \big(a^{s-1}b^{t-1}-a^{t-1}b^{s-1}\big).
\end{equation}

If $s=t$, the same pairing cancels the whole linear term of
$\Delta L_S/x^C$. Thus we may still replace $d^{-2}$ by $(1-z)^2$
when extracting a quadratic coefficient. Choose $g\in S\setminus\{e\}$,
which exists since $s=t\ge2$. After extracting $x_e$ from the
antisymmetric pair of factors, the coefficient of $x_g$ in the two
remaining products gives
\[
 w\big(A'(0)a^{s-2}b^{s-1}-D'(0)a^{s-1}b^{s-2}\big)
 =w^2(ab)^{s-2}.
\]
Consequently
\begin{equation}\label{balanced}
 u_{eg}-u_{fg}=(-1)^m k[z^k](1-z)^2
             \sum_{j>l\ge1}z^{j+l} w^2(ab)^{s-2}.
\end{equation}

Both expressions have sign $(-1)^m$ for every $k\ge3$. To see this,
fix $l$ and put $j=l+h$ with $h\ge1$. Then $b-a=h$, and $a,b$
are linear polynomials in $h$ with positive coefficients. In
\eqref{unbalanced} the summand after removing $z^{j+l}$ is
\[
  (-w)(ab)^{t-1}(b^{s-t}-a^{s-t}).
\]
Since $-w$ and $b^{s-t}-a^{s-t}$ are each $h$ times a polynomial
with nonnegative coefficients, this is a nonzero polynomial in $h$
with nonnegative coefficients and no terms below degree two. The
same holds in~\eqref{balanced}. Multiplication by $(1-z)^2$ takes
the second backward difference of this sequence, extended by zero
at nonpositive integers. For $h^p$ with $p\ge2$, the difference at $h=1$ is one.
For $h\ge2$ it is positive by strict convexity on $[0,\infty)$. Finally $l=1$
contributes whenever $k\ge3$. This proves the required strict
inequality in each case.
\end{proof}

For instance, take $S=\{1,2\}$, $T=\{3,4\}$ and $k=3$.
All $u_i$ coincide. In~\eqref{balanced} only $(j,l)=(2,1)$
contributes, giving $u_{12}-u_{32}=3\cdot 6^2=108$.

\subsection{Recovering the order}\label{orderproof}

\begin{proof}[Proof of Theorem~\ref{mainrec}]
Theorems~\ref{threeforms} and~\ref{secondtrace} show that the first
two traces are independent of the base. Theorem~\ref{threeforms}
also gives (i), and Theorem~\ref{affrecover} gives both assertions of (ii).

For (iii), suppose both arrangements are central and fix $k\ge3$.
The Boolean values of the $k$th trace recover the normal matroid.
Reorient each arrangement so that its base is positive. For each
circuit $C$, setting the variables outside $C$ to one gives the
trace on $C$ by Theorem~\ref{compression}. Theorem~\ref{circuitsign}
then recovers the signs of the circuit up to a common reversal.
These signed circuits determine the chamber signs by
Section~\ref{signedcircuits}, with the all-positive chamber as base.
Conversely, matching the signs and bases up to reorientation
preserves all separation sets, hence both matrices and the trace.

Finally an order isomorphism preserves the minimum and all
distances in the undirected cover graph. By~\eqref{edgeclass}
it permutes the hyperplane labels. The labels on a shortest
path between two chambers form their separation set, so this
permutation identifies the two Varchenko matrices as well as the
M\"obius matrices. Conversely, after permuting the variables,
(iii) recovers the based signs and hence the order.
\end{proof}

\begin{cor}\label{componentbase}
On a fixed labeled central arrangement and for $k\ge3$,
$\mathfrak M_{k}^{B}(\mathcal A,x)=\mathfrak M_{k}^{B'}(\mathcal A,x)$ exactly when $\Sep(B,B')$ is a union of
matroid components.
\end{cor}
\begin{proof}
Changing the base changes the circuit signs relative to the base
by reversing precisely the labels in $\Sep(B,B')$. It preserves every
unordered bipartition exactly when every circuit is wholly inside
or wholly outside this set. This is equivalent to the component
condition, including isolated coloops.
\end{proof}

The first trace thus counts distinct higher traces as the base
varies. Let $c$ be the number of irreducible factors of
$\mathfrak M_{1}(\mathcal A,x)$ over $\mathbb Q$. For each fixed $k\ge3$,
\begin{equation}\label{tracecount}
 \left|\{\mathfrak M_{k}^{R}(\mathcal A,x): R\in\TT\}\right|
                          =2^{-c}\mathfrak M_{1}(\mathcal A,\mathbf0).
\end{equation}
Indeed, Corollary~\ref{afffirstfactor} identifies the $c$ components.
Independent antipodes on their chamber sets act freely with orbits of
size $2^c$. These orbits are the equality classes by
Corollary~\ref{componentbase}, and $\mathfrak M_{1}(\mathcal A,\mathbf0)=|\TT|$.

\begin{ex}\label{penciltest}
Take the forms $s,t,s+t$ with base $+++$. The signed circuit has
parts $\{1,2\}$ and $\{3\}$. The first trace is
$6-2(x_1+x_2+x_3)+x_1x_2x_3$. Since $M$ is connected,~\eqref{tracecount}
gives three distinct labeled traces for every $k\ge3$.

For $k=3$ only $(j,l)=(2,1)$ contributes to~\eqref{unbalanced},
with $(a,b,w)=(3,4,-6)$. Thus $u_1-u_3=-18$ and $u_1=u_2$.
To compute $u_3$, write $A_B=R+x_3S$. Indexing chambers by
$+++,-++,-+-,+-+,+--,---$ gives
$\operatorname{diag}([x_1x_2]RS^2)=(0,-1,5,-1,5,0)$.
Cyclicity gives $u_3=3[x_1x_2]\operatorname{tr}(RS^2)=24$.
Permuting the lines gives the following values for one base from
each antipodal pair.
\begin{center}
\begin{tabular}{@{}cccc@{}}
\toprule
$B$ & $u_1$ & $u_2$ & $u_3$\\
\midrule
$-++$ & 6 & 24 & 6\\
$+++$ & 6 & 6 & 24\\
$+-+$ & 24 & 6 & 6\\
\bottomrule
\end{tabular}
\end{center}
The coefficient $24$ identifies the unique line that is not a wall
of the base. At equal weights all three traces coincide by symmetry
of the hexagon.
\end{ex}

Once the chamber sign set is known up to reorientation, $|E|-r$
circuit restrictions suffice to locate the base. Fix a basis $D$
and a representative of the sign set from Theorem~\ref{recoveryfull}.
Write $b_i$ for the unknown base signs in this representative.
For each $e\notin D$ let $\lambda$ and $\lambda'$ be the signs of
the fundamental circuit $C(e,D)$ in this representative and after
reorienting the base to be positive, respectively. On each edge
$ie$ of the fundamental graph,
\[
             b_i b_e=\lambda_i\lambda_e\lambda'_i\lambda'_e .
\]
The overall sign of each circuit cancels. Choosing one sign per
component determines all the others along a spanning forest,
leaving only a simultaneous reversal on each component.

\subsection{How many coordinates must remain free?}\label{freesub}
On each coordinate face of $[0,1]^E$, we know the trace as a polynomial
in the free coordinates, with all others fixed at zero or one. We seek
the least $d$ for which the restrictions to all faces of dimension at
most $d$ guarantee reconstruction for every arrangement of a given rank.

\begin{thm}\label{freethreshold}
Let $\mathcal A$ range over finite labeled real central arrangements of
rank $r\ge2$. For a single trace $\mathfrak M_k^B$, the optimal
dimensions are as follows.
\begin{enumerate}
\item For $k\ge1$, the vertex values ($d=0$) determine the labeled intersection lattice.
\item For $k\ge2$, the least dimension required to recover the chamber sign set is $2$.
\item For $k\ge3$, the least dimension required to recover the based chamber sign set is $r+1$.
\end{enumerate}
Sign sets are taken up to reorientation. Neither positive bound can be
lowered even if traces of all orders are available. For $r\ge3$,
nonisomorphic region orders can have identical traces of every order
on all coordinate faces of dimension at most $r$.
\end{thm}
\begin{proof}
By~\eqref{ml}, the vertex values determine $\mathfrak M_1$, so
Theorem~\ref{threeforms} gives (i).

For (ii), each mixed derivative in Theorem~\ref{recoveryfull} can be
read on a two-dimensional face.
Proposition~\ref{edgesquares} shows that the edge data only give
the matroid. For an example, take four labeled lines of rank two
with two different projective cyclic orders up to reversal. The
underlying matroid is $U_{2,4}$, but the two chamber sign sets
are inequivalent. Adding $r-2$ coloops gives every higher rank.

For (iii), every circuit has at most $r+1$ elements, so
Theorem~\ref{circuitsign} applies on the faces obtained by setting
all other coordinates to one. For sharpness take a single circuit
$C$ of size $r+1$. If any variable is one, deletion is Boolean and
all bases give the same trace. If any variable is zero, $L_S=0$
by~\eqref{crosspointed}, so~\eqref{jacobipointed} is independent
of the partition for every $z$. Taking the negative logarithm
proves equality of every trace on this face as well. In particular,
for any two bases of a circuit the difference of their traces is
divisible by
\[
                         \prod_{e\in C}x_e(x_e-1).
\]
Thus the trace on any proper coordinate face is independent of the base. Every
nontrivial unordered bipartition of $C$ is realized by some base,
since just two opposite sign patterns are forbidden. For $r\ge3$
compare partitions with smaller part of size one and two. Removing
the complementary pair of Boolean vertices gives different numbers
of atoms in the two orders, respectively $r$ and $r+1$.
\end{proof}

In rank two, a pencil of three lines already requires three free
coordinates to locate the base up to reorientation. In this example
all the orders are isomorphic.

\subsection{Ordinary traces in the affine case}\label{affbase}
\begin{thm}[The affine obstruction]\label{affspectral}
For every $r\ge1$ there is a rank-$r$ real affine arrangement with
connected normal matroid for which $\Xi_B$ and all ordinary M\"obius
traces are independent of $B$. One base gives a lattice and another
gives an order with $r+1$ maximal elements.
\end{thm}
\begin{proof}
In $\mathbb R^r$ take the $r$ coordinate hyperplanes and
$\sum_i x_i=1$. The normals have one circuit on all $r+1$ labels.
With the last form $\sum_i x_i-1$, the only impossible pattern
has every coordinate negative and last sign positive. Indeed a
positive coordinate can make the sum arbitrarily large, and values
near the origin give the negative last sign in every orthant.
With signs chosen positive on a base, its order is thus the Boolean
lattice on $r+1$ labels with one nonempty subset $D$ removed.
Changing the base realizes every nonempty $D$ as the missing set.

Use the full Boolean matrix $H=Z-zV$ from~\eqref{cubeinverse}.
Since the retained zeta matrix has determinant one, $\det(I-zA_B)$
is the principal minor of $H$ obtained by removing $D$. Thus
\begin{equation}\label{onehole}
              \det(I-zA_B)=\det(H)d(z,x).
\end{equation}
Since $H^{-1}$ has constant diagonal, the characteristic polynomial
and all ordinary traces are independent of $D$. If $D$ is an atom,
joins are unions. The meet is the intersection unless it equals $D$,
in which case the meet is $\varnothing$. If $D$ is the full set,
the order has $r+1$ maximal elements.
\end{proof}

\subsection{The linear term at infinity}\label{firstmarksec}

For a finite real affine arrangement, fix $k\ge3$. With
$\widehat B=(B,+)$ and $y=x_g$ at infinity, put
\[
 H_B(x,y)=\mathfrak M_k^{\widehat B}(\widehat{\mathcal A},(x,y)),
 \qquad J_B(x)=[y]H_B(x,y).
\]
By Theorem~\ref{mainrec}(iii), $H_B$ determines the based cone signs.
Keeping the chambers that agree with $\widehat B$ at $g$ recovers
the based affine signs. Conversely~\eqref{conechambers} reconstructs
the cone. By~\eqref{sliceformula},
\[
 H_B(x,y)\equiv 2\mathfrak M_k^B(\mathcal A,x)+yJ_B(x)\pmod{y^2}.
\]
To see why these two terms suffice, we first omit $g$ from
the comparisons in Theorem~\ref{circuitsign}.

\begin{lem}\label{omitindex}
In Theorem~\ref{circuitsign} fix $g\in C$. For every $k\ge3$ the
numbers
\[
       u_i,\quad u_{ij}\qquad(i,j\in C\setminus\{g\},\ i\ne j)
\]
determine the entire unordered partition of $C$, including the
part containing $g$.
\end{lem}
\begin{proof}
Restrict the comparisons in Theorem~\ref{circuitsign} to
$C\setminus\{g\}$. They still separate opposite signs. Indeed,
in an unbalanced partition $u_i\ne u_j$ for opposite $i,j$.
In a balanced partition $m\ge4$, so there is some
$l\notin\{i,j,g\}$. Choose the part containing $l$ first and
exchange $i,j$ if necessary. Then~\eqref{balanced} gives
$u_{il}\ne u_{jl}$. Indices in the same part agree under all
comparisons by symmetry.

If only one part occurs on $C\setminus\{g\}$, the other is $\{g\}$.
If two parts occur and all available $u_i$ agree, the full partition
is balanced, so add $g$ to the smaller part.

In the remaining case, for $i$ in the larger part and $j$ in the
smaller one, the positive number $(-1)^m(u_i-u_j)$ identifies the
larger part and its size. To check the size assertion, let
$s\ge t\ge1$ with $s+t=m$ and use the notation in~\eqref{unbalanced}.
The factor multiplying $-w$ in its paired sum is
\[
          b^{s-1}a^{t-1}-a^{s-1}b^{t-1}.
\]
On replacing $(s,t)$ by $(s+1,t-1)$ for $t\ge2$ its increase is
\[
       (b-a)(b^{s-1}a^{t-2}+a^{s-1}b^{t-2}).
\]
For fixed $l$ and first summation index $l+h$ in~\eqref{unbalanced},
we have $b-a=h$. Multiplying
the increase by $-w$ gives a nonzero polynomial in $h$ with
nonnegative coefficients starting in degree at least two.
The second-difference argument following~\eqref{balanced} makes
the increase strict for every $k\ge3$. Thus the observed difference
gives the full size $s$ by testing the finitely many possible sizes.
Comparing $s$ with the number of known indices in that part
locates $g$.
\end{proof}

\begin{proof}[Proof of Theorem~\ref{firstmark}]
Choose any basis $D$ of $M$. We will need $J_B$ only on the
fundamental circuits $C$ with $X_C=\varnothing$, setting all
variables outside $C$ to one.

By~\eqref{conechambers} and Theorem~\ref{mainrec}(iii), (i) and (iii)
are equivalent. Truncation gives (iii)~$\Rightarrow$~(ii).
It remains to recover (i) from (ii). The ordinary trace gives
the unbased signs up to reorientation by Theorem~\ref{affrecover}. Choose a representative
and form its cone. We know the normal matroid $M$, the
consistency of every set, and $\widehat M$ by~\eqref{ml} and
Theorem~\ref{threeforms}. In particular $D\cup\{g\}$ is a basis
of $\widehat M$.

For $e\in E\setminus D$ let $C_e\subseteq D\cup\{e\}$ be its
fundamental circuit in $M$. In the cone the fundamental circuit is
\[
 \widehat C_e=
 \begin{cases}
 C_e,& X_{C_e}\ne\varnothing,\\
 C_e\cup\{g\},& X_{C_e}=\varnothing .
 \end{cases}
\]
Indeed all proper subsets of $C_e$ are independent even after
adjoining $g$, and~\eqref{conerank} decides whether $C_e$ itself
is independent in the cone. In the first case the subarrangement
$\mathcal A|C_e$ is central, so Theorem~\ref{circuitsign} gives the
based signs of $\widehat C_e$. In the second case
deleting the finite labels off $C_e$ commutes with taking $[y]$.
The resulting polynomial is the linear coefficient in $y$ of the
cone circuit trace. It gives every comparison in Lemma~\ref{omitindex},
because the circuit monomial is $y x^{C_e}$ and the
remaining indices avoid $g$. This includes two parallel affine
hyperplanes, which give a three-element cone circuit.

It remains to identify the base in the chosen cone sign set. Write
$b_i$ for its unknown signs. As after Example~\ref{penciltest},
comparing each fundamental circuit with its based version gives
$b_i b_e$ on every edge $ie$ of the fundamental graph for
$D\cup\{g\}$. Set $b_g=+$ and solve along a spanning tree of its
component. The actual base ensures consistency. On each other
component the signs are determined up to simultaneous reversal.
Each such reversal preserves the cone sign set by the product
decomposition and fixes the sign at $g$. Consequently it preserves
the positive half, so restricting to that half and dropping $g$
gives exactly the class in (i).
\end{proof}

\begin{cor}\label{affthreshold}
Among labeled real affine arrangements of rank $r\ge1$ the three
optimal dimensions in Theorem~\ref{freethreshold} are again
$0,2,r+1$, respectively. For the first two use the ordinary trace
and recover the intersection poset and chamber signs. For the third
use $H_B\bmod y^2$ and count only free coordinates in $E$.
\end{cor}
\begin{proof}
For $k\ge1$ the vertex values
recover the labeled intersection poset by~\eqref{ml} and
Theorem~\ref{threeforms}. For $k\ge2$ two free coordinates suffice
to recover the unbased signs up to reorientation by
Theorem~\ref{affrecover}. Changing the middle label of three points
on a line changes the labeled path
(Example~\ref{linepoints}) but preserves all subarrangement counts,
hence all edge data at every order by Proposition~\ref{edgesquares}.
Taking a product with $r-1$ independent hyperplanes gives the same
obstruction in rank $r$.

For $k\ge3$ the proof of Theorem~\ref{firstmark} uses the unbased signs, the
ordinary trace on consistent fundamental circuits and $J_B$ on
the inconsistent ones. Thus $r+1$ free coordinates suffice since
$r+1\ge2$ and $|C_e|\le r+1$. In Theorem~\ref{affspectral},
$|E|=r+1$ and $E\cup\{g\}$ is a circuit of the cone. By the
divisibility in the proof of
Theorem~\ref{freethreshold}, fixing any finite coordinate at zero
or one makes all bases indistinguishable at every order, even with
the full polynomial in $y$. The two affine base chambers in
Theorem~\ref{affspectral} yield nonisomorphic region orders and
hence inequivalent based sign sets.
\end{proof}

For example, take the slice $s+t=1$ of Example~\ref{penciltest}.
We recover the two points $s=0,1$ of the introduction, and
the third label marks infinity,
with $y=x_3$. From left to right the lifted bases are
$-++,+++, +-+$, as in the table. By~\eqref{sliceformula} the specialization
$x_3=0$ gives twice the ordinary affine trace, the same at all three
bases in every order. At $k=3$ the coefficients of $x_1^2x_2$ and
$x_1x_2^2$ in $J_B$ are $u_1$ and $u_2$, respectively. These two
columns of the table in Example~\ref{penciltest} distinguish the
left, middle and right chambers.

\begin{cor}\label{affbasecount}
Fix a labeled real affine arrangement and $k\ge3$. Let
$\mathcal D_0$ consist of the components $D$ of $M$ for which
$X_D\ne\varnothing$. Then
\[
 H_B\equiv H_{B'}\pmod{y^2}
 \quad\Longleftrightarrow\quad
 \Sep(B,B')\text{ is a union of members of }\mathcal D_0 .
\]
The number of distinct classes is
$2^{-|\mathcal D_0|}\mathfrak M_1(\mathcal A,\mathbf0)$.
Both the allowed reversals and their number are determined by the
first trace.
\end{cor}
\begin{proof}
Choose a basis of $M$ and adjoin $g$ as in the proof of
Theorem~\ref{firstmark}.
The description of $\widehat C_e$ shows how its fundamental
graph changes. It retains every old edge and joins $g$ precisely
to the entering labels of inconsistent fundamental circuits.
A component $D$ has no such circuit exactly when $X_D$ is nonempty.
Indeed, solve the equations on the basis of $D$. Consistency of
each fundamental circuit means the equation at its entering label
is implied by those basis equations, since its linear part is in
their span. Thus one solution works for all of $D$. The converse
is immediate.

Consequently $\mathcal D_0$ is exactly the list of components of
$\widehat M$ avoiding $g$. Theorem~\ref{firstmark} turns the
congruence into equality of the full cone traces. Apply
Corollary~\ref{componentbase} there, noting that both lifts are
positive at $g$. The allowed component reversals act freely on
the positive half. Counting their orbits gives the formula.
Corollary~\ref{afffirstfactor} supplies the sets $D$ and
Theorem~\ref{threeforms} tests consistency on each one.
\end{proof}

This specializes to~\eqref{tracecount} for central arrangements.
If $\mathcal A$ is noncentral and its normal matroid is connected,
$H_B(x,y)\bmod y^2$ distinguishes all bases for every $k\ge3$,
even when the ordinary spectrum is independent of $B$ as in
Theorem~\ref{affspectral}.

\subsection{Reconstruction from the characteristic polynomial}\label{traces}
For any real affine arrangement put $v=|\TT|$. The first trace
determines $\Xi_B(0,x)=(-1)^v\det V(x)$, since $\det N_B=1$ and
Varchenko's determinant formula~\cite{Varchenko} gives
\[
 \det V(x)=
 \prod_{\substack{\varnothing\ne D\subseteq E\\{[x^D]\mathfrak M_1\ne0}}}
 \left(1-(x^D)^2\right)^{
     \beta(M|D)\,\left|[x^D]\mathfrak M_{1}(\mathcal A,x)\right|},
\]
where $\beta(N)=[s^1t^0]T_N(s,t)$ for the nonempty matroids
appearing here is Crapo's beta invariant~\cite{Crapo}.
Apply Hochst\"attler and Welker~\cite[Corollaries~5.7--5.8 and
Remark~5.9]{HW} to the cone at $x_g=0$. The matrix splits into two copies
of $V(x)$. For each surviving zero set $D$ we have $g\notin D$,
$\widehat M|D=M|D$ by~\eqref{conerank}, and $|[x^D]\mathfrak M_1|$
faces in each half by~\eqref{flatpoly}. Taking the square root with
constant term one gives the formula.

For $v\ge2$ the coefficients of $z^{v-1}$ and $z^{v-2}$ in
$\Xi_B$ are $-\mathfrak M_{1}(\mathcal A,x)$ and
$\big((\mathfrak M_{1}(\mathcal A,x))^2-\mathfrak M_{2}(\mathcal A,x)\big)/2$.
These two coefficients recover the chamber sign set up to
reorientation by Theorem~\ref{affrecover}. For $v\ge3$ the next
coefficient gives the third trace by Newton's identities. For central
arrangements this recovers the based region order by
Theorem~\ref{mainrec}(iii). Theorem~\ref{affspectral} shows why
centrality matters here.
Theorem~\ref{compression} also gives
$\Xi_B(z,x_S,\mathbf1)=z^{v-|\TT(\mathcal A|S)|}\Xi_{B_S}(z,x_S)$
with the induced base on the deletion.

\tocgroup{Factorization, stability and magnitude}
\section{Absolute factorization of M\"obius traces}\label{absolute}

Theorem~\ref{traceproduct} gives the finest factorization in
disjoint variables for any real affine arrangement. To prove
absolute irreducibility on a component we must also exclude factors
that share a variable. We treat central circuits first, then
inconsistent circuits, with a separate argument for parallel pairs
at the first three powers.

\begin{thm}\label{irred}
Let $\mathcal A$ be a finite real central arrangement of distinct hyperplanes with base chamber
$B$. For a component $D$ of its underlying matroid let
$B_D$ be the induced chamber in $\mathcal A|D$.
For every $k\ge1$ the factorization
\begin{equation}\label{absproduct}
 \mathfrak M_{k}^{B}(\mathcal A,x)=
     \prod_{\substack{D\text{ component}\\|D|\ge2}}\mathfrak M_{k}^{B_D}(\mathcal A|D,x_D)
     \prod_{e\text{ coloop}}P_k(x_e)
\end{equation}
has the following properties.
\begin{enumerate}
\item Each $\mathfrak M_{k}^{B_D}(\mathcal A|D,x_D)$ with $|D|\ge2$ is irreducible over $\mathbb C$.
\item The one-variable factors are determined by
\[
 P_0=2,\quad P_1=2-x,\qquad
 P_k=(2-x)P_{k-1}-(1-x^2)P_{k-2}.
\]
They have degree $k$. Their roots are simple, except that $1/2$
is a double root when $k\equiv3\pmod 6$.
\end{enumerate}
Thus the only possible repeated factors over $\mathbb C$ come from
coloops.
\end{thm}

For comparison, Merino, de Mier and Noy~\cite{MdMN} prove
irreducibility of the ordinary Tutte polynomial of a connected
matroid. Bohn, Cameron and M\"uller~\cite{BCM} study the multivariate
Tutte polynomial as a polynomial in $q$ over a rational function
field. Here the variables are the individual labels, and the first
trace uses the fixed value $q=-1$.

We prove irreducibility first on circuits. Every proper deletion
of a circuit is Boolean, so its trace is a product of copies of $P_k$.
In any factorization each root of $P_k$ at each label must
belong to at least one factor. We use a mixed derivative to prove
that a single factor must contain all these roots.

\subsection{The roots on a coordinate line}
In the notation of~\eqref{cubeinverse}, the single-hyperplane trace is
$P_k(x)=\operatorname{tr}((N_1V_1(x))^k)$. Set $\tau=2-x$ and $\Delta=1-x^2$, the
trace and determinant of $N_1V_1(x)$. Let $U_0=0$, $U_1=1$ and
$U_{j+1}=\tau U_j-\Delta U_{j-1}$ for $j\ge1$.

\begin{lem}\label{axial}
For $k\ge1$ the polynomial $P_k$ has degree $k$. All its roots
are simple, except that $1/2$ is a double root when $k\equiv3\pmod6$.
At every root $u$ of $P_k$ we have $d_k(u)\ne0$. For $k\ge2$
the following ratios at such a root satisfy
\begin{align}
 R_1(u)&:=\frac{p_{k-1}(u)q_1(u)}{d_k(u)}
           =2-\frac{u(2-u)}{1-u^2},\label{ratioR}\\
 R_2(u)&:=\frac{p_1(u)q_{k-1}(u)}{d_k(u)}
           =\frac{2(2-u)}{1+u}.\label{ratioT}
\end{align}
\end{lem}
\begin{proof}
Cayley--Hamilton gives the recurrence for $P_k$ and
$(N_1V_1(x))^j=U_jN_1V_1(x)-\Delta U_{j-1}I$ for $j\ge1$. The leading
coefficients in degrees $j$ for $P_j$ obey
$a_j=-a_{j-1}+a_{j-2}$ with $a_0=2$, $a_1=-1$, so they alternate
in sign and never vanish. Multiplication on the right by $N_1$ gives
\[
 d_j=U_{j+1}-U_j,\qquad p_j=xU_j-U_{j+1},\qquad q_j=xU_j,
 \qquad P_j=2d_j+q_j .
\]
The values of $P_k$ at $0,1,-1$ are $2,1,3^k$, respectively.
At a root $u$, the equation $P_k=\tau U_k-2\Delta U_{k-1}=0$
implies $U_k(u)\ne0$, since consecutive $U_j$ cannot both vanish
there. Hence $d_k(u)=-uU_k(u)/2\ne0$ and
$U_{k-1}(u)/U_k(u)=(2-u)/(2(1-u^2))$. The two ratios follow.

Differentiating $-\log(1-\tau z+\Delta z^2)=
\sum_{j\ge1}P_j z^j/j$ with respect to $x$ gives
$P'_k=k(-U_k+2xU_{k-1})$ and therefore
\[
      (1-x^2)P'_k=k\big((2x-1)U_k-xP_k\big).
\]
A repeated root can only be $1/2$. Differentiating this identity
once more shows that the second derivative there is nonzero if
it is a root. At $x=1/2$ the two eigenvalues of $N_1V_1(x)$ are
$(\sqrt3/2)\exp(\pm i\pi/6)$, so their $k$th powers sum to zero
precisely when $k\equiv3\pmod6$.
\end{proof}

\subsection{A criterion for irreducibility on a circuit}

The trace has degree at most $k$ in each variable by its matrix
formula. Setting every other variable to one gives $P_k$, so
Lemma~\ref{axial} shows that each degree equals $k$. Consequently
deletion preserves the degree of \emph{each factor} in every retained
variable. Indeed, these degrees add to $k$ before and after deletion,
and none can increase.

Let $C$ be a circuit of size $m\ge3$ in the normal matroid of an
affine arrangement. Write $F=\mathfrak M_k^{B_C}(\mathcal A|C,x_C)$.
For distinct $e,f\in C$ put $I=C\setminus\{e,f\}$,
$h=m-2$, $x=x_e$ and $y=x_f$. Define
\[
 D_{ef}(x,y)=
 \left.\partial_I\left(F-\prod_{i\in C}P_k(x_i)\right)
                         \right|_{x_I=\mathbf1}.
\]

\begin{lem}\label{rootgraph}
Form a graph on the pairs $(i,u)$ with $i\in C$ and $u$ a distinct
complex root of $P_k$. Join $(e,u)$ and $(f,v)$ when $e\ne f$ and
$D_{ef}(u,v)\ne0$. If this graph is connected, $F$ is absolutely
irreducible.
\end{lem}
\begin{proof}
Suppose $F=GH$ over $\mathbb C$. Since $F(\mathbf1)=1$ we may
normalize both factors to take value one there. Write $G_i,H_i$
for their restrictions to the $i$th coordinate line through
$\mathbf1$. Each proper deletion is Boolean. Hence on every
hyperplane $x_j=1$, unique factorization gives
$G=\prod_{i\ne j}G_i(x_i)$ and likewise for $H$. Indeed, every
irreducible factor there depends on a single variable, and the
normalization fixes the scalar. Thus
\begin{equation}\label{properfactor}
 G-\prod_{i\in C}G_i(x_i),\qquad H-\prod_{i\in C}H_i(x_i)
 \quad\text{are both divisible by}\quad\prod_{i\in C}(x_i-1).
\end{equation}

If $G_e(u)=H_f(v)=0$, then at $x_e=u,x_f=v$ each of $G,H$ is
divisible by $\prod_{i\in I}(x_i-1)$. Their product vanishes to
order at least two in each of these variables at one, and the
Boolean product is identically zero there. Hence $D_{ef}(u,v)=0$.

Assign to $(i,u)$ every factor among $G,H$ whose $i$th restriction
vanishes at $u$. This set is nonempty since $G_iH_i=P_k$.
At the endpoints of an edge the two sets must be the same singleton
by the preceding argument. As the graph has more than one vertex,
connectivity forces all roots, even repeated ones, into a single
factor. Every one-variable restriction of the other factor is
constant, so degree preservation makes that factor constant.
\end{proof}

\subsection{The derivative for a central circuit}
For a central circuit write $C=S\sqcup T$ as in
Section~\ref{pointed} and choose $e\in S$, $f\in T$. If one part
is a singleton, take it to be $S$.

\begin{lem}\label{crossderiv}
Assume $k\ge2$. For any two roots $u,v$ of $P_k$,
\begin{equation}\label{rootcoupling}
 \frac{D_{ef}(u,v)}{k\,d_k(u)d_k(v)}
 =
 \begin{cases}
  -2,&k\ge3,\ |S|,|T|\ge2,\\
  -2+2^h R_1(u)R_2(v),& S=\{e\}\ \text{or}\ k=2 .
 \end{cases}
\end{equation}
\end{lem}
\begin{proof}
The difference inside the derivative is
$-k[z^k]\log(d^2-L_S)$ by~\eqref{jacobipointed}. Work modulo
$(x_i-1)^2$ for each $i\in I$ and put $w=\prod_{i\in I}(x_i-1)$.
For $j\ge1$ the one-coordinate matrices satisfy
\[
 d_j(1)=p_j(1)=0,\quad q_j(1)=1,\qquad
 d'_j(1)=
 \begin{cases}-1&j=1,\\1&j\ge2,\end{cases}
 \qquad p'_j(1)=2\mathbf1_{\{j=1\}} .
\]
For instance these follow by evaluating and differentiating
\[
 \sum_{j\ge0} K_j(x)z^j=
 \frac{1}{(1-z)^2+zx-z^2x^2}
 \begin{pmatrix}1-z&zx-1\\zx&1-z\end{pmatrix}.
\]
By~\eqref{cubeinverse} and~\eqref{crosspointed} both $d-1$ and
$L_S$ are multiples of $w$. Since $h\ge1$, $w^2=0$ and
$-\log(d^2-L_S)=-2(d-1)+L_S$ in this quotient. The first term
contributes $-2d_k(x)d_k(y)$ to the coefficient of $z^kw$.

At a label of $I\cap S$ the factor $p_jq_l$ contributes
$p'_j(1)q_l(1)=2\mathbf1_{\{j=1\}}$ to the derivative. Similarly
a label of $I\cap T$ forces $l=1$ and contributes two.
If both sets are nonempty,
there is no contribution from $L_S$ for $k\ge3$. If $S=\{e\}$,
then $l=1$ and $j=k-1$. The contribution is
\[
       2^h p_{k-1}(x)q_1(x)\,p_1(y)q_{k-1}(y).
\]
This also holds for $k=2$ regardless of the partition, since
$j=l=1$. Now apply Lemma~\ref{axial}.
\end{proof}

\subsection{Proof of absolute irreducibility}
\begin{proof}[Proof of Theorem~\ref{irred}]
Theorem~\ref{traceproduct} gives~\eqref{absproduct},
Lemma~\ref{axial} handles the coloops, and
Corollary~\ref{afffirstfactor} handles $k=1$. For $k\ge2$ consider
a central circuit $C=S\sqcup T$. It suffices by Lemma~\ref{rootgraph}
to prove connectivity using only the edges between the two parts.

If both parts have size at least two and $k\ge3$, all cross edges
occur by~\eqref{rootcoupling}. For $k=2$ the roots are
$(2\pm i\sqrt2)/3$ and $R_1(u)=R_2(u)$ has absolute value $\sqrt{8/3}$
at either root. Thus $2^h|R_1(u)R_2(v)|>2$ and again all cross edges
occur. We are left with a singleton part $S=\{e\}$ and $k\ge3$.
For $k=3$ the two distinct roots are $1/2,2$. Their $R_1$ values
are $1,2$ and their $R_2$ values are $2,0$, respectively.
Equation~\eqref{rootcoupling} is always nonzero. For $k\ge4$
there are at least three distinct roots by Lemma~\ref{axial}.
Since the function in~\eqref{ratioT} is injective, each $(e,u)$
misses at most one root at any fixed $f\in T$. Any two vertices
over $e$ thus have a common neighbor. Each vertex over $f$ has
a neighbor over $e$ since the nonconstant rational function
in~\eqref{ratioR} assumes each value at most twice. This proves
connectivity.

It follows that the trace on each circuit is irreducible.
In a factorization on a connected nonsingleton component, restrict
to each circuit in turn. By degree preservation, all the variables
of that circuit occur in a single factor. Intersecting circuits
propagate this choice through the component, completing the proof.
\end{proof}

\subsection{Affine irreducibility}
Two parallel hyperplanes form a circuit of size two. For rank
at least two, connectedness allows us to avoid such pairs completely.

\begin{proof}[Proof of Theorem~\ref{affirred}]
Consider first a circuit $C$ of the normals with $m=|C|\ge3$.
If its hyperplanes meet, translation and Theorem~\ref{irred}
apply. Otherwise the joint values of the affine forms fill a
hyperplane $\sum_{i\in C}\lambda_i y_i=b$ with every coefficient
nonzero and $b\ne0$. All but one open orthant meet it, so
\eqref{onehole} holds for the deletion to $C$.

Take distinct $e,f\in C$ and form $D_{ef}$ as above. The difference
inside the derivative is now $-k[z^k]\log d$. Working modulo
$(x_i-1)^2$ for each $i\in C\setminus\{e,f\}$ gives
\[
 D_{ef}(u,v)=-k\,d_k(u)d_k(v)\,d'_k(1)^{m-2}.
\]
This is nonzero for every pair of roots of $P_k$ by
Lemma~\ref{axial} and $d'_k(1)\in\{-1,1\}$. Thus the graph in
Lemma~\ref{rootgraph} has every edge
between vertices with different labels and the trace on $C$ is
irreducible.

In a connected matroid every two distinct elements lie on a common
circuit~\cite[Proposition~4.1.3]{Oxley}. For nonparallel elements
this circuit has size at least three. Two parallel elements are
linked through a third element outside their parallel class, which
exists because the rank is at least two. Thus circuits of size at
least three connect all labels.
Degree preservation under deletion proves the assertion.
\end{proof}

\subsection{Parallel components and common factors}

A parallel pair requires a separate calculation because the
derivative in the proof of Theorem~\ref{affirred} uses a third label.

\begin{prop}\label{parallelirred}
For a finite family of at least two distinct parallel hyperplanes,
$\mathfrak M_k^B$ is absolutely irreducible for $k=1,2,3$.
\end{prop}
\begin{proof}
The case $k=1$ follows from Corollary~\ref{afffirstfactor}. For
the other two powers it suffices to treat a pair. Indeed, deletion
to any pair preserves the degree of every factor in both retained
variables, as shown before Lemma~\ref{rootgraph}. Irreducibility
on every pair therefore puts all degrees in a single factor.

For the pair use an end base, allowed by~\eqref{onehole}. Put
\[
 A=\begin{pmatrix}1&-1&0\\0&1&-1\\0&0&1\end{pmatrix}
   \begin{pmatrix}1&x&xy\\x&1&y\\xy&y&1\end{pmatrix},
 \qquad Q_j(x,y)=\operatorname{tr}(A^j).
\]
Bihomogenize $Q_j$ to bidegree $(j,j)$ and take its discriminant
in the first binary variable pair. This is a binary form of degree
$2j(j-1)$ in the second pair. If $Q_j$ factors with bidegrees
$(a,b)$ and $(j-a,j-b)$, with $0<a<j$, its discriminant contains the square
of the resultant of the two factors, by the product formula for
discriminants. The resultant is homogeneous of degree
$a(j-b)+b(j-a)>0$. If a nonconstant factor is independent of $x$, its
$(2j-2)$nd power divides the discriminant. Thus a nonzero
squarefree discriminant suffices for irreducibility.
For $j=2,3$ dehomogenization and reduction modulo $7$ give
squarefree polynomials of full degree
(Appendix~\ref{check:parallel}). Full degree excludes a root at
infinity, and the nonzero resultant with the derivative modulo
$7$ is also nonzero in characteristic zero.
\end{proof}

\begin{cor}\label{commongcd}
Take two real affine arrangements on the same labels with arbitrary
bases. For $k=1,2$ the gcd of their $k$th traces, normalized at
$\mathbf1$, is the product of the traces on those common components
$D$ of the normal matroids where the intersection data agree ($k=1$)
or the unbased chamber signs agree up to reorientation ($k=2$).
If both arrangements are central, the analogous rule for any
$k\ge3$ uses the based signs on $D$. It also applies to two full
cone traces with the same distinguished label.
\end{cor}
\begin{proof}
By Theorems~\ref{traceproduct}, \ref{irred}, \ref{affirred} and
Proposition~\ref{parallelirred}, in the cases stated a nonsingleton
component gives one absolutely irreducible factor. Its variable
set identifies the component. A singleton contributes $P_k(x_e)$
in full exactly when it is a singleton on both sides, since no
nonsingleton factor can be divisible by a univariate polynomial.
Normalization removes all scalar ambiguity. Apply
Theorem~\ref{mainrec} on the common components.
\end{proof}

For example, if $\mathcal A$ is central and $k\ge3$, then
Corollary~\ref{componentbase} gives
\[
 \gcd(\mathfrak M_{k}^{B}(\mathcal A,x),\mathfrak M_{k}^{B'}(\mathcal A,x))
 =\prod_{\substack{D\text{ component}\\
              D\cap \Sep(B,B')\in\{\varnothing,D\}}}
                \mathfrak M_{k}^{B|_D}(\mathcal A|D,x_D).
\]
If $M$ is connected the two traces are relatively prime unless
$B'=\pm B$, in which case they agree.

For the ordinary affine third trace the same factor argument
detects equality of the component \emph{polynomials}. Equality need
not identify the based signs, even on one connected component
(Theorem~\ref{affspectral}). The argument leaves open absolute irreducibility
for two or more parallel hyperplanes when $k\ge4$.

\section{Stability and connectivity of the first trace}\label{stability}
The component factorization of $\mathfrak M_1$ raises two questions.
Which arrangements give only linear factors? If a partition splits
a component, how much can the two sets of variables interact?
The first question leads to distributivity of the region order.
For the second we express the matroid connectivity function as
a matrix rank.

\subsection{Real stability and distributive region orders}\label{stablesec}

A real polynomial is \emph{real stable} if it never vanishes
when all variables lie in the open upper half-plane.

For central arrangements the equivalence of (iii) and (v) below
appears in Reading~\cite[Exercise~9.68]{Reading}. In the affine
case the choice of a base matters even for a single parallel class.

\begin{thm}\label{mainstable}
The following conditions are equivalent.
\begin{enumerate}
\item $\mathfrak M_1$ is real stable.
\item Every irreducible factor of $\mathfrak M_1$ over $\mathbb C$ is linear.
\item The normals of one representative from each parallel class are independent.
\item The chamber graph is a Cartesian product of paths.
\item Some base gives a distributive region lattice.
\end{enumerate}
Under these conditions the parallel classes are the components
of $M$, and every lattice base gives a product of chains.
\end{thm}
\begin{proof}
Condition (iii) holds exactly when each component has rank one.
Indeed, under (iii) the only circuits are parallel pairs. Conversely,
rank is additive over components, and parallel elements belong to
the same component.

Assume (iii) and write $D_1,\ldots,D_r$ for the parallel classes.
A class $D$ cuts space into $|D|+1$ chambers whose graph is a path.
Its first trace is $1+|D|-\sum_{e\in D}x_e$ by~\eqref{affsubset}.
Theorem~\ref{traceproduct} therefore gives (iv) and
\begin{equation}\label{stableproduct}
 \mathfrak M_1(\mathcal A,x)
   =\prod_{i=1}^r\left(1+|D_i|-\sum_{e\in D_i}x_e\right).
\end{equation}
For the empty arrangement there is one chamber and the product is one.
Each factor has degree one and has strictly negative imaginary part
when all variables lie in the open upper half-plane. This proves (ii)
and (i).

To see that (ii) implies (iii), suppose a component has rank at least
two. Choose two nonparallel members. They meet in codimension two, so their mixed
coefficient in the expansion at $\mathbf1$ is one by~\eqref{affsubset}.
The corresponding irreducible factor in Corollary~\ref{afffirstfactor}
then has degree at least two.

To deduce (iii) from (i), suppose a set of representatives contains
a circuit $C$ of size $m\ge3$. Set the variables off $C$ to one and
all variables on $C$ to $1-p$. The resulting univariate polynomial
has only real zeros under (i), by real specialization and
diagonalization~\cite[Lemma~2.4]{Wagner} followed by a real affine
change of variable. Its value at $p=0$ is one. Every proper subset
of $C$ is independent, so~\eqref{affsubset} gives
\[
 (1+p)^m-wp^m,\qquad
 w=\begin{cases}2,&X_C\ne\varnothing,\\1,&X_C=\varnothing.\end{cases}
\]
For any nonreal $m$th root $\zeta$ of $w$, the number
$1/(\zeta-1)$ is a nonreal zero, a contradiction.

Under (iv), choose an endpoint of each path. With this tuple as
base the metric description of $P_B$ gives a product of chains,
which proves (v). Conversely a base with an interior coordinate
gives at least two maximal elements, so every lattice base must
be an endpoint in each path.

Finally suppose $P_B$ is a distributive lattice, as in (v).
By the representation theorem for finite
distributive lattices~\cite[Theorem~3.4.1]{StanleyEC}, $P_B$ is
the lattice of lower ideals of a finite poset $J$. Distances in
its cover graph are symmetric difference sizes. Indeed one can
delete maximal elements down to the intersection and then add
minimal missing elements. Relation~\eqref{edgeclass} therefore
identifies the elements of $J$ with the hyperplane labels.
Each element occurs on an edge, for instance the edge
deleting it from its principal ideal. The empty ideal corresponds
to $B$ and orients every cut. Thus the
ideal of $R$ is exactly $\Sep(B,R)$ under this identification.

Two elements of $J$ are incomparable precisely when all four
membership patterns occur among the ideals, as seen by taking
downward closures of subsets of the pair. For hyperplanes all four
patterns occur precisely for nonparallel pairs, by perturbation at
a point of intersection. Consequently $J$ is a disjoint union of
chains, one for each parallel class. One representative per class
gives an antichain. Its subsets all occur as traces of ideals, so
all sign patterns on the representatives occur. The independence
test following~\eqref{ml} proves (iii).
\end{proof}

For example, take the four lines $x=0$, $x=1$, $y=0$ and $y=1$
in the plane. The first trace is
$(3-x_1-x_2)(3-x_3-x_4)$. The chamber graph is a three-by-three
grid. A base at a corner gives the product of two three-element
chains, whereas the middle chamber as base gives four maximal elements.
Corollary~\ref{stablebases} determines all bases that give a lattice
and the graph they induce.

\subsection{Connectivity from a matrix of derivatives}\label{firstconnect}

The pattern of signs in the translated coefficients measures
matroid connectivity. For a partition $E=X\sqcup Y$ of the ground
set of a matroid $M$, put
\[
 \lambda_M(X)=\rk X+\rk Y-\rk E,\qquad
 \epsilon(A)=\left.\partial_A\widetilde Z_M(-1,x-\mathbf1)\right|_{x=\mathbf1}.
\]
For real normals $\lambda_M(X)$ is the dimension of the intersection
of the two spans. For $A\subseteq X$ and $D\subseteq Y$, define
the entries of $K$ in terms of the local connectivity $\lambda(A,D)$ by
\[
 K(A,D)=\frac{\epsilon(A\cup D)}{\epsilon(A)\epsilon(D)}
        =(-1)^{\lambda(A,D)},\qquad
 \lambda(A,D)=\rk A+\rk D-\rk(A\cup D).
\]
Translation changes the basis on each side, and the denominators
only rescale rows and columns. Thus $K$ has the same rank as the
coefficient matrix of $\widetilde Z_M(-1,x-\mathbf1)$ across $X,Y$.
By rank factorization this is the least number of products
$f(x_X)g(x_Y)$ summing to $\widetilde Z_M(-1,x-\mathbf1)$.
We take ranks over $\mathbb Q$. For maximal chains $(A_i)$ and
$(D_j)$ in the Boolean lattices on $X$ and $Y$, write
\[
 K_{\rm ch}=(K(A_i,D_j))_{i,j},\qquad
 H_{\rm ch}=\bigl((\partial_{A_i\cup D_j}\mathfrak M_1)(\mathbf1)\bigr)_{i,j}.
\]
The second matrix is defined for a real affine arrangement with
normal matroid $M$.

\begin{thm}\label{chainrank}
For any matroid $M$ and every pair of maximal chains,
\[
 \operatorname{rank}K_{\rm ch}=1+\lambda_M(X).
\]
For a real affine arrangement with normal matroid $M$,
\[
 \max_{(A_i),(D_j)}\operatorname{rank}H_{\rm ch}=1+\lambda_M(X).
\]
If the arrangement is central, every pair attains the maximum.
\end{thm}
\begin{proof}
Write the chains as $A_0\subset\cdots\subset A_p$ and
$D_0\subset\cdots\subset D_q$. The entries
$\lambda_{ij}=\lambda(A_i,D_j)$ vanish along the two initial axes.
Form the mixed differences
\[
 c_{ij}=\lambda_{ij}-\lambda_{i-1,j}-\lambda_{i,j-1}+\lambda_{i-1,j-1}
 \qquad (i,j\ge1).
\]
These are nonnegative integers by submodularity of rank, applied
to $A_{i-1}\cup D_j$ and $A_i\cup D_{j-1}$. Each row sum is at most
one since adding one label changes rank by at most one. The same
holds for columns. Thus the ones occupy distinct rows and columns
and there are precisely $\lambda_M(X)$ of them by telescoping.

If row $i$ of $c$ is zero then rows $i$ and $i-1$ of $K_{\rm ch}$
coincide. If it has a one in column $j$, the difference between
these rows first becomes nonzero at $j$, with value $\pm2$.
Keep the initial row and the rows with a pivot, and the analogous
columns. Subtract the preceding retained row in descending order.
The first column of each difference row is zero. After permuting
the difference rows into pivot order the minor is upper triangular with first diagonal entry one and the others $\pm2$.
Thus $K_{\rm ch}$ has rank $1+\lambda_M(X)$ and a maximal minor
of absolute value $2^{\lambda_M(X)}$.

In the central case $H_{\rm ch}$ differs from $K_{\rm ch}$ only
by row and column signs. In general,~\eqref{affsubset} gives zero
at inconsistent unions. Put $a=\rk X$, $b=\rk Y$ and $r=\rk E$.
Compare each row to its predecessor. If the added normal lies in
the span of the preceding normals in $X$, its equation is implied
by the preceding equations or inconsistent with them. The new row
therefore repeats the preceding row or vanishes. If the step raises
rank even after adjoining all of $Y$, it preserves consistency in
every column and negates the row. Only steps that raise $\rk A_i$
but leave $\rk(A_i\cup Y)$ unchanged can increase the matrix rank.
There are $a-(r-b)=\lambda_M(X)$ such steps, proving the upper bound.

For equality, choose $A_{r-b}\subseteq X$ extending a basis of $Y$
to a basis of $M$. Extend $A_{r-b}$ to a basis $A_a$ of $X$, then
choose $D_{r-a}\subseteq Y$ completing $A_a$ to a basis of $M$.
Order $A_a$ with $A_{r-b}$ first.
We construct nested sets $D_j$ so that the unions on the
antidiagonal $i+j=r$ are bases. For $i=a-1,\ldots,r-b$ in descending order,
$A_i\cup D_{r-i-1}$ is independent and $A_i\cup Y$ spans.
Adjoin one more label of $Y$ to obtain a basis $A_i\cup D_{r-i}$.
Extend these prefixes to maximal chains.

Scale rows $r-b\le i\le a$ by $(-1)^i$ and columns $r-a\le j\le b$
by $(-1)^j$. In this square submatrix the entries are $1$ for $i+j\le r$
by independence and $-1$ or $0$ for $i+j=r+1$ since the union spans.
Subtract each row's predecessor from the bottom up. Expanding along the
first column, now zero below its initial $1$, leaves zeros for $i+j\le r$
and entries $-1$ or $-2$ on the antidiagonal $i+j=r+1$. This minor of
order $1+\lambda_M(X)$ is nonzero over every field of characteristic different from two.
\end{proof}

The maximum in the affine assertion is necessary. For the grid
of Section~\ref{stablesec} order the lines in $X$ as $x=0,y=0$.
Order those in $Y$ first as $x=1,y=1$ and then in the reverse order.
By~\eqref{affsubset} the two derivative matrices are
\[
 \begin{pmatrix}1&-1&1\\-1&0&0\\1&0&0\end{pmatrix},
 \qquad
 \begin{pmatrix}1&-1&1\\-1&1&0\\1&0&0\end{pmatrix}.
\]
They have ranks two and three, respectively.

For the full matrix, Theorem~\ref{chainrank} gives
$\operatorname{rank}K\ge1+\lambda_M(X)$. Equality
holds for uniform matroids, since $K(A,D)$ depends only on
$|A|,|D|$ and the chains represent all row and column types.
Equality also holds for $\lambda_M(X)\le1$. For $\lambda_M(X)=0$
all entries are one. For $\lambda_M(X)=1$, choose
chains through an arbitrary $A,D$. The single one in the mixed
difference array gives
$\lambda(A,D)=\lambda(A,Y)\lambda(X,D)$. Hence
$K(A,D)=1-2\lambda(A,Y)\lambda(X,D)$ has rank at most two.
Thus ranks one and two of $K$ detect exactly $\lambda_M(X)=0$
and $\lambda_M(X)=1$, respectively.

The proof for $K$ works more generally for the coefficient matrix of
$\widetilde Z_M(q,\mathbf v)$ defined after~\eqref{sokalpoly} at any scalar
$q\ne0,1$. After normalization the entries are $q^{\lambda(A,D)}$.
Each pivot is a nonzero power of $q$ times $q-1$, and the chain
rank is unchanged. At $q=-1$ the minors for both polynomials rule out
a product across any partition with $\lambda_M(X)>0$ in characteristic
different from two.

\section{Chamber weights and magnitude}\label{magsec}

Take a finite real affine arrangement. The matrix $V(x)$ has constant
term $I$, so it is invertible over the field of rational functions
and over formal power series at the origin. Let
\[
 w(x)=V(x)^{-1}\mathbf1_{\TT},\qquad
 \operatorname{Mag}_{\mathcal A}(x)=\mathbf1_{\TT}^{\mathsf T}w(x).
\]
At $x=t\mathbf1$ this is the magnitude of the chamber graph in
the sense of Leinster~\cite[Definition~2.1]{Leinster}. For central
arrangements, Koizumi and Liu~\cite[Theorem~3.7 and its proof]{KLmag}
give the equal-weight face decomposition, including the recurrence
for individual chambers. Koizumi~\cite[Theorem~3.1]{Kzeta} identifies
the equal-weight magnitude with a specialization of the motivic
zeta function of the normal matroid.

The multivariate recurrence below also follows from Koizumi's
description of magnitude homology by face flags
\cite[Lemmas~6.1--6.3 and Theorem~6.4]{Kmag}. Indeed, expanding
$V^{-1}=\sum_{j\ge0}(I-V)^j$ identifies $[x^\alpha]w_R$ with the
alternating count of chamber sequences ending at $R$ with
successive chambers distinct and exactly $\alpha_e$ crossings
of label $e$. Here we use symmetry of $V^{-1}$ to count sequences by their
last chamber. The signed sum is the Euler characteristic at
length vector $\alpha$ and terminal chamber $R$. In the flag description,
removing the last face gives the recurrence. We give a matrix
proof and study the inverse problem. The squarefree coefficients
of $w_R$ record the zero sets of the faces incident to $R$.
A second moment then detects pairs of zero sets occurring at a
common chamber.

\subsection{The face expansion of the chamber weights}
For a face $F$, write $D=F^0$. The localization $\mathcal A|D$ is
central about any point of $F$. Use $w^{D}_T(x_D)$ for its weight
at the local chamber $T$. When $D=\varnothing$ the local weight
is one. Write $[x^D]$ for extraction of a squarefree coefficient.

\begin{thm}\label{magfirst}
The multivariate magnitude, the support of its squarefree part
and the first trace determine one another.
For each chamber $R$,
\begin{align}
 w_R(x)
   &=\sum_{F\preceq R}\epsilon_F x^{F^0}
                   w^{F^0}_{R|_{F^0}}(x_{F^0}),\label{weightdecomp}\\
 \operatorname{Mag}_{\mathcal A}(x)
   &=\sum_{F\in\mathcal F}\epsilon_F x^{F^0}
                   \operatorname{Mag}_{\mathcal A|F^0}(x_{F^0}).
                   \label{magdecomp}
\end{align}
For $D\subseteq E$, the squarefree coefficients satisfy
\begin{align}
 [x^D]w_R(x)&=
 \begin{cases}
 (-1)^{\rk_M D},&\text{if some }F\preceq R\text{ has }F^0=D,\\
 0,&\text{otherwise},
 \end{cases}\label{maglocal}\\
 [x^D]\operatorname{Mag}_{\mathcal A}(x)
   &=|\TT(\mathcal A|D)|\,[x^D]\mathfrak M_{1}(\mathcal A,x).
                       \label{magcoeff}
\end{align}
\end{thm}
\begin{proof}
Let $u_R$ be the right side of~\eqref{weightdecomp}. Compute
$(Vu)_P$ by grouping the terms at each $F$. For fixed $D=F^0$,
the incident chambers correspond bijectively to the chambers of
$\mathcal A|D$ by a small displacement from a point of $F$. The
separations from $P$ outside $D$ are fixed, and those on $D$
give a row of the local Varchenko matrix. Multiplying by the local
weights sums this row to one. Hence
\[
 (Vu)_P
 =\sum_F\epsilon_F x^{\Sep(P,F\circ P)}x^{F^0}
 =\sum_F\epsilon_F x^{\Sep(P,b_P(F))}
 =\sum_{Q\in\TT}x^{\Sep(P,Q)}
                     \sum_{U\le_P Q}\mu_P(U,Q)=1.
\]
The penultimate equality uses~\eqref{omface} at base $P$. This
proves~\eqref{weightdecomp} by uniqueness. Summing it over $R$
gives~\eqref{magdecomp}.

Every nonconstant local term repeats a label already in the
prefactor. Each zero set occurs at most once among faces incident
to a fixed chamber because all other signs are prescribed. The local
weights have constant term one. This proves~\eqref{maglocal}, and
summing over the chambers incident to each face gives~\eqref{magcoeff}.

The squarefree support of magnitude is therefore precisely the
family of sets $E_X$ of nonempty flats, as in~\eqref{flatpoly}.
Ordered by inclusion, this family gives the labeled intersection
poset and hence the first trace by Theorem~\ref{threeforms}.

Conversely the first trace gives the intersection data of every
deletion. Grouping~\eqref{magdecomp} by zero set replaces the
sum of signs over each group $D$ by
$[x^D]\mathfrak M_{1}(\mathcal A,x)$. All local magnitudes are
thus determined inductively. If $D=E$ occurs, move this term to the
left and divide by $1-(-1)^{\rk M}x^E$, a unit at the origin for
$E\ne\varnothing$. The empty arrangement starts the induction.
\end{proof}

For an individual chamber,~\eqref{maglocal} gives the exact identity
\[
 \sum_{D\subseteq E}([x^D]w_R)x^D
                 =\sum_{Q\in\TT}\mu_R(R,Q)x^{\Sep(R,Q)}.
\]
Indeed $a_R(F)=R$ precisely when $F\preceq R$. Even the support
of this squarefree polynomial determines $w_R$. The zero sets
of incident faces, ordered by reverse inclusion, give the nonempty
face poset of $\overline R$. A face has codimension equal to the
length of a saturated chain from it to $R$, so its sign
$\epsilon_F$ is determined as well.

In the localization on $F^0$, the zero sets incident to $R|_{F^0}$
are precisely these same sets contained in $F^0$. Restricting signs
gives one inclusion. For the other, perturb a point of $F$ in the
direction of a point of the local face. Thus~\eqref{weightdecomp}
recovers the local weights recursively. As for magnitude, a term
with all labels in the zero set is moved to the left.

\subsection{Reconstruction from incidences with rays and edges}\label{magreconstruction}

Which faces can occur in the closure of a common chamber?
Consider the multiset of weights and its second moment
\[
 \mathcal W_{\mathcal A}=\{\!\{w_R(x):R\in\TT\}\!\},
 \qquad
 K_{\mathcal A}(x,z)=
               \sum_{R\in\TT}w_R(x)w_R(z).
\]
All coefficients below are taken at the origin. The two sets of
variables in $K_{\mathcal A}$ are independent.

\begin{thm}\label{magrays}
For finite real central arrangements on the same labels, the following
data determine one another.
\begin{enumerate}
\item The chamber sign set up to independent reversals of the labels.
\item The multiset $\mathcal W_{\mathcal A}$.
\item The pairs $D,J\subseteq E$ for which $[x^D z^J]K_{\mathcal A}\ne0$.
\end{enumerate}
In (iii) it suffices to use $J=\varnothing$ and the pairs $D,J$ of
distinct rank-$(r-1)$ flats whose intersection has rank $r-2$, where
$r$ is the rank of the arrangement.
\end{thm}
\begin{proof}
The sign set gives the Varchenko matrix up to simultaneous row and
column permutation, hence gives (ii), which gives (iii). Since
$w_R(\mathbf0)=1$, the specialization $K_{\mathcal A}(x,\mathbf0)$
is the magnitude. The supports of its squarefree terms are the
flats of $M$ by~\eqref{magcoeff}, so they recover $M$. Quotient by the common intersection
so the ambient dimension is $r$. Ranks zero and one are immediate.

For a chamber $R$ let $\mathcal Y_R$ consist of the zero sets of the
extreme rays of $\overline R$. These are exactly the rank-$(r-1)$
zero sets among the faces incident to $R$. By~\eqref{maglocal},
\begin{equation}\label{raypairs}
 [x^D z^J]K_{\mathcal A}
       =|\{R:D,J\in\mathcal Y_R\}|
       \qquad(\rk D=\rk J=r-1).
\end{equation}
The two signs in the product cancel. Fix a two-dimensional
intersection $X$ and put $I=E_X$. The localization $\mathcal A_X$
descends to an essential arrangement in $V/X$. The hyperplanes
outside $I$ cut out the lines of the restriction $\mathcal A^X$ in
$X$. Its distinct lines correspond to the rank-$(r-1)$ flats
containing $I$.
Two lines with distinct labels $D,J$ occur together in~\eqref{raypairs}
exactly when they are consecutive in the projective cyclic order
on $X$. Indeed, two
such rays in $\overline R$ span $X$, so $\overline R\cap X$ is a
closed sector of the restricted arrangement with these boundary rays.
Conversely each open sector is a face incident to a chamber. More
precisely, it has $|\TT(\mathcal A_X)|$ incident chambers, by a small
perturbation in each normal chamber. Distinct sectors have disjoint
sets of incident chambers. Thus a consecutive pair contributes
$2|\TT(\mathcal A_X)|$, or $4|\TT(\mathcal A_X)|$ if there are only
two lines. This recovers the cyclic order up to reversal.

To pass from cyclic orders to chamber signs we verify the hypothesis
of Lemma~\ref{gluing}. Fix an order on $E$ and compare two
realizations. Write $(-1)^{h(D)}$ for the ratio of their ordered
determinant signs on a basis $D$. Four distinct bases of an
$(r+2)$-set with even total incidence omit the edges of a
four-cycle, as in Proposition~\ref{gluecompat}. Their common part
$A$ has size $r-2$. In each realization set $X=X_A$.
Restriction to $X$ identifies $X^*$ with the quotient of $V^*$
by the span of the forms indexed by $A$. In a basis adapted to
this quotient, expansion along the columns of $A$ reduces each
determinant to a two-by-two minor, up to a common nonzero factor
and a permutation sign fixed by the labels.

The projective order of the lines determines the signs of these minors up
to reversing individual forms and an overall sign. Indeed, choose
representative normals in a half-open semicircle in cyclic order,
allowing parallel copies. Moving the cut reverses individual normals,
and reversing the orientation changes the common sign. Each of the
four varying labels occurs twice, so the four determinant ratios
multiply to one. Lemma~\ref{gluing}, with any fixed label, gives
$h(B)=a+\sum_{i\in B}u_i$ over $\mathbb F_2$. Reversing the labels
with $u_i=1$ matches all basis signs up to a common sign and hence
the chamber signs by Section~\ref{signedcircuits}.
\end{proof}

\begin{cor}\label{magpointed}
Fix a central arrangement. For each chamber $R$, let $\mathcal Y_R$
be the set of zero sets of the extreme rays of the image of
$\overline R$ in the essential quotient $V/\bigcap_{e\in E}H_e$.
For chambers $R,U$ we have
\[
 w_R=w_U
 \quad\Longleftrightarrow\quad
 \mathcal Y_R=\mathcal Y_U
 \quad\Longleftrightarrow\quad
 \Sep(R,U)\text{ is a union of components of }M .
\]
If $M$ has $c$ components, every distinct weight occurs $2^c$ times.
Thus the second moment together with a distinguished weight $w_B$
determines the based chamber sign set up to choices of positive sides.
\end{cor}
\begin{proof}
The first implication follows from~\eqref{maglocal}. For the second,
work in the essential quotient and group the forms by their sign
ratio $R_eU_e$. A rank-$(r-1)$ zero set determines the one-dimensional
intersection containing its ray. On each such line the chambers select either
the same ray or opposite rays. In the first case every form with
ratio $-1$ vanishes on the line, and in the second every form with
ratio $+1$ does. A form in both spans therefore vanishes on every
extreme ray of $\overline R$. These rays span the essential
quotient, so the two spans intersect only at zero.
A dependence meeting both parts splits into two dependences,
so no circuit meets both. Conversely,
reversal on a union of components permutes the chambers and preserves
their separation sets, by the direct product decomposition. Hence it
preserves weights. The group of order $2^c$ generated by the
component reversals acts freely.
Theorem~\ref{magrays} now proves the last assertion.
\end{proof}

\begin{cor}\label{magaffine}
For finite real affine arrangements on the same label set $E$,
the following data determine one another.
\begin{enumerate}
\item The chamber sign set up to reorientation.
\item The multiset $\mathcal W_{\mathcal A}$ of chamber weights.
\item The pairs $D,J\subseteq E$ for which $[x^D z^J]K_{\mathcal A}\ne0$.
\end{enumerate}
Specifying also the sets $D$ with $[x^D]w_B\ne0$
recovers the based chamber sign set up to reorientation.
\end{cor}
\begin{proof}
The chamber signs determine the weights, and their multiset
determines $K_{\mathcal A}$. Conversely, the pairs with
$J=\varnothing$ give the sets $E_X$ by~\eqref{magcoeff} and hence
the intersection poset. Hence we know the cone matroid
$\widehat M$ by~\eqref{conerank}. Quotient by the common kernel of
the normals and put $r=\rk M$. The case $r=0$ is immediate.
By~\eqref{maglocal} a coefficient $[x^D z^J]K_{\mathcal A}$ is
nonzero exactly when some chamber is incident to faces with zero
sets $D,J$, since all nonzero contributions have the same sign.

Compare the basis signs of two cones as in Theorem~\ref{magrays}.
By Lemma~\ref{gluing} we need only the equations for four bases in
spanning sets $S$ of size $r+3$ containing the distinguished label
$g$. The four omitted pairs again form a four-cycle. In the
rank-two dual of $\widehat M|S$, either $g$ is a nonloop, in which
case Proposition~\ref{gluecompat} reduces the test to cycles through
$g$, or it is a loop. In the first case we recover the order of points on an affine line.
In the second we recover the order of lines through a point in
an affine plane.

\smallskip
\noindent\emph{Cycles through $g$.} If $g$ lies on the cycle, the common part $A$ of the four bases
has size $r-1$ and $A\cup\{g\}$ is independent. Thus $A$ cuts out
an affine line $L$. From the intersection poset we know which
labels contain $L$, which miss it and which meet it in the same
point. It remains to recover the order of the distinct finite
intersection points up to reversal.
Indeed, two distinct such vertices occur in the closure of a common
chamber exactly when consecutive. No hyperplane can cut the segment
between two vertices of one chamber, and every uncut open segment
between consecutive vertices is incident to some chamber. Their
zero sets therefore give the adjacency path by (iii). Adjoin the
point at infinity to close this path. Every label missing $L$
restricts to the same line as $g$ in the cone plane cut out by $A$.
We now have the projective order there, including all coincident
directions.
As above, this order determines the required determinant signs
up to reorientation and a common sign.

\smallskip
\noindent\emph{Cycles with $g$ in every basis.} In the remaining
case $g$ is a coloop of $\widehat M|S$.
The common part of the four bases is $\{g\}\cup A$, where $A$ cuts
out an affine plane $P$. Since $S$ spans and $g$ is a coloop,
\[
 \rk_{\widehat M}(S\setminus\{g\})=r=\rk_M(S\setminus\{g\}).
\]
By~\eqref{conerank} the hyperplanes in $S\setminus\{g\}$ have a
common point $v$, unique in the essential quotient and lying in $P$.
The four varying labels give lines through $v$ in $P$, possibly
with repetitions. We first recover the projective cyclic order of
\emph{all} distinct lines of $\mathcal A^P$ through $v$.
Two such lines are consecutive exactly when some chamber $R$ is
incident to an edge on each. Indeed, $\overline R\cap P$ is then
two-dimensional and its relative interior lies in a single open
sector of the lines through $v$. Both lines meet the boundary
along edges, so they must be the two sides of that sector. Conversely, a sufficiently small
neighborhood of $v$ avoids all trace lines missing $v$, so each
sector there extends to a chamber incident to both edges.
The zero set of an open edge identifies its line, so (iii) detects
this adjacency. We now restrict the recovered order to the directions
of the four varying labels, keeping coincident directions together.
Translating these lines to the origin gives their directions in the
cone plane defined by $A\cup\{g\}$. This proves the remaining equations.
Lemma~\ref{gluing} now recovers the cone sign set. A simultaneous
negation preserves it, so we may match the signs at $g$ and use
\eqref{conechambers}.

\smallskip
\noindent\emph{Recovering the base.} The supports of the squarefree terms of $w_B$ give the zero sets of the faces in
$\overline B$, ordered by reverse inclusion. These determine the
rays of the cone chamber above $B$. The rays meeting $t=1$ come from the vertices of $\overline B$
and have the same zero sets. The dimension of each face is given by its rank in the
incidence order, with the vertices in dimension zero. In particular,
we know which vertices belong to each closed edge. An edge with
zero set $D$ is unbounded
exactly when it has one vertex, since $\overline B$ is pointed.
If $u$ is its direction, the normals on $D$ have common kernel
$\mathbb R u$ in the essential quotient. Thus $D\cup\{g\}$ cuts
out the line $\mathbb R(u,0)$ and the corresponding ray at
infinity has zero set $\cl_{\widehat M}(D\cup\{g\})$. All rays at infinity occur this way.
Indeed, take a compact polytope section of the closed pointed cone.
Each vertex with $t=0$ has a neighbor with $t>0$, since the edge
directions generate the tangent cone and $t$ takes positive values.
The corresponding two-dimensional cone face cuts $t=1$ in an
unbounded edge. Corollary~\ref{magpointed} thus identifies the
lifted base up to component reversals. Between two positive lifts
these reversals preserve the sign at $g$, as required.
\end{proof}

\begin{cor}\label{weightlevels}
The multivariate magnitude determines $\mathfrak M_1$ and conversely.
The second moment $K_{\mathcal A}$ determines $\mathfrak M_2$ and
conversely. For fixed $k\ge3$, the pair $(K_{\mathcal A},w_B)$
determines $H_B\bmod y^2$ and conversely. In each case it suffices
to know the supports of the squarefree terms on the weight side.
\end{cor}
\begin{proof}
The first assertion is Theorem~\ref{magfirst}. For the second,
Theorem~\ref{affrecover} and Corollary~\ref{magaffine} identify
the same reorientation class. Theorem~\ref{firstmark} and
Corollary~\ref{magaffine} do the same for the distinguished chamber.
\end{proof}

Since $K_{\mathcal A}$ is independent of the base, for $k\ge3$
we have $w_B=w_{B'}$ exactly when
$H_B\equiv H_{B'}\pmod{y^2}$. With $\mathcal D_0$ as in
Corollary~\ref{affbasecount}, each weight occurs $2^{|\mathcal D_0|}$
times. If $M$ is connected and $\mathcal A$ is noncentral, the weights
are pairwise distinct even when all ordinary traces agree across
bases, as in Theorem~\ref{affspectral}.

\begin{ex}\label{oneweight}
Two nonisomorphic region orders can have the same multivariate
magnitude and the same base weight $w_B(x)$. Take the two
realizations of $U_{3,6}$ in Theorem~\ref{twofamilies} for $n=6$.
In each choose a three-walled chamber and relabel its walls $1,2,3$.
Such a chamber exists since the average wall count is
$2\cdot60/32<4$ and every chamber has at least three walls.
The proper subsets of $\{1,2,3\}$ are precisely the zero sets of
its positive-dimensional incident faces. Indeed the chosen chamber is
simplicial, and uniformity precludes a third
hyperplane through a ray. The origin contributes the zero set $E$.

Each proper localization in~\eqref{weightdecomp} is Boolean, so
its weight is the product of $(1+x_e)^{-1}$ over its labels.
Moving the origin term to the left gives in both examples
\[
 (1+x^E) w_B(x)
    =\sum_{D\subsetneq\{1,2,3\}}
          \prod_{e\in D}\frac{-x_e}{1+x_e}
    =\frac{1+x_1x_2x_3}{(1+x_1)(1+x_2)(1+x_3)}.
\]
The first traces and the magnitudes agree by
Theorems~\ref{threeforms} and~\ref{magfirst}. By Theorem~\ref{twofamilies},
the coefficients of $t^2$ in the two diagonal second traces are
$768$ and $780$. These coefficients are unchanged by relabeling,
so the region orders cannot be isomorphic.
\end{ex}

\section{Equal weights and the Tutte polynomial}\label{diagonals}
Setting all variables equal erases the labels. We first determine
exactly when two Tutte polynomials give the same first trace on
this diagonal. We then compare this specialization with graph
magnitude. In central rank three either function recovers the
Tutte polynomial. For affine arrangements of rank three and
central arrangements of rank four, even the entire Tutte polynomial
can fail to determine the magnitude.

\subsection{When do two first traces agree at equal weights?}\label{tuttediagsec}
Write $r=\rk M$, $n=|E|$ and
$m_{\mathcal A}(t)=\mathfrak M_1(\mathcal A,t\mathbf1)$.
For each $k,j$ let $N_{k,j}$ count the consistent $k$-sets of
rank $j$. The semimatroid Tutte polynomial~\cite[Definition~8.1]{ArdilaSemi}
and the coboundary polynomial are
\[
 \begin{aligned}
 T_{\mathcal A}(x,y)&=\sum_{k,j}N_{k,j}(x-1)^{r-j}(y-1)^{k-j},\\
 \bar\chi_{\mathcal A}(q,t)&=\sum_{k,j}N_{k,j}q^{r-j}(t-1)^k .
 \end{aligned}
\]
By~\eqref{affsubset},
\begin{equation}\label{diagonal}
 m_{\mathcal A}(t)=(-1)^r\bar\chi_{\mathcal A}(-1,t)
        =(1-t)^r T_{\mathcal A}\left(\frac{2-t}{1-t},t\right).
\end{equation}
For central $\mathcal A$ we have $T_{\mathcal A}=T_M$.
The singularity at $t=1$ is removable. For the flat expansion
of the coboundary polynomial see~\cite[Theorem~3.8]{Ardila}.
At $t=0,1,2$ the diagonal takes the values $T_{\mathcal A}(2,0)$,
$1$ and $(-1)^rT_{\mathcal A}(0,2)$, respectively. At $t=1/2$,
multiaffinity and~\eqref{booleandata} give
\[
  2^n m_{\mathcal A}(1/2)=\sum_{S\subseteq E}|\TT(\mathcal A|S)|,
\]
the number of extendible partial sign patterns, including the empty one.

At each cardinality the diagonal retains only the sum of the rank
signs of the consistent sets. Which differences of Tutte polynomials
does this erase? Put $Q=(x-1)(y-1)$.

\begin{thm}\label{diagTutte}
Let $\mathcal A,\mathcal B$ be real affine arrangements of the same
rank. Write $\Delta T=T_{\mathcal A}-T_{\mathcal B}$. In $\mathbb Z[x,y]$ one has
\[
 m_{\mathcal A}=m_{\mathcal B}
 \quad\Longleftrightarrow\quad Q+1\mid\Delta T.
\]
If both arrangements are central, one also has
\[
 m_{\mathcal A}=m_{\mathcal B}
 \quad\Longleftrightarrow\quad Q^2-1\mid\Delta T.
\]
\end{thm}
\begin{proof}
By~\eqref{diagonal}, equality of the diagonals is equivalent to
vanishing of $\Delta T$ on substituting $x-1=-(y-1)^{-1}$.
With $X=x-1$ and $Y=y-1$, this substitution has
kernel $(XY+1)$ since the quotient is $\mathbb Z[Y,Y^{-1}]$.
This proves the first equivalence.

By~\eqref{affsubset}, $-m'_{\mathcal A}(1)=|E|$. Thus if the diagonals
agree, the two arrangements have the same number $n$ of hyperplanes.
The specialization $(t-1)^r T_{\mathcal A}(1+1/(t-1),t)
=\bar\chi_{\mathcal A}(1,t)$ counts consistent sets by
size~\cite[Lemma~2.1]{FuLinear}. For two central arrangements with
equal diagonals it gives $t^n$ in both cases, so $\Delta T$ also
lies in the kernel $(XY-1)$ of substitution of $X=Y^{-1}$.
The two generators are nonassociate primes, so their product
divides $\Delta T$. The converse follows from the first equivalence.
\end{proof}

\begin{ex}\label{diagTutteExamples}
Both divisors occur as differences for real arrangements.
In $\mathbb R^3$ take $f_1(z)=0$, $f_2(z)=z$, $f_3(z)=2z-2$ and
\begin{align*}
 \mathcal A\colon\quad&
 x=0,\ y=0,\ x+y=0,\ x+y+z=1,\ x+2y+4z=3,\ x+3y+9z=8,\\
 \mathcal B\colon\quad&
 x=f_i(z),\ y=f_i(z)\quad(1\le i\le3).
\end{align*}
Every pair meets in a line. In $\mathcal A$ the only dependent
triple of normals is $123$. The vanishing four-row determinants of
the augmented system are exactly $1234,1235,1236$, as direct
expansion shows. The three points on the common line of $123$
have heights $1,3/4,8/9$. In $\mathcal B$ the two triples of a single
type are inconsistent and every mixed triple has independent normals.
A quadruple meets precisely when an $x$-pair and a $y$-pair have the
same crossing height, one of $0,1,2$. Thus neither arrangement has
a consistent five-set. The counts $(N_{3,2},N_{3,3},N_{4,3})$ are
$(1,19,3)$ and $(0,18,3)$, respectively, giving $\Delta T=Q+1$.

For the central case take the following two lists of nine normals
in $\mathbb R^4$, using all four sign choices in the first list.
\begin{align*}
 \mathcal A\colon\quad&
 (\pm1,\pm1,0,1),\ (0,0,1,1),\ (1,2,0,0),\\
 & (1,0,-2,-2),\ (0,1,1,1),\ (-1,-1,1,1),\\
 \mathcal B\colon\quad&
 e_4,\quad e_i,\ e_i+e_4\ (1\le i\le3),\quad
 (1,1,1,4),\ (1,1,1,5).
\end{align*}
Both lists have rank four and every pair has rank two. Their
remaining counts through size five are
\[
\begin{array}{c|rr|rr|rr}
 &\multicolumn{2}{c|}{N_{k,2}}&
 \multicolumn{2}{c|}{N_{k,3}}&\multicolumn{2}{c}{N_{k,4}}\\
 k&\mathcal A&\mathcal B&\mathcal A&\mathcal B&\mathcal A&\mathcal B\\ \hline
 3&4&4&80&80&0&0\\
 4&1&0&30&30&95&96\\
 5&0&0&6&6&120&120
\end{array}
\]
Every set of six or more normals spans. Appendix~\ref{check:tutte}
verifies these counts. The only change in the rank distribution
moves one four-set from rank four to rank two. Thus $\Delta T=Q^2-1$.
\end{ex}

\subsection{Low-degree coefficients of magnitude}
For a real affine arrangement put
\[
 u(\mathcal A)=\#\{F\in\mathcal F:\operatorname{codim}F=2,\ |F^0|=3\}.
\]
We count relatively open faces, so several faces can have the same
affine span.
Leinster~\cite[Proposition~3.9 and Corollary~3.10]{Leinster} gives
the constant and linear coefficients of graph magnitude.

\begin{prop}\label{magprofile}
For every finite real affine arrangement,
\begin{equation}\label{magthird}
 \operatorname{Mag}_{\mathcal A}(t\mathbf1)
  =m_{\mathcal A}\!\left(\frac{2t}{1+t}\right)
    -2u(\mathcal A)t^3+O(t^4).
\end{equation}
If $m_{\mathcal A}=m_{\mathcal A'}$, then
\begin{equation}\label{cubicdifference}
 \operatorname{Mag}_{\mathcal A}(t\mathbf1)
 -\operatorname{Mag}_{\mathcal A'}(t\mathbf1)
 =-2\bigl(u(\mathcal A)-u(\mathcal A')\bigr)t^3+O(t^4).
\end{equation}
\end{prop}
\begin{proof}
Put $z=2t/(1+t)$. For $|F^0|=j\le2$ the localization is Boolean,
with magnitude $(2/(1+t))^j$. Thus the contribution of $F$ in
\eqref{magdecomp} is exactly $\epsilon_F z^j$, as in the first
trace~\eqref{flatpoly}. Faces with more than three zero labels
contribute only in degree four or higher.

For $|F^0|=3$ only the local chamber count enters the cubic term.
In codimension three this count is eight, matching $[t^3]z^3$.
In codimension two the localization is a pencil of three lines,
with six chambers. Each such face therefore contributes $-2t^3$
to the difference modulo $t^4$. This proves~\eqref{magthird},
and subtraction gives~\eqref{cubicdifference}.
\end{proof}

With $m_j=[t^j]m_{\mathcal A}(t)$, the cubic coefficient is
\[
 [t^3]\operatorname{Mag}_{\mathcal A}(t\mathbf1)
  =2m_1-8m_2+8m_3-2u(\mathcal A).
\]
By~\eqref{cubicdifference}, when the diagonal first traces agree,
the magnitudes first differ in degree three exactly when the values of
$u$ differ. Proposition~\ref{magcubic} gives such a pair.

Let $d_R$ count the walls of $R$ and $o_R$ its incident codimension-two
faces lying in exactly two hyperplanes. As before, $o$ counts all
such faces and $e_G$ counts the edges of the chamber graph.
By~\eqref{weightdecomp}, a facet contributes $-t/(1+t)$ and each
of the $o_R$ faces contributes $t^2/(1+t)^2$. Thus
\[
 w_R(t\mathbf1)=1-d_Rt+(d_R+o_R)t^2+O(t^3).
\]
Since $\sum_R d_R=2e_G$ and $\sum_R o_R=4o$, summing gives
$\operatorname{Mag}_{\mathcal A}(t\mathbf1)=|\TT|-2e_Gt+(2e_G+4o)t^2+O(t^3)$,
in agreement with~\eqref{magthird} for $m_0=|\TT|$, $m_1=-e_G$ and
$m_2=o$. Squaring before summing and using
Proposition~\ref{wallcoefficient} gives
\begin{equation}\label{weightdifference}
 [t^2]\mathfrak M_{2}(\mathcal A,t\mathbf1)
    =[t^2]\sum_R w_R(t\mathbf1)^2-3e_G.
\end{equation}

\subsection{Equal weights in central rank three}\label{magthree}
Assume the arrangement is central of rank three and pass to the
essential quotient. Write $n=|E|$, $v=|\TT|$ and let $n_j$ count
rays contained in exactly $j$ hyperplanes, $2\le j<n$. Thus the
number of intersection lines of multiplicity $j$ is $n_j/2$.

\begin{thm}[Rank-three inversion]\label{magthreeinv}
For real central arrangements of rank three the following data
determine one another.
\begin{enumerate}
\item The equal-weight first trace $\mathfrak M_{1}(\mathcal A,t\mathbf1)$.
\item The rational function $\operatorname{Mag}_{\mathcal A}(t\mathbf1)$.
\item The numbers $n,v$ and the multiplicities $n_j$.
\item The Tutte polynomial $T_M(x,y)$.
\end{enumerate}
\end{thm}
\begin{proof}
There are $\sum_j jn_j$ facets, since a ray on $j$ hyperplanes
is incident to $2j$ facets and each facet has two bounding rays.
Equation~\eqref{flatpoly} gives
\begin{equation}\label{magfirstthree}
 \mathfrak M_{1}(\mathcal A,t\mathbf1)=
 v-\left(\sum_j jn_j\right)t+\sum_j n_jt^j-t^n.
\end{equation}
Thus (i) and (iii) are equivalent. To obtain (iv) from (iii),
count subsets by size and rank as in Section~\ref{tuttediagsec}.
Each rank-two subset spans a unique rank-two flat of labels, so
\[
 N_{k,2}=\frac12\sum_{j=2}^{n-1} n_j\binom jk\quad(2\le k\le n),
 \qquad N_{k,3}=\binom nk-N_{k,2}\quad(3\le k\le n).
\]
The empty set and singletons account for the remaining entries.
Conversely the Tutte polynomial gives $n$ by evaluation at $(2,2)$,
which yields $2^n$, and gives (i) by~\eqref{diagonal}.

For the magnitude,
\begin{equation}\label{magequal}
 (1+t^n)\operatorname{Mag}_{\mathcal A}(t\mathbf1)
      =v-\sum_{j=2}^{n-1}n_j h_j(t),\qquad
 h_j(t)=\frac{2jt(1-t^{j-1})}{(1+t)(1-t^j)} .
\end{equation}
This is the rank-three formula of Koizumi and Liu
\cite[Theorem~4.1]{KLmag}, with $n_j$ counting rays.
To recover the multiplicities from the magnitude, first read
$v$ from its value at zero. Since each $h_j$ vanishes at
infinity, the order of vanishing of the magnitude at infinity is $n$.
Recover $n_j$ for $j=n-1,\ldots,3$ in descending order. At a
primitive $j$th root $\zeta$, subtract the known terms with higher
indices from $v-(1+t^n)\operatorname{Mag}_{\mathcal A}(t\mathbf1)$.
All terms of smaller index are regular there. Divide the residue
of the remainder by
\[
                 \operatorname{Res}_{t=\zeta}h_j(t)
                  =-\frac{2\zeta(\zeta-1)}{\zeta+1}\ne0
\]
to get $n_j$. The last remainder is $4n_2t/(1+t)^2$.
\end{proof}

These data also determine the characteristic polynomial, face
numbers and equal-weight Varchenko determinant in the essential
quotient. Put $b=\frac12\sum_j(j-1)n_j$. The M\"obius value of a line on
$j$ hyperplanes is $j-1$. Summing over lines and then using the
recurrence at the origin gives
\begin{align*}
 \chi_{\mathcal A}(z)&=z^3-nz^2+bz+n-b-1,\\
 (f_0,f_1,f_2,f_3)&=\left(1,\sum_j n_j,\sum_j jn_j,v\right).
\end{align*}
Finally, the Varchenko determinant formula in
Section~\ref{traces} gives
\[
 \det V(t\mathbf1)=(1-t^2)^{\sum_j jn_j}
    \prod_{j=3}^{n-1}(1-t^{2j})^{(j-2)n_j}
       (1-t^{2n})^{b-2n+3}.
\]
Here the beta invariants of a pencil of $j$ lines and of the
whole arrangement are $j-2$ and $\chi'_{\mathcal A}(1)$,
respectively.

Even in rank three the scalar magnitude can miss information
in the diagonal second trace. The two realizations in
Example~\ref{oneweight} have the same $n,v$ and $n_j$.
Their diagonal second traces differ in degree two, so
\eqref{weightdifference} distinguishes their multisets of chamber
weights at $x=t\mathbf1$.

\subsection{Equal Tutte polynomials and unequal magnitudes}\label{sec:maggap}

We now construct pairs of arrangements with equal Tutte polynomials
and unequal magnitudes.
For comparison, Speyer and Willerton's example in
Leinster~\cite[Proposition~5.1]{Leinster} fixes the cycle
matroid of a graph and varies its magnitude. The matroid in
that comparison is on graph edges. Our labels are hyperplanes.

The two cones in the next example have the underlying matroids
of Jensen, Kutler and Usatine~\cite[Example~8.1 and Figure~1]{JKU},
in reverse order. Those authors distinguish the two matroids by
their motivic zeta functions. Bonin and Kung~\cite[Figure~2]{BK}
give the dual pair and trace it to Brylawski. Specializing to
magnitude as in~\cite[Theorem~3.1]{Kzeta} could erase the
difference. We choose real realizations and a hyperplane at
infinity, then compute the first discrepancy in magnitude for
both the affine arrangements and their cones.

\begin{prop}[Separation in degree three]\label{magcubic}
There are two affine arrangements of six planes in $\mathbb R^3$
with the same Tutte polynomial and the same equal-weight first trace
whose equal-weight magnitudes first differ in degree three. Their cones
give such a pair in central rank four. The cubic coefficients differ
by $-2$ and $-4$, respectively.
\end{prop}
\begin{proof}
Number the planes in each row from left to right.
\[
\begin{array}{c|cccccc}
 &1&2&3&4&5&6\\ \hline
 \mathcal A  &x=0&x=1&y=0&z=0&y+z=0&2x=y+1\\
 \mathcal A' &x=0&x=1&y+2x=0&z+2x=0&z-y+1=0&y+x=0
\end{array}
\]
In both lists the normals on $1236$ span one plane and those on
$345$ span another. The planes meet in the direction of normal $3$,
and $12$ is the only parallel pair. Thus the normal matroids agree.
The dependent triples avoiding $12$ are $136,236,345$. Of these,
only $345$ meets in $\mathcal A$ and only $136$ meets in $\mathcal A'$.

The consistent four-sets are $1345,2345,3456$ in $\mathcal A$ and
$1346,1356,2456$ in $\mathcal A'$. Indeed, after excluding the
inconsistent pairs and triples, each surviving four-set containing
the consistent dependent triple meets in a point. This leaves only $1456$ and $2456$. Planes $456$ force $x=1/2$ in the first row and
$x=1$ in the second. No five-set is consistent. In the notation
of Section~\ref{tuttediagsec} the nonzero counts for each list are
\[
 (N_{0,0},N_{1,1},N_{2,2},N_{3,2},N_{3,3},N_{4,3})
       =(1,6,14,1,13,3).
\]
Their Tutte polynomials agree and Theorem~\ref{diagTutte} gives
equal diagonals, which by~\eqref{affsubset} are
\[
 \mathfrak M_1(\mathcal A,t\mathbf1)
 =\mathfrak M_1(\mathcal A',t\mathbf1)
 =30-58t+32t^2-3t^4.
\]
The triple line $345$ in the first row is cut at $x=0,1/2,1$.
The triple line $136$ in the second is cut at $z=0,-1$.
Thus $u(\mathcal A)=4$ and $u(\mathcal A')=3$.
Proposition~\ref{magprofile} gives the first difference in degree
three, with coefficients $-380$ and $-378$.

By~\eqref{conerank}, the common normal matroid and the consistent
set counts by size and rank determine the rank counts of the cones
at every size. Hence their Tutte polynomials and diagonals agree.
Each affine face contributes twice off $H_g$. On $H_g$ the only
codimension-two flat of the cone with three labels is $g12$,
since $12$ is the only parallel pair. The remaining hyperplanes cut this
flat in three distinct lines through the origin in each case,
adding six faces. Thus the two cone counts are $2\cdot4+6=14$
and $2\cdot3+6=12$. Proposition~\ref{magprofile} gives the cubic
difference $-4$.

For comparison with~\cite[Figure~1]{JKU}, label the hyperplane
at infinity $7$. In the right diagram $M_2$, label the rows
from top to bottom and from left to right by $(1,7,2)$, $(6,3)$,
$(4)$, $(5)$. In the left diagram $M_1$, use $(4,5)$ at the top,
$(3,7)$ on the middle horizontal line, $1$ at the intersection of
the diagonals and $(2,6)$ at the bottom. The three-point lines
are $127,345$ and $127,136$, respectively. Each diagram has the
unique five-point plane $12367$. In the second case the two
four-point planes containing neither three-point line are
$2456$ and $3457$. These data account for all dependent triples
and quadruples, as is also seen from~\eqref{conerank}.
\end{proof}

In the next example the two arrangements have the same value of
$u$. Every three planes meet, and the first discrepancy comes from
the localizations of four planes.

\begin{prop}[Separation in degree four]\label{maggap}
There are two affine arrangements of ten planes in $\mathbb R^3$
with equal Tutte polynomials and equal first traces at equal weights
whose magnitudes agree through degree three and first differ in
degree four. Their cones have the same properties in central rank
four. The fourth coefficients differ by $2$ and $4$, respectively.
\end{prop}
\begin{proof}
Both $\mathcal A$ and $\mathcal A'$ begin with the three planes
$x=0$, $y=0$, $x+2y=0$ through the $z$-axis $L$. Append seven
planes $ax+by+z=c$, in the order given by the rows of these matrices
of triples $(a,b,c)$,
\[
 \mathcal A:\quad
 \begin{pmatrix}
 -1&0&0\\0&1&1\\6&2&2\\2&8&3\\-12&4&4\\3&-9&4\\14&-2&4
 \end{pmatrix}
 \qquad\qquad
 \mathcal A':\quad
 \begin{pmatrix}
 -1&0&0\\0&1&1\\1&20&2\\20&3&3\\2&-9&3\\3&-3&4\\11&-1&4
 \end{pmatrix}.
\]
Label the planes $1,\ldots,10$ and write $P=(0,1,0)$, $Q=(1,0,1)$.
Substitution gives the following sets of incident labels. In the
five middle columns the heading is the height on $L$.
\[
\begin{array}{c|ccccc|cc}
 &0&1&2&3&4&P&Q\\ \hline
 \mathcal A&1234&1235&1236&1237&12389{,}10&14568&24579\\
 \mathcal A'&1234&1235&1236&12378&1239{,}10&1457&245689
\end{array}
\]
The only dependent triple of normals is $123$, and the table
exhausts all points on four or more planes. Appendix~\ref{check:tenplanes}
checks both claims by reducing minors modulo $67$.

Every triple meets. Two displayed incident sets share at most three
labels, so each intersecting subset of size at least four occurs
in exactly one column. The counts of intersecting subsets of sizes
zero through six are $1,10,45,120,29,8,1$ in both cases, with no
larger ones. Their ranks are the minima of their sizes and three,
except that $123$ has rank two. This proves equality of the
Tutte polynomials. Formula~\eqref{affsubset} gives
\[
 \mathfrak M_{1}(\mathcal A,t\mathbf1)
 =152-372t+290t^2-62t^3-4t^4-2t^5-t^6
\]
for either arrangement.

In~\eqref{magdecomp} the terms with fewer than four zero labels
agree in aggregate. Indeed, for zero, one or two labels the
localizations are Boolean and the face counts are the absolute
values of the corresponding trace coefficients. For three labels
there are six open pieces of $L$ and $68$ ordinary triple points,
since the latter count is
$\binom{10}{3}-1-(4\binom43+2\binom53+\binom63-5)$.
The subtraction of five inside the parentheses removes the triple
$123$ once at each point on $L$. The two localizations are a pencil
of three lines and a Boolean arrangement of rank three, respectively.

For four zero labels only the constant term of the local magnitude
enters $[t^4]$. This is the local chamber count. At a quadruple
point on $L$ it is $6\cdot2=12$, whereas four planes in general
central position give $14$. All four quadruple points of $\mathcal A$
lie on $L$. For $\mathcal A'$ three lie there and one is $P$.
Their codimension is three, giving
\[
 [t^4]\bigl(\operatorname{Mag}_{\mathcal A}(t\mathbf1)
       -\operatorname{Mag}_{\mathcal A'}(t\mathbf1)\bigr)
       =-4\cdot12+3\cdot12+14=2.
\]

Finally homogenize and include the hyperplane at infinity.
In the face expansions~\eqref{flatpoly} and~\eqref{magdecomp},
faces off $H_g$ contribute twice the affine terms, with the same
codimensions and localizations up to lineality. On $H_g$ the two
arrangements of normals have identical ranks on all subsets.
Thus the face counts at each zero
set agree by the region formula on each flat. Together with the
affine counts above, \eqref{conerank} gives equal subset counts
by size and rank in the cones, hence equal Tutte polynomials and
equal first traces at equal weights. For magnitude, every nonzero
face at infinity has a Boolean localization except along the line
$L_\infty=\{x=y=t=0\}$ in $H_g$, where the localization is the
product of a three-line pencil and one hyperplane.
Hence these terms also agree. The origin has eleven zero labels,
so contributes nothing to degree four. The difference for the
cones is therefore $2\cdot2=4$.
\end{proof}

\tocgroup{Region orders and lattice criteria}

\section{Local lattice criteria for region orders}\label{criteria}

A finite bounded poset is a lattice if every pair of covers of a
common element has a join~\cite[Lemma~2.1]{BEZ}. For a region order,
one therefore starts with two upward walls of a chamber $R$. If
their facets meet in a ridge, the join is obtained by crossing all
hyperplanes through that ridge. In central arrangements, requiring
this for every pair is called \emph{bineighborliness} or
\emph{tightness}. It characterizes semidistributive region
lattices~\cite[Theorem~4.2]{McC}, \cite[Definition~9-3.1 and
Theorem~9-3.8]{Reading}.

What happens when the facets meet in higher codimension?
Theorem~\ref{com} reduces the question to the existence of a third
cover below \emph{all} common upper bounds. This quantifier matters.
For each fixed upper bound $K$, the atoms of $[R,K]$ can be
connected by a sequence of elementary intervals~\cite[Lemma~3.4]{Del},
but the intermediate atoms may depend on $K$. Even a forced third
cover need not give a join at $R$ (Example~\ref{throughout}).
We must check the condition throughout the interval.

Other lattice criteria use interpolation between covers and
cocovers~\cite[Criterion~2]{Ziegler} or ask whether every regular
closed set of the associated convex geometry is a separation
set~\cite[Corollary~6.3]{SW}. For each given pair, our interval criterion uses only the
hyperplanes through the common face of the two facets. We first prove it for
intervals in central arrangements, then pass to affine arrangements
by taking a slice of the cone.

\subsection{Pairs of upward walls}
Let $\mathcal A$ be a finite real central arrangement of distinct
hyperplanes. In $[P,U]$ take $P$ as base. For $R\in[P,U]$ put
\[
 D_R=E\setminus\Sep(R,U),\qquad \UU_R=W(R)\cap\Sep(R,U).
\]
A chamber belongs to $[R,U]$ exactly when it agrees with $R$ on
$D_R$. The upward walls of $R$ in this interval are the labels
in $\UU_R$, with corresponding covers $R^a$.
For distinct $a,b\in\UU_R$ let $\HH_{ab}$ be the set of common
upper bounds of $R^a,R^b$ in $[R,U]$. We say $a,b$ \emph{force}
$c\in\UU_R\setminus\ab$ if $R^c\le Y$ for every $Y\in\HH_{ab}$.

\begin{thm}[Local lattice criterion]\label{com}
The interval $[P,U]$ is a lattice if and only if at every
$R\in[P,U]$ any two distinct walls $a,b\in\UU_R$ meet in a ridge
or force a third upward wall. In the ridge case the join always
exists and satisfies
\[
 \Sep(P,R^a\vee R^b)=\Sep(P,R)\cup\{e:H_a\cap H_b\subseteq H_e\}.
\]
\end{thm}
\begin{proof}
We first show that the facets meet in a ridge if and only if
some chamber $Q$ reverses precisely $a,b$ \emph{among the walls}
of $R$. Suppose such a $Q$ exists. Join interior points of $R,R^a$
by a segment, and likewise for $R^b,Q$. Their intersections with
$H_a$ lie on opposite sides of $H_b$. The segment in $H_a$
between these two points meets $H_b$ where every other wall
inequality is strict. These inequalities cut out $\overline R$,
so the intersection has codimension two
(cf.~\cite[Lemma~4.4 and proof of Theorem~4.2]{McC}).

Conversely, let $x$ lie in the relative interior of a ridge shared
by these facets. In a transverse plane the chamber is locally a sector,
so the only walls through $x$ are $a,b$. The hyperplanes through $x$
are precisely those indexed by
$D=\{e:H_a\cap H_b\subseteq H_e\}$. For $r\in R$ and sufficiently
small $\varepsilon>0$, the chamber $Q$ of $x-\varepsilon r$
reverses exactly the signs of $R$ on $D$.

We claim that $Q$ is the join
(cf.~\cite[Lemma~9-1.26(ii)]{Reading}). Orient the forms positively
on $R$. Each form indexed by $D$ is a nonnegative combination of
the two wall forms, since it is nonnegative on the transverse
sector. Both wall forms are positive on $P$ and negative on every
$Y\in\HH_{ab}$. Hence $P$ agrees with $R$ on $D$, and every such
$Y$ reverses all of $D$. In particular
\[
 \Sep(P,Q)=\Sep(P,R)\sqcup D\subseteq\Sep(P,Y).
\]
Taking $Y=U$ puts $Q$ in the interval. Since $a,b\in D$, it is
the least common upper bound there.

If $[P,U]$ is a lattice and there is no ridge, the join must
reverse a further wall $c$ of $R$. Every common upper bound
lies above the join, so $a,b$ force $c$.

It remains to prove sufficiency. For a forced wall $c$,
\begin{equation}\label{strict}
 \HH_{ab}\subsetneq\HH_{ac},\qquad
 \HH_{ab}\subsetneq\HH_{bc}.
\end{equation}
A generic segment from $R^a$ to $U$ gives an increasing chain
entering $\HH_{ab}$ at the crossing of $b$. It has already crossed
$c$, so the preceding chamber lies in $\HH_{ac}\setminus\HH_{ab}$.
Start at $R^b$ for the other inclusion. See~\cite[Exercise~9.11, pp.~474, 483]{Reading}
for Wehrung's related observation on lower covers.

Suppose the criterion holds but $[P,U]$ is not a lattice. Choose
$R$ maximal with $[R,U]$ not a lattice. By~\cite[Lemma~2.1]{BEZ} some two covers of a common
element in this interval have no join. They cover $R$, since each
proper upper interval is a lattice. Choose such a pair $R^a,R^b$
with $|\HH_{ab}|$ maximal. The ridge case is impossible, so $a,b$
force a wall $c$. By~\eqref{strict} both $V=R^a\vee R^c$ and
$W=R^b\vee R^c$ exist. Every $Y\in\HH_{ab}$ lies above $R^c$ and
hence above $V,W$. Conversely any upper bound of $V,W$ belongs
to $\HH_{ab}$. The join of $V,W$ in the lattice $[R^c,U]$ is
therefore the missing join of $R^a,R^b$, a contradiction.
\end{proof}

\subsection{Localization and signed circuits}
To test forcing without enumerating common upper bounds, orient the
linear forms $\beta_e$ positively on $R$. For disjoint $A,J\subseteq E$
write $\pat{A}{J}$ for the pattern prescribing negative signs on $A$
and positive signs on $J$, leaving the other signs free. By
Mandel's characterization, the inclusion-minimal infeasible patterns
are precisely signed circuits~\cite[proof of Theorem~1.1 and
Proposition~1.2]{Cordovil}, \cite[proof of Theorem~6.14]{BEZ}.
For our choice of signs this means that the forms on $A\cup J$
are minimally dependent, with a relation
\begin{equation}\label{localdependence}
 \sum_{a\in A}\lambda_a\beta_a=\sum_{j\in J}\mu_j\beta_j,
 \qquad \lambda_a,\mu_j>0 .
\end{equation}

For $a,b\in\UU_R$ distinct, let $X$ be the relative interior of
the intersection of their closed facets. Put $Z=X^0$ and
$d=\operatorname{codim}X=\rk Z$.

\begin{thm}[Local circuit criterion]\label{om}
The facets do not meet in a ridge if and only if there is a circuit
\begin{equation}\label{obst}
 \pat{\ab}{J},\qquad J\subseteq W(R)\setminus\ab .
\end{equation}
The walls $a,b$ force $c\in\UU_R\setminus\ab$ exactly when there
is a circuit
\begin{equation}\label{force}
 \pat{\ab}{\{c\}\cup I},\qquad I\subseteq D_R .
\end{equation}
Both circuits are supported on $Z$ and use at most $d+1$ labels
each. The bound for~\eqref{force} is sharp for every $d\ge3$.

The interval $[P,U]$ is a lattice if and only if, at every $R$
and every such pair $a,b$, each obstruction~\eqref{obst} admits
a circuit~\eqref{force} with $c\in J\cap\UU_R$.
\end{thm}
\begin{proof}
By the ridge argument in Theorem~\ref{com}, the first condition
amounts to the infeasibility of $\pat{\ab}{W(R)\setminus\ab}$.
Any minimal infeasible part retains $a,b$, since dropping either
allows $R^b$ or $R^a$. This gives~\eqref{obst}.

A chamber agreeing with $R$ on $D_R$ lies in $[R,U]$. Among
these chambers, those reversing $a,b$ are exactly $\HH_{ab}$.
Thus $a,b$ force $c$ if and only if $\pat{\ab}{D_R\cup\{c\}}$
is infeasible. A minimal infeasible subpattern must retain
$a,b,c$, since dropping one allows $R^b,R^a,U$, respectively.
This proves~\eqref{force} in both directions.

For any circuit $\pat{\ab}{J}$, evaluate~\eqref{localdependence}
on a face of $\overline R$ in $H_a\cap H_b$. The left side vanishes
and each term on the right is nonnegative, so all hyperplanes
of the circuit contain the face. Taking $X$ gives the bound,
since a circuit has size one more than its rank.
Example~\ref{sharp} attains it.

In a lattice the join must reverse some $c\in J$ for each
obstruction, since otherwise it would realize the forbidden pattern.
As it lies below $U$, this $c$ belongs to $\UU_R$. Every common upper
bound reverses it, so~\eqref{force} holds. Conversely, whenever
there is no ridge, the circuit condition supplies a forced wall.
Theorem~\ref{com} applies.
\end{proof}

\begin{cor}\label{witness}
The circuits~\eqref{obst} and~\eqref{force} with $c\in J$ use
at most $2d-1$ labels in total. The interval $[P,U]$ fails to be
a lattice if and only if some $R,a,b$ admit an obstruction~\eqref{obst}
such that for each $j\in J\cap\UU_R$ there is a chamber
$Y_j\in\HH_{ab}$ incident to $X$ with $(Y_j)_j=R_j$.
At most $d-1$ such chambers are needed.
\end{cor}
\begin{proof}
The two supports share $a,b,c$, giving $2(d+1)-3=2d-1$.
Negating the last assertion of Theorem~\ref{om} gives the witnesses
without the incidence requirement. Replace each $Y_j$ by $X\circ Y_j$.
This chamber is incident to $X$, retains the signs on $Z$ (including
$a,b,j$) and agrees with $R$ elsewhere, so it still lies in
$\HH_{ab}$. Finally $|J|\le d-1$.
\end{proof}

For this test at a fixed pair with known $Z$, only $\mathcal A|Z$
and the signs of $R,U$ on $Z$ are needed.
Indeed $W_{\mathcal A|Z}(R|_Z)=W(R)\cap Z$. Deletion preserves
adjacency across walls in $Z$. Conversely, extend any neighbor
of $R|_Z$ to a chamber $Y$ of $\mathcal A$. Then $X\circ Y$ is
adjacent to $R$ across the same wall. Thus we may work in the
localization at $\operatorname{span}X$. This localization can be the
whole arrangement, as in Example~\ref{sharp}.

\begin{cor}\label{central}
In a central arrangement orient the defining forms $\alpha_e$
positively on $B$. For a pair of upward walls $a,b$ at $R$ whose
facets do not meet in a ridge, forcing a third upward wall $c$
is equivalent to a minimally supported dependence
\[
 \alpha_c=\lambda\alpha_a+\mu\alpha_b+\sum_{i\in I}t_i\alpha_i,
 \qquad I\subseteq Z\cap\Sep(B,R),\qquad \lambda,\mu,t_i>0 ,
\]
where $Z$ indexes the hyperplanes containing the common face $X$.
Equivalently one may test for $c\in (Z\cap\UU_R)\setminus\ab$ with
\[
 \alpha_c\in\operatorname{cone}
 \big(\{\alpha_a,\alpha_b\}\cup\{\alpha_i:i\in Z\cap\Sep(B,R)\}\big).
\]
\end{cor}
\begin{proof}
Apply Theorems~\ref{com} and~\ref{om} to $[B,-B]$, where
$D_R=\Sep(B,R)$. Choose the forms positive on $R$ to be
$\alpha_a,\alpha_b,\alpha_c$ and $-\alpha_i$ for $i\in I$.
Normalizing~\eqref{localdependence} at $c$ gives the dependence.

This dependence gives the cone condition. Conversely take a
nonnegative representation of $\alpha_c$ on the indicated generators
with minimal support. The generators used are independent, since
otherwise varying the coefficients along a dependence would remove
one of them. At a point of $R^b$ every generator except $\alpha_a$
is negative while $\alpha_c$ is positive. Thus the coefficient of
$\alpha_a$ is positive. Using $R^a$ gives the same conclusion for
$\alpha_b$, as required.
\end{proof}

\begin{figure}[htbp]
\centering\small
\begin{tikzpicture}[x=1pt,y=1pt,line width=.42pt,
                     line cap=round,line join=round,inner sep=0pt]
 \path[use as bounding box] (0,0) rectangle (402,86);
 \foreach \p in {67,201,335}{
   \begin{scope}[shift={(\p,0)}]
     \draw (-21,36)--(0,15)--(21,36);
     \node at (0,8) {$R$};
     \node at (-21,42) {$a$};
     \node at (21,42) {$b$};
   \end{scope}
 }
 \foreach \p in {67,201}{
   \draw (\p-21,49)--(\p,70)--(\p+21,49);
 }
 \node at (67,78) {$ab$};
 \draw[ink,line width=.75pt] (201,15)--(201,35) (201,49)--(201,70);
 \node[ink] at (201,42) {$\mathbf c$};
 \node at (201,78) {$abc$};
 \draw (314,49)--(314,70)--(356,49)--(356,70)--cycle;
 \node at (314,78) {$abd$};
 \node at (356,78) {$abe$};
\end{tikzpicture}

\makebox[134pt]{Ridge}\makebox[134pt]{Forced wall $c$}\makebox[134pt]{No forced wall}
\caption{Selected comparabilities above $R$. Labels record flips from
$R$ and lines indicate order, possibly skipping ranks. Left, a Boolean
square. Center, the case $d=3$ of Example~\ref{sharp}, with $c=h$.
Right, the pair at $R=P^c$ in Example~\ref{throughout} has two minimal
upper bounds. The crossing of the lines is not an element.}
\label{diagram}
\end{figure}
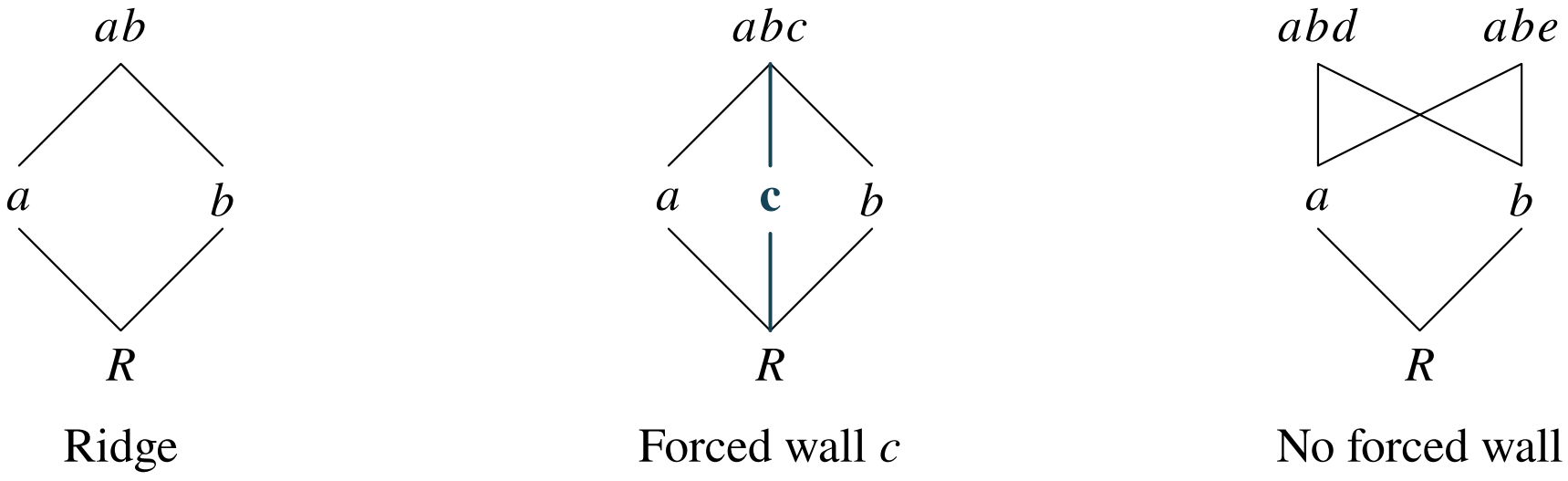

The labels in $I$ need not be walls. Figure~\ref{diagram}
illustrates the test in the next two examples.

\begin{ex}[Sharpness for every $d\ge3$]\label{sharp}
In $\mathbb R^d$ take the coordinate forms and
$h=x_1+\cdots+x_d$, with the positive orthant as base. The only
missing separation sets are $\{h\}$ and $\{x_1,\ldots,x_d\}$.
Indeed, with mixed coordinate signs one can arrange either sign of
the sum.

A union of two feasible sets cannot be $\{h\}$. If it consists
of all coordinates and omits $h$, its only feasible superset is the full
ground set. Every other union is feasible. Thus all joins exist.
For the rank-three instance and the effect of changing its base,
compare~\cite[Examples~9-3.6 and~9-3.7]{Reading}.

At the chamber with separation set $\{x_3,\ldots,x_d\}$, each of $x_1,x_2,h$
can be added separately. On the common face $x_1=x_2=0$, the remaining
coordinates are nonpositive and their sum is nonnegative, so this face
is the origin. Flipping $x_1,x_2$ upward forces $h$. Every $d$ forms
are independent, hence any forcing circuit uses all $d+1$ elements.
\end{ex}

\begin{ex}[A forced wall without a join]\label{throughout}
Two upper covers can force a third and still have no join.
This requires at least five varying labels. On $\mathbb R^5$
take the coordinate forms $a,b,c,d,e$ and
\[
        h_1=d-c,\qquad h_2=e-c,\qquad h_3=a+b-d-e .
\]
Let $P,U$ contain $(3,3,1,2,2)$ and $(-1,-1,-3,-2,-2)$ respectively.
Their interval fixes $h_1,h_2,h_3$ positive and allows the other
five signs to vary. Thus $c<d$, $c<e$ and $d+e<a+b$. A negative
set among the five coordinates is feasible precisely if it
contains $c$ whenever it contains $d$ or $e$, and contains at least
one of $d,e$ whenever it contains both $a,b$. Necessity follows
from the inequalities. For sufficiency, if one of $a,b$ is positive
take it large. If both are negative, take one negative coordinate
among $d,e$ sufficiently negative. Finally choose $c$ below both
$d,e$ with the prescribed sign.

At $P$ the upward walls are $a,b,c$. The minimal dependence
$a+b=2c+h_1+h_2+h_3$ forces $c$ when $a,b$ are reversed.
Yet the two minimal common upper bounds of $P^a,P^b$ have negative
sets $\{a,b,c,d\}$ and $\{a,b,c,e\}$. At $R=P^c$ the walls
$a,b,d,e$ point upward. The pair $a,b$ must reverse at least one
of $d,e$ and forces neither. Here the obstruction is the circuit
$a+b=d+e+h_3$, since $h_3$ is a wall of $R$ as well. Indeed one
can reverse $h_3$ alone by increasing $d$.

All common upper bounds at $P$ reverse $a,b,c$. Two incomparable
minimal ones must each reverse a further coordinate kept by the
other, proving the five-label minimum.
\end{ex}

\subsection{Affine arrangements and lattice bases}\label{affine}
The interval formulation of Theorem~\ref{com} allows us to keep
the sign at infinity fixed.

\begin{proof}[Proof of Theorem~\ref{mainlocal}]
A greatest element of $P_B$ must differ from $B$ on every label,
since each hyperplane has chambers on both sides. Conversely an
opposite chamber $U$ is greatest. In that case the lift identifies
$P_B$ with $[\widehat B,\widehat U]_{\widehat B}$, since the
endpoints agree only at $g$. Its covers and common upper bounds
therefore correspond to those of $P_B$. Theorem~\ref{com} proves
the equivalence of (i) and (iii).

Under (iii), a ridge of two lifted upward facets must meet $t=1$.
Indeed, if it lay entirely in $t=0$, then so would its span, the
intersection of the two lifted hyperplanes. Their affine slices
would be parallel. For both walls to be upward, $B$ would have to
lie between them, precluding an opposite chamber. Slicing the ridge
now gives (ii).

Assume (ii). Every pair of covers of a chamber has a common upper
bound. For a forced wall this is part of the definition. For an
affine ridge, lift it and apply the ridge formula of
Theorem~\ref{com} in the full cone interval
$[\widehat B,-\widehat B]$. The hyperplane at infinity does not
contain the lifted ridge, so the join still has positive sign at $g$
and gives a common upper bound on the slice.

It follows by descending induction that every principal filter has
a greatest element. This is clear for maximal chambers. Otherwise
each cover of $R$ already has a greatest element above it. Any two
covers have a common upper bound, so their greatest elements coincide
with the greatest element above that bound. Since every chamber
strictly above $R$ lies above a cover, the common greatest element
is greatest above $R$ as well. Taking $R=B$ gives an opposite
chamber. Since each affine ridge lifts to a ridge, (iii) follows.
\end{proof}

Suppose $B$ has an opposite chamber and orient $\alpha_e$ positively
on $B$. If the lifted facets of upward walls $a,b$ at $R$ meet in
codimension $d>2$, they force a third upward wall $c$ exactly when
\[
 \alpha_c=\lambda\alpha_a+\mu\alpha_b+\sum_{i\in I}t_i\alpha_i-\delta,\qquad
 I\subseteq\Sep(B,R),\quad \lambda,\mu,t_i>0,\quad\delta\ge0,
\]
with minimal support after homogenization. Indeed the fixed labels
are $\Sep(B,R)\cup\{g\}$. Normalize the circuit of Theorem~\ref{om}
at $c$ and set $t=1$, or homogenize to reverse the argument.
The bound $d+1$ counts $g$ exactly when $\delta>0$. Evaluation
at a common point gives $\delta=0$ in the central case.

For example, take $a=x$, $b=y$, $c=z$ and $h=x+y-z$ in this order.
The relation $a+b=c+h$ excludes exactly $--++$ and $++--$, since
every other orthant permits cancellation. At $P=++++$ all four
labels are walls. The covers $P^a,P^b$ have two minimal upper
bounds $---+$ and $--+-$. For $U=---+$ the interval consists of
all subsets of $\{a,b,c\}$ except $\{a,b\}$. It is closed under
intersection and has a top, hence is a lattice. Fixing $h>0$
forces $c<0$ when $a,b<0$. On the slice $h=1$ we have $c=a+b-1$.
The constant is essential since $a,b,c$ are linearly independent
as affine functions.

\begin{cor}\label{latticeinput}
For a real affine arrangement the second trace determines, up to
reorientation, all lattice bases and the graph they induce in
the chamber graph. For any fixed $k\ge3$, a single $k$th trace
tests the given base in the central case. In the affine case the
$k$th trace of the cone with $g$ distinguished suffices, or
equivalently its residue modulo $y^2$ by Theorem~\ref{firstmark}.
Each test splits over the irreducible factors of $\mathfrak M_1$.
\end{cor}
\begin{proof}
By Theorem~\ref{mainrec} the second trace gives the chamber signs.
Single sign reversals give the edges. For each base apply
Theorem~\ref{mainlocal}(ii), reading the affine ridges from
Lemma~\ref{signfaces} and checking forcing by common upper bounds.

For a specified central base, the Boolean values give the circuit
supports and Theorem~\ref{circuitsign} gives their signs relative
to $B$. Reversing signs on $\Sep(B,R)$ gives the two circuit tests
\eqref{obst} and~\eqref{force} at $R$. In the affine case
Theorem~\ref{firstmark} recovers the based cone, so we can apply
the same test on the lifted interval. Finally, a finite product
of nonempty posets is a lattice exactly when each factor is.
The conclusion follows from Theorem~\ref{traceproduct} and
Corollary~\ref{afffirstfactor}.
\end{proof}

\section{Limits of locality}\label{limits}
The circuits in Theorem~\ref{om} are small when the common face
has small codimension. Finding those circuits can nevertheless
require information from distant chambers. We make this distinction
precise for two kinds of data, neighborhoods in the chamber graph
and projections onto small sets of labels.

\subsection{Metric locality}\label{models}
Throughout this section orient a central arrangement positively
on $B$ and identify $R$ with its negative set $\Sep(B,R)$. The order
is inclusion, and graph distance is Hamming distance.

A \emph{pointwise test} for a class of based arrangements is a single
predicate $\operatorname{Test}$ satisfying, for every member of the class,
\[
       P_B\text{ is a lattice}\quad\Longleftrightarrow\quad
       \operatorname{Test}(\mathcal D(R))\text{ holds for every }R\in\TT.
\]
The predicate may use the rank, the number of labels and the base
signs. In the graph model $\mathcal D(R)$ is the rooted induced ball
about $R$, with edge orientations, edge labels and all vertex sign
sets. We measure distance in the undirected graph and supply no
defining equations.

Suppose $P_B$ fails to be a lattice. If every ball also occurs
in a lattice of regions of the same rank on the same labels, then
no such test exists. Indeed, the predicate must accept each ball.
The matching lattice may vary with $R$.

\begin{thm}[Radius bounds]\label{radius}
Let $\rho_4(n)$ be the least radius sufficient for a pointwise test
on rank-four central arrangements with $n$ labels in the sign-labeled
graph model. For every even $n\ge8$,
\[
 \left\lceil\frac{n-2}{4}\right\rceil \le \rho_4(n)
 \le \left\lfloor\frac n2\right\rfloor .
\]
More precisely, let $n=2m+6$ with $m\ge1$ and $2r<m+2$. There is
a rank-four arrangement on $n$ labels whose region order fails to
be a lattice, yet every rooted $r$-ball occurs in one of two lattices
of regions of the same rank on the same labels.
\end{thm}

Both lower bounds in this section come from adding two hyperplanes
to an arrangement whose region order $L$ is a lattice. Index the
sign pairs of the new forms $f,h$ by
\[
  0=(+,+),\qquad 1=(-,+),\qquad 2=(+,-),\qquad 3=(-,-).
\]
Order these four sign pairs by their sets of negative coordinates.
This gives the Boolean lattice $0<1,2<3$, with $1,2$ incomparable.
Let $K_i\subseteq L$ consist of the chambers in which sign pair $i$
occurs. With the all-positive chamber as base, the enlarged order
consists of the pairs $(x,i)$ with $x\in K_i$ in the product order.
The fiber over $x$ is the set of sign pairs $i$ with $x\in K_i$.
Recall that a subset is order-convex if it contains the interval
between any two of its comparable members.

\begin{lem}\label{prod}
Let $K_0,\ldots,K_3$ be subsets of a lattice $L$.
Suppose $K_0$ is a down-set, $K_3$ an up-set, and each fiber is
$\{0\}$, $\{3\}$, or contains both $0$ and $3$. Then the allowed
pairs $(x,i)$ in the product order form a lattice if and only if
$K_1,K_2$ are order-convex.
\end{lem}
\begin{proof}
If $x<y<z$ with $x,z\in K_i$ and $y\notin K_i$ for $i=1$ or $2$,
then $y\in K_0\cap K_3$ since $z\in K_0$ and $x\in K_3$.
In the product, the join of $(x,i),(y,0)$ and the meet of
$(z,i),(y,3)$ are both $(y,i)$. Hence this missing pair would be
the only possible join in the induced order. Indeed, any such
join must dominate the product join and lie below both of the
displayed upper bounds.

Conversely, assume order-convexity and take the product join $(y,i)$
of two allowed pairs. If it is absent, the fiber over $y$ cannot be
$\{0\}$, since then every lower fiber would be $\{0\}$ as well.
If it is $\{3\}$, so is every higher fiber, and the join is $(y,3)$.
Otherwise $i\in\{1,2\}$. One of the two elements has second
coordinate $i$, so
order-convexity excludes $i$ everywhere above $y$. Again $(y,3)$
is the join. Duality gives all meets.
\end{proof}

\begin{proof}[Proof of Theorem~\ref{radius}]
We construct three region orders on the same labels. The first
fails to be a lattice. Each of the other two is a lattice obtained
by omitting a different antipodal pair of chambers from the first.
The pairs are far enough apart that every
radius-$r$ ball misses at least one of them.

In coordinates $a,b,c,d$ take the coordinate forms and
\[
 p_i=a+t_i d,\qquad q_i=b-s_i c\quad(1\le i\le m),\qquad
 f=a+b+c+d,\qquad h=\alpha a+2b+3c+\beta d.
\]
Take distinct $t_i\in(8,9)$ and distinct $s_i\in(0,1)$.
The all-positive chamber exists, for instance at $(1,1,1,1)$.
Use $(\alpha,\beta)=(1,4)$ for the first order and
$(1,3),(2,4)$ for the two lattice orders.

Before adding $f,h$ we have a product of two pencils with label sets
$E_P=\{a,d,p_1,\ldots,p_m\}$ and $E_Q=\{b,c,q_1,\ldots,q_m\}$.
Write a chamber as $(S,T,i)$, with $S,T$ the negative sets in the
two pencils and $i$ the index of the sign pair for $f,h$ in Lemma~\ref{prod}.
The two lattice orders omit, respectively,
\[
\begin{aligned}
 D_1&=\{(\varnothing,\{c\},1),\ (E_P,E_Q\setminus\{c\},2)\},\\
 D_2&=\{(\varnothing,E_Q\setminus\{c\},2),\ (E_P,\{c\},1)\}.
\end{aligned}
\]
The verification of these deletions and the remaining sign
comparisons is in Appendix~\ref{check:radius}.

For $(\alpha,\beta)=(1,4)$ consider the chain
\[
 (\varnothing,\{c\})<(\{d\},\{c\})<(E_P,\{c\})
\]
in the product of the pencil orders. Both endpoints allow sign pair $1$.
The middle term does not, since $a>0$ and $c,d<0$ give
$h-2f=-a+c+2d<0$, contrary to $f<0<h$. Lemma~\ref{prod} therefore
rules out a lattice. The table in~\eqref{grid} shows that these
are the only two endpoints in $K_1$ whose interval leaves $K_1$.
They are respectively minimal and maximal in $K_1$.

Setting $\beta=3$ removes the lower endpoint from $K_1$, since
$h-3f=-2a-b<0$ there. Setting $\alpha=2$ instead removes the
upper endpoint, since $h-2f=c+2d<0$ there. Either deletion makes
$K_1$ order-convex. Antipodes give the same conclusion for $K_2$.
The table also verifies the hypotheses on $K_0,K_3$ and on the
fibers for all three arrangements. Thus the two modified orders
are lattices by Lemma~\ref{prod}.

Every member of $D_1$ differs from every member of $D_2$ on one
entire pencil, hence on at least $m+2$ labels. A ball with $2r<m+2$
misses one pair. Passing to the corresponding lattice example removes
no vertex of that ball. Hamming distance in both graphs guarantees equality
of the rooted balls with all signs, directions and edge labels.
Thus the required radius is at least
$\lceil(m+2)/2\rceil=\lceil(n-2)/4\rceil$ for $n=2m+6$.

Conversely, radius $\lfloor n/2\rfloor$ suffices in the sign-labeled
model. For any center $R$, the distances to $Y$ and $-Y$ sum to $n$.
The ball therefore contains a representative of every antipodal pair.
Adjoining the sign reversals recovers the entire region order.
\end{proof}

\subsection{Locality under deletion}\label{deletion}
In the deletion model the pointwise test of Section~\ref{models}
receives $\Sep(B,R),W(R),W(B)$ and the projections of the chamber
sign set onto every subset of at most $s$ labels.

Even all proper deletions can miss the obstruction. For $n\ge4$
take the rank-$(n-1)$ arrangement of coordinate hyperplanes on
\[
 \sum_{i\in A}x_i=\sum_{i\notin A}x_i,\qquad
 \varnothing\ne A\subsetneq[n],
\]
with all base signs positive. Every proper coordinate projection is surjective. Solve for a
missing coordinate and perturb the other values within their
open orthant so that the solution is nonzero. The
only impossible negative sets are $A,A^c$. In every other orthant
the terms in the difference of the two sums have both signs.
If either missing set is a singleton, the order is a lattice by
Example~\ref{sharp}. Otherwise split $A$ into two nonempty parts.
They have incomparable minimal upper bounds $A\cup\{j\}$ for
$j\notin A$. This is also the cycle case of Pilaud's
criterion~\cite[Theorem~1]{Pilaud}, using consecutive potential
differences with signs reversed on $A^c$. The base walls distinguish
the cases, since the singleton $\{e\}$ is feasible precisely when
$e$ is a base wall.

We next keep the wall data fixed. Pilaud~\cite[Section~8,
Examples~69--70]{Pilaud} discusses examples beyond the graphic
case. In particular, a counterexample due to Cartier uses the
coordinate vectors in rank four and the normals $(1,1,1,0)$,
$(0,1,2,2)$. For two additional normals with strictly positive
entries, diagonal rescaling reduces the problem to the following
family.

Take the coordinate forms in $\mathbb R^N$ and
\[
                  f=\sum_i x_i,\qquad h=\sum_i\lambda_i x_i,
                  \qquad \lambda_i>0 .
\]
Take the positive orthant as the base $B$ and assume that the
coefficients are not all equal. The negative coordinate set $S$
ranges over all subsets of $[N]$, with the same four sign pairs for
$f,h$. Sign pairs $0,3$ are possible exactly when $S\ne[N]$ and
$S\ne\varnothing$, respectively. For sign pair $1$ the rule is
\begin{equation}\label{inv}
 S\in K_1\quad\Longleftrightarrow\quad
 \text{some }i\in S,\ j\notin S\text{ satisfy }\lambda_i<\lambda_j.
\end{equation}
Indeed the total negative mass must exceed the positive mass, and
the reverse must hold for the weighted totals. Hence the positive
weighted average must be larger. Conversely, concentrate the two
masses on such $i,j$, taking their ratio strictly between $1$ and
$\lambda_j/\lambda_i$, and perturb the other entries to their required
signs. Sign pair $2$ reverses the comparison.

\begin{thm}\label{levels}
Let $\lambda_{\min}=\min_i\lambda_i$ and $\lambda_{\max}=\max_i\lambda_i$.
Then
\[
 P_B\text{ is a lattice}
 \quad\Longleftrightarrow\quad
 \#\{i:\lambda_{\min}<\lambda_i<\lambda_{\max}\}\le 1.
\]
\end{thm}
\begin{proof}
The hypotheses on the fibers and on $K_0,K_3$ in Lemma~\ref{prod}
follow from the description above. Complementation exchanges
$K_1,K_2$, so it suffices to decide when $K_1$ fails to be
order-convex. We claim this happens exactly when four distinct
indices satisfy
\begin{equation}\label{four}
             \lambda_i<\lambda_j\le\lambda_k<\lambda_l .
\end{equation}
This is equivalent to having at least two intermediate indices,
possibly with equal coefficients.

If $S\subseteq T\subseteq U$ with $S,U\in K_1$ but $T\notin K_1$,
a witness $(k,l)$ for $S$ lies entirely in $T$, and a witness $(i,j)$
for $U$ lies entirely outside $T$. Every value in $T$ is at least
every outside value, so $\lambda_j\le\lambda_k$ and we obtain
\eqref{four}.

Conversely, given \eqref{four}, set
\[
  T=\{v:\lambda_v>\lambda_j\}\cup\{k\},\qquad
  S=\{k\},\qquad U=T\cup\{i\}.
\]
Then $S,U$ allow sign pair $1$ by the pairs $(k,l)$ and $(i,j)$,
respectively, while every value in $T$ is at least every value
outside $T$. Thus $T$ does not allow sign pair $1$.
\end{proof}

\begin{thm}\label{support}
No fixed $s$ suffices for a pointwise test in the deletion model.
For each $s\ge1$ there is a central arrangement of rank $4s$ on
$4s+2$ labels with a base whose region order is not a lattice.
At each chamber the specified data also occur in a lattice of
regions of the same rank on the same labels.
\end{thm}
\begin{proof}
Take $N=4s$ and use four coefficient values $1,2,3,4$ with $s$
indices each. This order is not a lattice by Theorem~\ref{levels}.
For each chamber we will replace the coefficients by values in
$\{1,3\}$, allowing at most one exceptional coefficient equal to $2$.
Call the values $1$ and $3$ low and high, respectively. In either case we
keep at least $s$ indices at each extreme.

All these arrangements have rank $N$ on $N+2$ labels. Every set
of at most $s$ forms is independent. Indeed, a nonzero combination
of $f,h$ vanishes on at most one coefficient class, so at least
$s$ coordinate forms are needed to cancel it. Thus every sign
pattern on at most $s$ labels is realized. The base walls are
precisely the coordinates, since $f,h$ are strictly positive on the
positive orthant and remain so if just one coordinate becomes
slightly negative.

Fix the chamber $(S,z)$. By taking its antipode if needed we may
assume $z=0$ or $1$. Negating a chamber preserves its wall labels.

Suppose first that the chamber has sign pair $1$.
Let $I$ and $J$ be the sets of first and second indices occurring in
witnesses of \eqref{inv} for $S$. Make $I$ low and $S\setminus I$
high. Outside $S$ make $J$ high and all other indices low.
Every original minimum stays low and every original maximum stays
high. Both $I,J$ are nonempty. The new witnesses are $I\times J$,
so the sets of their first and second indices are unchanged.

Removing $v\in S$ destroys sign pair $1$ exactly when $I=\{v\}$.
Indeed in that case $v$ is strictly smaller in value than every
remaining member of $S$ and cannot become a new second index.
Otherwise an old witness survives. Dually, adding $v\notin S$
destroys sign pair $1$ exactly when $J=\{v\}$. Thus the same coordinate
flips are available. Flipping $f$ or $h$ leads to sign pair $0$ or $3$,
whose availability is independent of the coefficients.

It remains to consider sign pair $0$.
The coordinate flips are independent of the coefficients. We need
only preserve the availability of sign pairs $1,2$ at $S$. If $S$ is empty,
assign $2s$ indices to each extreme. If only one mixed pair is available,
collapse the bottom two original levels to low and the top two to high.
For instance, if only $1$ occurs among the mixed pairs, every
coefficient on $S$ is at most every coefficient off $S$.
A minimum in $S$ and a maximum outside it still give a strict
inequality after the replacement. The other case is dual. For nonempty proper $S$ at least one mixed pair occurs,
since the coefficients are nonconstant.

If both sign pairs occur and each side has at least two indices, split
each side as evenly as possible between low and high. Both sign pairs remain
available. If one side is a singleton, give it the unique middle value
and split the other side evenly up to rounding between the extremes.
In either case at least $s$ indices attain each extreme, since
$\lfloor |S|/2\rfloor+\lfloor(4s-|S|)/2\rfloor\ge2s-1\ge s$
when both sides have size at least two, and $\lfloor(4s-1)/2\rfloor=2s-1$
in the singleton case. Thus the specified data are preserved in
each case, and Theorem~\ref{levels} gives a lattice.
\end{proof}

\section{Changes of base and the lattice property}\label{change}
Moving the base across a wall reverses one class of edges in the
chamber graph. We use the chambers incident to that wall both to
test whether the change preserves the lattice property and to
compute the change of the M\"obius matrix.

Fix a finite real affine arrangement $\mathcal A$ of distinct
hyperplanes. For bases $B,C$ and any chamber $R$ we have
\[
 \Sep(C,R)=\Sep(B,R)\mathbin{\triangle}\Sep(B,C).
\]
Thus changing the base from $B$ to $C$ reverses precisely the Hasse
edges with labels in $\Sep(B,C)$. The transitive closure of the
resulting diagram gives $P_C$. In the central case $P_{-B}$ is the
dual of $P_B$ on the same chambers, and $R\mapsto -R$ identifies
these two orders.

By Reading's adjacency graph criterion~\cite[Exercise~9.25]{Reading},
$P_B$ and $P_C$ are isomorphic exactly when $B,C$ lie in the same
orbit of the automorphism group of the unlabeled chamber graph.
Indeed an order isomorphism preserves covers and the minimum.
Conversely a graph automorphism carrying $B$ to $C$ preserves
distances, hence the order, even in the affine case.

\subsection{Crossing one wall}\label{crossonesec}
Suppose $C=B^h$ is adjacent to $B$. Split the chambers according
to their signs at $h$, and mark the chambers incident to $H_h$.
\[
\begin{aligned}
 I&=\{R:R_h=B_h\},&\qquad T&=\{R\in I:h\in W(R)\},\\
 J&=\{R:R_h=C_h\},& T'&=\{R\in J:h\in W(R)\}.
\end{aligned}
\]
Their internal orders are unchanged by the crossing. The minima
of $I,J$ are $B,C$, respectively. Flipping $h$ defines an order
isomorphism $\phi:T\to T'$, since it leaves all other signs fixed.
For $x\in I$ and $y\in J$ the cross relations are
\begin{equation}\label{cross}
 x\le_B y\quad\Longleftrightarrow\quad
 \text{there is }t\in T\text{ with }x\le_I t,\quad \phi(t)\le_J y .
\end{equation}
A saturated chain from $x$ to $y$ crosses $h$ exactly once.
Conversely the edge $t\lessdot_B\phi(t)$ joins the two chains.

For any real affine arrangement, sending a chamber of $T$ or $T'$
to its facet on $H_h$ identifies each of these orders with the
region order of $\mathcal A^{H_h}$ based at the common facet of
$B,C$. Indeed, each proper trace contributes a whole block of
labels to a separation set, and hyperplanes disjoint from $H_h$
have constant signs there.

\begin{thm}[Adjacent bases in affine arrangements]\label{affadjacent}
Both $P_B$ and $P_C$ are lattices if and only if $I$ and $J$ are
lattices and $T\subseteq I$, $T'\subseteq J$ are sublattices
containing the respective greatest elements.
\end{thm}
\begin{proof}
In $P_B$ the set $J$ is the principal filter of $C$, and in $P_C$
the set $I$ is the principal filter of $B$. Thus if both orders
are lattices, so are $I$ and $J$.

For $x\in I$, whenever $g(x)=x\vee_B C$ exists, it is the least
member of $J$ above $x$. A witness $t$ in~\eqref{cross} for
$x\le_B g(x)$ satisfies $g(x)\le_J\phi(t)\le_J g(x)$.
For every $u\in T$ above $x$ we have $g(x)\le_J\phi(u)$.
Hence $t$ is the least member $c(x)$ of $T$ above $x$ and
$g(x)=\phi(c(x))$.

Assume from now on that $I,J$ are lattices. We prove the following
criterion for $P_B$ alone. It is a lattice if and only if $T$ is
closed under meets in $I$ and contains its top, and $T'$ is closed
under joins in $J$.

If $P_B$ is a lattice, $c(x)$ exists for every $x\in I$. Taking
$x$ to be the top of $I$ or the meet of two members of $T$ gives
the conditions on $T$. Both halves inherit joins from $P_B$.
Indeed $J$ is a filter, and the join of $x,x'\in I$ in $P_B$
lies below $x\vee_I x'$ in the ideal $I$. By associativity,
$g(x\vee_I x')=g(x)\vee_J g(x')$. Since $c$ fixes $T$, we have
$g(I)=T'$, proving join closure.

Conversely, the conditions on $T$ give $c(x)$ for all $x\in I$
by taking the meet of the members of $T$ above $x$. The pairs
$x,x'$ and $c(x),c(x')$ have the same upper bounds in $T$,
so $c(x\vee_I x')$ is the join of $c(x),c(x')$ in $T$.
Since $\phi$ is an isomorphism and $T'$ is join-closed in $J$,
$g=\phi c$ preserves joins into $J$. By~\eqref{cross},
$x\le_B y$ if and only if $g(x)\le_J y$ for $x\in I$, $y\in J$.
Thus $x\vee_I x'$ lies below every common upper bound in $J$
and is the ambient join. A mixed join is $g(x)\vee_J y$, and
joins in $J$ remain unchanged. The finite order $P_B$ has all
joins and a minimum, hence also all meets.

Applying the claim to both $B$ and $C$ proves the theorem.
\end{proof}

In a central arrangement $I=[B,-C]_B$ and $J=[C,-B]_B$.
Antipodes give an order anti-isomorphism $I\to J$ taking $T$
onto $T'$. Both endpoints of $I$ belong to $T$. This symmetry
gives separate tests for the two base orders using a single half.

\begin{thm}[Adjacent bases in central arrangements]\label{adjacent}
Assume centrality. With meets and joins taken in $I$, one has
\begin{align*}
 P_B\text{ is a lattice}
 &\ \Longleftrightarrow\
 I\text{ is a lattice and }T\text{ is closed under meets},\\
 P_C\text{ is a lattice}
 &\ \Longleftrightarrow\
 I\text{ is a lattice and }T\text{ is closed under joins}.
\end{align*}
Consequently both orders are lattices exactly when $I$ is a lattice
and $T$ is a sublattice of $I$.
\end{thm}
\begin{proof}
Both halves are intervals in either order. By antipodal duality,
$I$ is a lattice if and only if $J$ is. In that case $T$ and $T'$
contain the respective tops, and meet closure of $T$ in $I$ is
equivalent to join closure of $T'$ in $J$. The criterion for $P_B$
in the proof of Theorem~\ref{affadjacent} gives the first equivalence.
Interchanging $B,C$ and applying duality again gives the second.
\end{proof}

In the central case, if $P_B$ is a lattice, then $T$ is meet-closed
and contains the top of $I$, so the restriction is a lattice.
By Theorem~\ref{adjacent}, crossing the wall then preserves the
lattice property exactly when $T$ is also join-closed in $I$.

\subsection{The difference of the two matrices}
Write $F$ for the common facet of $B,C$ on $H=H_h$. The same
identification of $T$ and $T'$ with the chambers of $\mathcal A^H$
gives a formula for the change of the M\"obius matrix. With $R\in T$
paired with $R^h\in T'$, the face expansion~\eqref{omface} gives
\begin{equation}\label{restrictionblock}
 (N_B)_{R,U^h}=(N_C)_{R^h,U}=-\bigl(Z_T^{-1}\bigr)_{R,U}
                      \qquad(R,U\in T).
\end{equation}
Indeed, the only faces contributing to either off-diagonal block
are those contained in $H$. Their endpoints lift the endpoints in
the restriction to opposite sides of $H$, and their codimensions
increase by one. This accounts for the minus sign and all nonzero
entries in these blocks. The two diagonal blocks are unchanged.
Since $Z_T^{-1}$ is invertible and the two off-diagonal blocks
of the difference have disjoint row and column sets,
\begin{equation}\label{wallrank}
          \operatorname{rank}(N_C-N_B)=2|T|=2|\TT(\mathcal A^H)|.
\end{equation}

Theorem~\ref{wallfactor} compares the traces of $A_C^k$ and $A_B^k$.
We now take powers of the difference
$\Delta=A_C-A_B=(N_C-N_B)V(x)$.
Write $v=|\TT|$, $m=|T|$ and put
\[
 y_L=x^{E_L^H}\quad(L\in\mathcal A^H),\qquad
 A_H=Z_T^{-1}V_{\mathcal A^H}(y).
\]

\begin{thm}\label{walljump}
For adjacent bases $B,C$ with common facet $F$, the traces of powers
of $\Delta$ reduce to M\"obius traces on the wall $H$.
\begin{align}
 \det(zI_v-\Delta)
   &=z^{v-2m}\det\bigl(z^2I_m-(x_h^2-1)A_H^2\bigr),\label{wallchar}\\
 \operatorname{tr}(\Delta^{2\ell-1})&=0,\qquad
 \operatorname{tr}(\Delta^{2\ell})=2(x_h^2-1)^\ell\mathfrak M_{2\ell}^F(\mathcal A^H,y)
 \quad(\ell\ge1).\label{wallmoments}
\end{align}
\end{thm}
\begin{proof}
Let the columns of $E_+,E_-$ be the coordinate vectors of the
lifts of the restriction chambers to the $B$ and $C$ sides,
respectively, in the same order. Put $K=Z_T^{-1}$ and
$W=V_{\mathcal A^H}(y)$, so $A_H=KW$. By~\eqref{restrictionblock},
\[
 N_C-N_B=E_+KE_-^{\mathsf T}-E_-KE_+^{\mathsf T}.
\]
Set $E_*=(E_+\ E_-)$ and
$D=\left(\begin{smallmatrix}0&K\\-K&0\end{smallmatrix}\right)$.
Hyperplanes disjoint from $H$ have the same sign on all lifts.
Each proper trace separates two restriction regions exactly when
every label in its block separates their lifts. Hence
\[
 E_*^{\mathsf T}VE_*=
 \begin{pmatrix}W&x_hW\\x_hW&W\end{pmatrix}.
\]
Since $\Delta=E_*DE_*^{\mathsf T}V$, listing the coordinates of $E_*$
first makes $\Delta$ block upper triangular. The last $v-2m$ rows vanish
and the leading diagonal block is
\[
 DE_*^{\mathsf T}VE_*=
 \begin{pmatrix}x_h&1\\-1&-x_h\end{pmatrix}\otimes A_H .
\]
The $2\times2$ factor has trace zero and squares to $(x_h^2-1)I_2$,
which gives~\eqref{wallmoments}. The four blocks of
$zI_{2m}-DE_*^{\mathsf T}VE_*$ are polynomials in $A_H$ and hence
commute. The block determinant formula~\cite[Theorem~1]{Silvester}
gives~\eqref{wallchar}, with the factor $z^{v-2m}$ from the
remaining coordinates. No invertibility of $V$ is needed.
\end{proof}

Expanding $\operatorname{tr}((A_C-A_B)^2)$
in~\eqref{wallmoments} and using Theorem~\ref{wallfactor} yields
\[
 \operatorname{tr}(A_BA_C)
      =\mathfrak M_2(\mathcal A,x)-(x_h^2-1)\mathfrak M_2(\mathcal A^H,y).
\]

\subsection{The set of lattice bases}
Let $G$ be the chamber graph and put
$\mathcal B_{\rm lat}=\{B\in\TT:P_B\text{ is a lattice}\}$.
To test all bases at once, work in the cone of $\mathcal A$ with
$\widehat E=E\cup\{g\}$. For each chamber $R$ and pair of walls
$a,b\in W(R)$ whose lifted facets do not meet in a ridge, form
\[
 \mathcal J_R(a,b)=\{J\subseteq\widehat E\setminus\ab:
  [\ab\mid J]_{\widehat R}\text{ is a circuit of the cone}\}.
\]
By Theorem~\ref{mainlocal}(iii), $B\in\mathcal B_{\rm lat}$ exactly
when $-B$ is an affine chamber and for every such triple $(R,a,b)$,
with $D=\Sep(B,R)\cup\{g\}$,
\begin{equation}\label{allbases}
 D\cap\ab\ne\varnothing
 \quad\text{or}\quad
 J\setminus D=\{c\}\text{ for some }J\in\mathcal J_R(a,b)
                      \text{ and }c\in W(R).
\end{equation}
Indeed the first alternative says that the walls are not both
upward. Otherwise $D$ is the fixed set above $\widehat R$ in the
lifted interval, and the second alternative gives exactly the
circuit in Theorem~\ref{om} with $I=J\cap D$.
By the support assertion of that theorem, condition~\eqref{allbases}
at this pair is unchanged on crossing a base wall whose lift misses the
relative interior of the common face.

When the first trace is real stable we can describe the graph of
all lattice bases. Write $Q_s$ for the graph of the $s$-cube.

\begin{cor}\label{stablebases}
Suppose the first trace is real stable. Let $n_1,\ldots,n_r$
be the parallel class sizes and $s=\#\{i:n_i=1\}$. Then
\[
 |\mathcal B_{\rm lat}|=2^r,\qquad
 G[\mathcal B_{\rm lat}]\simeq\bigsqcup_{j=1}^{2^{r-s}}Q_s.
\]
This graph is connected exactly when all the normals are independent.
\end{cor}
\begin{proof}
By Theorem~\ref{mainstable} the chamber graph is a product of
$r$ paths, and a lattice base chooses one of the two endpoints
in each path. This gives the count.
Between endpoint tuples an edge changes just one choice,
in a factor with $n_i=1$. Fixing the other $r-s$ choices gives
one cube. Connectivity means $s=r$, which here is equivalent to
independence of all the normals.
\end{proof}

Isolated lattice bases also occur in central arrangements with a
connected normal matroid, even for a single circuit.

\begin{prop}\label{onebase}
Consider the $n$ coordinate hyperplanes restricted to
$\sum_{i=1}^n x_i=0$, with $n\ge4$. There are exactly $2n$ lattice
bases, all isolated in the induced graph. The number of isomorphism
types of region orders is $\lfloor n/2\rfloor$.
\end{prop}
\begin{proof}
A region is specified by a nonempty proper negative set $A$.
For this base the separation sets form the Boolean lattice with
$A$ and $A^c$ removed. By the argument of Section~\ref{deletion},
this order is a lattice exactly when $A$ or $A^c$ is a singleton.
These $2n$ choices are pairwise nonadjacent for $n\ge4$.
The rank polynomial is
$(1+t)^n-t^{|A|}-t^{n-|A|}$. It distinguishes the unordered sizes,
and permutations and antipodes identify all bases with the same
unordered sizes.
\end{proof}

\subsection{Hyperpolygonal arrangements}\label{hyperfam}
Bj\"orner, Edelman and Ziegler~\cite[p.~277]{BEZ} discuss whether
the existence of a lattice base for supersolvable arrangements
extends to free arrangements. For the full arrangement in rank
five, the research preview~\cite[Theorem~1 and Section~4]{Hpreview}
gives a counterexample by producing a rank-three localization
with a quadrilateral section. We extend this construction to every
higher rank and allow arbitrary deletions of coordinate hyperplanes.

For $n\ge1$ let $\mathcal S_n$ consist of the distinct hyperplanes
$\sum_{i=1}^n\epsilon_i x_i=0$, $\epsilon_i\in\{1,-1\}$.
For $J\subseteq[n]$ put
\[
     \mathcal H_n(J)=\mathcal S_n\cup\{x_j=0:j\in J\}.
\]
For $n\ge6$, Giordani, M\"ucksch, R\"ohrle and
Schmitt~\cite[Lemma~3.3]{GMRS} constructed a generic rank-three
localization of the full hyperpolygonal arrangement
$\mathcal H_n([n])$. Here we choose the localization according
to the base so that the induced chamber has four walls.

\begin{thm}\label{hypernon}
If $n\ge5$, every base of $\mathcal H_n(J)$ has a rank-three
localization whose induced base has four walls. In particular no
base gives a lattice. For the full hyperpolygonal arrangement all
bases give lattices when $n\le4$ and none does when $n\ge5$.
\end{thm}
\begin{proof}
Choose a point $b$ in the base chamber with nonzero coordinates and
distinct absolute values. A signed permutation preserves the family
while possibly changing $J$. Thus take $b_1>\cdots>b_n>0$. Put
\[
 p=\sum_{i=1}^{n-4}x_i,\qquad
 q=x_{n-3}-x_{n-2},\qquad s=x_{n-1}-x_n .
\]
The four forms $p\pm q\pm s$ are positive at $b$, since
$q(b)+s(b)<b_{n-3}<p(b)$. They span the annihilator of the
codimension-three flat $X=\ker p\cap\ker q\cap\ker s$.
Any form in this span is constant in its coefficients on the
first block and has opposite coefficients in each remaining pair.
Thus, up to sign, the four displayed forms are all the sign forms
in the span. The only possible extra hyperplane through $X$ is
$p=0$, occurring if $n=5$ and $1\in J$.

In the quotient by $X$ the induced base is the cone
$p>|q|+|s|$. Its section at $p=1$ is an open quadrilateral.
In particular this rank-three base is not simplicial, even when
$p=0$ is present. A lattice base would induce a simplicial base
in every localization~\cite[Proposition~4.6]{DHMP}, a contradiction.

For $n\le4$ the full hyperpolygonal arrangement is simplicial by
\cite[Theorem~1.2(v)]{GMRS}, so all bases give lattices by
\cite[Theorem~3.4]{BEZ}.
\end{proof}

Edelman and Reiner~\cite{ERfree} proved that $\mathcal H_5([5])$
is free. For $n\ge6$ the full arrangement is no longer free
\cite[Theorem~1.2(iv)]{GMRS}.

\subsection{Triangles with a common edge}
For two triangles sharing an edge, Bj\"orner, Edelman and Ziegler
\cite[Example~4.7 and Figure~4.2]{BEZ} exhibited two nonisomorphic
region lattices with the same rank polynomial. These are the types
$0$ and $1$ below for $m=2$. We classify all bases for any number
of triangles sharing the edge.

\begin{thm}\label{book}
Let $m\ge2$. Take the hyperplanes
\[
 x_1=x_2,\qquad x_1=x_j,\quad x_2=x_j\qquad(3\le j\le m+2).
\]
Let $k$ be the number of coordinates $x_j$, $j\ge3$, strictly
between $x_1$ and $x_2$ in the base. There are $m+1$ isomorphism
types of orders, indexed by $k$, and the rank polynomial is
\begin{equation}\label{bookrank}
 (1+t+t^2)^{m-k}\big((1+2t)^k+t(2t+t^2)^k\big).
\end{equation}
The lattice bases are exactly those with $k\le1$. They number
$2^m(m+2)$ and induce a connected graph. The semidistributive
lattices are exactly the orders of type zero.
\end{thm}
\begin{proof}
For each order of the first two coordinates, the other coordinates
independently choose one of the three positions left, middle or
right. Permuting them, interchanging the first two, and reflecting
any one of the others by $x_j\mapsto x_1+x_2-x_j$ preserve the
arrangement. These symmetries are transitive for fixed $k$.
A coordinate initially outside the middle contributes $1+t+t^2$
in either order of the first two coordinates. A middle coordinate
contributes $1+2t$ if the order is preserved, and $2t+t^2$ if
it is reversed. The reversal itself contributes $t$, proving
\eqref{bookrank}.

Each middle coordinate contributes two walls, and every other
coordinate $x_j$ with $j\ge3$ contributes one. The hyperplane
$x_1=x_2$ is a wall exactly when $k=0$. Thus the number of walls is
$m+k+\mathbf1_{\{k=0\}}$, which separates all types except $0$
and $1$. Every neighbor of a base of type $0$ has $m+1$ walls.
A base of type $1$ has a neighbor of type $2$ with $m+2$ walls.
No graph automorphism interchanges the two types, even though
their rank polynomials agree.

Orient each edge from the smaller to the larger coordinate in the
base, taking $x_1<x_2$ by symmetry. The region order is the
acyclic reorientation poset. By Pilaud's criterion~\cite[Theorem~1]{Pilaud},
it is a lattice exactly when the transitive reduction of every
induced subgraph is a forest. A subgraph missing $1$ or $2$ is
already a forest. With both present, each outside vertex is a leaf
after reduction, and the middle vertices give parallel paths of
length two from $1$ to $2$. They replace the edge $12$ whenever
at least one is present. The criterion is therefore $k\le1$.

For either order of the first two coordinates there are $2^m$
bases of type zero and $m2^{m-1}$ of type one. On each side, moving
a single coordinate between the two extremes via the middle
subdivides each edge of an $m$-cube once. The two subdivided cubes
are joined by matching edges between the corresponding type-zero
bases. This proves the count and connectivity.

For $k\le1$ semidistributivity is equivalent to the orientation
being filled~\cite[Theorem~3]{Pilaud}. This means that any directed
path whose endpoints are adjacent spans a clique. For $k=0$ such
a path involves at most one vertex outside $\{1,2\}$. For $k=1$,
choose a middle vertex and an outside vertex, possible since $m\ge2$.
Together with $1,2$ they form a directed path in coordinate order
whose endpoints are adjacent but whose two chosen vertices are not.
\end{proof}

\subsection{Two successive wall crossings}\label{fivebases}
Take $m=2$ in Theorem~\ref{book}. Label the five hyperplanes
$H_{ij}=\{x_i=x_j\}$ in the order $12,13,23,14,24$, using $+$
for $x_i<x_j$. Each word $ijkl$ denotes the chamber containing
$x_i<x_j<x_k<x_l$. Since $H_{34}$ is absent, some chambers admit
two words. Choose the lexicographically first. Crossing $H_{23}$
and then $H_{24}$ gives
\[
 B_0=1234,\qquad B_1=1324,\qquad B_2=1342.
\]
These represent the three types. The first two give the
nonisomorphic lattices of~\cite[Example~4.7]{BEZ}. They already
differ in their interval counts, although their rank sizes agree.
\begin{center}
\begin{tabular}{@{}ccrrrr@{}}
\toprule
 $B$ & Rank sizes & Intervals & Maximal chains & Nonzero $\mu$ & Lattice\\
\midrule
 $1234$ & $1,3,5,5,3,1$ & 97 & 14 & 59 & Yes\\
 $1324$ & $1,3,5,5,3,1$ & 95 & 12 & 59 & Yes\\
 $1342$ & $1,4,4,4,4,1$ & 99 & 16 & 59 & No\\
\bottomrule
\end{tabular}
\end{center}
To obtain the table, compare the separation sets of the $18$
distinct sign vectors and count maximal chains recursively over
lower covers. The $59$ common intervals correspond to $18$ chambers,
$28$ facets, $12$ codimension-two faces and the common intersection.
For instance the six chambers incident to $K=(0,0,0,+,+)$ form
$[1234,3214]$ at $B_0$ and $[1324,2314]$ at $B_1,B_2$.

At $B_1$ the identities
\[
 2314\vee2413=2314\vee3241=2341,\qquad 2413\wedge3241=1324,
\]
witness the failure of join semidistributivity.
To see why the second crossing destroys the lattice property, take
$B=B_1$, $C=B_2$ and $H=H_{24}$ in Theorem~\ref{adjacent}. The
diagram shows $I$, with the six members of $T$ in heavy outlines.
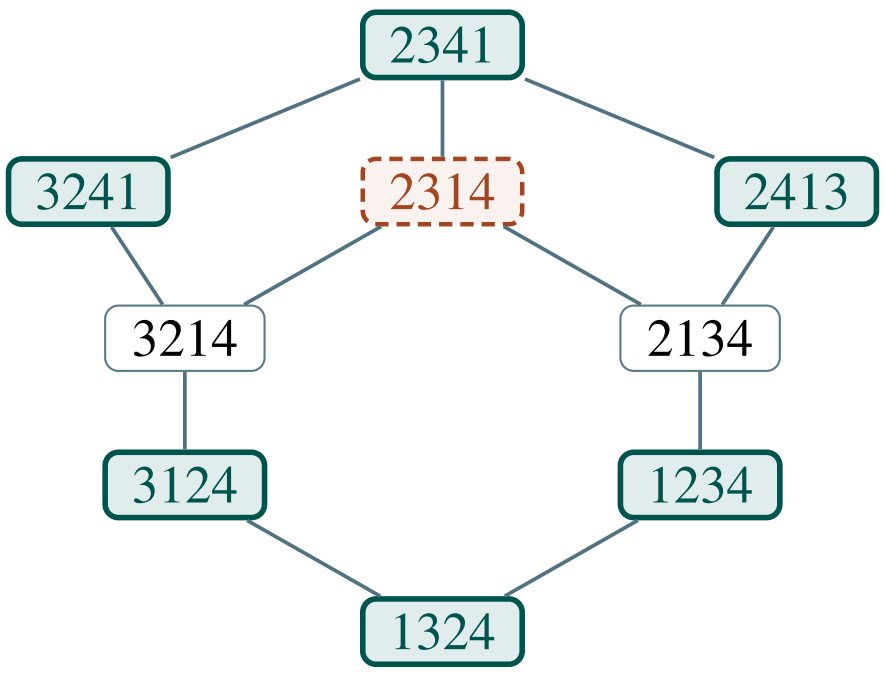
\begin{center}
\begin{minipage}[c]{.49\linewidth}
\centering
\begin{tikzpicture}[x=1.42cm,y=0.97cm,
 chamber/.style={draw=ink!70,fill=white,rounded corners=2.5pt,inner xsep=5pt,inner ysep=2.7pt,font=\small},
 wall/.style={chamber,draw=teal!80!black,fill=teal!12,text=teal!80!black,line width=1.05pt},
 off/.style={chamber,draw=rust,text=rust,fill=rust!7,line width=.85pt,dash pattern=on 2.5pt off 1.5pt},
 line/.style={draw=ink!75,line width=.7pt}]
 \node[wall] (a) at (0,0) {$1324$};
 \node[wall] (b) at (-1.2,1) {$3124$};
 \node[wall] (c) at (1.2,1) {$1234$};
 \node[chamber] (d) at (-1.2,2) {$3214$};
 \node[chamber] (e) at (1.2,2) {$2134$};
 \node[wall] (f) at (-1.65,3) {$3241$};
 \node[off] (g) at (0,3) {$2314$};
 \node[wall] (h) at (1.65,3) {$2413$};
 \node[wall] (j) at (0,4) {$2341$};
 \draw[line] (a)--(b) (a)--(c) (b)--(d) (c)--(e)
  (d)--(f) (d)--(g) (e)--(g) (e)--(h)
  (f)--(j) (g)--(j) (h)--(j);
\end{tikzpicture}
\end{minipage}\hfill
\begin{minipage}[c]{.48\linewidth}
The join of the two atoms in $I$ is
\[
 3124\vee_I 1234=\textcolor{rust}{2314}\notin T .
\]
In $T$ their join is $2341$.
Thus $T$ is a lattice and is closed under
meets in $I$, yet it fails join closure there.
By Theorem~\ref{adjacent}, the change to $1342$
destroys the lattice property.
\end{minipage}
\end{center}

\subsection{Base dependence at equal weights}
The multivariate traces of each order $k\ge3$ distinguish the three
bases by Corollary~\ref{componentbase}. A single coefficient still
separates them when all variables are equal.

\begin{thm}\label{tracepowers}
For the three bases of Section~\ref{fivebases}, $i=0,1$ and $k\ge1$,
\begin{equation}\label{tracegap}
 [t^4]\big(\mathfrak M_{k}^{B_{i+1}}(\mathcal A,t\mathbf1)-\mathfrak M_{k}^{B_i}(\mathcal A,t\mathbf1)\big)
              =4k\binom{k+2}{5}.
\end{equation}
For $k\ge3$ the coefficient of $t^4$ in the diagonal trace distinguishes
all three base orbits, including the adjacent lattice bases $B_0,B_1$
with the same rank polynomial $(1+t)(1+t+t^2)^2$.
Consequently, the only orders $k$ for which the trace is
base-independent for every affine arrangement are $1$ and $2$,
even on the diagonal and even for central arrangements.
\end{thm}
\begin{proof}
Theorems~\ref{threeforms} and~\ref{secondtrace} cover the first two
powers. We give an exact finite computation for the other direction
and explain why its length is independent of $k$.

Write $A_B(t\mathbf1)=I+L(t)$ and $a_j(B)=[t^4]\operatorname{tr}(L(t)^j)$.
A constant entry of $L$ can be nonzero only at a strict increase in
rank, since $L(0)=N_B-I$. An entry of degree $s>0$ from $P$ to $Q$
can be nonzero only if some $Y\ge_B P$ satisfies $d(Y,Q)=s$.
Consequently $\rk_{P_B}(Q)-\rk_{P_B}(P)\ge-s$. In a closed walk
of total degree four there are at most four positive-degree steps
and at most four constant steps, since each constant step raises
the rank. Thus $a_j(B)=0$ for $j>8$.

We compute the eight coefficients by a finite recurrence. In the
label order of Section~\ref{fivebases}, encode a region by the sum
of the weights $1,2,4,8,16$ on comparisons $x_i>x_j$.
The full list, obtained by taking all
coordinate orders and ignoring the comparison $34$, is
\[
 \mathcal D=\{0,1,3,4,6,7,9,11,15,16,20,22,24,25,27,28,30,31\}.
\]
The three bases correspond to $0,4,20$. Identify each integer with the support
of its binary expansion. For each base $b$, compute the rows
$U_s(a,c)$ in decreasing order of $d(a,b)=|a\mathbin{\triangle}b|$,
for $0\le s\le4$, by
\begin{align*}
 U_s(a,c)&=\mathbf1_{\{|a\mathbin{\triangle}c|=s\}}
  -\sum_{v:\,a\triangle b\subsetneq v\triangle b}U_s(v,c),\\
 L_s&=U_s-\mathbf1_{\{s=0\}}I,\qquad
 P_{0,s}=\mathbf1_{\{s=0\}}I,\qquad
 P_{j,s}=\sum_{u=0}^{s}P_{j-1,s-u}L_u .
\end{align*}
The first line solves $Z_BU_s=[t^s]V(t\mathbf1)$ and the last
recurrence multiplies polynomials modulo $t^5$. For
each base we have $a_j(B)=\operatorname{tr}(P_{j,4})$. Subtracting
across each wall gives, for $i=0,1$,
\[
 \bigl(a_j(B_{i+1})-a_j(B_i)\bigr)_{j=1}^{8}
     =12(0,0,1,4,5,2,0,0).
\]
Expanding $(I+L)^k$ now gives
\[
 12\left(\binom{k}{3}+4\binom{k}{4}
                +5\binom{k}{5}+2\binom{k}{6}\right)
         =4k\binom{k+2}{5}.
\]
The gap in~\eqref{tracegap} is positive for $k\ge3$. Theorem~\ref{book}
and~\eqref{bookrank} give the lattice and rank claims for $B_0,B_1$.
\end{proof}

\tocgroup{Facial orders and lattice quotients}

\section{Recovering faces from traces and interval families}\label{common}

Theorem~\ref{universalinterval} identifies the intervals common to
all region orders with the sets $\TT_F$ of chambers incident to a
face $F$. We compare three ways of recovering them. The first
trace counts them by their varying labels, the second recovers
their incidence relations, and a suitable family of bases lets us
recognize them by intersecting interval families.

\subsection{Face counts and incidence}
If $d=\dim V$ and $f_j$ counts the $j$-dimensional faces, then
\begin{equation}\label{facecount}
 \sum_{R\le_B Q}|\mu_B(R,Q)|\,z^{\rk_M \Sep(R,Q)}
       =\sum_{k=0}^d f_{d-k}z^k .
\end{equation}
Indeed $\Sep(a_B(F),b_B(F))=F^0$ and $\rk_M F^0=\operatorname{codim}F$.
Thus the exponent counts codimension even when the interval length
$|F^0|$ is larger.

\begin{cor}\label{facefromtrace}
Let $\mathcal A$ be real affine. For each $D\subseteq E$ the
number of common intervals whose varying labels are exactly $D$ is
\[
                \big|[x^D]\mathfrak M_1(\mathcal A,x)\big|.
\]
The labeled second trace, the chamber graph with its edges labeled
by separating hyperplanes, and the face poset with each face
labeled by its zero set determine one another up to isomorphism.
The reconstruction records codimensions and requires no ambient
dimension.
\end{cor}
\begin{proof}
The count follows from~\eqref{flatpoly} and
Theorem~\ref{universalinterval}, since all faces with the same
zero set have the same codimension. By Theorem~\ref{affrecover}
the second trace gives the chamber signs up to reorientation.
Choose any base, order chambers by their separation sets and invert
the zeta matrix. The intervals with nonzero entries, ordered by
reverse inclusion and labeled by the separating sets of their
endpoints, give the required poset by Theorem~\ref{universalinterval}.

Conversely the chambers are the maximal elements of the face
poset. Each facet gives an edge joining its two incident chambers,
labeled by the unique zero sign of the facet. Recover the chamber
signs along paths as in Section~\ref{prelim} and apply
Theorem~\ref{mainrec}. For an unlabeled graph,~\eqref{edgeclass}
recovers the edge classes up to permutation.
\end{proof}

For the three lines in Example~\ref{penciltest}, the absolute
coefficients of the first trace count six singleton intervals,
two adjacent pairs per line and the full chamber set. Thus the six
region orders have $6+3\cdot2+1=13$ common intervals.
For four labeled lines in a pencil, changing their cyclic order
can change the labeled face poset without affecting the first
trace. Conversely, the face poset alone does not specify a base.
The face poset in Proposition~\ref{onebase} admits bases both with
and without the lattice property.

\subsection{How many bases suffice?}
One base with its M\"obius function suffices to recover the family
of sets $\TT_F$. Suppose instead that we can only intersect families
of intervals. Let $\tau(\mathcal A)$ be the minimum size of a
nonempty set of bases $\mathcal D$ for which
\[
 \bigcap_{B\in\mathcal D}\operatorname{Int}(P_B)
    =\{\TT_F:F\in\mathcal F\}.
\]
\begin{prop}\label{testbases}
For the central single-circuit arrangement of Proposition~\ref{onebase},
$\tau(\mathcal A)=n$. A set of bases suffices if and only if it
meets every antipodal pair of lattice bases.

For any real affine arrangement with $E\ne\varnothing$, let $D$ run over
the variable sets of the irreducible factors of $\mathfrak M_1$. Then
\[
                     \tau(\mathcal A)=\max_D\tau(\mathcal A|D).
\]
If only lattice bases may be used, the same maximum formula holds,
with value $\infty$ when no such family suffices. This restricted
minimum is infinite for every noncentral arrangement.
\end{prop}
\begin{proof}
We use the endpoint criterion in the proof of
Theorem~\ref{universalinterval}. For the single circuit the only
missing sign vectors are the all-positive and all-negative vectors.
Fix a label $e$ and take all chambers positive there. Every other
sign varies. The family is not facial, since a vector supported only
on $e$ cannot lie in $\sum_i x_i=0$. For a base $B$ its proposed
endpoints have positive sign at $e$ and agree with $B$ and $-B$
respectively elsewhere. Thus an endpoint is missing exactly when
$B$ is constant on $E\setminus\{e\}$. To exclude this family we
must select one of the two bases exceptional only at $e$. Varying
$e$ gives $n$ disjoint pairs.

Conversely, suppose the selected bases meet all these pairs and
$\mathcal S$ is an interval for each of them. Let $X$ record its
common signs, with zeros elsewhere. If $X$ has both positive and
negative entries, balancing the two sums realizes it as a face.
The zero vector is also a face sign vector. Otherwise
take a nonzero coordinate $e$ of $X$. A selected base exceptional
only at $e$ is constant on $X^0$. One of the two proposed endpoints
would have constant sign everywhere, a contradiction.
Hence $X$ is a face, and the endpoint criterion gives
$\mathcal S=\TT_X$.

By Theorem~\ref{traceproduct}, bases, intervals and incident chamber
sets all decompose as products over the factors. A family suffices
exactly when its projection to each factor suffices. Indeed, lift a
set that is an interval at all projected bases but is not facial
to the product by taking singletons elsewhere. Conversely, project
a common interval to each factor and take the product of the
recovered faces. For the upper bound repeat bases in shorter lists
until all lengths agree, then pair the entries. The same argument
applies to lattice bases by Corollary~\ref{latticeinput}.

At every lattice base the full chamber set is an interval. If
a family of such bases suffices, this set is $\TT_F$ for a face
$F$. Since every hyperplane has chambers on both sides, $F$ has
all signs zero and the arrangement is central.
\end{proof}

\section{Region orders on restrictions}\label{based}
We next compare the orders on two restrictions, one obtained from
the other by passing to a smaller face. There are two embeddings,
according to how we fill the additional zero signs.

For a face $F$ of a real affine arrangement put
$X_F=\operatorname{aff}F$. The chambers of $\mathcal A^{X_F}$ are
\[
             \mathcal C_F=\{U\in\mathcal F:U^0=F^0\}.
\]
Denote their region order based at $F$ by $Q_F$. We retain the
original labels. Crossing a restricted hyperplane reverses an entire
block of signs, and hyperplanes disjoint from $X_F$ have constant
sign there. Thus inclusion of $\Sep(F,U)$ computes the order.
For $F\preceq G$ the maps $U\mapsto U\circ G$ and
$U\mapsto U\circ(-G)$ embed $Q_F$ in $Q_G$. When $Q_G$ is a
meet-semilattice the first preserves meets and the second preserves
existing joins (Theorem~\ref{heredity}).

\subsection{Restriction to a common face}
We order the based restrictions by $Q_F\sqsubseteq Q_G$ when
$F\preceq G$, retaining the embedded faces as part of the data.
This distinction matters even for a Boolean arrangement. All
chamber orders are isomorphic, while opposite chambers have only
the lineality face below both. In the noncentral case adjoin a
least element $\bot$ for disjoint closures.

\begin{thm}\label{facemeet}
The based restrictions form a meet-semilattice. For any faces
$F,G$ with $\overline F\cap\overline G\ne\varnothing$,
\[
       Q_F\wedge_{\rm res} Q_G=Q_K,\qquad
       K=\operatorname{relint}(\overline F\cap\overline G).
\]
Otherwise the meet is $\bot$. Every $Q_F$ is a meet of two chamber orders.

For $F\preceq G$, the maps
\[
 j^+_{FG}(U)=U\circ G,\qquad j^-_{FG}(U)=U\circ(-G)
\]
are order embeddings $Q_F\to Q_G$. For $F\preceq G\preceq H$
and $\varepsilon\in\{+,-\}$ they satisfy
\[
 j^\varepsilon_{GH}\circ j^\varepsilon_{FG}=j^\varepsilon_{FH}.
\]
\end{thm}
\begin{proof}
A nonempty intersection of two closed faces is a common closed face,
giving the meet formula. For any chamber $B$, the chambers $F\circ B$
and $F\circ(-B)$ differ exactly on $F^0$. The intersection of their
closures imposes equality on those labels and the weak inequalities
of $F$ elsewhere. Hence it is precisely $\overline F$.

For $F\preceq G$ take $u\in U$, $f\in F$ and $v\in G$. The points
$u\pm\delta(v-f)$ realize the two lifts for small
$\delta>0$. Indeed, on $F^0$ their signs are those of $\pm G$,
and all other signs agree with $U$. The positive lift has separation
set $\Sep(F,U)$ relative to $G$. The negative lift adds the fixed
disjoint set $F^0\setminus G^0$. This proves both embeddings.
Successive fillings agree with the direct lift since $H$ agrees with
$G$ wherever $G$ is nonzero.
\end{proof}

\subsection{Intersections of orders}
For central arrangements one can express this comparison in terms
of signed separation sets. Let
\[
 \mathcal I(F)=
 \big\{\{(e,F_e):e\in\Sep(F,U)\}:U\in\mathcal C_F\big\}.
\]
Then $F\preceq G$ if and only if $\mathcal I(F)\subseteq\mathcal I(G)$.
The forward direction uses $j^+_{FG}$, and the entry for $-F$
gives all the nonzero signs of $F$, proving the reverse direction.
Thus $\mathcal I(K)$ is the largest such family in
$\mathcal I(F)\cap\mathcal I(G)$. For adjacent chambers $F,G$ the
intersection is exactly $\mathcal I(K)$. Indeed, a common signed
separation set omits the separating wall. Its two realizing chambers
differ only on that wall and hence share a facet in the restriction.

For a common face of higher codimension, equality may fail. Take $B=1324$
in the arrangement of Section~\ref{fivebases} and let
$F=(+,+,0,+,+)$, $G=(+,0,-,+,+)$. These facets of $B$ share
$K=(0,0,0,+,+)$. Completing signs gives
\[
 \operatorname{im} j^+_{FB}\cap\operatorname{im} j^+_{GB}
 =\{1324,1342,4132\},\qquad
 \operatorname{im} j^+_{KB}=\{1324,4132\}.
\]
The extra chamber $1342$ witnesses
$\mathcal I(K)\subsetneq\mathcal I(F)\cap\mathcal I(G)$.
Its closure satisfies $x_1\le x_4\le x_2$, so imposing
$x_1=x_2=x_3$ forces all four coordinates to agree. Hence the
closure contains neither $K$ nor $-K$. The three-element intersection
cannot itself be a based restriction, since the chambers of any
nonempty central arrangement occur in antipodal pairs.

For arbitrary affine arrangements consider instead the relation $\Pi_s$ on the
original chambers given by
\[
 R\,\Pi_s\,U\quad\Longleftrightarrow\quad
 R_e=s_e\text{ for every }e\in \Sep(R,U)
 \qquad(s\in\{0,+,-\}^E).
\]
This is a partial order. Nonzero signs prescribe directions of
change, and zero signs forbid a change. Write $s\sqcap t$ for the
common nonzero signs, with zeros elsewhere. We have
\begin{equation}\label{relintersection}
 \Pi_F=\bigcap_{B\in\TT_F}\le_B,\quad
 \Pi_s\cap\Pi_t=\Pi_{s\sqcap t},\quad
 \Pi_s\subseteq\Pi_t\ \Longleftrightarrow\
 s_e=t_e\text{ whenever }s_e\ne0 .
\end{equation}
The first equality uses the opposite completions of $F$. For the
last equivalence the oriented comparison of a pair adjacent across
$H_e$, or its absence, recovers $s_e$.

\begin{prop}\label{rawmeet}
Let $F,G$ be faces. If $\overline F\cap\overline G\ne\varnothing$,
the largest member of $\{\Pi_H:H\in\mathcal F\}$ contained in
$\Pi_F\cap\Pi_G$ is $\Pi_K$, with $K$ as in Theorem~\ref{facemeet}.
We have $\Pi_K=\Pi_F\cap\Pi_G$ exactly when $F\sqcap G$ is a face
sign vector. If the closures are disjoint, no face $H$ satisfies
$\Pi_H\subseteq\Pi_F\cap\Pi_G$. The family $\{\Pi_H:H\in\mathcal F\}$
is closed under binary intersection if and only if the normals are
independent.
\end{prop}
\begin{proof}
By~\eqref{relintersection}, for any face $H$ we have
$\Pi_H\subseteq\Pi_F\cap\Pi_G$ exactly when $H\preceq F$ and
$H\preceq G$. Independent normals
realize every sign vector. Conversely, take a direction outside
all normal kernels. Two points far enough in opposite directions
give chambers with opposite signs. The intersection of their
relations is equality, so closure under intersection would force the
all-zero sign vector to be a face. Thus the arrangement is central.

If the normals are dependent, reorient and rescale a circuit of
$m\ge3$ forms so their sum is zero. Their joint image is the whole
hyperplane $\sum_{i=1}^m y_i=0$ by minimal dependence. Both
$(+,-,+,\ldots,+)$ and $(-,+,+,\ldots,+)$ occur there, and their
open preimages contain points avoiding every other hyperplane.
For the resulting chambers $F,G$ the signs of $F\sqcap G$ on
this circuit are $(0,0,+,\ldots,+)$, impossible by the dependence.
\end{proof}

\subsection{Computing the meet from one order}
\begin{prop}\label{code}
For chambers $B,C$ of any real affine arrangement,
\[
 \overline B\cap\overline C\ne\varnothing
 \quad\Longleftrightarrow\quad
 \text{some }U\ge_B C\text{ satisfies }\mu_B(B,U)\ne0.
\]
If the closures meet, the least such $U$ satisfies $[B,U]_B=\TT_K$
for $K=\operatorname{relint}(\overline B\cap\overline C)$, and
$\Pi_B\cap\Pi_C=\Pi_K$ exactly when $\mu_B(B,C)\ne0$.

Suppose now that $\mathcal A$ is central. Let $\mathcal I_\mu^*$
consist of the inclusion-maximal members of $\mathcal I_\mu(P_B)$
properly contained in $\TT$, viewing intervals as chamber sets.
Put $\Lambda(F)=\{D\in\mathcal I_\mu^*:\TT_F\subseteq D\}$.
Then $F\mapsto\Lambda(F)$ is injective, and for faces $F,G$ with
meet $K$ as in Theorem~\ref{facemeet},
\[
 \Lambda(K)=\Lambda(F)\cap\Lambda(G),\qquad
 \TT_K=\bigcap_{D\in\Lambda(F)\cap\Lambda(G)}D
      =\bigcap_{\substack{D\in\mathcal I_\mu(P_B)\\
                         \TT_F\cup\TT_G\subseteq D}}D.
\]
\end{prop}
\begin{proof}
Theorem~\ref{universalinterval} identifies the candidate intervals
$[B,U]_B$ with the chamber sets of faces incident to both $B$ and $C$.
The largest common face gives the smallest interval. The common
signs of $[B,C]_B$ form $B\sqcap C$. By the endpoint criterion
this interval is facial exactly when $B\sqcap C$ is a face sign
vector. Now apply Proposition~\ref{rawmeet}.

Now assume centrality and let $L_0$ be the common lineality space.
Modulo $L_0$ the maximal proper members correspond to the rays
of the fan by Theorem~\ref{universalinterval}. The set $\Lambda(F)$
therefore records the extreme rays of $\overline F/L_0$.
Pointed polyhedral cones are generated by their rays, and $K$
has exactly the rays common to $F$ and $G$ in the quotient.
This gives injectivity and the formula for $\Lambda(K)$. A chamber
contains all these rays in its closure precisely when its closure
contains $K$. Finally $\TT_K$ is itself the smallest facial
interval containing $\TT_F\cup\TT_G$ by reverse inclusion. This
proves both intersection formulas, with empty intersection $\TT$.
\end{proof}

\subsection{Meets and joins under restriction}
\begin{thm}\label{heredity}
Let $F\preceq G$ in a real affine arrangement. Suppose $Q_G$
is a meet-semilattice. Then $Q_F$ is a meet-semilattice,
$j^+_{FG}$ preserves binary meets and $j^-_{FG}$ preserves all
existing binary joins. In this case $Q_F$ is a lattice if and only
if a single chamber reverses all signs of $F$ on the hyperplanes of
$\mathcal A^{X_F}$.

In a central arrangement lattice structure passes to every smaller
based restriction. In particular the meet of two based orders is a
lattice as soon as one of them is.
\end{thm}
\begin{proof}
First take a facet $F$ of a chamber $B$. In the notation of
Section~\ref{crossonesec}, the two lifts identify $Q_F$ with $T$
and $T'$ respectively, and $\phi$ interchanges the lifts.
In a finite meet-semilattice any pair with a common upper bound
has a join. Whenever $x\in I$ and $x\vee_B C$ exists, the argument
using~\eqref{cross} in the proof of Theorem~\ref{affadjacent} gives
$x\vee_B C=\phi(c(x))$, where $c(x)$ is the least member of $T$
above $x$.

Take $t_1,t_2\in T$ and put $m=t_1\wedge_B t_2$. Since $I$ is
an ideal, $m\in I$. Both $\phi(t_i)$ are upper bounds of $m,C$,
so $c(m)$ exists and $m\le c(m)\le t_1,t_2$. Hence $c(m)=m$,
proving meet closure of $T$.

Suppose next that $t_1,t_2$ have an upper bound $u\in T$. Then
$x=t_1\vee_B t_2$ exists and lies in $I$ since $x\le u$.
The bound $\phi(u)$ of $x,C$ ensures that $c(x)$ exists. It is
the join of $t_1,t_2$ in $T$. As $\phi(t_i)=t_i\vee_B C$, we get
\[
  \phi(t_1)\vee_B\phi(t_2)=x\vee_B C=\phi(c(x)).
\]
Thus the negative lift preserves this join.

For arbitrary $F\preceq G$ take a saturated face chain. Each step
is the facet case inside the affine span of the larger face.
Successive restrictions agree with direct restriction after merging
coincident traces, and the lifts compose by Theorem~\ref{facemeet}.
Finally a finite meet-semilattice is a lattice exactly when it
has a greatest element. In $Q_F$ this means reversing the sign
of $F$ on each proper trace, since each such trace has chambers
on both sides. Centrality supplies this opposite chamber.
\end{proof}

The opposite chamber condition is necessary even for a facet
of a lattice base. For the forms $x,y,x+y-1$ at $B=+++$ in
Section~\ref{affine}, $P_B$ is a lattice. On the line $x+y=1$,
however, the facet $F=++0$ lies between the two points of the
restriction, so $Q_F$ has two maximal elements.

Return to the central case with lineality space $L_0$. By the
simpliciality theorem~\cite[Theorem~3.1]{BEZ}, each base cone of a
lattice order is simplicial modulo $L_0$. Thus
\[
     \{\Lambda(F):Q_F\text{ is a lattice}\}
\]
is a simplicial complex. Every subset of the ray set of such a
cone spans a subface, to which Theorem~\ref{heredity} applies.
Its faces of cardinality $\dim(V/L_0)$ are exactly the lattice
chambers. The complex may have no face of this size. For the
graphic arrangement of $K_{2,3}$, the forest criterion of
Pilaud~\cite[Theorem~1]{Pilaud} would require each induced four-cycle
to have three edges oriented around it in one sense and one in
the other. Give an edge sign $+1$ if it points from the two-element
part to the other part and $-1$ otherwise. Each of the three cycles
would have product $-1$, impossible since each edge occurs twice.

\section{Facial weak orders and their common intervals}\label{facial}
For a finite real affine arrangement, Theorem~\ref{universalinterval}
identifies each face $F$ with its set of incident chambers. The set
is independent of the base. Its two endpoints
$a_B(F)=F\circ B$ and $b_B(F)=F\circ(-B)$ depend on the base,
and comparing them gives a second order on the faces.

\subsection{Incidence and the facial weak order}

\begin{lem}\label{faceintervals}
Under $F\mapsto[a_B(F),b_B(F)]$, reverse inclusion in
$\mathcal I_\mu(P_B)$ gives face incidence. The endpoint order
gives the facial weak order $W_B$ defined by the coordinate
chains $B_e<0<-B_e$. Writing $a=a_B$ and $b=b_B$, we have
\begin{equation}\label{endpointorder}
 F\le_{W_B}G\quad\Longleftrightarrow\quad
 a(F)\le_B a(G)\quad\text{and}\quad b(F)\le_B b(G).
\end{equation}
\end{lem}
\begin{proof}
Indeed $F\preceq G$ exactly when $\TT_G\subseteq\TT_F$, since
the signs common to all chambers in $\TT_F$ are the nonzero signs
of $F$. For the second assertion, the coordinate map
\[
 B_e\longmapsto(B_e,B_e),\qquad
 0\longmapsto(B_e,-B_e),\qquad
 -B_e\longmapsto(-B_e,-B_e)
\]
embeds each three-element chain into the product of its two
endpoint orders. Comparing all coordinates proves~\eqref{endpointorder}.
In the affine case $-B$ is used only to fill the zeros of a face.
\end{proof}

In the central case this is the order of Dermenjian, Hohlweg,
McConville and Pilaud~\cite[Definition~2.9 and Theorem~3.9]{DHMP}.
For finite Coxeter groups the endpoint description and the
sublattice property below appear in~\cite[Theorem~3.14 and
Corollary~3.21]{DHP}.

Let $i:P_B\to W_B$ be the diagonal embedding of chambers,
$R\mapsto[R,R]$. We have $b\dashv i\dashv a$, since
$F\le_{W_B}i(R)$ means $b(F)\le_B R$, and $i(R)\le_{W_B}F$
means $R\le_B a(F)$.

\begin{lem}\label{diag}
Let $\mathcal I$ be a family of intervals of a poset $P$ containing
every singleton. Order $\mathcal I$ by comparing both endpoints
coordinatewise. For $S\subseteq P$, the join of $\{[x,x]:x\in S\}$
exists in $\mathcal I$ if and only if $\bigvee_P S$ exists, and
then the join is $[\bigvee_P S,\bigvee_P S]$. The dual statement
holds for meets.
\end{lem}
\begin{proof}
Every upper bound $[u,v]$ of the diagonal family dominates the
diagonal upper bound $[u,u]$. Thus the least upper bound exists
exactly when the diagonal upper bounds have a least element, and
then it is that element. Apply duality for meets.
\end{proof}

For central arrangements Dermenjian et al.~\cite[Theorem~4.1]{DHMP}
proved that $W_B$ is a lattice whenever $P_B$ is. The following
argument works on the affine slice itself.

\begin{thm}\label{fwlat}
For every finite real affine arrangement and base chamber $B$,
\[
\begin{aligned}
 P_B\text{ is a meet-semilattice}
     &\quad\Longleftrightarrow\quad W_B\text{ is a meet-semilattice},\\
 P_B\text{ is a lattice}
     &\quad\Longleftrightarrow\quad W_B\text{ is a lattice}.
\end{aligned}
\]
A pair of chambers has a join in one order exactly when it has
a join in the other, and the two agree. The same holds for meets.
In particular, when $W_B$ is a lattice, $P_B$ is a sublattice.
\end{thm}
\begin{proof}
The diagonal lemma proves all assertions about chambers, including
the implications from $W_B$ to $P_B$. For the converse, work with
the separation sets of chambers from $B$. They form a finite poset
$L$ under inclusion, and each cover adds one label. Assume $L$ is
a meet-semilattice. Every pair with a common upper bound has a
join, namely the meet of all its upper bounds. We prove the same
property for $\mathcal I_\mu(L)$.

Each interval $[a,b]$ in $L$ is a lattice. Writing $C[a,b]$
for its coatoms, Rota's crosscut formula~\cite{Rota} gives
\[
 \mu(a,b)=\sum_{\substack{S\subseteq C[a,b]\\ \bigwedge S=a}}
               (-1)^{|S|},\qquad \bigwedge\varnothing=b.
\]
If $\mu(a,b)\ne0$, then $a$ is the meet of the coatoms and,
dually, $b$ is the join of the atoms, with empty operations
taken in $[a,b]$.

Take $[x_i,y_i]\in\mathcal I_\mu(L)$, $i=1,2$, with a common upper
bound in this order. Set
\[
 p=x_1\vee x_2,\quad q=y_1\vee y_2,\quad
 C=\{c:p\le c\lessdot q\},\quad d=\bigwedge(C\cup\{q\}).
\]
The candidate join is $[d,q]$. To see that it belongs to the
support, observe first that $C=C[d,q]$, since $p\le d$ and
$d\le c$ for all $c\in C$. Each $c=q\setminus\{e\}\in C$ omits
a label of some $y_i$, for otherwise $q\le c$.
Since $x_i\le c$, some atom $z$ of $[x_i,y_i]$ lies outside
$\downarrow c$. Necessarily $z=x_i\cup\{e\}$. Every other member
of $C$ contains both $x_i$ and $e$, hence contains $z$. Thus
$\bigwedge((C\setminus\{c\})\cup\{q\})$ dominates $z$,
whereas $d\le c$ does not. Including $q$ covers the case $C=\{c\}$.
Consequently only the full set $C$ contributes to the crosscut
sum and $\mu(d,q)=(-1)^{|C|}$. Since $d\ge p$, this interval is
an upper bound.

For leastness let $[u,v]\in\mathcal I_\mu(L)$ be any common upper
bound. Then $p\le u$ and $q\le v$. If $u=v$, we already have
$d\le q\le u$. Otherwise, since $u$ is the meet of the
coatoms in $[u,v]$, it suffices to show $d\le c$ for every
$u\le c\lessdot v$. This is clear if $q\le c$. Otherwise,
write $c=v\setminus\{e\}$ and put $r=q\wedge c<q$. Every
$r<s\le q$ contains $e$, since otherwise $s\le c$. Every
saturated chain from $r$ to $q$ thus starts with $r'=r\cup\{e\}$.
Now $x_i\le r$. Each atom $x_i\cup\{f\}$ of $[x_i,y_i]$ lies
below $r$ if $f\ne e$, being below both $q$ and $c$, and below
$r'$ if $f=e$. Hence $y_i\le r'$ for both $i$, so $q=r'$.
Thus $p\le r\lessdot q$, giving $r\in C$ and $d\le r\le c$.

Finally the support contains the least diagonal interval $[B,B]$.
The common lower bounds of two intervals are therefore nonempty
and can be joined successively, since both intervals remain upper
bounds at every step. This gives their meet. If $L$ has a top,
so does the support, and the same construction gives all binary
joins.
\end{proof}

The implication from $W_B$ to $P_B$ proves the converse proposed
in~\cite[Conjecture~4.4]{DHMP}. The diagonal argument also proves the sublattice
assertion proposed after Remark~4.5 of the conference
version~\cite{DHMPshort}, removing the simpliciality assumption
in~\cite[Proposition~4.18]{DHMP}. The lattice tests of
Corollary~\ref{latticeinput} and Theorem~\ref{affadjacent} now
apply to facial weak orders as well.

\begin{cor}\label{facialops}
Suppose $P_B$ is a meet-semilattice. For any faces $F,G$, put
$u=a(F)\wedge_B a(G)$ and $v=b(F)\wedge_B b(G)$. Then
\[
 a(F\wedge_{W_B}G)=u,\qquad
 b(F\wedge_{W_B}G)=\bigvee_B\bigl(\{u\}\cup
                       \{c:u\lessdot_B c\le_B v\}\bigr).
\]
If $F,G$ have a common upper bound in $W_B$, put
$p=a(F)\vee_B a(G)$ and $q=b(F)\vee_B b(G)$. Then
\[
 b(F\vee_{W_B}G)=q,\qquad
 a(F\vee_{W_B}G)=\bigwedge_B\bigl(\{q\}\cup
                       \{c:p\le_B c\lessdot_B q\}\bigr).
\]
\end{cor}
\begin{proof}
The join was computed in Theorem~\ref{fwlat}. To dualize that
calculation when $P_B$ has no top, observe that it uses only the
following facts. Covers add one label, nonempty sets with a common upper
bound have joins, and nonempty sets with a common lower bound
have meets. The meet defining $d$ is bounded below by $p$, and
the meet $q\wedge c$ is bounded below by both $x_i$.

Represent the dual order by complements of separation sets.
It satisfies the same three conditions. Reversing the endpoints
identifies its M\"obius support with the dual of $W_B$.
In this dual every pair has the common upper bound $[B,B]$.
The join calculation therefore gives the stated meet for every pair.
\end{proof}

To recover the face, retain the common signs of the two endpoints
and put zeros elsewhere. This answers the question about explicit
operations in~\cite{DermTalk}. For finite Coxeter groups see the
parabolic coset formulas in~\cite[Theorem~3.19]{DHP}. The same
operations on covers occur in Hanson's formula for binuclear
intervals~\cite[Lemma~2.13]{Hanson}, to which we return in
Section~\ref{binucsec}.

\subsection{Common intervals of facial weak orders}
Which sets of faces are intervals in $W_B$ for every choice of $B$?
One example is the \emph{star} of a face $X$, the set of $Y\succeq X$.
It equals $[a_B(X),b_B(X)]_{W_B}$ for every $B$. Restriction to
$X^0$ identifies the star with the facial weak order of the
localization at the affine span of $X$ with the induced base. Indeed a small
displacement from a point of $X$ realizes each local face while
fixing the other signs.

\begin{thm}\label{facialbox}
Every nonempty common interval of the orders $W_B$ is obtained
uniquely as follows. Choose a face $X$ and work in its star.
Make independent choices on the matroid components of the
localization at the affine span of $X$. On a nonsingleton allow either all local face
sign vectors or only the zero vector. On a singleton allow one of
\[
       \{0\},\qquad \{0,+\},\qquad \{0,-\},\qquad \{0,+,-\}.
\]
Every such choice gives a common interval.
\end{thm}
\begin{proof}
A localization splits as a direct product over its matroid
components. The stated choices are intervals for both orientations
of a singleton chain, and all or only zero is an interval in every
factor. This proves sufficiency.

Conversely, let $\mathcal S$ be a common interval, and $D_e$ its set
of signs at coordinate $e$. For any base the interval is the
intersection of the faces with the coordinate box between its
endpoints. If both extreme signs occur at a coordinate, take the
segment between realizing points of the endpoints. It stays in this
box of signs and realizes zero there. Hence every $D_e$ is a
subinterval of the three-element chain, and the minimum for base
$B$ takes the least sign in each $D_e$ relative to $B$.

Let $X$ record the fixed nonzero coordinates, with zero elsewhere.
Every remaining $D_e$ contains zero. For each base $B$ let $Y,Z$
be the minimum and maximum of $\mathcal S$ in $W_B$. The coordinate
extrema give
\[
 X\circ B=Y\circ B,\qquad X\circ(-B)=Z\circ(-B).
\]
Both are chambers by the cone construction in Section~\ref{prelim}.
They account for the two halves of~\eqref{conechambers}, so
Lemma~\ref{signfaces} applied to $(X,+)$ shows that $X$ is an
affine face. Thus $\mathcal S$ lies in its star.

Consider a circuit $C$ in the localization at the affine span of $X$. Reorient it
so that its dependence is positive, say $\sum_{e\in C}h_e\alpha_e=0$
with $h_e>0$ after translating a point of $X$ to the origin.
The evaluation map onto these coordinates has rank $|C|-1$,
so its image is the entire hyperplane $\sum_{e\in C}h_et_e=0$.
Thus every full pattern with both signs occurs in a local chamber
and extends to an affine base. Conversely a local face with a
nonzero entry on $C$ must have both signs there.

Let $P=\{e\in C:+\in D_e\}$ and $N=\{e\in C:-\in D_e\}$.
If $j\notin N$, choose a base negative
only at $j$ on the circuit. Its interval minimum has plus signs on
$P\setminus\{j\}$ and zeros otherwise. Hence $P\subseteq\{j\}$.
Dually $i\notin P$ implies $N\subseteq\{i\}$. Since $|C|\ge3$,
a nonempty $P$ and a proper $N$ would force $P$ to be a singleton.
Applying the dual implication at two indices outside $P$ would give
$N=\varnothing$, and then $P=\varnothing$, a contradiction. By
symmetry either $P=N=\varnothing$ or $P=N=C$.

This dichotomy propagates across intersecting circuits. On a
singleton component the only constraint is $0\in D_e$. Since
$\mathcal S$ contains every face in its coordinate box, this
gives precisely the choices stated. The common nonzero signs
recover $X$ and the coordinate projections recover the choices.
\end{proof}

\begin{cor}\label{facialnumber}
For $D\subseteq E$ let $c(D)$ and $s(D)$ count the nonsingleton
and singleton components of $M|D$, respectively. The number of
intervals common to all facial weak orders is
\[
 \sum_{X\in\mathcal F}2^{c(X^0)}4^{s(X^0)}
   =\sum_{\substack{D\subseteq E\\ {[x^D]}\mathfrak M_1\ne0}}
       \big|[x^D]\mathfrak M_1(\mathcal A,x)\big|\,
       2^{c(D)}4^{s(D)} .
\]
The first trace determines this number, which multiplies over the
components of $M$.
\end{cor}
\begin{proof}
For each face $X$, Theorem~\ref{facialbox} gives two choices per
nonsingleton component of $M|X^0$ and four per singleton.
Grouping by $D=X^0$ gives the second sum, since the absolute
coefficient counts the faces with zero set $D$ by
Corollary~\ref{facefromtrace}. Setting the weights outside $D$ to
one gives $\mathfrak M_1(\mathcal A|D,x_D)$, whose irreducible
factors identify the components of $M|D$ by
Corollary~\ref{afffirstfactor}. Under direct sums the zero sets
pair up, the coefficients multiply and the exponents add.
\end{proof}

For two points on a line the singleton zero sets contribute even
though neither is a flat of $U_{1,2}$.
There are $3+2\cdot4=11$ common facial intervals and five common
region intervals.
For the three lines of Example~\ref{penciltest}, the full matroid
is connected. The empty flat, the singletons and the full flat give
$6+3\cdot2\cdot4+2=32$ common facial intervals, compared with
$13$ common region intervals in Section~\ref{common}.

\paragraph{An application to the Salvetti complex.}
The second trace determines a finer incidence structure. Order
the cells of the Salvetti complex~\cite{Sal} with the vertices
at the bottom as in~\cite[Section~2.1, Theorem~2.1]{LP}. The cells
are pairs $(F,T)$ with $T\in\TT_F$, and
\[
 (F,T)\le_{\rm Sal}(G,U)
   \quad\Longleftrightarrow\quad G\preceq F,\qquad F\circ U=T .
\]
The order complex models the complement of the complexified
arrangement up to homotopy.
Reorientation commutes with composition, so the face signs
recovered from the labeled second trace by
Corollary~\ref{facefromtrace} determine the cell order.
Conversely, each facet gives two one-cells with the same pair of
vertices. Identifying each such pair recovers the chamber graph
and hence, by the same corollary, the second trace. Without edge
labels the trace is determined up to a permutation of variables.

\subsection{M\"obius inversion along endpoint maps}
The two adjunctions $b\dashv i\dashv a$ recover the chamber
M\"obius matrix from the facial one. Let $C_{F,R}=\mathbf1_{\{F=i(R)\}}$
and let $D_a,D_b$ be the fiber matrices of $a,b$.
Write $Z_W$ and $N_W$ for the zeta and
M\"obius matrices of $W_B$.
The adjunctions give $C^{\mathsf T}Z_W=Z_BD_a^{\mathsf T}$ and
$Z_W C=D_bZ_B$. Therefore
\[
 D_a^{\mathsf T}N_W=N_B C^{\mathsf T},\qquad
 N_WD_b=C N_B,\qquad
 D_a^{\mathsf T}N_WD_a=D_a^{\mathsf T}N_WD_b
                  =D_b^{\mathsf T}N_WD_b=N_B .
\]
For $D=D_a,D_b$, Lemma~\ref{splitting} gives the integral similarity
$N_W D K D^{\mathsf T}\sim_{\mathbb Z}N_B K\oplus0$ for any region
matrix $K$. For $K=V(x)$ this gives
$\operatorname{tr}((N_W D V(x)D^{\mathsf T})^k)=\mathfrak M_k^B(\mathcal A,x)$
at either endpoint.

When does the fiber matrix of an order-preserving map $q:P\to Q$
of finite posets satisfy $D_q^{\mathsf T}N_PD_q=N_Q$?
For interval retracts, Forcey, Lauve and Sottile~\cite[Theorem~1.4
and Remark~1.7]{FLS} proved this for surjections from finite lattices
with interval fibers and an order-preserving section. Their remark
weakens the lattice hypothesis. Write $\chi$ for ordinary Euler
characteristic, with $\chi(\varnothing)=0$.

\begin{lem}\label{euler}
Let $q:P\to Q$ be an order-preserving map of finite posets
with fiber matrix $D=D_q$. Put $H(u,v)=\chi(\Delta(q^{-1}([u,v])))$ when $u\le v$ and zero
otherwise, where $\Delta$ denotes the order complex. Then
\[
     D^{\mathsf T}N_P D=N_Q H N_Q .
\]
In particular $D^{\mathsf T}N_P D=N_Q$ exactly when every nonempty
target interval has inverse image of Euler characteristic one.
\end{lem}
\begin{proof}
The $(u,v)$ entry of $Z_QD^{\mathsf T}N_PD Z_Q$ sums $\mu_P(x,y)$
over $x\le y$ with $u\le q(x)\le q(y)\le v$.
The inverse image of an interval is order-convex. Its M\"obius
function is therefore the restriction of $\mu_P$. By Philip Hall's
chain formula~\cite[Proposition~3.8.5]{StanleyEC}, summing over
both endpoints gives the alternating
count of all nonempty chains in this inverse image, which is $H(u,v)$.
Invert both zeta matrices.
\end{proof}

Deletion on faces can fail this test. For the forms $x,y,x+y$
with base $+++$, retain only the last coordinate. The fiber over
zero is the antichain $\{+-0,000,-+0\}$. Thus the diagonal entry
at zero is $3$ in $D^{\mathsf T}N_WD$ and $1$ in the target
M\"obius matrix.

\section{Restriction, localization and adjoint projections}\label{lifts}
For an incident pair $F\preceq B$, restriction to the affine span
$X=\operatorname{aff} F$ and localization at $X$ give two smaller
region orders. We first realize their product inside $P_B$.
We then ask which chambers of $P_B$ admit a least upper bound
among the lifts from the restriction.

Let $T_0=B|_{E_X}$.
Orient the defining forms positively on $B$. For each
$K\in\mathcal A^X$, the forms in the block $E_K^X$ restrict to
positive multiples of one another, since they vanish on the same
hyperplane of $X$ and are positive on $F$. Forms whose hyperplanes
miss $X$ have constant sign there. Recall that $Q_F$ is the region
order of $\mathcal A^X$ based at $F$.

\subsection{A product in the ambient region order}
Let $\TT^{X}=\{R\in\TT:\dim(\overline R\cap X)=\dim X\}$.
The set $\TT_F$ fixes one restriction region, whereas $\TT^{X}$
allows every region of that restriction.

\begin{prop}\label{flatproduct}
Composition gives an isomorphism of ordered sets
\[
 Q_F\times P_{T_0}(\mathcal A_X)\longrightarrow P_B|_{\TT^{X}},
 \qquad (U,T)\longmapsto U\circ T ,
\]
where the target is the induced subposet on $\TT^{X}$ and
$T$ fills the coordinates on $E_X$. More precisely,
\begin{equation}\label{flatseparation}
 \Sep(B,U\circ T)= \Sep_{\mathcal A_X}(T_0,T)
       \ \sqcup\bigsqcup_{K\in \Sep_{\mathcal A^X}(F,U)}E_K^X .
\end{equation}
\end{prop}
\begin{proof}
Translate a point of $X$ to the origin and view $\mathcal A_X$ in
the normal quotient $V/\operatorname{dir}X$, where $\operatorname{dir}X=X-X$.
A small displacement from a point of $U$ in a direction representing
$T$ realizes the signs of $U\circ T$.
Conversely a full-dimensional intersection with $X$ contains a point
away from all proper traces. The signs off $E_X$ determine its unique
restriction region. Those on $E_X$ give $T$. The positive proportionality
within each block now gives~\eqref{flatseparation}.
\end{proof}

Crossing $K\in\mathcal A^X$ changes the intrinsic rank by one and
the ambient rank by $|E_K^X|$. With $y_K=x^{E_K^X}$ and the chambers
of $\TT^{X}$ in product order, we have
\[
 V_{\mathcal A}(x)[\TT^{X},\TT^{X}]
   =V_{\mathcal A^X}(y)\otimes V_{\mathcal A_X}(x_{E_X}).
\]
The M\"obius matrix of the induced order also factors, by inversion
of the product zeta matrix. The corresponding principal submatrix
of $N_B$ need not give that inverse.

\subsection{Adjoint projections}
The lifts from the restriction are order embeddings. The following
matrix identity explains why their adjoints, when they exist,
preserve M\"obius inversion along fibers.

\begin{prop}\label{signed}
For an order embedding $j:Q\hookrightarrow P$ of finite posets let
$C_{x,u}=\mathbf1_{\{x=j(u)\}}$ and set $S_j=Z_P C N_Q$. Then
\[
 C^{\mathsf T}S_j=I,\qquad N_P S_j=C N_Q,\qquad
 S_j^{\mathsf T} N_P S_j=N_Q .
\]
If $k:T\hookrightarrow Q$ is another order embedding, then
$S_jS_k=S_{j\circ k}$. The embedding $j$ has a left adjoint $\pi$
exactly when $S_j$ is nonnegative with row sums one, in which case
$S_j=D_\pi$. The row sums are automatic if $Q$ has a top and $j$
maps it to the top of $P$.
\end{prop}
\begin{proof}
The first two identities follow from $C^{\mathsf T}Z_P C=Z_Q$ and
$N_P Z_P=I$. Together they give the third. Composition follows by
canceling $N_Q Z_Q$. A left adjoint $\pi$ satisfies
$\pi(x)\le u\Longleftrightarrow x\le j(u)$, so
$D_\pi Z_Q=Z_P C=S_j Z_Q$. Conversely, a nonnegative integral
matrix with row sums one selects a unique $\pi(x)$ in each row.
The same equation gives the adjunction, which implies monotonicity
of $\pi$. The last assertion follows by comparing the columns
indexed by the top of $Q$ in $S_j Z_Q=Z_P C$.
\end{proof}

Transposing the zeta matrices gives the dual formula for right
adjoints. Both types of adjoint retraction give exact M\"obius
compression. Compare Rota's formula for Galois connections
\cite[Theorem~1]{Rota}, stated in the order-reversing convention.

Write $j_\pm(U)=U\circ(\pm B)$ for the embeddings $j^\pm_{FB}$
of Section~\ref{based}, restricting their codomains as needed.
The positive lift into $P_B$ is $j_{B,F}$ of the introduction. In
Proposition~\ref{flatproduct} the two lifts fix the normal coordinate
at the bottom and top, respectively. Define
\[
 J_+=\downarrow j_+(Q_F),\qquad J_-=\uparrow j_-(F).
\]
In the central case the top of $Q_F$ is $-F$, so
$J_+=[B,j_+(-F)]_B$ and $J_-=[j_-(F),-B]_B$.

\begin{thm}\label{adjointlifts}
Suppose $P_B$ is a meet-semilattice. Then $j_+:Q_F\to J_+$
has a left adjoint $\pi_+(R)=R\vee_{W_B}F$.
If $Q_F$ has a greatest element $U_*$, then $j_-:Q_F\to J_-$
has a right adjoint $\pi_-(R)=R\wedge_{W_B}U_*$.
The domains are maximal for their respective adjunctions.
If $P_B$ is a lattice, the existence of $U_*$ is necessary
for the right adjoint on $J_-$.
For each adjoint that exists, $\pi_\pm j_\pm=\operatorname{id}_{Q_F}$ and the fiber
matrix $D_\pm$ of $\pi_\pm$ satisfies $D_\pm^{\mathsf T}N_{J_\pm}D_\pm=N_{Q_F}$.
\end{thm}
\begin{proof}
Let $R\in J_+$ and choose $U\in Q_F$ with $R\le_B j_+(U)$.
Then $R\le_{W_B}U$ by~\eqref{endpointorder}, and $F\le_{W_B}U$
since $F$ agrees with $B$ outside $E_X$. The finite meet-semilattice
$W_B$ therefore contains $Y=R\vee_{W_B}F$.

We claim that $Y^0=E_X$. The inequalities $F\le_{W_B}Y\le_{W_B}U$
force zeros on $E_X$. At any other zero of $Y$, the signs of both
$R$ and $F$ must agree with $B$. If such a zero existed, $Y\circ F$
would be a strictly smaller common upper bound. Thus $Y\in\mathcal C_F$,
where $W_B$ induces $Q_F$ by the block description above. Since
every $D\in Q_F$ dominates $F$ in $W_B$,
\[
 Y\le_{Q_F}D\ \Longleftrightarrow\ R\le_{W_B}D
       \ \Longleftrightarrow\ R\le_B j_+(D).
\]
Any left adjoint must satisfy $R\le_B j_+(\pi_+(R))$, proving
maximality of $J_+$.

Now assume $Q_F$ has a greatest element $U_*$. For $R\in J_-$
put $Y=R\wedge_{W_B}U_*$. Since $F\le_{W_B}R,U_*$, we have
$F\le_{W_B}Y\le_{W_B}U_*$. In particular $Y$ vanishes on $E_X$.
At any other zero of $Y$, both $R$ and $U_*$ are nonzero and
must have sign $-B_e$. Then $Y\circ U_*$ would be a strictly
larger lower bound. Hence $Y\in Q_F$. For $D\in Q_F$,
\[
 D\le_{Q_F}Y\ \Longleftrightarrow\ D\le_{W_B} R
          \ \Longleftrightarrow\ j_-(D)\le_B R .
\]
No chamber outside $J_-$ lies above any $j_-(D)$, proving
maximality. If $P_B$ has a top, a right adjoint must take it
to a top of $Q_F$. Finally the identities follow from order
reflection and
Proposition~\ref{signed} applied to $j_+$ and, by duality, to $j_-$.
\end{proof}

For the rest of this section assume centrality. The interval
$[F,-F]_{W_B}$ is the facial weak order of $(\mathcal A^X,F)$
by~\cite[Lemma~5.5]{DHMP}. Its coordinates on $E_X$ are fixed at
zero. The intervals $J_\pm$ consist of chambers agreeing with
$\pm B$ on $E_X$.

The projections compose along flags. Suppose $P_B$ is a lattice
and $C\preceq F\preceq B$. Then $Q_F$ is a lattice by
Theorem~\ref{heredity}. For each nested pair $D\preceq G$ in
this flag, write
\[
 J_+(D,G)=[G,j^+_{DG}(-D)]_{Q_G},\qquad
 \pi_{DG}:J_+(D,G)\longrightarrow Q_D
\]
for the domain and the positive projection. If $R\in J_+(C,B)$,
then $R\in J_+(F,B)$ and
$R\le j^+_{CB}(-C)=j^+_{FB}(j^+_{CF}(-C))$ by
Theorem~\ref{facemeet}. Thus $\pi_{FB}(R)\le j^+_{CF}(-C)$,
so the second projection is defined. For $U\in Q_C$ we have
\[
 \pi_{CF}(\pi_{FB}(R))\le U
 \iff \pi_{FB}(R)\le j^+_{CF}(U)
 \iff R\le j^+_{CB}(U).
\]
Uniqueness of the left adjoint gives $\pi_{CF}\pi_{FB}=\pi_{CB}$
on $J_+(C,B)$. The negative projections compose by duality.

\subsection{Which operations can fail under restriction?}
If instead we ignore the coordinates in $E_X$ and compare chambers
by the sets $\{e\notin E_X:R_e\ne F_e\}$, we obtain a preorder.
Its quotient is the region order of the deletion retaining
$E\setminus E_X$, based at the region containing $F$. Inside it $Q_F$
consists only of the chambers meeting $X$. For the forms $x,y,x+y$,
$F=0++$ and $B=+++$, the quotient has four chambers and $Q_F$ has
two. The lower lift selects the endpoints of the chain
$+++<+-+<+--$. Their M\"obius value in the ambient order is zero,
while in the restriction it is $-1$.

\begin{ex}\label{flatfailure}
The lower lift can fail to preserve joins, and both local factors
can be lattices even when the ambient order is not. Take the forms
$x,y,z,x+y+z$ with $B=++++$. By Example~\ref{sharp} with $d=3$,
$P_B$ is the lattice obtained by removing $\{4\}$ and $\{1,2,3\}$
from the Boolean order on four labels.

Take $F=++0+$. There are six chambers on $X=\{z=0\}$, seven
in $J_+$ and twelve in $\TT^{X}$. For $U=+-0+$ and $U'=-+0+$,
\[
 U\vee_{Q_F}U'=-F,\qquad
 j_+(U)\vee_B j_+(U')=--++<_B --+-=j_+(-F).
\]
The extra chamber restricts to the impossible signs $--+$ on
$x,y,x+y$. Also $\mu_{Q_F}(F,-F)=1$ and
$\mu_B(B,j_+(-F))=0$, by the recurrence in the Boolean poset
on $\{1,2,4\}$ with $\{4\}$ removed.

For $B'=-+++$ and $F'=0+++$ both factors in
Proposition~\ref{flatproduct} are lattices, yet $\{2\},\{3\}$ have
incomparable minimal upper bounds $\{1,2,3\},\{2,3,4\}$ in $P_{B'}$,
whose missing sets are $\{1,4\}$ and $\{2,3\}$.
\end{ex}

\section{Face projections and lattice quotients}\label{sec:quotient}

Suppose $\mathcal A$ is central, $P_B$ is a lattice and $F\preceq B$.
Then $Q_F$ is a lattice by Theorem~\ref{heredity}. By
Theorem~\ref{adjointlifts}, the embedding $j_+(U)=U\circ B$
into $J_+=[B,(-F)\circ B]_B$ has a surjective left adjoint
$\pi_+$, so $\pi_+$ preserves joins. We will show that $\pi_+$
preserves meets exactly when it extends to a lattice homomorphism
on $P_B$. The obstruction is a hyperplane of the restriction that
is missing from a complementary localization.

\subsection{Complementary faces}\label{complementaryfaces}
Pass to the quotient by the common intersection, which preserves
the region orders. Put $X=\operatorname{span}F$ and orient every
form positively on $B$. Set
$S=W(B)$ and $\beta_s=\alpha_s$ for $s\in S$. By the simpliciality
theorem of Bj\"orner, Edelman and Ziegler~\cite[Theorem~3.1]{BEZ},
the wall forms $(\beta_s)_{s\in S}$ are a basis of $V^*$. Thus
\[
 B=\{x:\beta_s(x)>0\ \text{for all }s\in S\},\qquad
 \alpha_e=\sum_{s\in S} c_{es}\beta_s,\qquad c_{es}\ge0 .
\]
The last inequalities follow by evaluating on the extreme rays of
$\overline B$. Put $I=\{s\in S:\beta_s|_F=0\}$ and $J=S\setminus I$.
Let $G\preceq B$ be the complementary face, on which precisely the
walls in $J$ vanish, and put $Y=\operatorname{span}G$. Thus $V=X\oplus Y$.
For $D\subseteq S$, taking supports in the wall basis gives
\[
 L_D:=\cl_M D=\{e\in E:\operatorname{supp}(\alpha_e)\subseteq D\}.
\]
Thus $I$ indexes the walls of $B$ containing $F$, and $L_I=E_X$
indexes all hyperplanes containing $X$. Similarly, $L_J=E_Y$
indexes all hyperplanes containing $Y$.
We have $a=j_+(-F)=(-F)\circ B$ and $v=G\circ(-B)$, with
\[
 \Sep(B,a)=E\setminus L_I,\qquad \Sep(B,v)=L_J.
\]
In particular $K=[B,v]_B\subseteq J_+$. The interval $K$ is the
region order of the localization at $Y$, realized by completing
its signs towards $G$.

\begin{lem}[Reading's projection]\label{q:parabolic}
The map $\tau:P_B\to K$ given by $\tau(R)=G\circ R$ is a lattice
homomorphism. Moreover $\tau(R)=R\wedge_B v$ and
$\tau j_+:Q_F\to K$ is the deletion map retaining the hyperplanes
$H_e\cap X$ for $e\in L_J$.
\end{lem}
\begin{proof}
The separation set of $\tau(R)$ is $\Sep(B,R)\cap L_J$, giving
the meet formula. This is Reading's parabolic projection for the
wall subset $J$~\cite[Lemma~6.2 and Proposition~6.3]{ReadingPar}.
In particular,
$\tau(R\wedge_B R')=(R\wedge_B v)\wedge_B(R'\wedge_B v)$,
so $\tau$ preserves meets. For joins observe that for
$U\in K$,
\[
 \tau(R)\le_B U\quad\Longleftrightarrow\quad R\le_B(-G)\circ U.
\]
Both sides compare only the signs on $L_J$. Thus $\tau$ has a
right adjoint and preserves joins.

Since $V=X\oplus Y$, the quotient $V/Y$ identifies with $X$. Forms
supported on $J$ vanish on $Y$, so their restrictions to $X$ are
nonzero and pairwise nonproportional. Thus the localization on
$L_J$ identifies with a subarrangement of $\mathcal A^X$, and
$\tau j_+$ records just its signs. Every chamber of this
subarrangement contains a point avoiding the remaining traces,
so $\tau j_+$ is onto.
\end{proof}

\begin{thm}\label{q:criterion}
Let $\mathcal A$ be central, $B$ a lattice base and $F\preceq B$.
Put $\delta=\tau j_+:Q_F\to K$. The following are equivalent.
\begin{enumerate}
\item The map $\pi_+:J_+\to Q_F$ is a lattice homomorphism.
\item There is a lattice homomorphism $p:P_B\to Q_F$ with
$p j_+=\operatorname{id}_{Q_F}$.
\item Every hyperplane in $\mathcal A^X$ is $H_e\cap X$ for some
$e\in L_J$.
\item For each flat $Z$ of the normal matroid containing $L_I$,
\[
       \rk(Z\cap L_J)=\rk Z-\rk L_I .
\]
\end{enumerate}
In this case $\delta$ is an isomorphism. The unique map in (ii)
is $p=\delta^{-1}\tau$. It extends $\pi_+$ and has fibers
\[
 p^{-1}(\{D\})=[\delta(D),(-G)\circ\delta(D)]_B
 \qquad (D\in Q_F).
\]
\end{thm}
\begin{proof}
We first show that (i) and (ii) each force $\delta$ to be
injective. If $v\le_B j_+(U)$, then every $\beta_j$ for $j\in J$
is negative on $U$. Each nonzero restricted form is a nonnegative
combination of these, so $U=-F$. By adjunction $\pi_+(v)=-F$,
the top of $Q_F$. Under (i) we consequently have
\[
 \pi_+(\tau(R))=\pi_+(R\wedge_B v)=\pi_+(R)
 \qquad (R\in J_+).
\]
Taking $R=j_+(U)$ gives $\pi_+\delta(U)=U$, so $\delta$ is injective.

Under (ii) we have $p(a)=-F$ and $p(B)=F$. For $i\in I$, the
separation sets of $B^i$ and $a$ are disjoint, so $B^i\wedge_B a=B$.
Applying $p$ gives $p(B^i)=F$. The join of $v$ with all these atoms
is $-B$, since any common upper bound reverses every wall of $B$.
It follows that $p(v)=p(-B)=-F$. Hence for each $R\in P_B$,
\[
 p(\tau(R))=p(R)\wedge p(v)=p(R),\qquad p\delta=pj_+=\operatorname{id}_{Q_F}.
\]
Again $\delta$ is injective.

A missing trace in (iii) separates two adjacent restriction chambers
having the same image under $\delta$. Conversely, if (iii) holds,
$\delta$ compares all restriction signs and is an isomorphism.
In terms of the wall basis, put
$\alpha_f^J=\sum_{s\in J}c_{fs}\beta_s$. Condition (iii) says
precisely that every nonzero $\alpha_f^J$ is a positive multiple
of some $\alpha_e$ with $e\in L_J$, since both forms vanish on
$Y$ and are positive on $F$.

Suppose now that (iii) holds. On $R\in J_+$
all $\beta_i$ with $i\in I$ are positive, so if $\alpha_f$ is
negative then so is $\alpha_f^J$. Hence
\[
 R\le_B j_+(U)
       \quad\Longleftrightarrow\quad \tau(R)\le_B\delta(U).
\]
Apply $\tau$ for the forward implication. Conversely, suppose
$\tau(R)\le_B\delta(U)$ and let $f\in\Sep(B,R)$. A representative
of $\alpha_f^J$ in $L_J$ is negative on $R$, hence on $U$ by the
assumed inequality. Thus $f\in\Sep(B,j_+(U))$. The equivalence
identifies the left adjoint as $\pi_+=\delta^{-1}\tau|_{J_+}$.
Since $\tau$ is a lattice homomorphism, this proves (i) and (ii).
Any map in (ii) satisfies $p=p\tau$ and $p\delta=\operatorname{id}$,
so it equals $\delta^{-1}\tau$. Fixing the signs on $L_J$ gives
the stated fibers.

For (iii) $\Rightarrow$ (iv), project the span of the forms in $Z$
onto the $J$ coordinates. The kernel has dimension $\rk L_I$.
Each nonzero projection of a form in $Z$ has a representative in
$Z\cap L_J$ since $Z$ is closed and contains $L_I$. This gives (iv).
Conversely, for $f\notin L_I$ take $Z=\cl_M(L_I\cup\{f\})$.
By (iv), $Z\cap L_J$ has rank one and its forms are proportional
to $\alpha_f^J$, with positive factors by orientation.
\end{proof}

In (iv) every such $Z$ forms a modular pair with $L_J$, because
$L_I\cup L_J$ spans. The proof shows it suffices to test the covers
of $L_I$. For a fixed lattice base, the subsets $J$ passing the test
are closed under intersections, since successive coordinate
projections amount to projection onto the intersection. Closure
under unions fails for the two end walls in Example~\ref{q:middle}.

\subsection{Counting the chambers of the restriction}\label{q:trace}
Deletion of a proper trace strictly reduces the number of chambers.
Thus it suffices to compare $|Q_F|$ and $|K|$. Both numbers come
from the first trace once the walls of $B$ and the subset $I$
are specified.

\begin{thm}\label{q:count}
With the notation of Theorem~\ref{q:criterion},
\begin{equation}\label{q:gap}
 \begin{aligned}
 \Delta_{B,F}
   &:=\big|[x^{L_I}]\mathfrak M_1(\mathcal A,x)\big|
       -\mathfrak M_1(\mathcal A,\xi_{L_J})\\
   &=|Q_F|-|K|\ge0 .
 \end{aligned}
\end{equation}
For any fixed $k\ge1$ the following are equivalent.
\begin{enumerate}
\item $\Delta_{B,F}=0$.
\item There is a lattice homomorphism $p:P_B\to Q_F$ with $p j_+=\operatorname{id}_{Q_F}$.
\item For independent variables $y_H$ indexed by $H\in\mathcal A^X$,
\begin{equation}\label{q:traceidentity}
  \mathfrak M_k^{B|_{L_J}}(\mathcal A|L_J,z)
       =\mathfrak M_k^{F}(\mathcal A^X,y),
       \qquad z_e=y_{H_e\cap X}\quad(e\in L_J).
\end{equation}
\end{enumerate}
\end{thm}
\begin{proof}
Equations~\eqref{flatpoly} and~\eqref{booleandata} give the two counts.
By Lemma~\ref{q:parabolic}, $\delta$ is onto, so
$\Delta_{B,F}=\sum_{U\in K}(|\delta^{-1}(\{U\})|-1)\ge0$.
Thus (i) means $\delta$ is injective, which is equivalent to (ii)
by Theorem~\ref{q:criterion}.

The forms in $L_J$ are supported on $J$, so their traces on $X$
are distinct. Under (ii) they exhaust $\mathcal A^X$. Hence $p$ is
deletion to $L_J$ followed by identification with $Q_F$
(Theorem~\ref{q:criterion}). Theorem~\ref{compression} gives
\[
       D_p^{\mathsf T}N_BD_p=N_{Q_F},\qquad
       A_B(z,\mathbf1_{E\setminus L_J})
          \ \sim_{\mathbb Z}\ N_{Q_F} V_{\mathcal A^X}(y)\oplus0 .
\]
Thus~\eqref{q:traceidentity} holds for all $k\ge1$. Conversely,
setting $y=0$ in (iii) gives $|K|=|Q_F|$ by~\eqref{booleandata}.
\end{proof}

The lift need not preserve joins even when the retraction exists.
For example, at the wall $H_{24}$ of $1324$ in
Section~\ref{fivebases} both counts are six.

When $\Delta_{B,F}=0$, taking $k=1$ and $y_H=x^{E_H^X}$ in
\eqref{q:traceidentity} gives the deletion trace
$(-1)^{|I|}\partial_{L_I}\mathfrak M_1(\mathcal A,x)$ by~\eqref{flatderivative}.
For a facet on $H_h$, the first count in~\eqref{q:gap} is also
$\tfrac12\operatorname{rank}(N_{B^h}-N_B)$ by~\eqref{wallrank}.

\begin{ex}\label{q:middle}
Use the braid arrangement on four coordinates with
$B$ given by $x_1<x_2<x_3<x_4$. Number the walls by consecutive
pairs. For $I=\{2\}$ the restriction identifies $x_2=x_3$.
It orders three blocks freely and has six regions. The surviving
end walls give just two independent comparisons, hence four
regions. For $I=\{1\}$ both counts are six, since the surviving
labels compare $x_2,x_3,x_4$ in all three pairs. Thus the gap
in~\eqref{q:gap} is two at the middle wall and zero at the end wall.
\end{ex}

Both counts multiply over components by Theorem~\ref{traceproduct}.
Thus equality holds exactly when it holds in every component.

\subsection{The induced quotient on faces}\label{facequotient}
The same numerical equality controls the facial weak order.
Write $W_F^X$ for the facial
weak order of $\mathcal A^X$ based at $F$, and $a_F,b_F$ for its
chamber completions. By Theorems~\ref{heredity} and~\ref{fwlat},
both $W_B$ and $W_F^X$ are lattices.

In the notation of Theorem~\ref{facialtracequot}, the endpoint
rule in \textup{(iii)} amounts to the two identities
\begin{equation}\label{faceendcommute}
       a_F\rho=p\,a_B,\qquad b_F\rho=p\,b_B .
\end{equation}

\begin{proof}[Proof of Theorem~\ref{facialtracequot}]
Theorem~\ref{q:count} gives the inequality and the equivalence
of (i) and (ii). Assume (iii). A chamber has equal endpoints,
so $\rho$ sends chambers to chambers and restricts there to $p$.
By the diagonal sublattice assertion in Theorem~\ref{fwlat},
$p$ is a lattice homomorphism, giving (ii).

Suppose now that equality holds and take the lattice retraction
$p$ of Theorem~\ref{q:count}. The star of $G$ is the
interval $[B,v]_{W_B}$. Reading its signs on $L_J$ gives the facial
order of the localization at $Y$. By Theorem~\ref{q:criterion} and
Lemma~\ref{q:parabolic} this localization identifies with the
entire restriction $\mathcal A^X$, and the induced base with $F$.
We therefore have $[B,v]_{W_B}\simeq W_F^X$.

The map $T\mapsto G\circ T$ from $W_B$ onto this interval is
meet with $v$. Indeed, $G\circ T$ agrees with $T$ on $L_J$
and with $B$ elsewhere, so it is the coordinatewise minimum
of $T$ and $v$. It preserves joins as a left adjoint, since
for $U\in[B,v]_{W_B}$ we have
\[
       G\circ T\le_{W_B} U
           \quad\Longleftrightarrow\quad T\le_{W_B}(-G)\circ U .
\]
Transporting this map by the identification just described gives
$\rho$. On chambers it is precisely $p$ by Theorem~\ref{q:criterion}.
Filling zeros commutes with reading the retained signs, proving
\eqref{faceendcommute}. The chamber map is unique by that same
theorem. Each face is determined by its two endpoints, so $\rho$
is unique as well. The two maps are onto by construction.
\end{proof}

The same trace can be computed on the faces by pulling back
the chamber weights through either endpoint map.
Indeed, the fiber matrices satisfy
\begin{equation}\label{twoordercompression}
 D_p^{\mathsf T}N_BD_p=N_{Q_F},\qquad
 D_\rho^{\mathsf T}N_{W_B}D_\rho=N_{W_F^X}.
\end{equation}
Indeed, the inverse image of an interval under a surjective
homomorphism of finite lattices is nonempty, order-convex and
closed under meets and joins. It is an interval, so its order
complex has Euler characteristic one. Apply Lemma~\ref{euler}.

Take $h=a$ or $b$. Equation~\eqref{faceendcommute} gives
$D=D_{h_B}D_p=D_\rho D_{h_F}$. By~\eqref{twoordercompression} and
the endpoint identities in Section~\ref{facial},
$D^{\mathsf T}N_{W_B}D=N_{Q_F}$. Lemma~\ref{splitting} yields
\[
 \operatorname{tr}\!\left(
   (N_{W_B} D V_{\mathcal A^X}(y)D^{\mathsf T})^k\right)
       =\mathfrak M_k^F(\mathcal A^X,y).
\]

\subsection{Retractions at all bases and faces}

Let $L=\bigcap_{e\in E}\ker a_e$. In the following theorem
$Q_F$ denotes the region order of the restriction to
$\operatorname{aff}F$ based at $F$, and $j_{B,F}(U)=U\circ B$.

\begin{thm}\label{mainquot}
For a finite real affine arrangement $\mathcal A$ of distinct hyperplanes, the following are equivalent.
\begin{enumerate}
\item For every chamber $B$ and incident face $F$, $P_B,Q_F$ are
lattices and there is a lattice homomorphism
$p:P_B\to Q_F$ with $p\circ j_{B,F}=\operatorname{id}_{Q_F}$.
\item The induced arrangement in $V/L$ is a product of central arrangements
of rank at most two.
\item Each irreducible factor of $\mathfrak M_1(\mathcal A,x)$
over $\mathbb Q$, normalized to equal one at $\mathbf1$, has the form
\[
  2-x_e \qquad\text{or}\qquad
  2|D|-2\sum_{e\in D}x_e+x^D \quad (D\subseteq E,\ |D|\ge3).
\]
\end{enumerate}
\end{thm}

\begin{proof}
\emph{Reduction to central arrangements.}
Each condition forces centrality. Under (i), the full chamber
set is an interval at every base. By Theorem~\ref{universalinterval}
it equals $\TT_F$ for some face $F$. Since every hyperplane has
chambers on both sides, all coordinates of $F$ vanish.
Under (ii), a common point in $V/L$ lifts to one in $V$.
Under (iii), the factors have disjoint variable sets covering $E$
by Corollary~\ref{afffirstfactor}. Each contains the product of its
variables with nonzero coefficient, so $[x^E]\mathfrak M_1\ne0$.
Equation~\eqref{flatpoly} again gives a common point.

We can thus assume that $\mathcal A$ is central and essential.
By Corollary~\ref{afffirstfactor}, the normalized factors of the
first trace correspond to the matroid components. A rank-one
component consists of one hyperplane and contributes $2-x_e$.
In rank two a connected component $D$ is a pencil of at least
three lines. Counting its chambers, rays and origin gives the
second polynomial in (iii). Conversely, the monomial supports
of that polynomial are precisely the empty set, the singletons
and $D$, so its lattice of flats has rank two. The product
decomposition of Theorem~\ref{traceproduct} now gives
(ii)$\Longleftrightarrow$(iii).

To prove (ii)$\Rightarrow$(i), apply Theorem~\ref{q:criterion}.
For a product the orders, lifts and left adjoints act componentwise.
In rank at most two all chambers are simplicial, and the region order
is a lattice (in rank two, two chains with common endpoints).
The set $J$ of retained wall coordinates is empty, full or a
singleton. In each case every nonzero projection onto $J$ is
represented in $L_J$, as required in Theorem~\ref{q:criterion}(iii).

\emph{The rank-three case of (i)$\Rightarrow$(ii).}
In ranks zero, one and two the conclusion is immediate. Suppose
the rank is three. The normal
vectors define noncollinear projective points. By the
Sylvester--Gallai theorem~\cite[Section~1.1]{PS}, some projective
line contains exactly two of them. The corresponding planes meet
along a line contained in no third plane. A transverse slice at a
nonzero point of this line gives a chamber with both planes as
walls. Use its three wall forms as coordinates $x,y,z$, the first
two coming from the chosen pair. No normal has
support exactly $\{x,y\}$. Projection onto $\{x,y\}$ therefore
rules out full support as well. Besides the coordinate forms,
only positive multiples of $x+az$ or $y+bz$ with $a,b>0$ can
occur. If both families occur, let $a_0,b_0$ be the respective
minima. In the plane $z=-1$ the rectangle
$0<x<a_0,\ 0<y<b_0$ is a chamber section. Its four sides give
four distinct walls, contradicting the simpliciality of each base
chamber~\cite[Theorem~3.1]{BEZ}.
Thus the arrangement splits in rank three.

\emph{Reduction to rank three.}
Fix a chamber in rank greater than three. For any three wall
indices $D$, localize at the face on which precisely these wall
forms vanish. Each local chamber lifts by composition with the face
to an incident chamber. With the lift as base, the local order
is an interval and hence a lattice~\cite[Proposition~4.6]{DHMP}.
Its three wall forms are precisely the forms in the lifted wall
basis that vanish on the face. A local normal belongs to their
span. Projecting it onto any subset of these three coordinates
gives zero or a multiple of an ambient normal, by (i) and
Theorem~\ref{q:criterion}. That normal is still in this span,
so it belongs to the localization. The rank-three argument
therefore applies with every choice of local base.

Join two wall indices by an edge if some normal has exactly that
support. Two edges sharing a vertex would give a connected
rank-three localization. Indeed, each edge and its two coordinate
normals give a circuit, and together these circuits connect a basis.
This contradicts the splitting just proved. A support of size at
least three is also impossible, since projecting onto its pairs
would give all edges among them. Thus every normal is supported
on one component of a matching with isolated vertices. The wall
basis gives the required product.
\end{proof}

\subsection{Affine restrictions of the cone}\label{affproject}
For an affine pair $F\preceq B$, put $X=\operatorname{aff}F$
and $J_+=\downarrow j_+(Q_F)$. Let $\widehat Q$ be the restriction
order at the lifted face $\widehat F$ of the cone. The slice $t=1$
identifies $Q_F$ with
the order ideal of $\widehat Q$ on which $g$ is positive. Indeed
$\operatorname{span}\widehat F=\operatorname{span}(X\times\{1\})$.
Any ambient hyperplane missing $X$ restricts there to the hyperplane
at infinity, so its sign is fixed in the positive slice.
Coincident proper traces give the same blocks as in the affine
restriction.

\begin{prop}\label{afflift}
Assume the region order of the cone at $\widehat B$ is a lattice.
Then $P_B$ and $Q_F$ are meet-semilattices. Each is a lattice exactly
when its base has an opposite chamber in its own arrangement.
If $Q_F$ has such a chamber $U$, then $J_+=[B,U\circ B]_B$.
Under the complementary-face condition of Theorem~\ref{q:criterion}
at $\widehat F$, the projection $\pi_+:J_+\to Q_F$ preserves meets
and all existing binary joins. In particular it is a lattice
homomorphism when $U$ exists.
\end{prop}
\begin{proof}
The positive chambers form an order ideal of the cone lattice,
so $P_B$ is a meet-semilattice. Theorem~\ref{heredity} gives the
same property for $Q_F$. In either order a top must reverse every
base sign, since chambers occur on both sides of each hyperplane.
Conversely, an opposite chamber is a top and makes the finite
meet-semilattice a lattice. This proves the assertion about $U$
and $J_+$.

For $R\in J_+$ choose $D\in Q_F$ with
$R\le_B j_+(D)$. The central adjunction gives
$\widehat\pi_+(\widehat R)\le\widehat D$, so the image is in the
positive slice. Its restriction is the left adjoint in
Theorem~\ref{adjointlifts} by uniqueness. Both $J_+$ and $Q_F$ are
order ideals in the corresponding central intervals or lattices.
Their meets and all existing joins are therefore computed there.
The complementary-face condition makes $\widehat\pi_+$ a lattice
homomorphism, proving the assertion.
\end{proof}

\begin{ex}[An affine interval with no extension]\label{q:affcounter}
At the middle wall of Example~\ref{q:middle} the cone fails the
complementary-face condition in Proposition~\ref{afflift} (six regions versus four). In the
affine chart $x_2-x_1=1$ the interval retraction exists but does
not extend to the whole lattice. Let $g$ be the comparison $12$ and
write permutations in increasing coordinate order. Take $B=1234$ and its facet
\[
 F=\{x:x_2-x_1=1,\quad x_1<x_2=x_3<x_4\}.
\]
The affine chambers are the permutations with $1$ before $2$.
With base $B$ they form the principal ideal below $4312$ in the
weak order, since $4312$ reverses every pair except $12$. Hence
$P_B$ is a lattice. The restricted order $Q_F$ is a three-element
chain, with lifted elements
\[
                1234 < 1423 < 4123 .
\]
Indeed $23$ is a single block following $1$, and $4$ may occupy
any of the three positions. The interval below $4123$ is the
chain obtained by inserting $1243$ between the first two displayed
terms. Its left adjoint to the lift rounds upward and preserves
both operations.

If a lattice retraction on the whole ideal existed, the inverse
image of the top of the three-element chain would be a principal
filter. Its minimum would be at most $4123$ and could
not lie below $1423$. Thus it would be $4123$. The complement
would be join-closed, as the other two elements form an ideal of
the chain. Yet $1423$ and $3412$ are both outside this filter,
and together their inversions include every pair except $12$.
Their join is $4312$, a contradiction.
\end{ex}

For a specified affine pair $(B,F)$ the based signs recover $P_B$,
$Q_F$ and $j_+$, hence also its adjoint whenever it exists. By
Theorem~\ref{firstmark}, the constant and linear terms at infinity
of any cone trace of order $k\ge3$ supply those signs up to
reorientation. To list all incident pairs up to reorientation,
the second trace suffices by Theorem~\ref{affrecover}.

\tocgroup{M\"obius support, congruences and polytopes}
\section{Binuclear intervals and semidistributivity}\label{binucsec}
Lemma~\ref{faceintervals} identifies $W_B$ with the endpoint order
on the M\"obius support of $P_B$. The join formula in
Corollary~\ref{facialops} takes the join of the upper endpoints,
then adjusts the lower endpoint by a meet of coatoms.
For an arbitrary finite lattice the same construction need not
give a least upper bound, even for two intervals with nonzero
M\"obius value (Example~\ref{sevenbin}). We first characterize
the obstruction and then show how semidistributivity excludes it.

\subsection{A criterion in terms of covers}
By the crosscut formula in the proof of Theorem~\ref{fwlat},
each interval in $\mathcal I_\mu(L)$ is generated at its top by
atoms and at its bottom by coatoms. Following Hanson~\cite{Hanson},
we study these two conditions separately. They make sense for
any complete lattice $L$. For $a\le b$ set
\[
 \begin{aligned}
 d_b(a)&=\bigwedge\bigl(\{b\}\cup\{z:a\le z\lessdot b\}\bigr),\\
 u_b(a)&=\bigvee\bigl(\{a\}\cup\{z:a\lessdot z\le b\}\bigr).
 \end{aligned}
\]
An interval $[a,b]$ is \emph{nuclear} if $a=d_b(a)$,
\emph{conuclear} if $b=u_b(a)$, and \emph{binuclear} if both
equalities hold. Call $L$ binuclear when its nuclear and conuclear
intervals coincide. Let $\mathcal N(L)$ be the set of binuclear
intervals ordered by their endpoints.
In a binuclear lattice both $[d_b(a),b]$ and $[a,u_b(a)]$
belong to $\mathcal N(L)$, since the indicated meet or join
already witnesses the corresponding equality.

Hanson~\cite[Lemma~2.13]{Hanson} determines the join in
$\mathcal N(L)$ whenever it exists. The following criterion for
existence answers his Question~2.15. In the finite case it requires
one test for each pair $b,c$ with $c\lessdot b\vee c$.

\begin{thm}\label{hansoncriterion}
Let $L$ be a complete binuclear lattice. For each pair $b,c\in L$
with $c\lessdot b\vee c$, put $a=b\wedge c$.
All binary joins exist in $\mathcal N(L)$ if and only if for every
such pair and all $x,y\le a$,
\begin{equation}\label{hansontest}
 u_b(x)\vee u_b(y)=b
        \quad\Longrightarrow\quad d_b(x\vee y)\le c.
\end{equation}
Thus $\mathcal N(L)$ is a lattice exactly when this test and its
dual hold. For finite $L$, $\mathcal N(L)$ is a lattice if and only
if every such pair satisfies
\begin{equation}\label{finitehanson}
 \bigvee_{x\le a} u_b(x)=b\quad\Longrightarrow\quad d_b(a)=a.
\end{equation}
\end{thm}
\begin{proof}
Take $I=[x,s]$ and $J=[y,t]$ in $\mathcal N(L)$.
Put $r=x\vee y$ and $b=s\vee t$.
By Hanson's formula, $I\vee J$, if it exists, is
\begin{equation}\label{binjoin}
                  [d_b(r),b].
\end{equation}
Indeed, this interval belongs to $\mathcal N(L)$ by binuclearity
and is an upper bound. Any least upper bound must have upper
endpoint $b$, since every upper bound has upper endpoint at least
$b$. Among intervals with upper endpoint $b$, its lower endpoint
is forced as well. The map $d_b$ is increasing and idempotent,
so $d_b(r)$ is its least fixed point above $r$. The only possible
obstruction is an upper bound with upper endpoint strictly above
$b$ and lower endpoint not above $d_b(r)$.

For necessity, apply~\eqref{binjoin} to $[x,u_b(x)]$ and
$[y,u_b(y)]$. Under the hypotheses of~\eqref{hansontest}, their
join is $[d_b(x\vee y),b]$. The common upper bound $[c,b\vee c]$
therefore forces $d_b(x\vee y)\le c$.

Conversely let $[v,w]$ be any upper bound of $I,J$. Then $v\ge r$
and $w\ge b$. We prove $d_b(r)\le v$. Since $v=d_w(v)$ it suffices
to prove $d_b(r)\le c$ for every $v\le c\lessdot w$. If $b\le c$
this is immediate. Otherwise $c\lessdot w=b\vee c$. We have
$x,y\le b\wedge c$ and $u_b(x)\vee u_b(y)=b$ since the two terms
dominate $s,t$, respectively. Apply~\eqref{hansontest}. This proves
that~\eqref{binjoin} is the least upper bound. Duality handles meets.

Now let $L$ be finite. If $\mathcal N(L)$ is a lattice and the
premise of~\eqref{finitehanson} holds, take the join of all
$[x,u_b(x)]$ with $x\le a$. It lies below both $[b,b]$ and
$[c,b\vee c]$, so its lower endpoint is at most $a$. The term
with $x=a$ forces equality. Its upper endpoint is $b$ by the
premise. Hence $[a,b]$ is binuclear. Conversely, in the situation
of~\eqref{hansontest}, the premise of~\eqref{finitehanson} holds
with $a=b\wedge c$. Monotonicity gives $d_b(x\vee y)\le d_b(a)=a$.
Thus all joins exist. A finite join-semilattice with bottom $[0,0]$
has all meets.
\end{proof}

\begin{ex}[An obstruction with seven elements]\label{sevenbin}
Consider the seven-element lattice whose maximal chains are
\[
  0<p<q<b<1,\qquad 0<s<b<1,\qquad 0<p<c<1 .
\]
Besides singletons and covers, the only nuclear intervals are
$[0,b]$ and $[p,1]$, obtained by taking the meet of the two lower
covers of $b$ or of $1$. They are also the only additional conuclear
intervals. Each has two atoms with join the upper endpoint and
hence M\"obius value one. Thus $\mathcal N(L)=\mathcal I_\mu(L)$.

For $a=b\wedge c=p$ we have $u_b(0)=p\vee s=b$ but $d_b(p)=q$,
violating~\eqref{finitehanson}. In fact $[0,b]$ and $[p,p]$ have
no join. Their only candidate $[q,b]$ is not below the common
upper bound $[c,1]$. Compare~\cite[Example~2.14]{Hanson}.
\end{ex}

\subsection{Semidistributivity and M\"obius support}
We use the two semidistributive laws recalled in the introduction.
Only join-semidistributivity is needed for the join formula below.

\begin{cor}\label{sdbin}
If $L$ is a complete binuclear lattice satisfying the two ordinary
semidistributive laws, then $\mathcal N(L)$ is a complete lattice.
For any nonempty family $[u_i,v_i]\in\mathcal N(L)$ set
$a=\bigwedge_i u_i$, $b=\bigwedge_i v_i$, $s=\bigvee_i u_i$ and
$t=\bigvee_i v_i$. In the endpoint order,
\[
 \bigvee_i[u_i,v_i]=[d_t(s),t],
 \qquad
 \bigwedge_i[u_i,v_i]=[a,u_b(a)].
\]
For a finite semidistributive lattice $L$, binuclearity is automatic
and $\mathcal N(L)=\mathcal I_\mu(L)$.
\end{cor}
\begin{proof}
The proposed join is an upper bound, nuclear by construction and
therefore binuclear.
Let $[p,q]$ be any upper bound. Then $s\le p$ and $t\le q$.
As $p=d_q(p)$, it suffices to prove $d_t(s)\le c$ whenever
$p\le c\lessdot q$. Suppose $t\nleq c$ and set $h=t\wedge c$.
If $h<r<t$, then $c\vee r=q$. For each $u_i\lessdot z\le v_i$,
either $z\le c$, in which case $z\le h$, or $c\vee z=q$.
In the latter case join-semidistributivity gives $c\vee(z\wedge r)=q$.
Since $u_i\le h\le c$, we have $z\wedge r\nleq u_i$. The cover
$u_i\lessdot z$ now gives $z=u_i\vee(z\wedge r)\le r$.
Conuclearity gives $v_i\le r$ for every $i$, contradicting
$t>r$. Therefore $s\le h\lessdot t$, and $d_t(s)\le h\le c$.
If $t\le c$ the inequality holds directly. This proves leastness.
The meet formula follows by duality.
The diagonal intervals at the bounds of $L$ give the empty join
and meet.

For the finite assertion apply~\cite[Proposition~2.13]{Muhle} to
each nonsingleton interval and its dual. Thus $\mu_L(a,b)\ne0$
is equivalent both to $u_b(a)=b$ and to $d_b(a)=a$. Singletons
satisfy both conditions and have M\"obius value one.
\end{proof}

\subsection{Complete semidistributivity of the binuclear intervals}

A complete lattice is \emph{completely join-semidistributive} if,
for every nonempty family $(y_i)$,
\[
 x\vee y_i=z\quad\text{for all }i
       \quad\Longrightarrow\quad x\vee\bigwedge_i y_i=z.
\]
The dual law defines complete meet-semidistributivity. We use
\emph{completely semidistributive} when both laws hold.
Hanson~\cite[Corollary~7.16]{Hanson} proved that for finite
semidistributive $L$, the order $\mathcal N(L)$ is semidistributive
whenever it is a lattice. We now prove both existence and complete
semidistributivity, answering the part of his Question~7.15
concerning the complete semidistributive laws.

We first remove the well-separatedness assumption from the
binuclearity result of Barnard and Hanson~\cite[Definition~6.1
and Corollary~7.9]{BHlabels}.

\begin{lem}\label{wsbin}
Every completely semidistributive lattice is binuclear.
\end{lem}
\begin{proof}
Let $[a,b]$ be conuclear with $a<b$. For each atom $z$ of this
interval the set $\{x\in[a,b]:x\wedge z=a\}$ has a greatest
element $m_z$ by complete meet-semidistributivity. Every other
atom lies below $m_z$, so conuclearity gives $m_z\vee z=b$.
If $m_z<x\le b$, then $x\wedge z>a$ by maximality of $m_z$.
Thus $z\le x$ and $x=b$, proving $m_z\lessdot b$.
Putting $h=\bigwedge_z m_z$ gives $h\wedge z=a$ for all atoms $z$.
The same law gives $h=h\wedge b=a$, proving nuclearity.
Singletons are immediate, and the converse is dual.
\end{proof}

The main difficulty is that taking a meet of intervals can
strictly decrease the upper endpoint from the coordinatewise
meet, as in~\eqref{strictmeetexample} below. The next proof
controls this decrease using covers in $L$.

\begin{thm}\label{csdtransfer}
A complete lattice $L$ is completely semidistributive if and only
if $\mathcal N(L)$ is a complete lattice satisfying both complete
semidistributive laws. The diagonal map preserves all joins and meets.
\end{thm}
\begin{proof}
Suppose $L$ is completely semidistributive. Lemma~\ref{wsbin}
and Corollary~\ref{sdbin} give completeness of $\mathcal N(L)$.
Let $A=[a,b]$ and a nonempty family
$B_i=[u_i,v_i]$ in $\mathcal N(L)$ satisfy
\[
             A\vee B_i=[c,t]\qquad\text{for every }i.
\]
By Corollary~\ref{sdbin}, $b\vee v_i=t$ and
$c=d_t(a\vee u_i)$. Put $s=\bigwedge_i u_i$ and $v=\bigwedge_i v_i$.
The meet of the $B_i$ is $[s,r]$ with $r=u_v(s)$. We must show
\[
       b\vee r=t,\qquad d_t(a\vee s)=c .
\]
Complete join-semidistributivity gives $b\vee v=t$, but $r$ can
be strictly smaller than $v$.

\emph{The upper endpoint.} Suppose $D=b\vee r<t$. We first find
a coatom $q$ of $[D,t]$ such that $c\le q$.
We have $s\le r\le D$ and each $D\vee u_i$ is at most $t$.
If all were $t$, complete join-semidistributivity would give
$D=D\vee s=t$.
Choose $i$ with $D\vee u_i<t$. Here $D\vee v_i=t$ and $u_i=d_{v_i}(u_i)$.
If $D\vee p=t$ for every $u_i\le p\lessdot v_i$, then applying
the complete law to these $p$ together with $v_i$ would give
$D\vee u_i=t$. Thus some $u_i\le p\lessdot v_i$ satisfies
$D\vee p<t$.

The set $\{x:D\vee p\le x<t\}$ is nonempty. Each of its elements
satisfies $x\wedge v_i=p$, since $p\lessdot v_i$ and $v_i\le x$
would imply $t\le x$.
By complete meet-semidistributivity,
$q=\bigvee\{x:D\vee p\le x<t\}$ still satisfies $q\wedge v_i=p$.
Thus $q<t$, so $q$ is the greatest element of this nonempty
set and $q\lessdot t$.
Since $a\le D$ and $u_i\le p$, we have $a\vee u_i\le q$, so
$c=d_t(a\vee u_i)\le q$. In particular,
\[
              u_j\le c\le q,\qquad v_j\nleq q
                     \qquad\text{for every }j,
\]
because $u_j\le d_t(a\vee u_j)=c$, whereas $b\le q$ and
$b\vee v_j=t$.

We next construct an atom of $[s,v]$ outside $\downarrow q$.
Every $x\le t$ with $x\nleq q$ satisfies $q\vee x=t$.
The set of such elements contains $t$, and its meet $\ell$
satisfies $q\vee\ell=t$ by complete join-semidistributivity.
For each $j$ some atom $z_j$ of $[u_j,v_j]$ lies outside
$\downarrow q$, by conuclearity. Hence $\ell\le z_j$ and
$z_j\wedge q=u_j$.

We claim $s\lessdot s\vee\ell\le v$. The inequality follows from
$\ell\le z_j\le v_j$ for all $j$, and $s\vee\ell>s$ since $s\le q$.
If $s\le w<s\vee\ell$ and $w\nleq q$, then $\ell\le w$ by
the choice of $\ell$, a contradiction. Thus $w\le q$. Since
$s\vee\ell\le z_j$ for every $j$, we have $w\le z_j\wedge q=u_j$
for every $j$, giving $w=s$.
As $r=u_v(s)$ is the join of $s$ and all its covers below $v$,
the claim gives $\ell\le s\vee\ell\le r\le D\le q$, a contradiction.

\emph{The lower endpoint.} If $a\vee s\le h\lessdot t$, some
$u_i$ lies below $h$. Otherwise all $h\vee u_i=t$ and complete
join-semidistributivity gives $h=h\vee s=t$. Thus
$c=d_t(a\vee u_i)\le h$.
This proves $c\le d_t(a\vee s)$. Monotonicity gives the reverse
inequality. We obtain $A\vee\bigwedge_i B_i=[c,t]$. The dual argument
proves the complete meet law.

Conversely, by Lemma~\ref{diag} the diagonal embedding of $L$ in
$\mathcal N(L)$ preserves all joins and meets. Both complete
semidistributive laws therefore descend to $L$.
\end{proof}

\subsection{Fixed atom labels}

Theorem~\ref{csdtransfer} also applies to a natural partition of
$\mathcal N(L)$. The idea comes from the lattice of torsion classes
of an abelian length category. For a wide interval the bricks on
its atoms are the simple objects of its heart~\cite[Theorem~1.4(3)]{AP},
and a brick $X$ corresponds to the completely join-irreducible
torsion class it generates~\cite[Example~7.3]{Hanson}. Hanson
proved that intervals with a fixed heart form a completely
semidistributive lattice and proposed a description by atom
labels~\cite[Theorem~8.5 and Remarks~8.6--8.7]{Hanson}.
We give the lattice-theoretic argument and then apply it to faces
in Section~\ref{facesupportlabels}.

An element $j$ of a complete lattice is \emph{completely
join-irreducible} if there is a greatest element $j_*$ strictly
below it. Dually write $m^*$ for the least element strictly above
a completely meet-irreducible $m$. In a completely semidistributive
lattice define
\[
         \kappa(j)=\max\{x:j\wedge x=j_*\}.
\]
Indeed this set contains $j_*$ and is closed under nonempty joins.
For $m=\kappa(j)$ we have $j\le x$ whenever $x>m$, so $m^*=m\vee j$.
The dual minimum $\min\{x:m\vee x=m^*\}$ equals $j$, since it
lies below $j$ but cannot lie below $j_*\le m$. This proves
bijectivity by duality.

Let $L$ be completely semidistributive. For a cover $x\lessdot y$ define
\[
 j(x,y)=\min\{t:x\vee t=y\},\qquad
 m(x,y)=\max\{t:y\wedge t=x\}.
\]
By~\cite[Lemma~3.11]{RSTfacial} and its dual, these labels exist
and are completely join-irreducible and completely meet-irreducible,
respectively. For $j=j(x,y)$ we have $j_*=j\wedge x$ and
$m(x,y)=\kappa(j)$ by~\cite[Proposition~2.13(3)]{BHlabels}.

For $I=[a,b]\in\mathcal N(L)$ let
$\operatorname{lab}(I)=\{j(a,z):a\lessdot z\le b\}$. The dual coatom labels are
exactly $\kappa(\operatorname{lab}(I))$. Barnard and Hanson proved
this for well-separated lattices~\cite[Corollary~7.9]{BHlabels}.
In general, for each $a\lessdot z\le b$
there is a coatom $q$ over $a$ with $z\nleq q$, by nuclearity.
Conversely, for any such coatom there is an atom $z\nleq q$,
by conuclearity. For each crossing pair,
\[
                    j(q,b)=j(a,z).
\]
Indeed $q\vee z=b$ implies $j(q,b)\le z$, so $a\vee j(q,b)=z$.
Conversely $j(a,z)\nleq q$, giving the reverse inequality.

\begin{thm}\label{fixedlabels}
Let $L$ be completely semidistributive. For each label set $S$
that occurs, the class
$\mathcal C_S=\{I\in\mathcal N(L):\operatorname{lab}(I)=S\}$
contains the meet and join in $\mathcal N(L)$ of each of its
nonempty subfamilies. With its own bounds it is a complete,
completely semidistributive lattice. For $S=\varnothing$ it is
the diagonal copy of $L$.
\end{thm}
\begin{proof}
Let $[a_i,b_i]\in\mathcal C_S$ be a nonempty family, and put
$a=\bigwedge_i a_i$, $b=\bigwedge_i b_i$. Their meet in $\mathcal N(L)$
is $[a,u_b(a)]$, whose atoms are precisely the covers of $a$
below $b$.

For $j\in S$ we have $j\le b$ and $a_i\lessdot a_i\vee j$ with label $j$
for every $i$. Thus $a<a\vee j\le b$. If $a\le t<a\vee j$,
then $j\nleq t$. For each $i$ we have $a_i\le a_i\vee t\le a_i\vee j$.
Equality on the right would imply $j\le t$ by minimality of the
label $j$. The cover relation forces $a_i\vee t=a_i$, so $t\le a_i$
for every $i$ and $t=a$.
This proves $a\lessdot a\vee j$. Its label is at most $j$ and cannot
be smaller, because $j_*\le a_i$ for all $i$ and hence $j_*\le a$.

Conversely, let $a\lessdot z\le b$. Choose $i$ with $z\nleq a_i$.
Since $a_i=d_{b_i}(a_i)$ and $z\le b_i$, some $a_i\le q\lessdot b_i$
satisfies $z\nleq q$. By the crossing pair argument, $j(q,b_i)\in S$.
This label lies below $z$, since
$q\vee z=b_i$. It does not lie below $a$. Thus
$z=a\vee j(q,b_i)$, whose label has just been identified.
This proves closure under nonempty meets. The statement for joins
follows by duality and the coatom label description.

Taking the meet and join of the entire nonempty class gives its own
bounds. The two complete laws pass to the class by
Theorem~\ref{csdtransfer}. An interval with no atoms is a singleton
by conuclearity.
\end{proof}

Hanson~\cite[Remark~8.6]{Hanson} obtains coordinatewise meets for
wide intervals with a fixed heart. Even two intervals with identical
atom labels need not have this property in general. In the Boolean
lattice on atoms $p,q,r$, replace $p$ by a chain $p^-<p^+$,
retaining all comparisons with the other
elements. The resulting nine-element lattice $L$ is semidistributive.
Indeed, collapsing the chain is a lattice homomorphism, so we need
only check the two laws when the common value is $p^-$ or $p^+$.
For a common join all inputs lie in the chain $[0,p^+]$, and for
a common meet they lie in $[p^-,1]$, a Boolean lattice with a new
bottom. Both intervals are distributive. The covers
$I=[q,p^-\vee q]$ and $J=[r,p^-\vee r]$ both have label $p^-$.
Since $p^-$ is the only atom below $p^+$, Corollary~\ref{sdbin} gives
\begin{equation}\label{strictmeetexample}
 I\wedge_{\mathcal N(L)}J=[0,p^-]\ne[0,p^+]=I\wedge_{L\times L}J.
\end{equation}

\section{Congruences and facial weak orders}\label{congsec}
We next ask whether a quotient of $L$ induces a quotient of
$\mathcal N(L)$. For joins, the issue is whether the meet of
coatoms in~\eqref{binjoin} commutes with the quotient map. A
coatom of an interval can collapse to its top, so this requires
an argument.

\subsection{Quotients by endpoints}

A lattice congruence is an equivalence relation compatible with
meet and join. For a congruence $\theta$ on $L$ the endpoint rule
defines an equivalence relation on intervals by
\[
 [a,b]\equiv_{\widehat\theta}[c,d]
 \quad\Longleftrightarrow\quad
 a\equiv_\theta c\ \text{ and }\ b\equiv_\theta d.
\]
For finite Coxeter groups Dermenjian, Hohlweg and Pilaud proved
that this gives a congruence on the facial weak order
\cite[Theorem~4.11 and Proposition~4.12]{DHP}. The conference
paper~\cite[Theorem~4.10]{DHMPshort} states this for central
arrangements with a lattice of regions.

\begin{lem}\label{coatomimage}
Let $f:L\to L'$ be a surjective homomorphism of finite lattices
and write $\bar x=f(x)$. For two conuclear intervals $[x_i,y_i]$
in $L$ put $a=x_1\vee x_2$ and $b=y_1\vee y_2$. Then
\begin{equation}\label{popimage}
                   f(d_b(a))=d_{\bar b}(\bar a).
\end{equation}
\end{lem}
\begin{proof}
For $x\le y$, any element of $[\bar x,\bar y]$ with lift $z$
also has a lift $x\vee(z\wedge y)$ in $[x,y]$. A cover therefore
maps to a cover or an equality. In particular, a coatom of $[a,b]$
maps to $\bar b$ or to a coatom of $[\bar a,\bar b]$.

It remains to lift each coatom $\bar a\le p\lessdot\bar b$ to a
coatom of $[a,b]$. Set
\[
             t=\bigvee\{z\le b:\bar z\le p\}.
\]
Then $a\le t<b$ and $\bar t=p$, since a lift of $p$ met with $b$
still maps to $p$. Choose $t\le c\lessdot b$. If $\bar c=\bar b$,
then for every $x_i\lessdot z\le y_i$ with $z\nleq c$ we have
$z\wedge c=x_i$ since $x_i\le t$. But then
$\bar z=\bar z\wedge\bar c=\bar x_i\le p$, which forces $z\le t\le c$.
All atoms of each input interval would therefore lie below $c$.
By conuclearity $b=y_1\vee y_2\le c$, a contradiction. Hence
$p\le\bar c<\bar b$, so $\bar c=p$. Taking meets proves the identity.
\end{proof}

\begin{lem}\label{binquotient}
Let $L$ be a finite binuclear lattice for which $\mathcal N(L)$
is a lattice, and let $f:L\to L'$ be a surjective lattice
homomorphism. Then $\mathcal N(L')$ is a lattice and
\[
    \Phi:\mathcal N(L)\longrightarrow\mathcal N(L'),\qquad
           [a,b]\longmapsto[f(a),f(b)]
\]
is a surjective lattice homomorphism.
\end{lem}
\begin{proof}
Since $f$ preserves finite meets and joins and sends covers to
covers or equalities, it sends binuclear intervals to binuclear
intervals. To lift $[p,q]\in\mathcal N(L')$, take the greatest
element $x$ of $f^{-1}(p)$, which exists by finiteness and join
closure. For each $p\lessdot s\le q$, choose $z$ with $f(z)=s$
and take the first step $x\lessdot z_s$ of a saturated chain
from $x$ to $x\vee z$. Maximality of $x$ forces $f(z_s)=s$.
Let $y$ be the join of $x$ and all the $z_s$. Then $[x,y]$ is
conuclear and hence binuclear, and $f(y)=q$ by conuclearity of
$[p,q]$.

Now let $I,K\in\mathcal N(L)$ satisfy $\Phi(I)\le\Phi(K)=[p,q]$.
By~\eqref{binjoin} and Lemma~\ref{coatomimage},
$\Phi(I\vee K)=[d_q(p),q]=\Phi(K)$, where the last equality
uses nuclearity. For arbitrary $I_1,I_2$, lift a common upper
bound $K'$ of their images to $K$. Applying the preceding
identity twice gives
\[
 \Phi(I_1\vee I_2)\le\Phi(I_1\vee(I_2\vee K))=K'.
\]
Thus $\Phi(I_1\vee I_2)$ is the join of the images. Duality gives
the corresponding assertion for meets.
\end{proof}

\subsection{Join-irreducibles and congruence uniformity}

For a finite lattice $L$ let $J(L)$ be its set of join-irreducibles,
each with unique lower cover $j_*$. Write $\theta_j$ for the least
congruence identifying $j_*$ with $j$. The finite lattice $L$ is
\emph{congruence uniform} if the map $j\mapsto\theta_j$ and its
meet-irreducible dual are bijections onto the join-irreducibles
of its congruence lattice~\cite[Section~9-5]{Reading}.

For distinct $p,q\in J(L)$ put
\[
 p\mathrel{D_L}q\quad\Longleftrightarrow\quad
 \text{some }z\in L\text{ satisfies }p\le q\vee z
                  \text{ and }p\nleq q_*\vee z.
\]
By Gr\"atzer and Wehrung~\cite[Theorem~1.2]{GW}, $p\mapsto\theta_p$
maps onto the join-irreducible congruences, and
$\theta_p\subseteq\theta_q$ exactly when $q$ is reachable from $p$
in $D_L$, allowing paths of length zero. Thus two vertices have
the same image exactly when each is reachable from the other.
Applying this criterion also to the dual, we see that $L$ is
congruence uniform exactly when $D_L$ and $D_{L^{\rm op}}$ are
both acyclic.

\begin{thm}\label{cutransfer}
For every finite lattice $L$,
\[
       L\text{ is congruence uniform}
       \quad\Longleftrightarrow\quad
       \mathcal N(L)\text{ is a congruence-uniform lattice}.
\]
\end{thm}
\begin{proof}
Put $W=\mathcal N(L)$. Suppose $L$ is congruence uniform.
Then $L$ is semidistributive~\cite[Theorem~9-5.19]{Reading},
so by Corollary~\ref{sdbin}, $L$ is binuclear and $W$ is a
lattice. By Hanson~\cite[Proposition~7.11 and Corollary~7.12]{Hanson},
the join-irreducibles of $W$ come in pairs indexed by $j\in J(L)$,
with lower covers given by
\begin{equation}\label{twinchain}
            [j_*,j_*]\lessdot j^-=[j_*,j]\lessdot j^+=[j,j].
\end{equation}
For simultaneous contraction in the Coxeter case
see~\cite[Propositions~3.27 and~4.14]{DHP}.

By Lemma~\ref{binquotient} each congruence of $L$ lifts to $W$
by comparing both endpoints. The lift contracts both edges
in~\eqref{twinchain} if it contracts $j_*\lessdot j$ in $L$,
and neither otherwise. We claim that
\[
 j^\sigma\mathrel{D_W}k^\tau
      \quad\Longrightarrow\quad \theta_j\subseteq\theta_k
      \qquad(\sigma,\tau\in\{-,+\}).
\]
Indeed, the lift of $\theta_k$ contracts the edge of $k^\tau$,
hence that of $j^\sigma$ by the path criterion. Thus $\theta_k$
identifies $j_*$ and $j$.

Along a directed cycle, all these inclusions would be equalities.
Since $L$ is congruence uniform, $j\mapsto\theta_j$ is injective.
The cycle would therefore lie in a single pair $\{j^-,j^+\}$.
This is impossible since $j^-=(j^+)_*$ rules out
$j^-\mathrel{D_W}j^+$.
This proves acyclicity of $D_W$. Applying the same argument to
$L^{\rm op}$ gives acyclicity of $D_{W^{\rm op}}$, since
$\mathcal N(L^{\rm op})\simeq W^{\rm op}$. Thus $W$ is congruence uniform.

Conversely, if $W$ is a congruence-uniform lattice, its diagonal
is a sublattice isomorphic to $L$ by Lemma~\ref{diag}. The two
acyclicity conditions characterize lower and upper boundedness
by~\cite[Corollary~2.39]{FJN} and its dual. Both properties
pass to finitely generated sublattices by~\cite[Corollary~2.14]{FJN}
and its dual, so $L$ is congruence uniform.
\end{proof}

\subsection{Applications to facial weak orders}\label{arrapp}
\begin{proof}[Proof of Theorem~\ref{maintransfer}]
If $\mathcal I_\mu(P)$ is a lattice, Lemma~\ref{diag} identifies
$P$ with its diagonal sublattice, since every singleton has
M\"obius value one. Thus in either direction we may assume that
$P$ is a finite lattice $L$.

Write $\mathcal W=\mathcal I_\mu(L)$. If $L$ is semidistributive,
Corollary~\ref{sdbin} gives $\mathcal W=\mathcal N(L)$ and
Theorem~\ref{csdtransfer} gives semidistributivity of $\mathcal W$,
since the ordinary and complete laws agree in finite lattices.
Conversely if $\mathcal W$ is a semidistributive lattice, its
diagonal is a sublattice by Lemma~\ref{diag}, so $L$ inherits both
laws. Congruence uniformity on either side implies semidistributivity
and thus the identification $\mathcal W=\mathcal N(L)$. Apply
Theorem~\ref{cutransfer}.

The assertion for arrangements now follows from
$W_B=\mathcal I_\mu(P_B)$ in Lemma~\ref{faceintervals}.
\end{proof}

The facial weak order of every finite Coxeter group is therefore
congruence uniform, since its weak order is the region order of
its reflection arrangement and is congruence uniform~\cite{CLM,Reading}.
For simplicial arrangements the transfer of congruence uniformity
and its Coxeter specialization answer Conjectures~5.4.10 and~5.4.9
of~\cite{DermThesis}, respectively. Semidistributivity of the facial
order in the simplicial case was proved in~\cite[Theorem~4.27]{DHMP}.
In type~$A$, congruence uniformity also follows from the interval
doublings of Philippe and Pilaud~\cite[Remark~42 and Proposition~43]{PPfacial}
with $s=(1,\ldots,1)$.

For a central arrangement, Reading's criterion
\cite[Corollary~9-7.22]{Reading} now says that $W_B$ is a
congruence-uniform lattice exactly when the arrangement is
tight with respect to $B$ and its shard digraph is acyclic.
For a description of this digraph by covectors see Cuntz, Elia
and Labb\'e~\cite[Theorem~3.18 and Corollary~3.19]{CEL}. Their
Corollary~2.11 and Theorem~4.2 imply, in particular, that all
facial weak orders of arrangements of finite Weyl groupoids
are congruence uniform.

The lifting of congruences holds even when $P_B$ fails to be
semidistributive. In this case one can apply
Lemma~\ref{coatomimage} directly to the intervals in the
M\"obius support.

\begin{cor}\label{facefrombased}
If $P_B$ is a lattice, every congruence $\theta$ of $P_B$ lifts
by the endpoint rule to a congruence $\widehat\theta$ of $W_B$
restricting to $\theta$ on the diagonal.
\end{cor}
\begin{proof}
Let $f:P_B\to P_B/\theta$ be the
quotient map. By Theorem~\ref{fwlat}, $W_B$ is a lattice, and the
crosscut formula in its proof makes each interval in the M\"obius
support of $P_B$ binuclear. For faces $F_1,F_2$ put
$p=a_B(F_1)\vee_B a_B(F_2)$ and $q=b_B(F_1)\vee_B b_B(F_2)$.
Applying Lemma~\ref{coatomimage} to the formula in
Corollary~\ref{facialops} gives, for $H=F_1\vee_{W_B}F_2$,
\[
 f(a_B(H))=d_{f(q)}(f(p)),\qquad f(b_B(H))=f(q).
\]
Both images depend only on the images of the four input endpoints.
The dual argument applies to meets. Thus the endpoint rule defines
a congruence whose restriction to the diagonal is $\theta$.
\end{proof}

\subsection{Atom labels on a fixed supporting flat}\label{facesupportlabels}

Let $P_B$ be a semidistributive lattice. For each face put
$\operatorname{lab}_B(F)=\operatorname{lab}([a_B(F),b_B(F)]_B)$ as in
Section~\ref{binucsec}. A single first-trace derivative counts the
distinct label sets on a flat once the oppositely oriented blocks
are known. For the relation between join-irreducibles and shards
in the central case see~\cite[Proposition~9-7.8]{Reading}.

Choose affine defining forms $\alpha_e$ positive on $B$. For
$X\in L(\mathcal A)$ let $\mathcal F_X$ consist of the faces with
affine span $X$. Thus $\mathcal F_X=\mathcal C_F$ for any
$F\in\mathcal F_X$. With the blocks $E_K^X$ of Section~\ref{derivsec},
define a subarrangement of $\mathcal A^X$ by
\[
 \mathcal D_X(B)=
 \bigl\{K:\ \alpha_e|_X=-\lambda\alpha_f|_X
       \text{ for some }e,f\in E_K^X\text{ and }\lambda>0\bigr\}.
\]
Thus a proper trace belongs to $\mathcal D_X(B)$ exactly when the
forms inducing it give both orientations on $X$. Positive rescaling of
any of the forms has no effect.

\begin{thm}\label{atomcomponents}
For a finite real affine arrangement with $P_B$ a semidistributive
lattice, $\operatorname{lab}_B(F)=\operatorname{lab}_B(G)$ if and
only if $F,G$ have the same affine span $X$ and lie in the same
chamber of $\mathcal D_X(B)$.
For each $X$ these classes are the connected components of the
comparability graph of $W_B$ induced on $\mathcal F_X$. Each
component is a sublattice of $W_B$.
\end{thm}
\begin{proof}
Let $a=a_B(F)$, $b=b_B(F)$. For a cover $a\lessdot z\le b$,
the label $j=j(a,z)$ has $j\le z$ and $j\nleq a$, with
$j_*=j\wedge a$. Let $e$ be the wall separating $a$ and $z$.
Since $\Sep(B,z)=\Sep(B,a)\cup\{e\}$ and $j\nleq a$, we have
$e\in\Sep(B,j)$. But $j_*\le a$, so $e\notin\Sep(B,j_*)$.
Thus the cover $j_*\lessdot j$ also crosses $e$.

The walls so obtained are exactly the facets of $\overline a$
containing $F$, identified with their supporting hyperplanes.
Their intersection is the affine span of $F$, since a face of a
polyhedron is cut out by its active facet inequalities. Thus
$\operatorname{lab}_B(F)$ determines $X$, with the empty intersection denoting
the ambient space. For a fixed $X$ the wall labels $e$ are the
same for all $F\in\mathcal F_X$. Indeed, the interval of incident
chambers is the region order of the localization at $X$, based at
the restriction of $B$ to $E_X$. This follows by a small transverse
slice at any point of $F$.

Suppose $F\le_{W_B}G$ in $\mathcal F_X$. For a common wall $e$
write $u_F=a_B(F)$, $z_F=u_F^e$ and similarly $u_G,z_G$.
Then $u_F\le_B u_G$ and $z_F\le_B z_G$. The label $j_F$ of
$u_F\lessdot z_F$ is below $z_G$ and has crossed $e$, so
$u_G\vee j_F=z_G$. By minimality $j_G\le_B j_F$. Strict inequality
would give $j_G\le_B(j_F)_*\le_B u_F$, impossible at $e$. Thus the labels agree.

Each connected component in $\mathcal F_X$ has a single
label set. Conversely, Theorem~\ref{fixedlabels} and
Lemma~\ref{faceintervals} make each label class a sublattice
of $W_B$. All its faces have the same span, so any two are
connected through their join within $\mathcal F_X$.

Finally no comparable pair in $\mathcal F_X$ can be separated by
a member of $\mathcal D_X(B)$, since two of its coordinates would
change in opposite directions. Within a chamber of $\mathcal D_X(B)$
a generic segment joining points of two faces crosses the other
proper traces one at a time. At each crossing all coordinates in
the block change in the same direction, so the successive chambers
of $\mathcal A^X$ are comparable in $W_B$. This identifies the
components.
\end{proof}

\begin{cor}\label{atomderivative}
Under the hypotheses of Theorem~\ref{atomcomponents}, put
$D_X=\bigcup_{K\in\mathcal D_X(B)}E_K^X$. The number of distinct
atom label sets on $\mathcal F_X$ is
\begin{equation}\label{atomcount}
 |\TT(\mathcal D_X(B))|=
 (-1)^{\operatorname{codim} X}
 \left.\partial_{E_X}\mathfrak M_1(\mathcal A,x)\right|_{x=\xi_{D_X}} .
\end{equation}
The based chamber signs determine the whole partition and its
sublattices.
\end{cor}
\begin{proof}
Every chamber of the smaller arrangement contains a chamber of
$\mathcal A^X$. Theorem~\ref{atomcomponents} gives the count.
In~\eqref{flatderivative} the indicated evaluation sets $y_K$
to zero exactly for $K\in\mathcal D_X(B)$. Apply~\eqref{booleandata}
inside $X$. For the partition itself, the based signs give the
order $P_B$ and all endpoints by Lemma~\ref{faceintervals}.
Each label is then the least element in the defining join equation.
\end{proof}

For example, take the forms $x,y,x+y$ with the first quadrant as
base. On $X=\{x+y=0\}$ the first two forms are opposite, so the
two open rays have distinct label sets. On $X=\{x=0\}$ the two
remaining forms agree and the rays have the same label set.
Thus~\eqref{atomcount} gives $2$ and $1$, respectively.

\section{Face intervals and directed paths on simple polytopes}\label{polyfaces}

For a simplicial central arrangement the chamber order at a base
$B$ is the reachability order on the vertices of the dual zonotope
for a linear objective minimized at $B$. The interval attached to
an arrangement face consists of the vertices of its dual zonotope
face. Dermenjian~\cite[pp.~180--181]{DermThesis} asks how far the
facial weak order extends beyond zonotopes. For simple polytopes
the key question is whether a directed path can leave a face and
later return to it.

Let $P$ be a simple convex polytope. Orient its edges by increasing
values of a linear functional that is nonconstant on every edge.
A sufficiently small perturbation separates all vertex values
without changing any edge direction. Each nonempty face $F$ has
a unique source $s_F$ and sink $t_F$.
From every vertex of $F$ there is a directed path inside $F$ to
$t_F$, since the edge directions at a vertex generate its tangent
cone in $F$. The dual assertion holds for $s_F$. Let $L$ be the
reachability poset. We require that the oriented graph itself be
the Hasse diagram of $L$, so that every edge is a cover.
References to Hersh~\cite{Hersh} follow the preprint.

\subsection{Nonrevisiting and the M\"obius support}
Barnard and McConville~\cite[Section~2.4
and Theorem~2.18]{BMchains} call the property below the
non-revisiting chain property, observe its equivalence to the
interval description of faces and prove it for graph associahedra.
For Bruhat interval polytopes $Q_{e,w}$ see
Gaetz and Hersh~\cite[Proposition~3.1]{GHpaths}.

\begin{thm}[Face nonrevisiting]\label{hershface}
Let $P$ be a simple convex polytope. Suppose a linear functional
nonconstant on every edge orients its graph as the Hasse diagram
of a lattice $L$. For every nonempty face $F$ of $P$, each directed
path with both endpoints in $F$ lies entirely in $F$. Consequently
\begin{equation}\label{polyinterval}
                   \operatorname{Vert}(F)=[s_F,t_F]_L .
\end{equation}
\end{thm}
\begin{proof}
We adapt the final argument of Hersh's Theorem~4.6~\cite{Hersh}
from a polygon to an arbitrary face. By simplicity, two distinct
outgoing edges $v\to w$ and $v\to z$ span a unique polygon.
The same theorem identifies its sink as $w\vee z$.

Fix $F$, with sink $t$. Suppose some edge $v\to w$ leaves $F$
and satisfies $w\le t$. Among all such edges take one with $v$
maximal in $L$. Since $v<t$, some edge $v\to z$ lies in $F$.
These two outgoing edges span a polygon $G$ with source $v$.
As $w\notin F$, the intersection $G\cap F$ is a proper face of
$G$ containing $vz$, hence is exactly $vz$.

Both $w$ and $z$ lie below $t$, so the sink $w\vee z$ of $G$
lies below $t$. Here the Hasse diagram hypothesis matters.
The distinct covers $w,z$ of $v$ are incomparable, whence
$z<w\vee z$. Thus there is an outgoing edge $z\to z'$ in $G$.
It leaves $F$ because $G\cap F=vz$ and $vz$ points into $z$.
But $z'\le w\vee z\le t$ and $z>v$, contradicting maximality.

If a path left $F$ and returned at $u$, its first exit $v\to w$
would satisfy $w\le u\le t$. This is impossible by the preceding
argument. Finally, every vertex of $F$ lies between $s_F$ and $t_F$,
and every vertex of the interval lies on a path between them.
\end{proof}

This proves the nonrevisiting assertion of Hersh's Conjecture~1,
extending the cases in
\cite[Corollary~4.3 and Theorems~5.1 and~5.2]{Hersh}.
The bound on directed path lengths under these hypotheses is due
to Preu\ss~\cite[Appendix, Theorem~7.4]{Hersh}. The proof above
also works for any acyclic orientation in which every face has a
unique source and sink and the graph is a lattice diagram. The
polygon sink identity then follows from~\cite[Theorem~5.13(1)]{Hersh}.
For the corresponding identity under directional simplicity
see~\cite[Theorem~3.5]{GHpaths}.

Retain the hypotheses of Theorem~\ref{hershface}. Hersh's formula
for joins of covers gives the endpoints of the face intervals.
Nonrevisiting now identifies their vertices and hence their
inclusions.

\begin{cor}\label{polyweak}
The map $F\mapsto[s_F,t_F]$ identifies the nonempty faces of $P$
with $\mathcal N(L)=\mathcal I_\mu(L)$, and $L$ is binuclear.
The M\"obius values are
\begin{equation}\label{polyfacemu}
 \mu_L(u,v)=
 \begin{cases}
 (-1)^{\dim F} & (u,v)=(s_F,t_F)\text{ for some face }F,\\
 0 & \text{otherwise}.
 \end{cases}
\end{equation}
Face inclusion corresponds to interval inclusion. The endpoint
order is a lattice precisely when~\eqref{finitehanson} holds in $L$.
It is a semidistributive lattice exactly when $L$ is, and a
congruence-uniform lattice exactly when $L$ is.
\end{cor}
\begin{proof}
At any vertex $v$, a set of incident edges determines a unique face
with exactly those incident edges at $v$, by simplicity. If all
chosen edges point out of $v$, then $v$ is its source and their
upper endpoints join to its sink by Hersh's theorem
\cite[Theorem~4.7 in the preprint]{Hersh}, with the singleton face
handled separately. Dually, the lower endpoints of the incoming
edges at the sink meet to give the source. Thus each face gives
a binuclear interval. Conversely apply the construction to the
atoms of a conuclear interval, or dually to the coatoms of a nuclear
one. In each case the resulting face has the prescribed endpoints,
so both types of interval coincide. Equation~\eqref{polyinterval}
gives injectivity since a face is determined by its vertices.
It also identifies the two inclusion orders.

For the M\"obius values one can use the atom form of the crosscut
formula~\cite{Rota}. If the atoms of $[u,v]$ do not join to $v$,
no subset contributes. Otherwise they are the $\dim F$ outgoing
edges at $u=s_F$, identified with their upper endpoints.
Any proper subset determines a proper subface of $F$ at $u$.
Its sink cannot be $v=t_F$, since~\eqref{polyinterval} would then
give the same vertex set for the two faces. Thus only the full
atom set contributes, proving~\eqref{polyfacemu}, including the
empty atom set for a singleton. Compare the stronger topological
result in~\cite[Theorem~4.11 and proof]{Hersh} and
\cite[Theorem~2.15]{GHpaths}.
The assertions on lattice properties follow from
Theorems~\ref{hansoncriterion} and~\ref{maintransfer}.
\end{proof}

\begin{cor}\label{polyfacetrace}
Use a variable $y_H$ for each facet $H$ of $P$. Let $T(F)$ be the
facets containing a nonempty face $F$, and put
$K(y)_{u,v}=y^{T(u)\cap T(v)}$ on vertices. If $N_L$ is the
M\"obius matrix of $L$, then
\begin{equation}\label{polysupporttrace}
 \operatorname{tr}(N_L K(y))=
       \sum_{\varnothing\ne F\text{ face of }P}(-1)^{\dim F}y^{T(F)}.
\end{equation}
This polynomial is independent of the choice of linear objective
among those giving lattice diagrams. It determines the face lattice
with the facets labeled.
\end{cor}
\begin{proof}
By Theorem~\ref{hershface}, a facet containing $s_F,t_F$ contains
every vertex of $F$. Thus $T(s_F)\cap T(t_F)=T(F)$, and
\eqref{polyfacemu} gives the formula. Each nonempty face is the
intersection of its containing facets, with the empty intersection
giving $P$. Hence the monomial supports, ordered by reverse inclusion,
recover the nonempty faces. Adjoin a bottom element for the empty face.
\end{proof}

Put $d=\dim P$ and $\Delta=\{T(F):F\ne\varnothing\}$.
By simplicity $|T(F)|=d-\dim F$. For $d>0$, polarity identifies
$\Delta$ with the boundary complex of the polar polytope, after
translating the origin into the interior~\cite{ZPolytopes}.
Thus the trace in~\eqref{polysupporttrace} realizes
$(-1)^d F_\Delta(-y)$, where $F_\Delta(y)=\sum_{\sigma\in\Delta}y^\sigma$
is the multigraded face polynomial~\cite{MTfaces}.

For the zonotope of a central simplicial arrangement
\cite[Propositions~5.9 and~5.10]{Hersh}, choose an objective minimized
at the vertex for $B$. The vertices of each zonotope face correspond
to the chambers incident to its dual face $F$ in the normal fan. The endpoints
$a_B(F),b_B(F)$ recover the facial weak order by Lemma~\ref{faceintervals}.
Thus the polytope trace~\eqref{polysupporttrace} and the first
trace~\eqref{flatpoly} sum over the same M\"obius intervals, weighting
them by common facets and separating hyperplanes, respectively.

\subsection{A counterexample without the lattice hypothesis}

Hersh~\cite[Remark~6.7]{Hersh} asks whether the Hasse diagram
condition alone suffices for nonrevisiting. The same example
that gives a negative answer also shows where the trace formula
can fail.

\begin{thm}\label{hershcounter}
For every $d\ge3$ there is a simple $d$-polytope whose linearly
oriented graph is a Hasse diagram and has two comparable vertices
on a facet such that every directed path between them leaves that
facet.

In the three-dimensional example below, let $\Phi_P(y)$ denote
the signed face sum in~\eqref{polysupporttrace}. Labeling the
facet in question by~$3$, we obtain
\[
             \operatorname{tr}(N_L K(y))-\Phi_P(y)=y_3-1 .
\]
\end{thm}
\begin{proof}
Orient the simple $3$-polytope of Appendix~\ref{check:polytope}
by increasing height $z$. Label its eighteen vertices $A,\ldots,R$
in this order. The table there shows that the outgoing neighbors
of each vertex are pairwise incomparable. An alternative path of
length at least two between the endpoints of an edge would make
two such neighbors comparable. Thus every edge is a cover.
The common upper bounds of $B,D$ are $E,H,K,M,N,Q,R$, with two
minimal elements $E,K$. Thus the order is not a lattice.

The boundary of facet~$3$ consists of two directed chains
from $B$ to $N$ (Figure~\ref{fig:facetpath}). The vertices $C$ and
$M$ lie on different chains, so no directed path on the facet leads
from $C$ to $M$. In the polytope the path $C\to E\to H\to M$
connects them through two vertices off the facet.

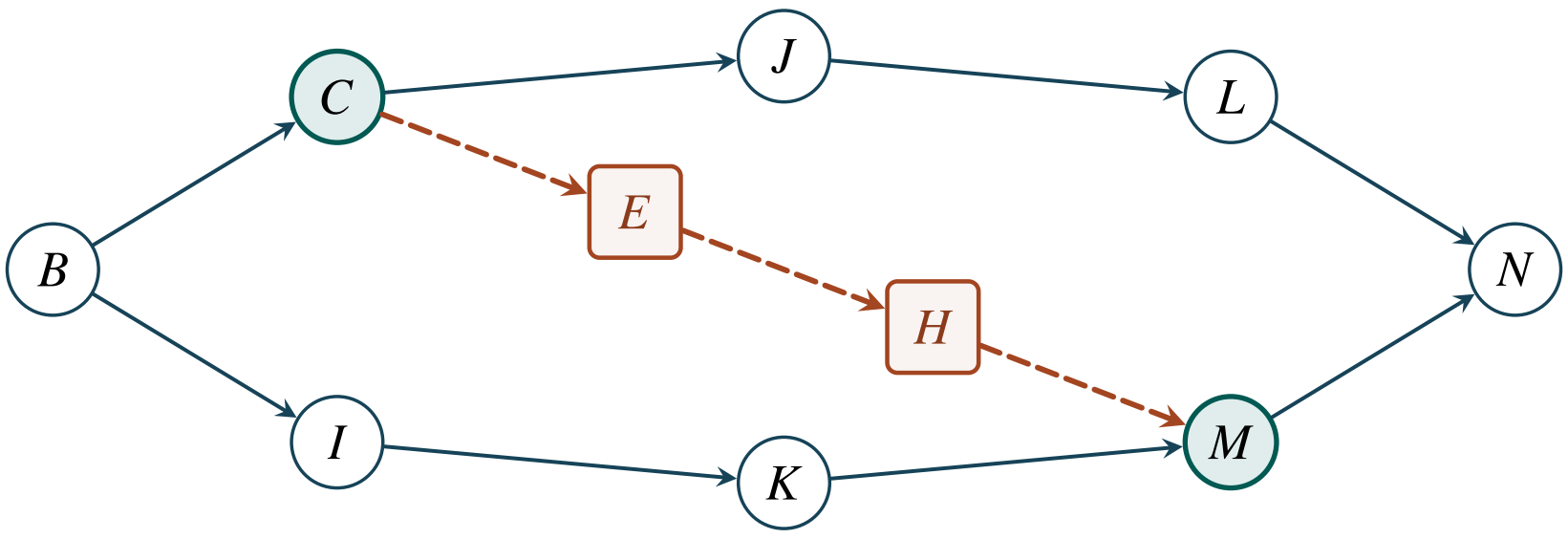
\begin{figure}[!htbp]
\centering
\begin{tikzpicture}[x=1pt,y=1pt,>=stealth,line cap=round,
  vertex/.style={circle,draw=ink,line width=.65pt,minimum size=18pt,
                 inner sep=0pt,fill=white,font=\small},
  endpoint vertex/.style={vertex,draw=teal!85!black,fill=teal!12,line width=1pt},
  off facet/.style={vertex,rectangle,rounded corners=2pt,draw=rust,
                fill=rust!6,text=rust!85!black,line width=.85pt},
  facet edge/.style={->,draw=ink,line width=.75pt},
  detour/.style={->,draw=rust,line width=1.1pt,
                 dash pattern=on 4pt off 2pt}]
  \node[vertex] (B) at (0,0) {$B$};
  \node[endpoint vertex]   (C) at (56,34) {$C$};
  \node[vertex] (J) at (144,42) {$J$};
  \node[vertex] (L) at (232,34) {$L$};
  \node[vertex] (N) at (288,0) {$N$};
  \node[vertex] (I) at (56,-34) {$I$};
  \node[vertex] (K) at (144,-42) {$K$};
  \node[endpoint vertex]   (M) at (232,-34) {$M$};
  \node[off facet]  (E) at (114.67,11.33) {$E$};
  \node[off facet]  (H) at (173.33,-11.33) {$H$};
  \foreach \u/\v in {B/C,C/J,J/L,L/N,B/I,I/K,K/M,M/N}
    \draw[facet edge] (\u)--(\v);
  \foreach \u/\v in {C/E,E/H,H/M}
    \draw[detour] (\u)--(\v);
\end{tikzpicture}
\caption{The interval $[B,N]$ in Theorem~\ref{hershcounter}.
Solid arrows follow the boundary of facet~$3$. The dashed path
passes through $E$ and $H$ outside the facet.}
\label{fig:facetpath}
\end{figure}

To compute the coefficient of $y_3$, consider pairs of nonadjacent
vertices in facet~$3$. In Figure~\ref{fig:facetpath} the open
intervals $(B,M)$ and $(C,N)$ each consist of two disjoint nonempty
chains, so $\mu(B,M)=\mu(C,N)=1$. In $[B,N)$ only $B,C,I,M$ have
nonzero M\"obius values from $B$, namely $1,-1,-1,1$. Hence
$\mu(B,N)=0$. All other comparable nonadjacent pairs on this facet
span chains of length at least two and contribute zero. The
coefficient is thus two in the trace and one in the face sum.

Every other facet $F$ has vertex set $[s_F,t_F]$
(Appendix~\ref{check:polytope}). For any interval $[s,t]$,
\[
  \sum_{s\le u\le v\le t}\mu(u,v)
   =\sum_{s\le u\le t}\mathbf1_{\{u=t\}}=1.
\]
In the polygon $F$, the contributions of vertices and edges cancel.
Each remaining comparable pair shares only $F$, so $y_F$ has
coefficient one. Vertex and edge terms agree in the two polynomials
because each edge is a cover. Thus the difference is $y_3+c$.
At $y=\mathbf1$ the trace is one by the same identity for $L$, and
$\Phi_P(\mathbf1)=1$ by Euler's formula. We conclude that $c=-1$.

For $d>3$ take the product with a $(d-3)$-cube, adding a small generic
linear objective on the cube. In the product Hasse diagram every directed path
from $(C,u)$ to $(M,u)$ keeps the cube coordinate fixed and hence
leaves the corresponding facet.
\end{proof}

\tocgroup{Appendices}

\appendix
\section{A matrix criterion for partition orders}\label{app:orders}

For a partition $\mathcal C$ of a nonempty poset $P$, define
\begin{equation}\label{raworder}
 C\preceq_{\mathcal C} D
 \quad\Longleftrightarrow\quad
 x\le y\text{ for some }x\in C,\ y\in D .
\end{equation}
This reflexive relation need not be transitive. For partitions of a lattice,
Stump asked when it defines a lattice~\cite[Problem~9.4]{Reading}.

For the chamber partition under deletion, the support of a
compressed zeta matrix records this relation. We first give the
matrix test and then compare it with the compression of the
M\"obius matrix in Theorem~\ref{compression}.

For a finite partition set $Z_{CD}=\mathbf1_{\{C\preceq_{\mathcal C} D\}}$.
If $P$ is finite and $D_0$ is the fiber matrix of its projection,
then $Z_{CD}=1$ exactly when $(D_0^{\mathsf T}Z_P D_0)_{CD}>0$.
Write $r_C$ for the rows of $Z$ and $\odot$ for entrywise multiplication.

\begin{thm}\label{stumpfinite}
Suppose $\mathcal C$ is finite and $P$ has a least and a greatest
element. Relation~\eqref{raworder} is a lattice order if and only if
$Z$ is nonsingular over $\mathbb Q$ and
\begin{equation}\label{stumppos}
        (r_C\odot r_D) Z^{-1}\ \ge\ 0
          \qquad\text{entrywise for all }C,D\in\mathcal C .
\end{equation}
In that case the row in~\eqref{stumppos} is the unit row indexed
by $C\vee D$. Neither transitivity nor antisymmetry is assumed.
\end{thm}
\begin{proof}
For a lattice, $Z$ is a zeta matrix and
$r_C\odot r_D=r_{C\vee D}$. Conversely the hypothesis expresses each
row product as a nonnegative combination of the rows. Its coefficients
sum to one, by the column of the class containing the greatest
element. A convex combination of zero-one vectors is a zero-one
vector only if all vectors of positive weight coincide. Thus the
supports $S_C$ of the rows are closed under intersection.

To recover the order on the classes, let $T_D$ be the intersection
of all row supports containing column $D$. This family is nonempty
by reflexivity, so $T_D$ is a row support. By construction,
$D\in S_C$ if and only if $T_D\subseteq S_C$. Thus $T_D=T_E$
makes columns $D$ and $E$ identical, so nonsingularity gives $D=E$.
The family $(T_D)$ therefore permutes $(S_D)$. Since $T_D\subseteq S_D$
for every $D$, summing cardinalities gives equality throughout.
Hence $C\preceq_{\mathcal C} D$ exactly when $S_D\subseteq S_C$. This is a
partial order with joins given by intersection. The class of the
least element is its bottom, so finiteness gives meets.
\end{proof}

For instance, in the four-element Boolean lattice identify the two
atoms and leave the other two elements alone. The quotient is a
three-element chain and satisfies~\eqref{stumppos}. The partition
is not a lattice congruence, since meeting the identified atoms
with one of them would also identify that atom with the bottom.

For $S\subseteq E$, let $D_S$ be the fiber matrix of $R\mapsto R|_S$
on $P_B$. The transitive closure of~\eqref{raworder} on these fibers
is the deletion order, even when $P_B$ has no greatest element.

\begin{cor}\label{deletionclasses}
For a finite real affine arrangement, partition the chambers by their
signs on $S$. Then~\eqref{raworder} defines a lattice on the classes
if and only if the deletion order is a lattice and
\[
 \mathbf1_{\{D_S^{\mathsf T}Z_BD_S>0\}}
       =\big(D_S^{\mathsf T}N_BD_S\big)^{-1},
\]
where the left side denotes entrywise support.
\end{cor}
\begin{proof}
The relation lies in the deletion order and contains every cover
of that order. To lift a cover, cross the relative interior of the
common facet away from the deleted hyperplanes. Thus transitivity forces equality
with the deletion order. The left side records~\eqref{raworder},
and the right side is the deletion zeta matrix by~\eqref{compressionformula}.
\end{proof}

\section{Proof details and computations}\label{app:checks}

\subsection{The rank counts for nine central hyperplanes}\label{check:tutte}
We verify the table in Example~\ref{diagTutteExamples}. Both
lists have rank four and no proportional pair.
For $\mathcal A$, use the affine chart with last coordinate one
in projective three-space. The last four lie on the line
$L$ given by $z=1$, $y=2x+1$, including its point at infinity.
The five other points are the corners of a square and $v=(0,0,1)$.
They give distinct planes through $L$, since the four corner values
of $y-2x$ are distinct and $v$ gives $z=1$. No line through two
of the five meets $L$. Thus only triples on $L$ have rank two.
Rank-three quadruples consist of three points on $L$ and one off
it ($20$ choices), the square, or a triple off $L$ and one on it.
The plane of any three corners meets $L$ at its point at infinity.
The plane of $v$ and two corners cuts $z=1$ in the line through $v$
parallel to their segment. This meets $L$ at a listed point for all four sides
and the diagonal of slope one, giving $20+1+4+5=30$ in all.
The rank-three five-sets are $L$ with one extra point and the
square with the point at infinity.

For $\mathcal B$, projection modulo $e_4$ gives four pairs of equal
vectors, any three distinct images independent. Taking one from
each pair gives rank four since the sum of the first three heights
is at most three and the fourth is at least four. The four dependent
triples consist of $e_4$ with one pair. Their $24$ extensions by a
single element and the six unions of two pairs give the rank-three
quadruples. The rank-three five-sets consist of $e_4$ and two pairs.
In each list the six rank-three five-sets together use all nine
labels, so they cannot be the six five-subsets of a nonspanning
six-set. Hence every subset of size at least six spans.

\subsection{Discriminants for two parallel hyperplanes}\label{check:parallel}
For $j=2,3$ compute $Q_j(x,y)=\operatorname{tr}(A^j)$ from the
matrix in the proof of Proposition~\ref{parallelirred}. Bihomogenize
$Q_j$ and take the discriminant in the first pair of variables.
In the chart with coordinate $y$, reduce the discriminant modulo $7$
and scale to be monic. In descending order its coefficients are
\[
 \begin{array}{c|l}
 j & \text{coefficients over }\mathbb F_7\\ \hline
 2 & 1,-1,-2,0,1\\
 3 & 1,0,-1,-1,1,1,3,-2,-1,1,1,3,1 .
 \end{array}
\]
Applying the Euclidean algorithm to each polynomial and its derivative
gives nonzero remainders of degrees $2,1,0$ and $10,9,8,7,5,4,3,2,1,0$,
respectively. Both reductions have full degree, so there is no root
at infinity. The resultants are nonzero modulo $7$, hence both
discriminants are squarefree over~$\mathbb C$.

\subsection{Incidences in the ten-plane examples}\label{check:tenplanes}
For each list in Proposition~\ref{maggap}, we verify that $123$
is the only dependent triple of normals and that the listed points
exhaust the intersections of four or more planes. Form a ten-row
matrix with rows
$(1,0,0,0),(0,1,0,0),(1,2,0,0)$ followed by $(a,b,1,c)$.
For $k=3,4$ take the $k$-row minors on the first $k$ columns in
increasing row order. Omit $123$ for $k=3$ and all four-subsets of the
incidence sets in the proof of Proposition~\ref{maggap} for $k=4$.
Group the remaining minors by the number $j$ of selected rows
among the first three. The products in these groups modulo $67$ are
\[
\begin{array}{c|rrr|rrr}
 (k,j)&(3,0)&(3,1)&(3,2)&(4,0)&(4,1)&(4,2)\\ \hline
 \mathcal A  &44&27&6&37&44&53\\
 \mathcal A' &65&7&6&63&25&13
\end{array}
\]
Each product is nonzero, so no unlisted triple is dependent and
no unlisted quadruple has a common point. The triple $123$ has
rank two, and each four-set contains an independent triple.
Its intersection, if nonempty, is therefore a single point.

\subsection{The two pencils in the radius bound}\label{check:radius}
In the proof of Theorem~\ref{radius}, the two pencil orders $P,Q$
each consist of two chains with common ends. Their product is
refined by the four sign pairs of Lemma~\ref{prod}. We check that the
choices $(\alpha,\beta)=(1,3)$ and $(2,4)$ remove precisely $D_1$
and $D_2$, respectively, and identify the obstruction to
order-convexity in the original $K_1$.

Put $p=\{p_i\}$ and $q=\{q_i\}$. The table lists the negative
sets in each block. A starred entry ranges over a chain of $m$ sets.
Each unstarred entry is the sole set in its block. In either pencil
the block indices form two chains, $0<1<2<3$ and $0<5<4<3$.
\[
\begin{array}{c|cccccc}
 i&0&1&2&3&4&5\\ \hline
 P_i&\varnothing&\{d\}\cup p' \ (*) &\{d\}\cup p&
 \{a,d\}\cup p&\{a\}\cup(p\setminus p')\ (*) &\{a\}\\
 Q_i&\varnothing&\{c\}&\{b,c\}\cup q' \ (*) &
 \{b,c\}\cup q&\{b\}\cup q&q\setminus q'\ (*)
\end{array}
\]
Here $p',q'$ run through the proper initial segments, including the
empty set, in decreasing order of $t_i$ and increasing order of $s_i$,
respectively. This follows by crossing the lines in each plane, starting
by changing the sign of $d$ or $c$. Opposite sectors have indices
differing by three modulo six.

Write $\yes=\{0,1,2,3\}$, $\oc=\{0,1,3\}$, $\od=\{0,2,3\}$.
Single digits denote singletons. For $(\alpha,\beta)=(1,4)$, entry
$(i,j)$ gives the codes allowed for every pair of sectors in block
$i$ of the first pencil and block $j$ of the second.
\begin{equation}\label{grid}
\renewcommand{\arraystretch}{1.15}
\begin{array}{c|cccccc}
 i\backslash j&0&1&2&3&4&5\\ \hline
 0&0&\yes&\yes&\yes&\yes&0\\
 1&0&\od&\od&\od&\yes&0\\
 2&\od&\od&\od&\od&\yes&\od\\
 3&\yes&\yes&3&3&\yes&\yes\\
 4&\oc&\yes&3&3&\oc&\oc\\
 5&\oc&\yes&\oc&\oc&\oc&\oc
\end{array}
\end{equation}
For $(1,3)$ delete $(0,1,1)$ and $(3,4,2)$ from the allowed triples.
For $(2,4)$ delete $(0,4,2)$ and $(3,1,1)$. In each triple the last
entry indexes the sign pair. All four triples refer to singleton blocks.
At $(1,1)$ the set $\od$ excludes $1$, so the triple
$(\{d\},\{c\},1)$ used in the proof is absent. Since
$P_3=E_P$ and $Q_4=E_Q\setminus\{c\}$, the listed deletions
are exactly $D_1,D_2$.

The four boundary rays of any product sector map under $(f,h)$ to
positive or negative multiples of $(1,u)$ with $u>0$. The interior
consists of positive combinations of the four rays before mapping.
Positive rays permit sign pair $0$, negative rays permit sign pair $3$.
For mixed rays, sign pair $1$ occurs exactly when some slope in the positive
group exceeds one in the negative group, with the comparison reversed for sign pair $2$.
Indeed, the two slope averages must have that order, and a strict
comparison can be realized by weighting the selected rays dominantly.

The positive images of the rays $(t_i,-1)$ in the first plane and
$(s_i,1)$ in the second have respective slopes
\[
    \tau_i=\frac{\alpha t_i-\beta}{t_i-1},\qquad
    \sigma_i=\frac{2s_i+3}{s_i+1},\qquad
    0<\tau_i<\alpha\le 2<\sigma_i<3\le\beta .
\]
The coordinate rays give the other slopes. For clarity the complete
comparison data are below. A minus sign means a negative multiple of
$(1,u)$ for the indicated slope $u$. Each $\tau$ or $\sigma$ denotes
a slope of the indicated family.
\[
\begin{array}{c|lll}
 &0&1&2\\ \hline
 P&+\alpha,+\beta&(+\alpha,+\tau)\ \text{or }(+\tau,+\tau)&+\tau,-\beta\\
 Q&+2,+\sigma&+2,-3&(-3,-\sigma)\ \text{or }(-\sigma,-\sigma)
\end{array}
\]
Negate the signs for blocks $3,4,5$. Comparing the two rays from
each row gives \eqref{grid}. In particular at $(0,1)$ the largest
positive slope is $\beta$ and the only negative-ray slope is $3$.
At $(0,4)$ the smallest positive slope is $\alpha$ and the sole
negative-ray slope is $2$. The strict comparisons lost on tying these
values occur only here and at the two antipodes, as the lists show.

For all three parameter choices the cells allowing only $0$ form the down-set
$\{0,1\}\times\{0,5\}$ in block indices. The cells allowing only $3$
form the opposite up-set. Every other cell allows both $0$ and $3$,
so $K_0$ is a down-set and $K_3$ an up-set. In \eqref{grid} the cells
missing $1$ that have both a $1$ below and a $1$ above are exactly
\[
                           (1,1),\quad(2,1).
\]
Cells allowing only $0$ or only $3$ cannot intervene. In row $2$ the missing
entries of columns $0,5$ have no $1$ below. In rows $1,2$ the missing
entries of columns $2,3$ have no $1$ above. This leaves only column
$1$, where the only lower and upper witnesses are $(0,1)$ and $(3,1)$.
These two blocks are singletons, respectively minimal and maximal
among those allowing $1$. Projection to block indices preserves
order, and each block has constant codes. Hence the only such
endpoints in $K_1$ are $(\varnothing,\{c\})$ and $(E_P,\{c\})$.

\subsection{The three-dimensional counterexample}\label{check:polytope}
For Theorem~\ref{hershcounter} use height $z$ on the polytope in
$\mathbb R^3$ given below. Row numbers label the facets.

\[
\begin{array}{r@{\quad}rcl@{\qquad}r@{\quad}rcl@{\qquad}r@{\quad}rcl}
0& x+y-z&\le&0 & 4&x-2y+z&\le&42 &8&-x-2y+z&\le&38\\
1& -y&\le&0    & 5&x+2y-z&\le&6  &9&-2x+y+z&\le&72\\
2& -x&\le&0    & 6&x-y+z&\le&54  &10&y&\le&30\\
3& -3x+y&\le&3 & 7&-x+y&\le&17
\end{array}
\]
The point $(1,1,4)$ is interior. Boundedness follows from $0\le
y\le30$ and $0\le x\le z\le54-x+y$.
The table gives coordinates, tight rows $T$, the absolute determinant
of their normals, higher neighbors $U$, and the set $R^+$ of vertices
reachable by nonempty directed paths. Strings of letters denote sets.

\begin{center}\small
\setlength{\tabcolsep}{8pt}
\begin{tabular}{@{}crrccl@{}}
\toprule
Vertex & $(x,y,z)$ & $T$ & $|\det|$ & $U$ & $R^+$\\
\midrule
A & $(0,0,0)$ & $0,1,2$ & 1 & \texttt{BDF} & \texttt{BCDEFGHIJKLMNOPQR} \\
B & $(0,3,3)$ & $0,2,3$ & 1 & \texttt{CI} & \texttt{CEHIJKLMNOPQR} \\
C & $(1,6,7)$ & $0,3,5$ & 3 & \texttt{EJ} & \texttt{EHJLMNOPQR} \\
D & $(21,0,21)$ & $0,1,4$ & 2 & \texttt{EG} & \texttt{EGHKMNQR} \\
E & $(24,6,30)$ & $0,4,5$ & 2 & \texttt{H} & \texttt{HMNQR} \\
F & $(0,0,38)$ & $1,2,8$ & 1 & \texttt{GI} & \texttt{GIKMNR} \\
G & $(2,0,40)$ & $1,4,8$ & 2 & \texttt{K} & \texttt{KMNR} \\
H & $(24,12,42)$ & $4,5,6$ & 2 & \texttt{MQ} & \texttt{MNQR} \\
I & $(0,3,44)$ & $2,3,8$ & 1 & \texttt{K} & \texttt{KMNR} \\
J & $(7,24,49)$ & $3,5,7$ & 2 & \texttt{LO} & \texttt{LNOPQR} \\
K & $(2,9,58)$ & $3,4,8$ & 2 & \texttt{M} & \texttt{MNR} \\
L & $(7,24,62)$ & $3,7,9$ & 2 & \texttt{NP} & \texttt{NPR} \\
M & $(3,12,63)$ & $3,4,6$ & 3 & \texttt{N} & \texttt{NR} \\
N & $(4,15,65)$ & $3,6,9$ & 3 & \texttt{R} & \texttt{R} \\
O & $(13,30,67)$ & $5,7,10$ & 1 & \texttt{PQ} & \texttt{PQR} \\
P & $(13,30,68)$ & $7,9,10$ & 1 & \texttt{R} & \texttt{R} \\
Q & $(15,30,69)$ & $5,6,10$ & 2 & \texttt{R} & \texttt{R} \\
R & $(14,30,70)$ & $6,9,10$ & 3 & \texttt{--} & \texttt{--} \\
\bottomrule
\end{tabular}
\end{center}

Substitution verifies the tight rows and strict slack elsewhere.
The determinants give eighteen distinct simple vertices. Euler's
formula and minimum degree three give $f_0\le 2f_2-4\le18$, so
the list is exhaustive. Two vertices are adjacent exactly when
they share two tight rows. The last column is checked from bottom to
top using $R^+(v)=\bigcup_{w\in U(v)}(\{w\}\cup R^+(w))$.

The reachable sets in the last column show that the outgoing
neighbors of each vertex are pairwise incomparable.

For facet $F_i$, the rows with $i\in T$ list its vertices in
increasing height, from its source $s_i$ to its sink $t_i$.
Comparing these rows with the vertices reachable from $s_i$
that can reach $t_i$, including the endpoints, gives
\[
 [s_i,t_i]\setminus\operatorname{Vert}(F_i)
 =\begin{cases}
    \{E,H\},&i=3,\\
    \varnothing,&i\ne3.
  \end{cases}
\]

\section*{Declaration of generative AI use}

During the preparation of this manuscript, OpenAI's ChatGPT and
Codex were used to explore mathematical constructions and proof
strategies, develop and refine mathematical arguments, search the
literature, perform computational checks, and assist with manuscript
preparation. The authors take full responsibility for the mathematical
content and the final manuscript.

\end{document}